\documentclass[11pt,a4paper]{amsart}
\usepackage[T1]{fontenc}
\usepackage{lmodern,amsmath,amssymb,amsthm,mathtools}
\usepackage[margin=28mm]{geometry}
\usepackage{microtype,needspace,array}
\usepackage{xcolor}
\usepackage[colorlinks=true,linkcolor=blue!45!black,citecolor=blue!45!black,urlcolor=blue!45!black]{hyperref}
\newtheorem{theorem}{Theorem}[section]
\newtheorem{proposition}[theorem]{Proposition}
\newtheorem{lemma}[theorem]{Lemma}
\newtheorem{corollary}[theorem]{Corollary}
\newtheorem*{maintheorem}{Main theorem}
\theoremstyle{definition}

\theoremstyle{remark}
\newtheorem{remark}[theorem]{Remark}
\numberwithin{equation}{section}
\DeclareMathOperator{\GL}{GL}
\DeclareMathOperator{\Ind}{Ind}
\DeclareMathOperator{\cInd}{c\!\operatorname{-Ind}}
\DeclareMathOperator{\Hom}{Hom}
\DeclareMathOperator{\Tr}{Tr}
\DeclareMathOperator{\tr}{tr}
\DeclareMathOperator{\Nm}{N}
\DeclareMathOperator{\Gal}{Gal}
\DeclareMathOperator{\Art}{Art}
\DeclareMathOperator{\AS}{AS}
\DeclareMathOperator{\Sw}{Sw}
\DeclareMathOperator{\rsw}{rsw}
\DeclareMathOperator{\Res}{Res}
\DeclareMathOperator{\vol}{vol}

\newcommand{\C}{\mathbb C}
\newcommand{\F}{\mathbb F}
\newcommand{\Q}{\mathbb Q}
\newcommand{\Z}{\mathbb Z}
\newcommand{\mc}{\mathcal}
\newcommand{\mf}{\mathfrak}
\newcommand{\ol}{\overline}
\newcommand{\one}{\mathbf 1}

\DeclareMathOperator{\End}{End}
\title[Local constructions for local Langlands for $\GL_3$]{Local constructions for the local Langlands correspondence for $\GL_3$}
\author{Fukuhiro Ueda}
\address{Research Institute for Mathematical Sciences, Kyoto University, Kyoto 606--8502, Japan}
\email{fueda@kurims.kyoto-u.ac.jp}
\date{}
\begin{document}
\begin{abstract}
We give purely local constructions of the local Langlands correspondence for $\GL_3$ in residue characteristic three. We use local Fourier transformation in equal characteristic and cubic induction and tame descent in mixed characteristic. In the essentially tame cases described by Bushnell and Henniart, we verify the local factor identities by finite character sums. The correspondence matches central characters with determinants and preserves local factors under all character twists. These identities characterize it. The Langlands classification gives the full correspondence over every nonarchimedean local field.
\end{abstract}
\maketitle
\begingroup
\raggedbottom
\linespread{0.98}\selectfont
\tableofcontents
\clearpage
\endgroup

\begingroup
\raggedbottom
\section{Introduction}\label{sec:combined-intro}
Let $F$ be a nonarchimedean local field with residue field $k$ of characteristic $p$ and cardinality $q$. Write $\mathcal G_3(F)$ for the isomorphism classes of irreducible three-dimensional Weil representations of $F$, and $\mathcal A_3(F)$ for the isomorphism classes of supercuspidal complex representations of $\GL_3(F)$. We construct a correspondence between these sets when $p=3$, in both equal and mixed characteristic.

Put $\Psi(z)=\exp(2\pi i\Tr_{k/\mathbf F_p}(z)/p)$ for $z\in k$. Fix a uniformizer $\varpi$ of $F$ and an additive character $\psi_F$ of conductor ideal $\mathfrak p_F$ whose restriction to $\mathcal O_F$ is $x\mapsto\Psi(\bar x)$. Reciprocity sends a uniformizer to geometric Frobenius. We call $\sigma\in\mathcal G_3(F)$ and $\pi\in\mathcal A_3(F)$ a \emph{matching pair} if
\begin{equation}\label{eq:combined-matching}
 \det\sigma=\omega_\pi,\qquad
 \varepsilon(s,\sigma\otimes\nu,\psi_F)
 =\varepsilon(s,\pi\otimes(\nu\circ\det),\psi_F)
\end{equation}
for every quasi-character $\nu:F^\times\to\C^\times$ and every $s\in\C$. Here $\omega_\pi$ is the central character of $\pi$.

\begin{maintheorem}
Let $F$ be a nonarchimedean local field. The matching relation~\eqref{eq:combined-matching} defines a unique bijection
\[
 \mathcal L_F^{-1}:\mathcal A_3(F)\xrightarrow{\sim}\mathcal G_3(F).
\]
It commutes with quasi-character twists and is independent of the choice of nontrivial additive character.
\end{maintheorem}

Theorem~\ref{thm:supercuspidal-correspondence} proves this statement. Local class field theory, the rank-two correspondence~\cite{BH06}, and the Langlands classification extend it to a bijection between three-dimensional Frobenius-semisimple Weil--Deligne parameters and irreducible admissible representations of $\GL_3(F)$, including reducible parameters and those with nonzero monodromy (Theorem~\ref{thm:full-GL3-correspondence}).

In residue characteristic three, the proof proceeds as follows. First, for positive Swan conductor prime to three, we construct a matching Weil representation from the simple type. The local converse theorem (Theorem~\ref{thm:converse}) shows that a Weil representation matches at most one supercuspidal representation. The finite counts in Propositions~\ref{prop:automorphic-normalized-count} and~\ref{prop:Weil-normalized-count} then show that the matching relation defines a bijection at each positive Swan conductor prime to three. The Weil count uses local Fourier transformation in equal characteristic and Koch's local numerical theorem in mixed characteristic~\cite{Koch80Sem,Koch80}. Every supercuspidal representation and every irreducible cubic Weil representation outside the unramified-cubic family is a quasi-character twist of one with positive Swan conductor prime to three (Lemmas~\ref{lem:automorphic-conductor-lowering}--\ref{lem:Weil-conductor-lowering}). The prime-to-three correspondence above and the unramified-cubic correspondence (Theorem~\ref{thm:unramified-cubic-pairing})
 therefore give the result in all cases. 
 
Table~\ref{tab:construction-cases} summarizes the constructions. In the minimal cubic cases, $m=\Sw_F(\pi)>0$ and $3\nmid m$. In the mixed-characteristic rows, $p=3$, $E_0/F$ is the initial adapted cubic parameter field and $w=d_{E_0/F}-2$. For $m\leq2w$, the coefficient $s_0$ comes from the adapted equation $\beta^3+s_0\beta=A$ of Proposition~\ref{prop:mixed-depressed}. When $s_0\ne0$, $m$ is even and $P$ is the residue quartic~\eqref{eq:boundary-quartic}.

\begin{table}[htbp]
\centering
\small
\renewcommand{\arraystretch}{1.2}
\begin{tabular}{@{}>{\raggedright\arraybackslash}p{0.40\textwidth}>{\raggedright\arraybackslash}p{0.34\textwidth}>{\raggedright\arraybackslash}p{0.18\textwidth}@{}}
\hline
Case & Construction & Reference \\
\hline
$p\ne3$ & Local tame cubic comparison & Theorem~\ref{thm:prime-to-three-supercuspidal} \\
$p=3$, unramified-cubic family & Unramified-cubic correspondence & Theorem~\ref{thm:unramified-cubic-pairing} \\
Equal characteristic three, minimal cubic data & Local Fourier transformation, specialization and tame descent & Theorem~\ref{thm:equal-characteristic-comparison} \\
Mixed characteristic, $m>2w$ & Corrected cubic induction & Theorem~\ref{thm:mixed-strict} \\
Mixed characteristic, $m\leq2w$, $s_0\ne0$, and $P$ has a residue-field root & Boundary cubic induction & Theorem~\ref{thm:mixed-boundary} \\
Mixed characteristic, $m\leq2w$, and either $s_0=0$, or $s_0\ne0$ and $P$ has no residue-field root & Construction over a tame extension and descent & Theorem~\ref{thm:boundary-tame-descent} \\
Remaining supercuspidals with $p=3$ & Conductor lowering by character twists and untwisting & Theorem~\ref{thm:supercuspidal-correspondence} \\
General three-dimensional Weil--Deligne parameters & Generalized Steinberg representations and Langlands quotients & Theorem~\ref{thm:full-GL3-correspondence} \\
\hline
\end{tabular}
\caption{Construction of the correspondence by cases.}
\label{tab:construction-cases}
\end{table}

 The classifications on both sides and the $\GL_3$ correspondence were already known. On the Weil side, Koch treated the primitive case~\cite{Koch77} and Kutzko the imprimitive case in prime dimension~\cite{Kut79}. On the automorphic side, Bushnell and Kutzko classified supercuspidal representations of $\GL_3(F)$ by extended simple types and compact induction~\cite{BK93}. Henniart proved the correspondence over every nonarchimedean local field~\cite{Hen83}. The contribution here is instead a purely local explicit construction in residue characteristic three.

\subsection{Construction strategy and local inputs}
Our constructions start from the explicit character data of a minimal cubic type. The theory of simple types of Bushnell and Kutzko~\cite{BK93} and the character models of Bushnell and Henniart~\cite[Sections~2.1--2.4]{BH19Char} express the type in terms of a character of a parameter field and describe its behavior under adapted changes of parameter; we also use the corresponding parameter-change and different-stability propositions~\cite[Section~6.1, Proposition~(2); Section~6.2, Proposition]{BH19Car}.

A guiding principle is the explicit formula for the character-twisted epsilon factors of a minimal cubic type obtained in Theorem~\ref{thm:general-automorphic-factors}. Their dependence on the twisting character has the form of a rank-one stationary-phase calculation over a cubic field. We use this form to identify candidate Weil representations and, in the mixed-characteristic boundary case, to determine the correction character and the cubic parameter field; the subsequent arguments prove that the resulting representations give the required identities for every character twist. In equal characteristic this leads to the local Fourier construction of Section~\ref{subsec:fourier-construction}; in mixed characteristic it leads to the cubic induction constructions of Theorems~\ref{thm:mixed-strict} and~\ref{thm:mixed-boundary}.

Several previously known cases and constructions enter as inputs or precedents. Bushnell and Henniart constructed the essentially tame correspondence in terms of admissible pairs and determined the rectifying characters relating the Weil and compact-induction parametrizations~\cite{BH05I,BH05II,BH10III}. We retain their local admissible-pair classifications, but prove the factor comparisons in Theorems~\ref{thm:prime-to-three-supercuspidal} and~\ref{thm:unramified-cubic-pairing} directly. In particular, the compatibility with cyclic base change and automorphic induction used in~\cite[Proposition~3.2(6)--(7), Theorem~3.3 and Corollary~3.3]{BH05I} is not assumed. Their description of epipelagic parameters also gives an explicit treatment of a wild Swan-one family~\cite{BH14}. Imai and Tsushima constructed Weil representations of Swan conductor one using compactly supported cohomology of Artin--Schreier sheaves and identified the parameters of simple supercuspidal representations~\cite[Theorem~4.1]{IT23}; their construction includes primitive parameters. They also realized the simple supercuspidal correspondence in the cohomology of reductions of affinoids in the Lubin--Tate perfectoid space~\cite{IT21}. These results provide geometric precedents for the Artin--Schreier cohomology and tame-extension arguments used below.

The local-factor calculations use the Godement--Jacquet functional equation, rank-one local constants, epsilon induction, and the twisting and congruence theorems of Deligne--Henniart and Henniart~\cite{GJ72,DH81,Hen84}. We use Langlands's local epsilon-factor formalism~\cite[Theorem~A, p.~vii; Theorem~2.1 and Lemma~2.2, pp.~7--9]{Langlands}, together with the local proofs of the First and Second Main Lemmas in~\cite[Theorem~1.1]{UedaFML,UedaSML}. On the geometric side we use Laumon's local Fourier functors and their rank and ramification properties~\cite[Section~2.4]{Lau87}, the local character calculations of Abbes--Saito~\cite{AS10}, and the base-change results specified in Sections~\ref{sec:unified-local-bridge}--\ref{sec:unified-initial-conductors}.

The proof uses auxiliary curves over the finite residue field and their compactly supported cohomology to realize local Fourier transforms and to compare local constants. In particular, the proof of the local Fourier equivalence and its Swan formulas uses Gabber--Katz extension and stationary phase~\cite[Sections~2.2 and~2.5]{Lau87}. The construction does not globalize a local automorphic representation or use a global automorphic correspondence, cyclic base change, automorphic induction, or a global product formula for epsilon factors.

\subsection{The equal-characteristic construction}
Suppose $F=k((t))$ and $p=3$. After treating the unramified-cubic family and allowing character twists, it suffices to consider a supercuspidal representation $\pi$ of positive Swan conductor $m$ with $3\nmid m$. Its simple type supplies adapted data $(E,\beta,\xi)$ as defined in Section~\ref{sec:general-automorphic-factors}: $E/F$ is a totally ramified cubic parameter field, $v_E(\beta)=-m$, and $\xi$ is the character occurring in the compact-induction model.  The field $E/F$ may be inseparable.

Put $b=t\beta$. Its valuation in $E$ is $3-m$, so it defines a tame extension of degree $|3-m|$ over the local field with parameter $b$ or $b^{-1}$, according to the sign of $3-m$. Multiplying $\xi$ by the Artin--Schreier and quadratic characters specified in~\eqref{eq:Fourier-construction} gives a character $\Gamma$. Tame induction gives a representation of rank $|3-m|$ and Swan conductor $m$. The appropriate local Fourier transform then has rank three. After the Gaussian normalization in~\eqref{eq:Fourier-construction}, we obtain the representation $\Sigma(E,\beta,\xi)$, which we call the \emph{Fourier construction}.

Theorem~\ref{thm:equal-characteristic-comparison} proves that this construction matches $\pi$. The determinant--epsilon identity of Theorem~\ref{thm:unified-cubic-epsilon-bridge}, proved using the local change-of-variable formula, converts the comparison into an identity of arithmetic rank-one sheaves. For $m>3$, a family of normalized cubic parameters has a nonempty separable open set where Abbes--Saito and the direct separable comparison apply. The determinant and every character-twisted identity extend from that open set to the original parameter.

For $m=1,2$, Proposition~\ref{prop:conceptual-tame-compatibility} identifies the restricted Fourier representation of normalized cubic data, after a suitable tame extension, with the Fourier construction of higher conductor. Proposition~\ref{prop:critical-normalization} normalizes the transported adapted data while preserving their supercuspidal and Fourier representations. Theorem~\ref{thm:unified-large-conductor-comparison} then gives the determinant and all character-twisted local-factor identities over the extended field, and tame descent through degrees four and thirteen gives the corresponding identities over $F$.

\subsection{The mixed-characteristic construction}
Suppose $F$ is a nonarchimedean local field of mixed characteristic $(0,3)$. Let $\pi$ be a supercuspidal representation of Swan conductor $m$ prime to three. Proposition~\ref{prop:minimal-cubic-types} supplies a minimal cubic type; choose an adapted parameter for its simple character as in Subsection~\ref{subsec:adapted-character-model}, and let $E_0/F$ be its parameter field. Put $w=d_{E_0/F}-2$, where $d_{E_0/F}$ is the different exponent. The construction has two cases. If $m>2w$, the parameter-change results used in Section~\ref{sec:mixed-strict} produce a parameter for the same simple character and a quasi-character $\chi$ of the multiplicative group of its cubic field $E$. The representation
\[
 \delta_{E/F}\otimes\Ind_{W_E}^{W_F}\chi
\]
then matches $\pi$ (Theorem~\ref{thm:mixed-strict}); here $\delta_{E/F}$ is the discriminant character. The character $\chi$ is obtained from the automorphic character by the explicit finite correction in that theorem.

If $m\leq2w$, Proposition~\ref{prop:mixed-depressed} chooses an adapted trace-zero parameter satisfying $\beta^3+s_0\beta=A$ for the same simple character. A residue-field quartic determines the possible cubic inducing data. When $s_0\ne0$ and the residue quartic has a root in $k$, Theorem~\ref{thm:mixed-boundary} constructs the inducing character directly. In the remaining cases, the construction is made over a tame extension $T/F$ of two-power degree. The self-twists of the resulting supercuspidal representation establish the Galois invariance of the representation over $T$, and descent with prescribed determinant (Proposition~\ref{prop:general-determinant-descent}) gives a representation of $W_F$. This descent specifies the Frobenius action as well as the inertia action. Theorem~\ref{thm:boundary-tame-descent} proves the local-factor identities over $F$. For $s_0\ne0$, the residue quartic distinguishes the imprimitive parameters constructed by cubic induction in Section~\ref{sec:mixed-boundary} from the primitive parameters constructed by tame descent in Section~\ref{sec:mixed-descent} (Remark~\ref{rem:boundary-primitivity}).

Thus Theorem~\ref{thm:mixed-all-minimal} is independent of the equal-characteristic construction. Remark~\ref{rem:mixed-equal-close-fields} explains how the equal- and mixed-characteristic constructions are nevertheless related by close-fields transport in a small-conductor range; Appendix~\ref{app:close-fields} proves the comparison.

Part~1 contains the common local arguments, including the case $p\ne3$. Part~2 constructs and compares the equal-characteristic parameters, and Part~3 gives the direct mixed-characteristic construction. Part~4 assembles the correspondence, first in residue characteristic three and then for all three-dimensional Weil--Deligne parameters. Statements whose proofs do not depend on rank three are formulated in their natural generality.

\clearpage
\endgroup
\part{Common local arguments}

\section{Local tools}\label{sec:tools}
For a nonarchimedean local field $F$, write $\mc O_F$, $\mf p_F$, $v_F$, and $k_F$ for its valuation ring, maximal ideal, normalized valuation, and residue field. Put $v_F(0)=+\infty$, $q_F=|k_F|$, and $|x|_F=q_F^{-v_F(x)}$ for $x\in F^\times$, and write $\ol x$ for the residue of $x\in\mc O_F$. Put $U_F^0=\mc O_F^\times$ and $U_F^j=1+\mf p_F^j$ for integers $j\geq1$. For $a\in k_F$, let $[a]$ denote its Teichmueller representative in $\mc O_F$, with $[0]=0$. In equal characteristic this is the representative in the coefficient field.

When $p=3$, write $\chi_2:k^\times\to\{1,-1\}$ for the quadratic character.

\subsection{Conductors and epsilon factors}\label{subsec:conventions-epsilon}
A quasi-character of $F^\times$ is a locally constant homomorphism $\nu:F^\times\to\C^\times$. Its conductor exponent and Swan conductor are
\[
a_F(\nu)=\min\{j\in\Z_{\geq0}:\nu|_{U_F^j}=1\},\qquad
\Sw_F(\nu)=\max\{a_F(\nu)-1,0\}.
\]
It is unramified if $a_F(\nu)=0$, tame if $a_F(\nu)\leq1$, and wild otherwise. For an integer $r\geq1$, write $\mu_r(F)=\{z\in F^\times:z^r=1\}$ and abbreviate $\mu_r=\mu_r(\C)$. Write $\mu_{3^\infty}=\bigcup_{j\geq0}\mu_{3^j}$.

Write $W_F$ for the Weil group of $F$, $I_F$ for inertia, $P_F$ for wild inertia, and $I_F^u$ for the upper-numbered ramification subgroup at a real index $u>0$.  A Weil representation is a continuous homomorphism $\sigma:W_F\to\GL(V)$ on a finite-dimensional complex vector space $V$, smooth on inertia; equivalently, its inertia image is finite. Its Swan and Artin conductor exponents are
\[
\Sw_F(\sigma)=\int_0^\infty\bigl(\dim V-\dim V^{I_F^u}\bigr)\,du,
\qquad
a_F(\sigma)=\dim V-\dim V^{I_F}+\Sw_F(\sigma).
\]
Here $V^H$ denotes the fixed subspace. We use upper numbering throughout. If $\sigma$ is irreducible, its upper ramification break is the unique $b\geq0$ such that $V^{I_F^u}=0$ for $0<u\leq b$ and $V^{I_F^u}=V$ for $u>b$; the breaks of a general Weil representation are those of its irreducible constituents. For a finite Galois extension $E/F$, a break means a jump of the upper ramification filtration $\Gal(E/F)^u$~\cite{Ser79}. If $\sigma$ is irreducible of dimension $n>1$, then $V^{I_F}=0$, so $a_F(\sigma)=n+\Sw_F(\sigma)$. We use reciprocity $\Art_F:F^\times\to W_F^{\rm ab}$ taking a uniformizer to geometric Frobenius, and identify quasi-characters of $F^\times$ with one-dimensional Weil representations by this map.

Let $\psi_F:F\to\C^\times$ be a nontrivial continuous additive character. Its conductor ideal exponent $c(\psi_F)$ is the integer for which it is trivial on $\mf p_F^{c(\psi_F)}$ and nontrivial on $\mf p_F^{c(\psi_F)-1}$. For a Weil representation $(\sigma,V)$ of $W_F$, write $\varepsilon(s,\sigma,\psi_F)$ for Langlands's local epsilon factor in the normalization of~\cite[Theorem~A, p.~vii]{Langlands}; the local First and Second Main Lemmas used in its construction are proved in~\cite[Theorem~1.1]{UedaFML,UedaSML}. All additive measures in epsilon factors are self-dual for the indicated additive characters.

Let $(\pi,V_\pi)$ be an irreducible smooth admissible complex representation of $\GL_n(F)$, where $n\geq1$. Its central quasi-character $\omega_\pi:F^\times\to\C^\times$ is specified by $\pi(zI_n)=\omega_\pi(z)\operatorname{id}_{V_\pi}$ for $z\in F^\times$, where $I_n$ is the identity matrix. It is supercuspidal if it is not a subquotient of parabolic induction from a proper parabolic subgroup. Write $\varepsilon(s,\pi,\psi_F)$ for its standard Godement--Jacquet epsilon factor~\cite{GJ72}. For a Weil or automorphic representation $\tau$ over $F$, define its local constant by
\[
 \Delta_F(\tau,\psi_F)=\varepsilon(1/2,\tau,\psi_F).
\]
When $\psi_F$ is fixed, we also write $\varepsilon_F(s,\tau)=\varepsilon(s,\tau,\psi_F)$ and $\Delta_F(\tau)=\Delta_F(\tau,\psi_F)$. For $\tau=\pi$ of rank $n$ or $\tau=\sigma$ of dimension $n$,
\[
 \varepsilon(s,\tau,\psi_F)=\Delta_F(\tau,\psi_F)
 q_F^{-(a_F(\tau)-n c(\psi_F))(s-1/2)}\qquad(s\in\C).
\]
This identity characterizes $a_F(\pi)$; for Weil representations it holds with the Artin conductor defined above. For supercuspidal $\pi$ of rank $n>1$, put $\Sw_F(\pi)=a_F(\pi)-n$. If $c(\psi_F)=1$ and $\tau$ is either such a $\pi$ or a Weil representation with no inertia invariants, then
\begin{equation}\label{eq:epsilon-exponent}
 \varepsilon(s,\tau,\psi_F)=\Delta_F(\tau,\psi_F)q_F^{-\Sw_F(\tau)(s-1/2)}.
\end{equation}
For a quasi-character $\nu$ of $F^\times$, the abbreviations $\sigma\nu$ and $\pi\nu$ mean $\sigma\otimes\nu$ and $\pi\otimes(\nu\circ\det)$, respectively.

For a finite extension $E/F$, write $e(E/F)$ for its ramification index and $f_{E/F}=[k_E:k_F]$ for its residue degree. Write $\Nm_{E/F}:E^\times\to F^\times$ and $\Tr_{E/F}:E\to F$ for its norm and trace. If $E/F$ is separable, let $\mathfrak D_{E/F}\subset\mc O_E$ be its different ideal, put $d_{E/F}=v_E(\mathfrak D_{E/F})$ and $\psi_E=\psi_F\circ\Tr_{E/F}$, and write $\delta_{E/F}=\det\Ind_{W_E}^{W_F}1$ for the discriminant character of $F^\times$.
The Langlands constant is
\[
\lambda_{E/F}(\psi_F)=
\frac{\Delta_F(\Ind_{W_E}^{W_F}1,\psi_F)}{\Delta_E(1,\psi_E)},
\]
where $1$ denotes the trivial representation of the indicated Weil group.

\begin{proposition}[Induction and duality of local factors]\label{prop:induction-duality}
Let $E/F$ be finite and separable. For a quasi-character $\xi:E^\times\to\C^\times$,
\begin{equation}\label{eq:determinant-induction}
 \det\Ind_{W_E}^{W_F}\xi=\delta_{E/F}\,\xi|_{F^\times}.
\end{equation}
For an $n$-dimensional Weil representation $\rho$ of $W_E$,
\begin{equation}\label{eq:induction}
\begin{gathered}
\varepsilon(s,\Ind_{W_E}^{W_F}\rho,\psi_F)
=\lambda_{E/F}(\psi_F)^n\varepsilon(s,\rho,\psi_E),\\
a_F(\Ind_{W_E}^{W_F}\rho)=f_{E/F}\bigl(a_E(\rho)+n d_{E/F}\bigr).
\end{gathered}
\end{equation}
Epsilon factors are multiplicative on direct sums and extend multiplicatively to virtual Weil representations, meaning integral linear combinations of Weil representations; \eqref{eq:induction} holds for them as well.
For a Weil representation $\sigma$ of $W_F$, with $\sigma^\vee$ its contragredient and with self-dual additive measure,
\begin{equation}\label{eq:epsilon-duality}
 \Delta_F(\sigma,\psi_F)\Delta_F(\sigma^\vee,\psi_F)
 =\det\sigma(-1),\qquad \Delta_F(1,\psi_F)=1.
\end{equation}
\end{proposition}
\begin{proof}
In a coset basis the determinant of the induced character is the sign of the permutation of the cosets times $\xi$ evaluated on group transfer. The sign is $\delta_{E/F}$, and local reciprocity identifies transfer with the inclusion $F^\times\hookrightarrow E^\times$. This proves~\eqref{eq:determinant-induction}.

Epsilon factors are multiplicative on direct sums, so the factor of a difference of two representations is the quotient of their factors. By Langlands's induction formula~\cite[Theorem~A(iii), p.~vii]{Langlands}, the quotient of the epsilon factor of $\Ind_{W_E}^{W_F}\rho$ by that of $\rho$ is the $n$th power of a constant depending only on $E/F$ and $\psi_F$. The induced-character presentation and its independence are given in~\cite[Theorem~2.1 and Lemma~2.2, pp.~7--9]{Langlands}, with the local First and Second Main Lemmas supplied by~\cite[Theorem~1.1]{UedaFML} and~\cite[Theorem~1.1]{UedaSML}. Taking $\rho=1$ and $s=1/2$ identifies the constant with $\lambda_{E/F}(\psi_F)$.

To compare exponents, put $e=e(E/F)$, $f=f_{E/F}$ and $d=d_{E/F}$. The character $\psi_E$ is trivial on $\mf p_E^j$ precisely when $\Tr_{E/F}(\mf p_E^j)\subseteq\mf p_F^{c(\psi_F)}$. Indeed the trace image is a fractional $\mc O_F$-ideal. Since $\mf p_E^j$ is stable under multiplication by $\mc O_E$, trace duality identifies this condition with $\mf p_E^j\subseteq\mf p_F^{c(\psi_F)}\mathfrak D_{E/F}^{-1}$. Thus $c(\psi_E)=e c(\psi_F)-d$. Comparing the exponents in the induction formula gives
\[
 a_F(\Ind_{W_E}^{W_F}\rho)-efn c(\psi_F)
 =f\bigl(a_E(\rho)-n c(\psi_E)\bigr).
\]
This proves~\eqref{eq:induction}. Taking quotients and subtracting conductor exponents gives both identities for virtual representations.

Let $V$ be the space of $\sigma$ and write $\psi_F^-(x)=\psi_F(-x)$. The inverse formula with self-dual measure gives
$\Delta_F(\sigma,\psi_F^-)\Delta_F(\sigma^\vee,\psi_F)=1$.
Indeed, apply~\cite[Remark~1.4, (3.1.1), (3.4.1) and Corollary~5.11]{Ces16} to $\sigma|\cdot|_F^{1/2}$ and $\psi_F^-$. Over $\C$ the inertia invariants of the dual are dual to the inertia invariants. The two Frobenius determinants by which one divides the $\varepsilon_0$-factors therefore have product $q_F^{-\dim V^{I_F}}$, cancelling the factor in the inverse formula. Changing the additive character by $-1$ multiplies the first local constant by $\det\sigma(-1)$, which is its own inverse. This proves the first identity of~\eqref{eq:epsilon-duality}. The second is~\cite[Lemma~2.12]{UedaFML}.
\end{proof}

\subsection{Twisting and local converse}\label{subsec:twisting-ramification}

\begin{theorem}[Deligne--Henniart twisting]\label{thm:DH}
Let $F$ be a nonarchimedean local field and let $\psi_F:F\to\C^\times$ be a nontrivial continuous additive character. Let $(\sigma,V)$ be a nonzero Weil representation of $W_F$ with $V^{P_F}=0$, and let $\alpha>0$ be its smallest upper ramification break. Let $\tau$ be a virtual Weil representation of $W_F$ of dimension zero and determinant one. If all ramification breaks of the constituents of $\tau$ are at most $b\geq0$ and $2b<\alpha$, then
\begin{equation}\label{eq:DH-positive-break}
\varepsilon(s,\tau\otimes\sigma,\psi_F)=1\qquad(s\in\C).
\end{equation}
For a wild quasi-character $\nu:F^\times\to\C^\times$ of Swan conductor $d$, let $\rho$ be a Weil representation of $W_F$ with all breaks at most $b<d/2$. There exists $c_\nu\in F^\times$ with $v_F(c_\nu)=c(\psi_F)-d-1$ and
\[
\nu(1+x)=\psi_F(c_\nu x)
\qquad\bigl(x\in\mathfrak p_F^{\lfloor d/2\rfloor+1}\bigr).
\]
Then
\begin{equation*}
\varepsilon(s,\rho\otimes\nu,\psi_F)
=(\det\rho)(c_\nu)^{-1}\varepsilon(s,\nu,\psi_F)^{\dim\rho}.
\end{equation*}
\end{theorem}
\begin{proof}
Equation~\eqref{eq:DH-positive-break} applies in particular when $\tau$ is tame. These are the determinant-one and rank-one forms of~\cite[Theorem~4.6 and Lemma~4.7]{DH81}. The general form is obtained there from the rank-one calculation by Brauer induction and the norm--trace comparison; see~\cite[Sections~4.7--4.8]{DH81}. The existence and valuation of $c_\nu$ follow from~\cite[Lemma~4.7]{DH81}. For the second formula, apply~\cite[Theorem~4.6 and Lemma~4.7]{DH81} to $\nu$ and the virtual representation $\rho-(\dim\rho)1$. At the displayed depth the truncated exponential and $1+x$ have quotient in $U_F^{d+1}$, so the coefficient in Lemma~4.7 is $c_\nu$.
\end{proof}

\begin{corollary}[Refined Swan conductor]\label{cor:rsw}
Let $\sigma$ be an $n$-dimensional Weil representation of $W_F$ whose restriction to $P_F$ has no trivial constituent, and let $\psi_F:F\to\C^\times$ be a nontrivial continuous additive character. There is a class $\rsw(\sigma,\psi_F)\in F^\times/U_F^1$ such that
\[
\varepsilon(s,\sigma\otimes\eta,\psi_F)
=\eta\bigl(\rsw(\sigma,\psi_F)\bigr)\varepsilon(s,\sigma,\psi_F)
\]
for every tame quasi-character $\eta:F^\times\to\C^\times$. Tame twisting does not change this class. If $E/F$ is a finite tamely ramified extension, the refined Swan class of $\sigma|_{W_E}$ is the image of $\rsw(\sigma,\psi_F)$ in $E^\times/U_E^1$, with additive character $\psi_E$. If $c(\psi_F)=1$, its valuation is $\Sw_F(\sigma)$.
\end{corollary}
\begin{proof}
For the zero representation take the identity class. Otherwise write $V$ for the space of $\sigma$. Apply the variation formula of Deligne--Henniart~\cite[Theorem~4.6]{DH81} to $\tau-r\cdot 1$, where $\tau$ is any tame representation of dimension $r$. This gives a single $A\in F^\times$, depending on $\sigma$ and $\psi_F$, such that
\[
 \varepsilon_F(s,\sigma\otimes\tau)
 =(\det\tau)(A)^{-1}\varepsilon_F(s,\sigma)^r .
\]
Indeed all breaks of $\sigma$ are positive, and the unramified shift in $s$ leaves the character on positive units determining the multiplier unchanged. Taking $\tau=\eta$ gives the asserted class $A^{-1}U_F^1$.

Let $\eta$ be unramified with value $2$ on a uniformizer. Its value on geometric Frobenius is $2$ and on arithmetic Frobenius is $2^{-1}$. The unramified twisting formula~\cite[Remark~1.4 and (3.2.1)]{Ces16} gives
$2^{-v_F(A)}=2^{a_F(\sigma)-n c(\psi_F)}$.
This fixes the valuation of the class, which for $c(\psi_F)=1$ is $\Sw_F(\sigma)$ since $V^{I_F}=0$. Two possible representatives therefore differ by a unit. Every character of $k_F^\times$ extends to a tame character of $F^\times$ by prescribing its value on a uniformizer. Finite character duality shows that the unit lies in $U_F^1$. Applying the formula to $\eta\theta$ and dividing by the formula for $\eta$, with $\eta,\theta$ tame, proves invariance under tame twisting.

Let $E/F$ be tame and let $\eta$ be a tame character of $E^\times$. Then $P_E=P_F$, and $P_F$ acts trivially on $\tau=\Ind_{W_E}^{W_F}\eta$ since it is normal in $W_F$ and acts trivially on the inducing line. By~\eqref{eq:determinant-induction}, $\det\tau=\delta_{E/F}\eta|_{F^\times}$. Apply the variation formula to $\tau$ and to $\Ind_{W_E}^{W_F}1$. The projection formula and~\eqref{eq:induction} give
\[
 \frac{\varepsilon_E(s,\sigma|_{W_E}\otimes\eta)}
      {\varepsilon_E(s,\sigma|_{W_E})}
 =\frac{(\det\tau)(A)^{-1}}{\delta_{E/F}(A)^{-1}}
 =\eta(A)^{-1}.
\]
The induction constants cancel because the two representations over $E$ have the same dimension. Uniqueness over $E$ now gives the claimed image of the class.
\end{proof}

\begin{lemma}[Breaks and character twists]\label{lem:single-break}\label{lem:twist-conductors}
Let $(\sigma,V)$ be an irreducible $n$-dimensional Weil representation of $W_F$, with $m=\Sw_F(\sigma)>0$. Then $\sigma$ has the unique upper break $m/n$, and its determinant has Swan conductor at most $\lfloor m/n\rfloor$.

Let $\nu:F^\times\to\C^\times$ be a quasi-character with Swan conductor $d$. If $d\ne m/n$, then
\[
 \Sw_F(\sigma\otimes\nu)=\max(m,nd).
\]
Matching local-factor identities are preserved by a common character twist.
\end{lemma}
\begin{proof}
Each fixed space $V^{I_F^u}$ is $W_F$-stable by normality and hence is zero or $V$. Integrating its codimension gives $m=nb$, where $b$ is the single break. The determinant of $\sigma$ is trivial above $b$. Under reciprocity a wild character has a positive integral upper break, proving the determinant bound. In particular, the determinant is tame if $0<m<n$.

If $d\ne m/n$, the two breaks are distinct, and the larger one survives in the tensor product, giving the displayed formula. If $n\nmid m$, the nonintegral number $m/n$ cannot equal the integer $d$, so the formula holds for every character twist. The final assertion follows by replacing every twisting character by its product with the common twist.
\end{proof}

\begin{theorem}[Local converse in rank three]\label{thm:converse}
Let $\pi_1,\pi_2$ be supercuspidal representations of $\GL_3(F)$ with equal central characters. If their standard epsilon factors agree after twisting by $\nu\circ\det$ for every quasi-character $\nu:F^\times\to\C^\times$, then $\pi_1\simeq\pi_2$.
\end{theorem}
\begin{proof}
For a character twist of a supercuspidal representation of rank greater than one, the standard $L$-factor is one, and the same is true of its contragredient. Thus the hypotheses are those of~\cite[Lemma~7.5.3, p.~210]{JPSS79}. That lemma follows from the local Whittaker-model uniqueness argument of Proposition~7.5.2 and the local functional equation of Theorem~7.4 in the same reference. More explicitly, equality of the twisted functional equations makes the subspace of pairs of Whittaker functions with equal mirabolic restrictions stable under the Weyl element. It is already stable under the mirabolic subgroup; these subgroups generate $\GL_3(F)$. The restriction injectivity of Proposition~7.5.1 then identifies the two Whittaker representations. These arguments hold over every nonarchimedean local field. The general local converse theorem~\cite[Theorem~1.3]{JL18}, specialized to $n=3$, gives the same result. No global existence or surjectivity statement from~\cite{Hen83} is used.
\end{proof}

\subsection{Langlands's local constants}
\begin{lemma}[Finite formula for rank-one local constants]\label{lem:rank-one-finite-formula}
For a quasi-character $\xi$ with $m=a_F(\xi)\geq1$, a nontrivial additive character $\psi$, and $\gamma\in F^\times$ with $v_F(\gamma)=m-c(\psi)$, the finite local-constant formula is
\begin{equation}\label{eq:rank-one-finite-sum}
 \Delta_F(\xi,\psi)=\xi(\gamma)q_F^{-m/2}
 \sum_{v\in\mathcal O_F^\times/U_F^m}\xi(v)^{-1}\psi(v/\gamma).
\end{equation}
\end{lemma}
\begin{proof}
Put $R=\mc O_F/\mf p_F^m$ and $\Psi(x)=\psi(x/\gamma)$. The condition on $\gamma$ makes the pairing $(x,y)\mapsto\Psi(xy)$ on $R$ perfect. Write
$S(y)=\sum_{u\in R^\times}\xi(u)^{-1}\Psi(uy)$ and $G=S(1)$.
For $y\in R^\times$ a change of variable gives $S(y)=\xi(y)G$. For a nonunit $y$, choose $v\in U_F^{m-1}$ with $\xi(v)\ne1$. Then $vy=y$ in $R$, so multiplication by $v$ in the sum gives $S(y)=0$.

Fourier inversion at $1$ gives
\[
 q_F^m=\sum_{y\in R}S(y)\Psi(-y)
      =G\sum_{y\in R^\times}\xi(y)\Psi(-y)=G\ol G.
\]
Indeed the inner sum over $y$ after expanding $S$ vanishes unless $u=1$, and $\xi$ has absolute value one on units. By~\cite[Proposition~2.4]{UedaFML}, $\Delta_F(\xi,\psi)=\xi(\gamma)G/|G|$, giving~\eqref{eq:rank-one-finite-sum}.
\end{proof}

\begin{lemma}[Stationary summation]\label{lem:stationary}
Let $F$ be a nonarchimedean local field, let $\xi:F^\times\to\C^\times$ be a quasi-character with conductor exponent $m=a_F(\xi)\geq2$, and let $\psi:F\to\C^\times$ be a nontrivial continuous additive character with conductor ideal exponent $c_\psi=c(\psi)$. There exists $b\in F^\times$ with $v_F(b)=c_\psi-m$ and
\[
\xi(1+x)=\psi(bx)\qquad(x\in\mf p_F^{\lceil m/2\rceil}).
\]
Then
\begin{equation*}
\Delta_F(\xi,\psi)
=q_F^{\lfloor m/2\rfloor-m/2}
\sum_{y\in U_F^{\lfloor m/2\rfloor}/U_F^{\lceil m/2\rceil}}
\xi(by)^{-1}\psi(by).
\end{equation*}
For every tame quasi-character $\eta:F^\times\to\C^\times$,
\begin{equation}\label{eq:rank-one-tame}
\varepsilon(s,\xi\eta,\psi)=\eta(b)^{-1}\varepsilon(s,\xi,\psi).
\end{equation}
In particular $\rsw(\xi,\psi)=b^{-1}\pmod{U_F^1}$.
\end{lemma}
\begin{proof}
On $\mf p_F^{\lceil m/2\rceil}$ the map $x\mapsto\xi(1+x)$ is additive since products of two elements of this ideal lie in $\mf p_F^m$. Additive duality gives $b$ as in the statement, and nontriviality on $\mf p_F^{m-1}$ together with triviality on $\mf p_F^m$ gives $v_F(b)=c_\psi-m$~\cite[Lemma~4.2]{UedaFML}.

Apply Lamprecht's formula~\cite[Theorem~4.5]{UedaFML} with $\theta=\xi$, $\gamma=b^{-1}$ and stationary numerator $\beta=1$. The valuation condition on $\gamma$ is $v_F(\gamma)=m-c_\psi$. For even $m$ this gives $\xi(b)^{-1}\psi(b)$, the required one-term sum. If $m=2h+1$, choose $\delta$ of valuation $h$ and, for each $\bar x\in k_F$, any lift $x\in\mc O_F$. The odd-conductor formula and the magnitude of its residual sum give
\[
 \Delta_F(\xi,\psi)=
 \xi(b)^{-1}\psi(b)q_F^{-1/2}
 \sum_{\bar x\in k_F}\psi(b\delta x)\xi(1+\delta x)^{-1}.
\]
The elements $y=1+\delta x$ represent $U_F^h/U_F^{h+1}$. Replacing $y$ by $y(1+t)$ with $t\in\mf p_F^{h+1}$ multiplies the summand $\xi(by)^{-1}\psi(by)$ by $\psi(b(y-1)t)=1$, proving independence of the lifts.

Finally $\Sw_F(\xi)=m-1$ and $\lfloor(m-1)/2\rfloor+1=\lceil m/2\rceil$. Thus $b$ is a coefficient for the wild character $\xi$ in Theorem~\ref{thm:DH}. The breaks of a tame $\eta$ are zero, strictly below $(m-1)/2$. The rank-one twisting formula of that theorem with $\rho=\eta$ gives~\eqref{eq:rank-one-tame} for every $s$. Corollary~\ref{cor:rsw} identifies the class as $b^{-1}U_F^1$.
\end{proof}

\subsection{Induction and tame restriction of local constants}
\begin{lemma}[Induction constant of a cubic extension]\label{lem:sep-induction-constant}
Assume that $F$ has residue characteristic three. Let $E/F$ be a separable totally ramified cubic extension. With the additive character $\psi_F$ fixed above, one has
\[
\lambda_{E/F}(\psi_F)=\Delta_F(\delta_{E/F},\psi_F).
\]
\end{lemma}
\begin{proof}
If $E/F$ is cyclic, let $\eta$ be a nontrivial character of $\Gal(E/F)$. Then $\Ind_{W_E}^{W_F}1=1\oplus\eta\oplus\eta^{-1}$ and $\delta_{E/F}=1$. Since $\eta(-1)=1$, equation~\eqref{eq:epsilon-duality} gives $\Delta_F(\eta)\Delta_F(\eta^{-1})=1$. Multiplicativity and $\Delta_F(1)=\Delta_E(1)=1$ give the assertion.

Suppose $E/F$ is non-Galois. Let $T/F$ be its quadratic discriminant extension, $L=ET$ its normal closure, and $\eta:W_T/W_L\to\mu_3$ a nontrivial character. In the permutation representation of $\Gal(L/F)\simeq S_3$ the two nontrivial eigenspaces for $\Gal(L/T)$ are interchanged by a transposition. Thus $\Ind_{W_E}^{W_F}1=1\oplus\Ind_{W_T}^{W_F}\eta$ and $\eta^\iota=\eta^{-1}$ for the nontrivial automorphism $\iota$ of $T/F$.

On $F^\times$ the character $\eta$ has order dividing both two and three, so it is trivial there. Choose $z\in T^\times$ with $\Tr_{T/F}(z)=0$. Since $\iota z=-z$, we have $z^2\in F^\times$ and again $\eta(z)=1$. The Fr\"ohlich--Queyrut formula~\cite[Theorem~2.2]{Pra94}, with the trace character $\psi_T$, gives $\Delta_T(\eta,\psi_T)=\eta(z)=1$.

By~\eqref{eq:induction} the local constant of $\Ind_{W_T}^{W_F}\eta$ is therefore $\lambda_{T/F}(\psi_F)$. Since $\Ind_{W_T}^{W_F}1=1\oplus\delta_{E/F}$ and the local constant of the trivial character is one, we obtain
\[
 \lambda_{E/F}(\psi_F)
 =\Delta_F(\Ind_{W_E}^{W_F}1)
 =\lambda_{T/F}(\psi_F)
 =\Delta_F(\delta_{E/F}).
\]
\end{proof}

\begin{lemma}[Galois epsilon congruence]\label{lem:coprime-local-descent}
Let $F$ be a nonarchimedean local field of residue characteristic three, with the additive character $\psi_F$ fixed above. Let $\sigma$ be a cubic Weil representation irreducible on wild inertia, and let $A\in F^\times$ represent its inverse refined Swan class $\rsw(\sigma,\psi_F)^{-1}$. Put $S=\Sw_F(\sigma)=-v_F(A)$ and
\[
 g_\psi(A)=
 \begin{cases}
  1,&S\text{ odd},\\
  q^{-1/2}\displaystyle\sum_{x\in k}
       \exp\!\left(2\pi i\Tr_{k/\F_3}(\overline{A\varpi^S}x^2/2)/3\right),&S\text{ even}.
 \end{cases}
\]
Then
\[
 \frac{\Delta_F(\sigma,\psi_F)^3\det\sigma(A)}{g_\psi(A)}
 \in\mu_{3^\infty}.
\]
\end{lemma}
\begin{proof}
We compare the conventions with~\cite[Sections~1--2, p.~119, and Section~5, p.~122]{Hen84}. The reciprocity map there also sends geometric Frobenius to a uniformizer, and Henniart's $\varepsilon'(V)$ is $\Delta_F(\sigma,\psi_F)$ here. The order $\nu_F$ of the additive character in that reference is $-c(\psi_F)=-1$. Henniart's class $c_V$ is characterized by the tame multiplier $\eta(c_V)^{-1}$, so $c_V=A$ in $F^\times/U_F^1$. Corollary~2 and Remark~4 of its Section~5 therefore give
\[
 \Delta_F(\sigma,\psi_F)^3\det\sigma(A)
 \equiv G_F(A)\pmod{\mu_{3^\infty}}.
\]
Here $G_F$ is the Gaussian of its Section~2. Since $v_F(A)+\nu_F=-S-1$, this Gaussian is one for odd $S$. For even $S$, the integer used in that definition is $S/2$, so its summand is $\psi_F(A\varpi^S x^2/2)$, with $x$ ranging over all residue classes. Thus $G_F(A)=g_\psi(A)$, proving the displayed congruence.

The proof of~\cite[Section~6]{Hen84} reduces its theorem to rank-one Gauss sums by the relative Brauer-induction argument of~\cite[Section~2.3]{DH81}. The induction-constant comparison there is then proved by a sufficiently ramified rank-one twist and~\cite[Theorem~4.6]{DH81}. These are local operations. The existence and induction properties of the epsilon factors used in that proof are supplied here by Proposition~\ref{prop:induction-duality}; no global construction of epsilon factors is required.

Finally, replacing $A$ by an element of $AU_F^1$ changes the determinant value only by a three-power root of unity, so the congruence is independent of the representative. The cited result applies to arbitrary semisimple complex representations, with no unitarity hypothesis.
\end{proof}

\begin{proposition}[Cubic local-constant congruence]\label{prop:cubic-source-congruence}
Let $E/F$ be totally ramified cubic, possibly inseparable, in residue characteristic three. Let $x\in E^\times$ and $A=\Nm_{E/F}(x)$. Suppose that $\sigma$ is a cubic Weil representation irreducible on wild inertia, that $A$ represents $\rsw(\sigma,\psi_F)^{-1}$, and that $\det\sigma=\xi|_{F^\times}\nu^3$ for quasi-characters $\xi$ of $E^\times$ and $\nu$ of $F^\times$. With $g_\psi$ as in Lemma~\ref{lem:coprime-local-descent}, one has
\[
 \Delta_F(\sigma)\xi(x)\nu(A)g_\psi(A)\in\mu_{3^\infty}.
\]
\end{proposition}
\begin{proof}
Put $S=\Sw_F(\sigma)=-v_F(A)$. If $S$ is odd, $g_\psi(A)=1$; if $S$ is even, the quadratic Gauss-sum identity gives $g_\psi(A)^2=\chi_2(-1)$. Thus $g_\psi(A)^4=1$, and cubing the displayed expression gives $\Delta_F(\sigma)^3\det\sigma(A)g_\psi(A)^{-1}\xi(x^3/A)$. The first factor belongs to $\mu_{3^\infty}$ by Lemma~\ref{lem:coprime-local-descent}. For the second, write $x=u^jv$ with $u$ an $E$-uniformizer and $v\in\mathcal O_E^\times$. The Eisenstein polynomial of $u$ gives $\Nm_{E/F}(u)/u^3\equiv1\pmod{\mathfrak p_E}$, while total ramification gives $\overline{\Nm_{E/F}(v)}=\bar v^3$. Hence $x^3/A\in U_E^1$. Since $U_E^1$ is pro-three, its image under $\xi$ has three-power order. Thus $\xi(x^3/A)\in\mu_{3^\infty}$, and a complex number whose cube has three-power order also has three-power order.
\end{proof}

\begin{lemma}[Tame restriction of local constants]\label{lem:tame-local-constant-restriction}
Let $n$ be a positive integer and let $(\sigma,V)$ be an $n$-dimensional Weil representation over $F$ with $V^{P_F}=0$. Let $A\in F^\times$ represent $\rsw(\sigma,\psi_F)^{-1}$. For a finite tame extension $T/F$,
\[
 \Delta_T(\sigma|_{W_T})
 =\lambda_{T/F}(\psi_F)^{-n}\delta_{T/F}(A)^{-1}
   \Delta_F(\sigma)^{[T:F]}.
\]
Moreover, $\lambda_{T/F}(\psi_F)\in\mu_4$.
\end{lemma}
\begin{proof}
Put $d=[T:F]$ and let $\eta$ be a tame character of $T^\times$. The representation $\tau=\Ind_{W_T}^{W_F}\eta$ is tame since $P_F=P_T$ fixes the cosets of $W_T$ and acts trivially on each conjugate of the inducing line. Its determinant is $\delta_{T/F}\eta|_{F^\times}$ by~\eqref{eq:determinant-induction}. Apply the variation formula in the proof of Corollary~\ref{cor:rsw} to $\tau$. The projection formula and~\eqref{eq:induction} give
\[
 \lambda_{T/F}(\psi_F)^n
 \varepsilon_T(s,\sigma|_{W_T}\otimes\eta)
 =\eta(A)^{-1}\delta_{T/F}(A)^{-1}\varepsilon_F(s,\sigma)^d .
\]
Taking $\eta=1$ and $s=1/2$ proves the first assertion.

The permutation representation $\mathcal I=\Ind_{W_T}^{W_F}1$ is self-dual. Since $\Delta_T(1)=1$, equation~\eqref{eq:epsilon-duality} gives $\lambda_{T/F}(\psi_F)^2=\Delta_F(\mathcal I)^2=\delta_{T/F}(-1)$. Squaring once more proves the last assertion, for which tameness is unnecessary.
\end{proof}

\subsection{The Godement--Jacquet functional equation}
Let $n$ be a positive integer, put $G=\GL_n(F)$, and let $I_n$ be the identity matrix. Fix a Haar measure $d^\times g$ on $G$, and write $\vol_G$ for the resulting volume. For a subset $A\subset M_n(F)$, write $\one_A$ for its characteristic function. For $X\in M_n(F)$, let $s_i(X)$ be the sum of its principal $i$-by-$i$ minors. Then $\det(1+X)=\sum_{i=0}^n s_i(X)$, with $s_0=1$, $s_1=\tr$ and $s_n=\det$. In dimension three this is $1+\tr X+s_2(X)+\det X$.

Let $\pi$ be an irreducible smooth admissible complex representation of $G$, let $f:G\to\C$ be a matrix coefficient of $\pi$, let $\Phi:M_n(F)\to\C$ be a locally constant compactly supported function, and let $\nu:F^\times\to\C^\times$ be a quasi-character. Put
\[
Z(s,\Phi,f,\nu)=\int_G\Phi(g)f(g)\nu(\det g)|\det g|_F^{s+(n-1)/2}\,d^\times g,
\qquad \check f(g)=f(g^{-1}).
\]
For the Fourier transform $\widehat\Phi(Y)=\int_{M_n(F)}\Phi(X)\psi_F(\tr(XY))\,dX$, with self-dual additive measure, the local Godement--Jacquet functional equation~\cite[Theorem~3.3]{GJ72} reads
\begin{equation}\label{eq:GJ}
Z(1-s,\widehat\Phi,\check f,\nu^{-1})
=\gamma(s,\pi\otimes(\nu\circ\det),\psi_F)Z(s,\Phi,f,\nu).
\end{equation}
For supercuspidal representations of rank greater than one the standard $L$-factors are one, so this gamma factor is the epsilon factor.

\section{Inertia, self-twists and descent}\label{sec:general-arithmetic}
The statements in this section do not require residue characteristic three.

\begin{lemma}[Inertia and unramified normalization]\label{lem:general-inertia}
Let $\sigma$ be an irreducible $n$-dimensional Weil representation of $W_F$ with Swan conductor $m$. If $\gcd(n,m)=1$, then $\sigma|_{I_F}$ is irreducible, and $\sigma$ has no nontrivial unramified self-twist. If $n$ is a power of the residue characteristic and $\sigma|_{I_F}$ is irreducible, then $\sigma|_{P_F}$ is irreducible. Every irreducible Weil representation is an unramified twist of a finite-image representation. If its determinant has finite order, it has finite image.
\end{lemma}
\begin{proof}
Let $\eta$ be an unramified self-twist of $\sigma$ and put $z=\eta(\varpi_F)$ for a uniformizer $\varpi_F$. Equality of determinants gives $z^n=1$. By the unramified twisting formula~\cite[Remark~1.4 and (3.2.1)]{Ces16},
\[
 1=\frac{\Delta_F(\sigma\eta,\psi_F)}{\Delta_F(\sigma,\psi_F)}
   =z^{a_F(\sigma)-n c(\psi_F)} .
\]
If $n>1$, then $a_F(\sigma)=n+m$, whence $z^m=1$. Thus $\gcd(n,m)=1$ implies $z=1$. The same conclusion is immediate for $n=1$.

We use the following observation twice. Let $G$ act irreducibly on a finite-dimensional complex vector space $V$, and let $N$ be a normal subgroup with finite image and cyclic quotient $G/N$, possibly infinite. If $V|_N$ is reducible, complete reducibility for the finite image gives a nonscalar $N$-equivariant projection. Subtracting its scalar part shows that the space of trace-zero elements of $\End_N(V)$ is nonzero. Conjugation by a lift of a generator of $G/N$ preserves this space, so it has an eigenvector $B\ne0$ there. For some character $\chi$ of $G/N$ we have
\[
 gBg^{-1}=\chi(g)B\qquad(g\in G).
\]
The kernel of $B$ is $G$-stable, so $B$ is invertible. Schur's lemma and $\tr B=0$ exclude $\chi=1$. Thus $\chi^{-1}$ is a nontrivial self-twist, and taking determinants gives $\chi^{\dim V}=1$.

Apply the observation with $G=W_F$ and $N=I_F$. Under the coprimality hypothesis the preceding calculation rules out such a self-twist, proving irreducibility on inertia. Now suppose $n=p^a$ and $\sigma|_{I_F}$ is irreducible. Take $G=\sigma(I_F)$ and $N=\sigma(P_F)$. The quotient is cyclic of order prime to $p$, so it has no nontrivial character of order dividing $n$. This proves irreducibility on wild inertia.

Choose a Frobenius lift $\Phi$. Since the inertia image is finite, some power $\sigma(\Phi)^r$, $r\geq1$, centralizes it. This power also commutes with $\sigma(\Phi)$, so Schur's lemma gives $\sigma(\Phi)^r=z_0 I_n$. An unramified twist whose value at $\Phi$ has $r$th power $z_0^{-1}$ makes this power the identity and gives finite image. If the determinant has finite order, then $z_0^n$, and hence $z_0$, has finite order already. The original image is then finite as well.
\end{proof}

\begin{lemma}[Self-twists]\label{lem:general-self-twists}
Let $\rho:G\to\GL(V)$ be an irreducible complex representation of a group, with $\dim V=n$. Define
\[
 X(\rho)=\{\chi\text{ a character of }G:\rho\otimes\chi\simeq\rho\}.
\]
Then every $\chi\in X(\rho)$ has order dividing $n$, and $|X(\rho)|\leq n^2$. If equality holds, then
\[
 \End(V)=\bigoplus_{\chi\in X(\rho)}\C A_\chi,
 \qquad \rho(g)A_\chi\rho(g)^{-1}=\chi(g)A_\chi,
\]
where each $A_\chi$ is invertible. The commutators
\[
 A_\chi A_\eta A_\chi^{-1}A_\eta^{-1}=\langle\chi,\eta\rangle_\rho I_n
\]
define a nondegenerate alternating bicharacter on $X(\rho)$.
\end{lemma}
\begin{proof}
Taking determinants in a self-twist isomorphism gives $\chi^n=1$. Schur's lemma makes the corresponding intertwining space one-dimensional. Its nonzero elements are invertible. Distinct character eigenspaces in $\End(V)$ are linearly independent, proving the bound and, at equality, the decomposition.

The product $A_\chi A_\eta$ spans the $\chi\eta$-eigenspace, so the commutator is scalar. Associativity proves multiplicativity in each argument; alternation follows by putting $\eta=\chi$. If $\langle\chi,\eta\rangle_\rho=1$ for every $\eta$, then $A_\chi$ commutes with a spanning set of $\End(V)$ and is scalar. Its conjugation character is then trivial. This proves nondegeneracy.
\end{proof}

For a supercuspidal representation $\pi$ of $\GL_n(F)$, put
\[
 X(\pi)=\{\eta\text{ quasi-character of }F^\times:\pi\otimes(\eta\circ\det)\simeq\pi\}.
\]
For a Weil representation $\sigma$, $X(\sigma)$ denotes its self-twist characters, identified with quasi-characters of $F^\times$ by reciprocity.

\begin{proposition}[Descent with prescribed determinant]\label{prop:general-determinant-descent}
Let $N\triangleleft G$ have finite index $a$, and let $\tau:N\to\GL_n(\C)$ be an irreducible complex representation, invariant up to isomorphism under $G$. Suppose $\gcd(a,n)=1$ and that a character $\omega:G\to\C^\times$ restricts to $\det\tau$. Then $\tau$ has a unique extension up to isomorphism to a representation $\Sigma$ of $G$ with determinant $\omega$. If $T/F$ is a finite Galois extension and $G=W_F$, $N=W_T$, so that $a=[T:F]$, the extension is smooth on inertia when $\tau$ and $\omega$ are smooth on inertia.
\end{proposition}
\begin{proof}
Put $H=G/N$. Choose representatives $s_g$ for $g\in H$, with $s_1=1$. The assumed $G$-invariance of $\tau$ supplies intertwiners $A_g$ satisfying
\[
 A_g\tau(x)A_g^{-1}=\tau(s_gxs_g^{-1}),\qquad A_1=I_n.
\]
Write $t_{g,h}=s_gs_hs_{gh}^{-1}\in N$. Schur's lemma defines scalars $c(g,h)$ by
\[
 A_gA_h=c(g,h)\tau(t_{g,h})A_{gh}.
\]
Associativity gives a scalar two-cocycle $c$ on $H$. Set $b_g=\det A_g/\omega(s_g)$. Determinants give
\[
 c(g,h)^n=b_gb_h/b_{gh}.
\]
Put $p_g=\prod_{x\in H}c(g,x)$. Multiplying the cocycle identity over $x$ gives $c(g,h)^a=p_gp_h/p_{gh}$. Choose integers $u,v$ with $nu+av=1$ and set $q_g=b_g^up_g^v$. Thus $q_gq_h/q_{gh}=c(g,h)$, and $A'_g=q_g^{-1}A_g$ satisfies the exact multiplication rule with $\tau$.

The quotients
\[
 \chi_H(g)=\det A'_g/\omega(s_g)
\]
define a character $\chi_H:H\to\C^\times$ with $\chi_H^a=1$. The further matrices
\[
 A''_g=\chi_H(g)^{-u}A'_g
\]
still satisfy that rule and have determinant $\omega(s_g)$, since $1-nu=av$. Define $\Sigma(xs_g)=\tau(x)A''_g$. This gives the extension. Smoothness follows from that of $\tau$ on an open finite-index subgroup.

Two extensions differ by an $H$-character, by Schur's lemma on $N$. Equal determinants make its order divide $n$, while its order also divides $a$. It is therefore trivial.
\end{proof}

\section{The tame cubic correspondence for \texorpdfstring{$p\ne3$}{p not equal to 3}}\label{sec:prime-to-three}
Assume $p\ne3$. We use the local admissible-pair parametrizations on the Weil and automorphic sides, and compare their epsilon factors directly. The unramified calculation is given in Subsection~\ref{subsec:unramified-local-calculation}; the totally ramified calculation below includes non-Galois extensions and residue characteristic two.

\subsection{Admissible pairs}
An irreducible Weil representation is \emph{essentially tame} if its restriction to wild inertia is a direct sum of characters.

An \emph{admissible pair} $(E/F,\xi)$ consists of a tamely ramified extension $E/F$ and a quasi-character $\xi:E^\times\to\C^\times$ with the following properties. For every intermediate field $F\subseteq K\subseteq E$, factorization of $\xi$ through $\Nm_{E/K}$ implies $K=E$; factorization of $\xi|_{U_E^1}$ through the norm on principal units implies that $E/K$ is unramified. These are the admissibility conditions of~\cite[Section~2]{BH05I}. An isomorphism of pairs is an $F$-isomorphism of the fields carrying one quasi-character to the other.

Let $\mathcal P_3(F)$ be the set of such pairs of degree three, modulo this equivalence. A degree-three tame extension is either unramified or totally ramified. In the latter case it need not be Galois. 
\begin{proposition}[Admissible-pair parametrizations]\label{prop:admissible-pair-parametrizations}
The maps
\begin{equation*}
\begin{aligned}
 \mathcal P_3(F)&\longrightarrow\mathcal G_3(F),
 &(E/F,\xi)&\longmapsto\Ind_{W_E}^{W_F}\xi,\\
 \mathcal P_3(F)&\longrightarrow\mathcal A_3(F),
 &(E/F,\xi)&\longmapsto\pi(E,\xi).
\end{aligned}
\end{equation*}
are bijective. The central character of $\pi(E,\xi)$ is $\xi|_{F^\times}$.
\end{proposition}
\begin{proof}
By Clifford theory, the irreducible constituents of the restriction of an irreducible cubic Weil representation to $P_F$ have a common dimension which is a power of $p$ dividing three. Their dimension is therefore one. On the automorphic side the number $t(\pi)$ of unramified self-twists divides three, since every such twist has cube one by central-character comparison. Thus $p\nmid3/t(\pi)$, and both sides are essentially tame.

The Weil parametrization is~\cite[Appendix~A.3, Theorem]{BH05I}; its proof uses Clifford theory and local class field theory. The automorphic parametrization is~\cite[Theorem~2.3]{BH05I}; its proof uses the local classification of maximal simple types~\cite[Theorem~8.4.1]{BK93} and the algebraic lifting of simple characters. The latter input is~\cite[Theorems~(9.6), (9.8), (9.9) and Corollary~(9.13), pp.~159--163]{BH96}; its proof uses the local restriction theorems~(7.10), (7.15) and intertwining of simple strata. The comparison with automorphic base change and induction in Sections~14--16 of that paper is not used. The central character and compatibility with norm twists are~\cite[Proposition~2.4(2)--(3)]{BH05I}. These are the independently constructed parametrizations of Section~2 and Appendix~A of that reference. Their comparison with the classical correspondence in its Section~3 is not an input here.
\end{proof}

The correspondence between these parametrizations requires the rectifier in the following theorem.

\subsection{The correspondence and its rectifier}
\begin{theorem}[Local tame cubic correspondence]\label{thm:prime-to-three-supercuspidal}
For $(E/F,\xi)\in\mathcal P_3(F)$, define
\[
 \mu_\xi=\begin{cases}
  1,&E/F\text{ unramified},\\
  \delta_{E/F}\circ\Nm_{E/F},&E/F\text{ totally ramified}.
 \end{cases}
\]
The assignment
\[
 \mathcal L_F\bigl(\Ind_{W_E}^{W_F}\xi\bigr)
   =\pi(E,\mu_\xi\xi)
\]
defines a bijection $\mathcal L_F:\mathcal G_3(F)\to\mathcal A_3(F)$, independent of the representative pair. It commutes with quasi-character twists and satisfies
\begin{equation*}
\begin{aligned}
 \omega_{\mathcal L_F(\sigma)}&=\det\sigma,\\
 \varepsilon\bigl(s,\mathcal L_F(\sigma)\otimes(\nu\circ\det),\psi\bigr)
   &=\varepsilon(s,\sigma\otimes\nu,\psi)
\end{aligned}
\end{equation*}
for every quasi-character $\nu$, every nontrivial additive character $\psi$ of $F$, and every $s\in\C$. Both standard $L$-factors are one.
\end{theorem}
\begin{proof}
The unramified case is the direct local calculation of Proposition~\ref{prop:unramified-direct-epsilon}, which is valid in every residue characteristic. In that case $\lambda_{E/F}(\psi_F)=1$ and $\delta_{E/F}=1$, so epsilon induction gives the required comparison. We now prove the totally ramified case, first with $c(\psi_F)=1$. Write $q=q_F$. No Galois hypothesis on $E/F$ is imposed.

\paragraph{The induction constant.}
Suppose $E/F$ is totally tamely ramified of degree three. There is a
uniformizer $\varpi_E$ such that $\varpi_0=\varpi_E^3\in F$ is a uniformizer
of $F$. Indeed, the cube map on $U_E^1$ is an automorphism, so a unit
adjustment of an arbitrary uniformizer gives this form. Put
\[
 \epsilon_E=\begin{cases}1,&q\equiv1\pmod3,\\-1,&q\equiv-1\pmod3.
 \end{cases}
\]
The discriminant character is unramified and
$\delta_{E/F}(\varpi_0)=\epsilon_E$. To see this, tame inertia permutes the
three embeddings by a three-cycle, whereas Frobenius acts on this cycle
by its $q$th power. The sign is therefore trivial on inertia and has the
displayed Frobenius value. In particular
$\mu_\xi(\varpi_E)=\epsilon_E$.

For $c(\psi_F)=1$, one has
\begin{equation}\label{eq:tame-cubic-lambda-local}
 \lambda_{E/F}(\psi_F)=\epsilon_E.
\end{equation}
Choose $c\in F^\times$ of valuation $-1$ and a quasi-character $\nu$
of $F^\times$ such that
\[
 \nu(1+x)=\psi_F(cx)\qquad(x\in\mathfrak p_F).
\]
Indeed, the right hand side defines a nontrivial character of
$U_F^1/U_F^2$, which extends to $F^\times$. Thus $a_F(\nu)=2$.
Put $\nu_E=\nu\circ\Nm_{E/F}$. Since the different has exponent two,
$c(\psi_E)=1$. For $y\in\mathfrak p_E^2$ one has
\[
 \Nm_{E/F}(1+y)\equiv1+\Tr_{E/F}y\pmod{\mathfrak p_F^2},
\]
since the terms of degree at least two have valuation at least $4/3$
over $F$. Hence $\nu_E(1+y)=\psi_E(cy)$. As $v_E(c)=-3$, this
character is trivial on $U_E^4$ and nontrivial on $U_E^3$.

Both sums in Lemma~\ref{lem:stationary} now consist of one term. Thus
\[
 \Delta_E(\nu_E,\psi_E)=\nu_E(c)^{-1}\psi_E(c)
 =\nu(c)^{-3}\psi_F(c)^3=\Delta_F(\nu,\psi_F)^3.
\]
On the other hand $\rho=\Ind_{W_E}^{W_F}1$ is tame. Applying
Theorem~\ref{thm:DH} to $\rho$ and $\nu$ and using epsilon induction,
we obtain
\[
 \lambda_{E/F}(\psi_F)\Delta_E(\nu_E,\psi_E)
 =\Delta_F(\rho\otimes\nu,\psi_F)
 =\delta_{E/F}(c)^{-1}\Delta_F(\nu,\psi_F)^3.
\]
Since $\delta_{E/F}(c)^{-1}=\epsilon_E$, this proves
\eqref{eq:tame-cubic-lambda-local}.

\paragraph{Reduction to minimal characters.}
An admissible character of a totally ramified tame cubic extension can be
written
\[
 \xi=\xi_0(\chi\circ\Nm_{E/F}),\qquad
 m=\Sw_E(\xi_0)>0,\qquad 3\nmid m.
\]
For completeness, if the positive Swan conductor of a character is $3a$,
then the norm induces an isomorphism
\[
 U_E^{3a}/U_E^{3a+1}\longrightarrow U_F^a/U_F^{a+1}.
\]
With $\varpi_E^3=\varpi_0$, its leading term is multiplication by three.
The character on this last nontrivial unit quotient can consequently be
removed by a norm pullback of a character of $F^\times$. Repetition lowers
the conductor until it is not divisible by three. The process cannot end
with a tame character: that would make the original restriction to
$U_E^1$ a norm pullback, contrary to admissibility. Existence of each
character extension follows from elementary duality for finite abelian
groups. By the twisting property of the local parametrization, it is
enough to do the calculation for such a minimal $\xi_0$ and every twist
by $\nu\circ\det$. Write $\xi$ for this minimal character in the
calculation below.

Choose a linearizing
coefficient $\beta\in E$ with
\[
 v_E(\beta)=-m,\qquad
 \xi(1+x)=\psi_E(\beta x)
 \quad\bigl(x\in\mathfrak p_E^{\lfloor m/2\rfloor+1}\bigr).
\]
Since $3\nmid m$, this is an $E/F$-minimal element. Let $\mathfrak a$ be
the hereditary order preserving the powers of $\mathfrak p_E$ in the
regular representation of $E$ on $F^3$, and put
$\mathfrak P=\operatorname{rad}(\mathfrak a)$ and
$U^j=1+\mathfrak P^j$. Thus
$\mathfrak P^3=\varpi_0\mathfrak a$ and
$\mathfrak P^j\cap E=\mathfrak p_E^j$.

\paragraph{The type and its finite trace.}
The minimal-element formulas~\cite[proof of Proposition~(7.1) and formula~(7.8), pp.~142, 145]{BH96} and the local admissible-pair construction~\cite[Section~2.3]{BH05I} give the following model for the local admissible-pair representation. If $m$ is odd,
\[
 J=E^\times U^{(m+1)/2},\qquad
 \Lambda|_{E^\times}=\xi,\qquad
 \Lambda(1+X)=\psi_F(\tr(\beta X))
       \quad(X\in\mathfrak P^{(m+1)/2}),
\]
and $\Lambda$ is one-dimensional. If $m=2h$ is even, put
\[
 H^1=U_E^1U^{h+1},\qquad J^1=U_E^1U^h,
 \qquad J=E^\times U^h.
\]
The character $\theta$ on $H^1$ is $\xi$ on $U_E^1$ and
$\psi_\beta$ on $U^{h+1}$. These prescriptions agree on their
intersection by the chosen linearization, and are compatible with
conjugation because $\beta$ commutes with $E$. The character is
$J^1$-invariant. To see the Heisenberg quotient directly, write
$X=\varpi_E^h\operatorname{diag}(x_i)$ and
$Y=\varpi_E^h\operatorname{diag}(y_i)$ in
$\mathfrak P^h/\mathfrak P^{h+1}$, with indices in $\mathbb Z/3\mathbb Z$.
Choose the cyclic ordering so that conjugation by $\varpi_E$
shifts the indices. If $b\in k^\times$ is the residue of
$\beta\varpi_E^{2h}$, the commutator pairing is
\[
 \theta([1+X,1+Y])
 =\Psi\!\left(b\sum_i(x_{i-h}y_i-y_{i-h}x_i)\right).
\]
Terms of degree at least three contribute a trace in $\mathfrak p_F$
and vanish. The radical of this pairing is $k(1,1,1)$, since
$3\nmid h$. Thus $J^1/H^1\simeq k^3/k(1,1,1)$ is nondegenerate
of order $q^2$, also when $p=2$. Its unique Heisenberg representation
containing $\theta$ has dimension $q$. In the odd case the same
multiplication calculation already makes $\psi_\beta$ a character
on $U^{(m+1)/2}$, so the displayed one-dimensional model follows.
The extension $\Lambda$ is precisely the one
in \cite[Section~2.3, Lemmas~1--3]{BH05I}: factor $\xi=\xi_w\xi_t$
using $\varpi_0$, extend the Heisenberg representation so that
$\varpi_0$ acts trivially and its determinant has $p$-power order, and
then tensor by $\xi_t$. This specifies the normalization locally.

For $m=2h$, set $T=\xi(\varpi_E)^{-1}\Lambda(\varpi_E)$. Since
$\xi_w(\varpi_E)=1$, the normalization just described gives
\[
 T^3=1,\qquad \det T=1.
\]
The action of $T$ on the Heisenberg quotient is the action of cyclic
permutation on $k^3/k(1,1,1)$. It has no nonzero fixed vector because
$p\ne3$.

We give the required trace calculation, including the case $p=2$. The
endomorphism algebra of the Heisenberg representation has a basis
indexed by its symplectic quotient, obtained from the Heisenberg
operators. Conjugation by $T$ fixes only the basis line indexed by zero;
the other lines form orbits of length three. Hence
\[
 |\tr T|^2=\tr(\operatorname{Ad}T)=1.
\]
Let $a,b,c$ be the multiplicities of $1,\zeta_3,\zeta_3^2$ in $T$.
Then $a+b+c=q$, $b+2c\equiv0\pmod3$, and
\[
 |a+b\zeta_3+c\zeta_3^2|^2=1.
\]
The units of norm one in $\mathbb Z[\zeta_3]$ are
$\{\pm1,\pm\zeta_3,\pm\zeta_3^2\}$. The determinant condition excludes
the four nonreal possibilities. The dimension congruence then gives
\[
 \tr T=\tr T^2=\epsilon_E.
\]
Since $U_E^1$ and $k^\times\subset F^\times$ act by $\xi$, it follows
that, for every $z\in E^\times$,
\begin{equation}\label{eq:tame-cubic-type-trace}
 \tr\Lambda(z)=
 \begin{cases}
  q\xi(z),&3\mid v_E(z),\\
  \epsilon_E\xi(z),&3\nmid v_E(z).
 \end{cases}
\end{equation}
This calculation uses neither a quadratic logarithm nor division by two.

\paragraph{The Godement--Jacquet sum.}
Let $\nu$ be a quasi-character of $F^\times$. If it is wild, put
$d=\Sw_F(\nu)$ and choose $c\in F$ with $v_F(c)=-d$ and
\[
 \nu(1+x)=\psi_F(cx)
 \quad\bigl(x\in\mathfrak p_F^{\lfloor d/2\rfloor+1}\bigr).
\]
For tame $\nu$, put $d=0$ and $c=0$. Define
\[
 S=\max(m,3d),\qquad N=\lfloor S/2\rfloor+1,
 \qquad \beta_\nu=\beta+c,\qquad P_c=\Nm_{E/F}(\beta+c).
\]
The two valuations are different, so $\beta_\nu\ne0$,
$v_E(\beta_\nu)=-S$ and $|P_c|_F=q^S$. The character
$\xi\nu_E$, where $\nu_E=\nu\circ\Nm_{E/F}$, has conductor $S+1$.

Let $f$ be $\operatorname{tr}\Lambda/\dim\Lambda$ on $J$ and zero
elsewhere. It is a finite linear combination of matrix coefficients of
$\pi(E,\xi)$, obtained from vectors in the inducing type. In the functional equation for the twist use $f_\nu(g)=f(g)\nu(\det g)$. Take
\[
 \Phi(1+X)=\psi_F(-\tr(\beta_\nu X))
       \quad(X\in\mathfrak P^N),
 \qquad \Phi=0\text{ outside }U^N.
\]
The trace-pairing annihilator of $\mathfrak P^N$ is
$\mathfrak P^{1-N}$, so
\[
 \widehat\Phi(Y)=\operatorname{vol}(\mathfrak P^N)
       \psi_F(\tr Y)\,
       \one_{\beta_\nu+\mathfrak P^{1-N}}(Y),
 \qquad
 \beta_\nu+\mathfrak P^{1-N}
       =\beta_\nu U^{S+1-N}.
\]
For $X\in\mathfrak P^N$, the trace has valuation at least
$\lceil N/3\rceil$, and the second and third determinant coefficients
have valuations at least $\lceil2N/3\rceil$ and $N$. The definition of
$N$ consequently gives
\[
 \nu(\det(1+X))=\psi_F(c\tr X).
\]
The initial zeta integral is therefore $\operatorname{vol}_G(U^N)$.
Self-duality and $[\mathfrak a:\mathfrak P]=q^3$ give
\[
 \operatorname{vol}(\mathfrak P^j)=q^{3/2-3j}.
\]
The functional equation reduces the epsilon factor to
\begin{equation}\label{eq:tame-cubic-GJ-finite}
 \varepsilon(s,\pi(E,\xi)\nu,\psi_F)
 =\operatorname{vol}(\mathfrak P^N)q^{S(2-s)}
 \sum_{u\in U^{S+1-N}/U^N}
 \frac{\tr\Lambda((\beta_\nu u)^{-1})}{\dim\Lambda}
 \nu(\det(\beta_\nu u))^{-1}
 \psi_F(\tr(\beta_\nu u)).
\end{equation}
The combined summand is independent of the chosen representatives:
right multiplication by $U^N$ cancels the linear type and twist phases,
and the remaining product terms have trace in $\mathfrak p_F$.

If $S$ is odd, the quotient in \eqref{eq:tame-cubic-GJ-finite} has one
element. When $S=m$, the type is one-dimensional. When $S=3d>m$,
$\beta+c\in F^\times U_E^1$, so it acts by the scalar $\xi(\beta+c)$
also in the even-depth type. In both cases,
\begin{equation}\label{eq:tame-cubic-odd-GJ}
 \varepsilon(s,\pi(E,\xi)\nu,\psi_F)
 =\xi(\beta+c)^{-1}\nu(P_c)^{-1}\psi_E(\beta+c)
       q^{S(1/2-s)}.
\end{equation}

Suppose $S=m=2h>3d$. Conjugation by $U^h$ acts on
$\beta_\nu U^h/U^{h+1}$. On the corresponding graded coordinates this
is translation by the image of $1-\operatorname{Ad}(\beta_\nu)$ on
$\mathfrak P^h/\mathfrak P^{h+1}\simeq k^3$. Since $3\nmid m$,
$\operatorname{Ad}(\beta_\nu)$ is a nontrivial cyclic permutation. Its
fixed line is $\mathfrak p_E^h/\mathfrak p_E^{h+1}$; since $3$ is
invertible in $k$, that line complements its image. Every orbit thus has
$q^2$ elements and meets the $E$-unit line once. The summand in
\eqref{eq:tame-cubic-GJ-finite} is conjugation invariant. Formula
\eqref{eq:tame-cubic-type-trace} and the measure factor consequently give
\[
 \begin{split}
 \varepsilon(s,\pi(E,\xi)\nu,\psi_F)
 ={}&\epsilon_E q^{m(1/2-s)}q^{-1/2}
 \sum_{y\in U_E^h/U_E^{h+1}}
      (\xi\nu_E)((\beta+c)y)^{-1}\psi_E((\beta+c)y)\\
 ={}&\epsilon_E\varepsilon(s,\xi\nu_E,\psi_E).
 \end{split}
\]
The last equality is the rank-one stationary formula of
Lemma~\ref{lem:stationary}. The same formula and
\eqref{eq:tame-cubic-odd-GJ} give equality without the multiplier
$\epsilon_E$ when $S=m$ is odd.

\paragraph{The larger character twists.}
Suppose $3d>m$. The same finite sum gives
\begin{equation}\label{eq:tame-cubic-scalar-GJ}
 \varepsilon(s,\pi(E,\xi)\nu,\psi_F)
 =\xi(\beta+c)^{-1}\psi_E(\beta)
       \nu(P_c/c^3)^{-1}\varepsilon(s,\nu,\psi_F)^3.
\end{equation}
For odd $d$ this follows immediately from
\eqref{eq:tame-cubic-odd-GJ} and the one-term rank-one stationary formula.
For $d=2a$, one has $S=6a$, and $U^{3a}$ is contained in the subgroup
on which the type is linear. Its linear phase cancels the $\beta$-part
of the Fourier phase. Representatives for
$\mathfrak P^{3a}/\mathfrak P^{3a+1}$ are
\[
 X=\varpi_0^a\operatorname{diag}(\widetilde x_1,
                                  \widetilde x_2,\widetilde x_3),
 \qquad x_i\in k.
\]
The remaining normalized sum is
\[
 \left(q^{-1/2}\sum_{x\in k}
  \nu(1+\varpi_0^a\widetilde x)^{-1}
  \psi_F(c\varpi_0^a\widetilde x)\right)^3.
\]
Applying Lemma~\ref{lem:stationary} to each factor gives
\eqref{eq:tame-cubic-scalar-GJ}. This calculation remains valid in
residue characteristic two.

There is an identical rank-one reduction over $E$:
\begin{equation}\label{eq:tame-cubic-scalar-Tate}
 \varepsilon(s,\xi\nu_E,\psi_E)
 =\xi(\beta+c)^{-1}\psi_E(\beta)
       \nu(P_c/c^3)^{-1}\varepsilon(s,\nu_E,\psi_E).
\end{equation}
Indeed, both rank-one stationary sums have conductor $3d+1$. On the
middle unit group, $\xi$ is linear because $3d>m$; its phase cancels the
$\beta$-term. The residual sum is therefore the sum for $\nu_E$ with
linearizing coefficient $c$. This proves the formula in both parities
without a further restriction on the size of $d$.

To compare the last factors, set
$P=\Ind_{W_E}^{W_F}1$. The virtual representation
$P-\delta_{E/F}-2\cdot1$ is tame, of dimension zero and determinant one.
Theorem~\ref{thm:DH} applied to the wild character $\nu$ gives
\[
 \varepsilon(s,P\otimes\nu,\psi_F)
 =\varepsilon(s,\delta_{E/F}\nu,\psi_F)
       \varepsilon(s,\nu,\psi_F)^2.
\]
Since $\delta_{E/F}$ is unramified and
$a_F(\nu)-c(\psi_F)=d$, its multiplier is $\epsilon_E^d$.
Epsilon induction and \eqref{eq:tame-cubic-lambda-local} therefore give
\[
 \varepsilon(s,\nu,\psi_F)^3
   =\epsilon_E^{d+1}\varepsilon(s,\nu_E,\psi_E).
\]
Together with \eqref{eq:tame-cubic-scalar-GJ} and
\eqref{eq:tame-cubic-scalar-Tate}, this proves
\begin{equation}\label{eq:tame-cubic-local-comparison}
 \varepsilon(s,\pi(E,\xi)\nu,\psi_F)
   =\epsilon_E^{S+1}\varepsilon(s,\xi\nu_E,\psi_E),
 \qquad S=\max(m,3d).
\end{equation}
The low-twist calculation proves the same formula when $3d<m$.
Its epsilon exponents also prove
$\Sw_F(\pi(E,\xi)\nu)=S$.

\paragraph{Completion of the tame comparison.}
The local twisting property gives
\[
 \pi(E,\mu_\xi\xi)=\pi(E,\xi)\otimes
       (\delta_{E/F}\circ\det).
\]
An unramified twist by $\delta_{E/F}$ multiplies the epsilon factor at
Swan conductor $S$ by $\epsilon_E^S$. Thus
\eqref{eq:tame-cubic-local-comparison} implies
\[
 \begin{split}
 \varepsilon(s,\pi(E,\mu_\xi\xi)\nu,\psi_F)
 &=\epsilon_E\varepsilon(s,\xi\nu_E,\psi_E)\\
 &=\varepsilon(s,(\Ind_{W_E}^{W_F}\xi)\otimes\nu,\psi_F).
 \end{split}
\]
The reduction by norm twists proves the assertion for every admissible
$\xi$. Moreover, $\mu_\xi|_{F^\times}=\delta_{E/F}$ because
$\delta_{E/F}$ is quadratic and $[E:F]=3$, so the determinant and central
character agree. The construction of $\mu_\xi$ is invariant under
$F$-isomorphism, preserves admissibility, commutes with norm twists, and
is an involution on admissible pairs. The two local parametrizations
therefore make the assignment bijective.
Put $\sigma=\Ind_{W_E}^{W_F}\xi$. For the change of additive character from $\psi_F$ to $x\mapsto\psi_F(ax)$,
both epsilon factors are multiplied by
$\det(\sigma\nu)(a)|a|_F^{3(s-1/2)}$.
Finally, $\sigma\nu$ is irreducible of dimension three and has no
inertia invariants, while $\mathcal L_F(\sigma)\nu$ is supercuspidal
of rank three. Their standard $L$-factors are therefore one, on the
automorphic side by~\cite{GJ72}.
\end{proof}

The determinant formula~\eqref{eq:determinant-induction}, together with the central-character identity for $\pi(E,\mu_\xi\xi)$, shows that determinant compatibility gives
\[
 \mu_\xi|_{F^\times}=\delta_{E/F}.
\]

The rank-two case needed for nonsupercuspidal parameters is recalled in Subsection~\ref{subsec:small-rank-inputs}.

\section{Local types and cubic Weil representations}\label{sec:all-conductor-classification}
From this section through Section~\ref{sec:supercuspidal-correspondence}, assume that the residue characteristic is three unless explicitly stated otherwise.
We recall the local type classification for $G=\GL_3(F)$ and the facts about cubic Weil representations needed for the conductor-lowering argument.

\subsection{Supercuspidal representations and simple types}
A periodic lattice chain in $F^3$ is a sequence $(L_i)_{i\in\Z}$ of $\mc O_F$-lattices with $L_i\supsetneq L_{i+1}$ and $L_{i+e}=\varpi L_i$ for some positive integer $e$. Its hereditary order is $\mathfrak a=\{x\in M_3(F):xL_i\subset L_i\text{ for all }i\}$, its radical is $\mathfrak p_{\mathfrak a}=\{x:xL_i\subset L_{i+1}\text{ for all }i\}$. Thus $\mathfrak p_{\mathfrak a}^{e}=\varpi\mathfrak a$. Write \(e(\mathfrak a)=e\) for the period of the lattice chain.

Let $[\mathfrak a,n,0,\beta]$ be a simple stratum in $M_3(F)$, with $\mathfrak a$ a hereditary order, $n\in\Z_{>0}$, and $\beta\in M_3(F)$, in the sense of~\cite[Sections~1.4 and~3.2]{BK93}. Thus $E=F[\beta]$ is a field, $E^\times$ normalizes $\mathfrak a$, $\beta\mathfrak a=\mathfrak p_{\mathfrak a}^{-n}$, and $k_0(\beta,\mathfrak a)<0$. To specify the last condition, put $B=\operatorname{End}_E(F^3)$, $\mathfrak b=B\cap\mathfrak a$, and
\[
\mathfrak N_t(\beta,\mathfrak a)=\{x\in\mathfrak a:\beta x-x\beta\in\mathfrak p_{\mathfrak a}^t\}\quad(t\in\Z).
\]
For $E\ne F$, the integer $k_0(\beta,\mathfrak a)$ is the largest $t$ for which $\mathfrak N_t(\beta,\mathfrak a)\not\subset\mathfrak b+\mathfrak p_{\mathfrak a}$; for $E=F$ it is $-\infty$. Require also that $\mathfrak b$ be a maximal $\mc O_E$-order in $B$. This is the maximality condition on the stratum used here.

The construction in~\cite[Chapter~3]{BK93} attaches to these data a compact open subgroup $H^1=H^1(\beta,\mathfrak a)$ of $G$ and a finite set $\mc C(\mathfrak a,\beta,\psi_F)$ of characters $\theta:H^1\to\C^\times$, called simple characters. The construction is recursive in approximations to $\beta$ by generators of smaller fields; its complete definitions are recalled in~\cite[Section~6]{Bus14}. The explicit minimal-element case is given in Proposition~\ref{prop:minimal-cubic-types} below.

For such a $\theta$, let $\boldsymbol J_\theta$ be its normalizer: an element $g\in G$ belongs to this group precisely when $gH^1g^{-1}=H^1$ and $\theta(g^{-1}hg)=\theta(h)$ for every $h\in H^1$. Put $J_\theta^0=\boldsymbol J_\theta\cap\mathfrak a^\times$ and $J_\theta^1=\boldsymbol J_\theta\cap(1+\mathfrak p_{\mathfrak a})$. Put $r=3/[E:F]$ and $U_{\mathfrak b}^1=1+\operatorname{rad}(\mathfrak b)$. The field degree $[E:F]$ is either one or three; the parameter field $E$ need not be separable over $F$.

For a smooth complex representation $\lambda:L\to\GL(V_\lambda)$ of an open subgroup $L\subset G$ and $g\in G$, write $\lambda^g(x)=\lambda(g^{-1}xg)$ on $gLg^{-1}$ and define its intertwining set by
\[
I_G(\lambda)=\{g\in G:\Hom_{L\cap gLg^{-1}}(\lambda,\lambda^g)\ne0\}.
\]
\begin{proposition}[Simple-character groups and extensions]\label{prop:simple-character-extensions}
\begin{equation}\label{eq:general-type-groups}
\begin{gathered}
\boldsymbol J_\theta=E^\times\mathfrak b^\times J_\theta^1,\\
J_\theta^0/J_\theta^1\simeq\mathfrak b^\times/U_{\mathfrak b}^1\simeq\GL_r(k_E).
\end{gathered}
\end{equation}
One has $H^1\subset J_\theta^1$. There is a unique irreducible representation $\eta_\theta$ of $J_\theta^1$ whose restriction to $H^1$ is a direct sum of copies of $\theta$. It has an extension $\kappa_\theta$ to $\boldsymbol J_\theta$ with $I_G(\kappa_\theta)=I_G(\theta)=J_\theta^1B^\times J_\theta^1$.
\end{proposition}
\begin{proof}
The group descriptions and their formulation on $\boldsymbol J_\theta$ are those recalled in~\cite[Sections~9.1--9.3]{Bus14}. The existence and uniqueness of $\eta_\theta$ are the Heisenberg representation theorem~\cite[Section~5.1]{BK93}. The extension with the stated intertwining set is supplied by~\cite[Section~5.2]{BK93}, as formulated in~\cite[Sections~9.1--9.3]{Bus14}.
\end{proof}

We call $\eta_\theta$ the \emph{Heisenberg representation} associated with $\theta$, and fix an extension $\kappa_\theta$ as in Proposition~\ref{prop:simple-character-extensions}.

Choose an irreducible cuspidal complex representation $\lambda_0$ of $\GL_r(k_E)$. Inflate it to $\mathfrak b^\times$ and extend it to a representation $\lambda_E$ of $E^\times\mathfrak b^\times$ by choosing a quasi-character of $E^\times$ agreeing on $\mc O_E^\times$ with its central character. The value of that quasi-character on a uniformizer of $E$ is arbitrary. Equation~\eqref{eq:general-type-groups} inflates $\lambda_E$ uniquely to a representation $\widetilde\lambda_E$ of $\boldsymbol J_\theta$ trivial on $J_\theta^1$. Put $\Lambda=\kappa_\theta\otimes\widetilde\lambda_E$.

Include also the level-zero data: take $\mathfrak a=M_3(\mc O_F)$, $\theta=1$ on $1+\varpi M_3(\mc O_F)$, $\boldsymbol J_\theta=F^\times\GL_3(\mc O_F)$, and $\kappa_\theta=1$. In this case $\lambda_0$ ranges over the irreducible cuspidal representations of $\GL_3(k)$ and the same scalar-extension construction defines $\Lambda$.

\begin{theorem}[Local supercuspidal classification]\label{thm:all-supercuspidals}
For every datum above,
\[
\pi(\boldsymbol J_\theta,\Lambda)=\cInd_{\boldsymbol J_\theta}^{G}\Lambda
\]
is irreducible and supercuspidal, and every supercuspidal representation of $G$ occurs. Two data give isomorphic representations if and only if their pairs $(\boldsymbol J_\theta,\Lambda)$ are $G$-conjugate.

For positive-level data $[\mathfrak a,n,0,\beta]$, one has $\Sw_F(\pi(\boldsymbol J_\theta,\Lambda))=3n/e(\mathfrak a)$, while for level-zero data $\Sw_F(\pi(\boldsymbol J_\theta,\Lambda))=0$. The central character of $\pi(\boldsymbol J_\theta,\Lambda)$ is the character by which $F^\times$ acts in $\Lambda$.
\end{theorem}
\begin{proof}
The classification is~\cite[Chapter~6 and Theorem~8.4.1]{BK93}, equivalently the Classification Theorem of~\cite[Section~4.3]{Bus14}. The conductor formula is the local simple-stratum calculation recalled in~\cite[Section~2.1]{BH14}. The parameters are the extended types, not the matrix $\beta$ or its field alone: different choices of $\beta$ can define the same character and the same type.
\end{proof}

\begin{proposition}[Minimal cubic strata]\label{prop:minimal-cubic-types}
Let $m>0$ be an integer not divisible by three. In Theorem~\ref{thm:all-supercuspidals}, every representation of Swan conductor $m$ comes from a totally ramified cubic parameter field $E/F$, an Iwahori order $\mathfrak a$ normalized by $E^\times$, and an element $\beta\in E$ with $v_E(\beta)=-m$. These data have
\begin{equation*}
\begin{gathered}
H^1=U_E^1(1+\mathfrak p_{\mathfrak a}^{\lfloor m/2\rfloor+1}),\\
J_\theta^1=U_E^1(1+\mathfrak p_{\mathfrak a}^{\lceil m/2\rceil}),\qquad
\boldsymbol J_\theta=E^\times J_\theta^1.
\end{gathered}
\end{equation*}
The simple characters are exactly the characters $\theta:H^1\to\C^\times$ satisfying
\[
\theta(1+Y)=\psi_F(\tr(\beta Y))\qquad
(Y\in\mathfrak p_{\mathfrak a}^{\lfloor m/2\rfloor+1}).
\]
The representation $\eta_\theta$ has dimension $[J_\theta^1:H^1]^{1/2}$. All its irreducible extensions to $E^\times J_\theta^1$, followed by compact induction, give all supercuspidal representations of Swan conductor $m$, with the equivalence relation of Theorem~\ref{thm:all-supercuspidals}. Each resulting representation \(\pi\)   has a nonzero $(1+\mathfrak p_{\mathfrak a}^{m+1})$-fixed vector.
\end{proposition}
\begin{proof}
Maximality gives $e(\mathfrak a)=e(E/F)\in\{1,3\}$. The conductor formula and $3\nmid m$ force $e(\mathfrak a)=3$ and $n=m$. Thus $E/F$ is totally ramified cubic and $v_E(\beta)=-m$. The minimality criterion is that $v_E(\beta)$ be prime to $e(E/F)$ and that the residue of the unit $\varpi^{m}\beta^3\in\mc O_E^\times$ generate $k_E/k$; the latter condition is automatic here. The minimal-element formulas~\cite[Sections~3.1--3.2 and~4.1]{Bus14} give the stated formulas for $H^1$, $J_\theta^1$, and $\boldsymbol J_\theta$, and the stated character condition. Since $B=E$, the finite quotient in~\eqref{eq:general-type-groups} is $k^\times$, whose irreducible representations are characters. Hence all extensions of $\eta_\theta$ arise in the preceding construction. The dimension formula is the Heisenberg representation theorem~\cite[Section~5.1]{BK93}.

For $Y\in\mathfrak p_{\mathfrak a}^{m+1}$, one has $\beta Y\in\mathfrak p_{\mathfrak a}$ and $\tr(\beta Y)\in\mf p_F$. Therefore $\theta$ is trivial on $1+\mathfrak p_{\mathfrak a}^{m+1}$. Since $\eta_\theta|_{H^1}$ is a multiple of $\theta$, this subgroup acts trivially in every inducing extension. A compact-induction vector supported on $\boldsymbol J_\theta$ gives the asserted fixed vector.
\end{proof}
\subsection{Cubic induction and tame restriction}
An irreducible cubic Weil representation is \emph{imprimitive} if it is induced from a character of a proper finite separable extension, necessarily cubic, and \emph{primitive} otherwise.

A representation of a group is \emph{monomial} if it is induced from a character of a subgroup. For Weil groups we use this term for $\Ind_{W_E}^{W_F}\xi$, with $E/F$ finite and separable and $\xi$ a quasi-character of $E^\times$ under reciprocity.

\begin{proposition}[Cubic induction]\label{prop:imprimitive-list}
Let $E/F$ be a separable cubic extension and let $\xi:E^\times\to\C^\times$ be a quasi-character. Put $\sigma=\Ind_{W_E}^{W_F}\xi$.
If $E/F$ is cyclic, the induction is irreducible precisely when the three Galois conjugates of $\xi$ are distinct. Two irreducible inductions from this fixed cyclic extension are isomorphic precisely when their characters are Galois conjugate.

If $E/F$ is totally ramified, put $w=d_{E/F}-2$ and $m_\xi=\Sw_E(\xi)$. If $m_\xi>w/2$ and $3\nmid m_\xi+w$, then $\sigma$ is irreducible on wild inertia.
\end{proposition}
\begin{proof}
Let $v$ be the basis vector of the identity coset in the induction and $\ell$ the corresponding coordinate functional. The translates of $v$ span the space and the translates of $\ell$ separate its points. For $u\in W_E$ one has
\[
 \sigma(u)v=\xi(u)v,\qquad \ell\circ\sigma(u)=\xi(u)\ell .
\]
If there is an invariant line, $\ell$ cannot vanish on it, so its character extends $\xi$ to $W_F$. If there is an invariant plane, the image of $v$ in the one-dimensional quotient is nonzero and gives the same conclusion. Thus reducibility in dimension three implies that $\xi$ extends to $W_F$, or equivalently by reciprocity that $\xi$ is a norm pullback.

Suppose $E/F$ is cyclic. A character extending to $W_F$ is invariant under conjugation on $W_E$, so distinct conjugates of $\xi$ imply irreducibility. Conversely, a coset representative outside $W_E$ stabilizing $\xi$ would translate $v$ to a second independent $\xi$-eigenvector. By Frobenius reciprocity this contradicts Schur's lemma for an irreducible induction. The three coset lines have characters the three conjugates of $\xi$. An isomorphism of two inductions must carry the inducing vector to an eigenvector of the same character, so the two characters are conjugate. Conjugating the inducing character gives an isomorphic induction.

Now suppose $E/F$ is totally ramified and put $m=m_\xi$. We exclude a norm pullback directly. Write $D=w+2$ and abbreviate the trace and norm by $\Tr$ and $\Nm$. Trace duality gives $\Tr(\mf p_E^i)=\mf p_F^{\lfloor(i+D)/3\rfloor}$ for every $i$, since containment in $\mf p_F^a$ is equivalent to $i-3a\geq-D$. For $x\in E$ we have
\[
 \Nm(1+x)=1+\Tr(x)+
 \frac{\Tr(x)^2-\Tr(x^2)}{2}+\Nm(x).
\]
Put $c=\lceil(m+w)/3\rceil$. For $x\in\mf p_E^m$ the trace lies in $\mf p_F^c$, and so does $\Tr(x^2)$. Also $v_F(\Nm(x))=v_E(x)\geq m\geq c$ since $2m>w$. Thus $\Nm(U_E^m)\subseteq U_F^c$.

If $\xi=\nu\circ\Nm$, nontriviality on $U_E^m$ gives $a_F(\nu)=d+1$ with $d\geq c$. Put $j=3d-w$. Since $3\nmid m+w$, we have $j>m$, and $2m>w$ gives $2d>w$, hence $j>d$. The trace maps $\mf p_E^j$ onto $\mf p_F^d$. For $x\in\mf p_E^j$ the terms of degree at least two in the norm expansion vanish modulo $\mf p_F^{d+1}$, since $2d\geq d+1$, $\lfloor(2j+D)/3\rfloor=d+\lfloor(j+2)/3\rfloor\geq d+1$ and $j\geq d+1$. Consequently every element of $U_F^d$ is congruent modulo $U_F^{d+1}$ to a norm from $U_E^j$. Triviality of $\xi$ on $U_E^j$ would force $\nu$ to be trivial on $U_F^d$, a contradiction.

This proves irreducibility. By~\eqref{eq:induction}, $\Sw_F(\sigma)=m+w$. Since $3\nmid m+w$, Lemma~\ref{lem:general-inertia} gives irreducibility on inertia and then on wild inertia.
\end{proof}

\begin{proposition}\label{prop:primitive-rank-one}
Let $\sigma$ be a primitive irreducible cubic Weil representation. There is a finite tamely ramified Galois extension $T/F$ of two-power degree and a totally ramified cyclic cubic extension $M/T$ such that
\[
\sigma|_{W_T}\simeq\Ind_{W_M}^{W_T}\xi
\]
for a quasi-character $\xi:M^\times\to\C^\times$. Moreover,
\[
e(T/F)\Sw_F(\sigma)=a_M(\xi)+d_{M/T}-3.
\]
\end{proposition}
\begin{proof}
We first recall how a self-twist of order three gives induction. For an irreducible three-dimensional representation $\rho$ of a group $G$ and such a self-twist $\mu$, choose an invertible operator $A$ with
\[
 A\rho(g)=\mu(g)\rho(g)A\qquad(g\in G).
\]
Schur's lemma allows us to rescale $A$ so that $A^3=1$. An element on which $\mu$ takes a primitive cube root of unity cyclically permutes the three eigenspaces. They are therefore lines, stable under $\ker\mu$, and $\rho$ is induced from the character of $\ker\mu$ on any one of them.

If $\sigma|_{I_F}$ were reducible, the cyclic-quotient argument in the proof of Lemma~\ref{lem:general-inertia} would give a nontrivial unramified self-twist. Its order is three by determinants. Thus $\sigma$ would be induced from the unramified cubic extension, contrary to primitivity. Lemma~\ref{lem:general-inertia} now gives irreducibility of $\rho=\sigma|_{P_F}$.

From this point on we need only that $\sigma$ is three-dimensional and irreducible on wild inertia. Let $P=\rho(P_F)$, a finite $3$-group. It is nonabelian by irreducibility, and its center acts by scalars. Lift a nonidentity element of the center of $P/Z(P)$ to $B\in P$. Then
\[
 B\rho(u)B^{-1}=\chi(u)\rho(u)\qquad(u\in P_F)
\]
for scalars $\chi(u)$ which form a character. This character is nontrivial since $B\notin Z(P)$. By Lemma~\ref{lem:general-self-twists}, $X=X(\rho)$ is therefore an elementary abelian $3$-group of order three or nine.

Conjugation by $W_F$ acts on $X$, with $P_F$ acting trivially. This action factors through the action on the finite group $P$, since every self-twist is trivial on $\ker\rho$. Let $H$ be the image on $X$ and $C$ the image of $I_F$. Then $C$ is normal cyclic of order prime to three, and $H$ is generated by $C$ and the image $t$ of a Frobenius lift. We seek a normal subgroup $N$ of $H$ with
\[
 [H:N]\text{ a power of two},\qquad X^N\ne\{1\}.
\]
Indeed $H\subseteq\GL_r(\F_3)$ with $r=1$ or $2$, so the only possible prime divisors of $|H|$ are two and three. In particular $C$ has two-power order. If $3\nmid |H|$, take $N=1$. Otherwise $3$ divides the order of $t$ modulo $C$. Some power $y$ of $t$ has order three and centralizes $C$, since the automorphism group of a cyclic $2$-group is a $2$-group. Thus $y$ is central in $H$. Its orbits on $X$ have size one or three, so the proper fixed subgroup $X^y$ has order divisible by three and hence equal to three. The kernel of the action of $H$ on $X^y$ is normal of index at most two and has the required property.

The inverse image of $N$ in $W_F$ is $W_T$ for a finite Galois extension $T/F$ of two-power degree. It contains $P_F$, so $T/F$ is tame and $P_T=P_F$. Choose $1\ne\chi\in X^N$ and an intertwiner $B$ as above for $\chi$. Conjugation by $W_T$ preserves the one-dimensional space of these intertwiners. Hence $B\sigma(g)B^{-1}=\mu(g)\sigma(g)$ for $g\in W_T$, where $\mu$ is a character extending $\chi$. It is smooth on inertia and has order three by determinants. Its kernel is $W_M$ for a cyclic cubic extension $M/T$, totally ramified since $\mu$ is nontrivial on $P_T$. The representation $\sigma|_{W_T}$ is irreducible because its restriction to $P_T$ is. Applying the eigenspace argument above gives
\[
 \sigma|_{W_T}\simeq\Ind_{W_M}^{W_T}\xi
\]
for a quasi-character $\xi$ of $M^\times$. Finally, tame restriction multiplies the positive upper breaks by $e(T/F)$~\cite{Ser79}. Since $M/T$ has residue degree one, conductor induction~\eqref{eq:induction} gives
\[
 e(T/F)\Sw_F(\sigma)
 =\Sw_T(\sigma|_{W_T})=a_M(\xi)+d_{M/T}-3.
\]
\end{proof}

\section{Automorphic local factors of minimal cubic types}\label{sec:general-automorphic-factors}

\subsection{The adapted character model}\label{subsec:adapted-character-model}
Consider minimal cubic data $(E,\mathfrak a,\beta,\theta)$ as in Proposition~\ref{prop:minimal-cubic-types}, with $m=-v_E(\beta)>0$ prime to three. Put $U_{\mathfrak a}^j=1+\mathfrak p_{\mathfrak a}^j$ for $j\geq1$. The parameter field $E/F$ may be inseparable. We say that $\theta$ is \emph{adapted to $\beta$} if $m$ is odd, or if $m=2h$ and $\theta(1+x)=\psi_F(\tr(\beta x))$ for every $1+x\in H^1\cap U_{\mathfrak a}^h$.

Every simple character in Proposition~\ref{prop:minimal-cubic-types} admits a stratum parameter to which it is adapted~\cite[Section~2.1, Proposition]{BH19Char}. Fix an extended type $(\boldsymbol J_\theta,\Lambda)$ from Theorem~\ref{thm:all-supercuspidals} in this minimal cubic case, and its supercuspidal representation $\pi$. Choose a stratum parameter $\beta$ adapted to $\theta$, put $E=F[\beta]$, and let $\mathfrak a$ be the Iwahori order of the fixed extended type.

Put $\theta_E=\theta|_{U_E^1}$ and $j_0=\lfloor m/2\rfloor+1$. Proposition~\ref{prop:minimal-cubic-types} gives $H^1=U_E^1U_{\mathfrak a}^{j_0}$ and
\[
\theta(z(1+Y))=\theta_E(z)\psi_F(\tr(\beta Y)),
\qquad z\in U_E^1,\quad Y\in\mathfrak p_{\mathfrak a}^{j_0}.
\]
The restrictions agree on $U_E^1\cap U_{\mathfrak a}^{j_0}=U_E^{j_0}$: there $\theta_E(z)=\psi_F(\tr(\beta(z-1)))$. Fix a uniformizer $\varpi_E$ of $E$.

If $m=2h+1$, then $J_\theta^1=H^1$, so $\Lambda$ is one-dimensional. Put $I=\boldsymbol J_\theta=E^\times U_{\mathfrak a}^{h+1}$ and write $\lambda:I\to\C^\times$ for its character. Thus
\[
 \lambda(1+X)=\psi_F(\tr(\beta X))\qquad(X\in\mathfrak p_{\mathfrak a}^{h+1}).
\]
If $m=2h$, choose an ordered basis adapted to the lattice chain and write the class of $X\in\mathfrak p_{\mathfrak a}^h$ in $\mathfrak p_{\mathfrak a}^h/\mathfrak p_{\mathfrak a}^{h+1}$ as
\[
 \varpi_E^h\operatorname{diag}(x_1,x_2,x_3),\qquad x_i\in k.
\]
Let $K_h\subset U_{\mathfrak a}^h$ be the inverse image of the plane $x_1+x_2+x_3=0$ under the map $1+X\mapsto X\bmod\mathfrak p_{\mathfrak a}^{h+1}$ and these coordinates, and put $I=E^\times K_h$.

\begin{lemma}[Even-depth character model]\label{lem:even-adapted-character-model}
Assume $m=2h$. The quotient $U_E^1K_h/H^1$ is the unique $\varpi_E$-invariant $k$-line in $J_\theta^1/H^1$, and is Lagrangian. The restriction $\Lambda|_I$ contains a unique character
$\lambda:I\to\C^\times$ satisfying
\begin{equation}\label{eq:general-even-character-model}
 \lambda(1+X)=\psi_F\bigl(\tr(\beta(X-X^2/2))\bigr)
 \qquad(1+X\in K_h).
\end{equation}
This character induces the given extended type:
\[
 \Ind_I^{\boldsymbol J_\theta}\lambda\simeq\Lambda.
\]
\end{lemma}
\begin{proof}
Proposition~\ref{prop:minimal-cubic-types} gives
$H^1=U_E^1U_{\mathfrak a}^{h+1}$ and
$J_\theta^1=U_E^1U_{\mathfrak a}^{h}$. Under
$\mathfrak p_{\mathfrak a}^h/\mathfrak p_{\mathfrak a}^{h+1}\simeq k^3$,
the image of $H^1\cap U_{\mathfrak a}^h$ is the diagonal line $k(1,1,1)$, so
$J_\theta^1/H^1\simeq k^3/k(1,1,1)$ with its nondegenerate Heisenberg
commutator pairing. Conjugation by $\varpi_E$ cyclically permutes the three
coordinates. In characteristic three the plane $x_1+x_2+x_3=0$ maps to the
unique $\varpi_E$-invariant line in this quotient; it is maximal isotropic, and
its inverse image in $J_\theta^1$ is $U_E^1K_h$.

By adaptedness, the formula~\eqref{eq:general-even-character-model}, together
with $\theta_E$ on $U_E^1$, defines a character of $U_E^1K_h$ extending
$\theta$; this is~\cite[Equation~(2.4.2)]{BH19Char} in the minimal case.
The Heisenberg construction induces this character to $\eta_\theta$, so
Frobenius reciprocity shows that it occurs with multiplicity one in
$\Lambda|_{J_\theta^1}\simeq\eta_\theta$.

The group $E^\times$ normalizes $K_h$ and preserves the formula~\eqref{eq:general-even-character-model}:
it centralizes $\beta$, and matrix trace is invariant under conjugation.
It also preserves $\theta_E$ on $U_E^1$. Thus the one-dimensional subspace of
$\Lambda$ on which $U_E^1K_h$ acts through this character is
$E^\times$-stable. Its $I$-action defines the unique character $\lambda$ in the statement. Since
$\boldsymbol J_\theta=I J_\theta^1$ and
$I\cap J_\theta^1=U_E^1K_h$, one has
$[\boldsymbol J_\theta:I]=q=\dim\Lambda$.
Frobenius reciprocity gives a nonzero map
$\Ind_I^{\boldsymbol J_\theta}\lambda\to\Lambda$.
It is surjective by irreducibility of $\Lambda$, and the dimensions are equal;
hence it is an isomorphism.
\end{proof}

In either parity, put $\xi=\lambda|_{E^\times}$ and $\pi(E,\beta,\xi)=\cInd_I^{\GL_3(F)}\lambda$. We call $(E,\beta,\theta,\xi)$ \emph{adapted cubic data}.

\begin{lemma}[Adapted character parametrization]\label{lem:adapted-character-parametrization}
The fixed representation $\pi$ is isomorphic to $\pi(E,\beta,\xi)$, and $\xi|_{U_E^1}=\theta_E$. Conversely, every quasi-character $\xi:E^\times\to\C^\times$ extending $\theta_E$ defines a character of $I$ by the unit formulas above and its restriction to $E^\times$. The resulting compact inductions give precisely the supercuspidal representations containing $\theta$, with central character $\xi|_{F^\times}$.
\end{lemma}
\begin{proof}
Write $J=\boldsymbol J_\theta$. For any supercuspidal representation containing $\theta$, the action of $J$ on its $\theta$-isotypic space is an extended type from which the representation is compactly induced~\cite[Section~4.3, Classification Theorem~(2)]{Bus14}. For the fixed $\pi$ this action is $\Lambda$. In odd depth it is the character $\lambda$ of $I=J$. In even depth Lemma~\ref{lem:even-adapted-character-model} gives $\Lambda\simeq\Ind_I^J\lambda$. Thus transitivity of compact induction gives $\pi\simeq\cInd_I^G\lambda$ in both cases. Since $\lambda$ occurs in $\Lambda|_I$ and $U_E^1\subset H^1$ acts on $\Lambda$ by $\theta_E$, the character $\xi=\lambda|_{E^\times}$ extends $\theta_E$.

Conversely, let $\xi$ extend $\theta_E$. Write $I=E^\times K$, with $K=U_{\mathfrak a}^{h+1}$ if $m=2h+1$ and $K=K_h$ if $m=2h$. Let $\phi$ denote the indicated unit character of $K$. The group $E^\times$ normalizes $K$ and preserves $\phi$ by invariance of matrix trace under conjugation. In odd depth $E^\times\cap K=U_E^{h+1}$ and the two characters agree there by the simple-character formula. In even depth the diagonal line lies in the plane defining $K_h$, so $E^\times\cap K=U_E^h$. For $x\in\mf p_E^h$ the element $\beta x^2$ is integral in $E$ and its matrix trace lies in $\mf p_F$, since the three diagonal residues are equal and $k$ has characteristic three. Hence~\eqref{eq:general-even-character-model} agrees with $\theta_E$ on $U_E^h$ by adaptedness. The rule
\[
 \lambda(tu)=\xi(t)\phi(u)\qquad(t\in E^\times,\ u\in K)
\]
therefore defines a character of $I$. Its restriction to $H^1=U_E^1U_{\mathfrak a}^{j_0}$ is $\theta$, since the quadratic term in even depth vanishes under $\psi_F$ on $U_{\mathfrak a}^{h+1}$.

We verify intertwining for any two such characters $\lambda,\lambda'$ of $I$. An element $g$ intertwining them also intertwines $\theta$, hence belongs to $J$ by Proposition~\ref{prop:simple-character-extensions} with $B=E$. In odd depth this gives $g\in I$. In even depth write $g=tu$ with $t\in E^\times$ and $u\in J_\theta^1$. Both characters agree on $U_E^1K_h$, which is normalized by $J$. Its character is preserved by $t$, so it must also be preserved by $u$. Thus the class of $u$ in $J_\theta^1/H^1$ is orthogonal for the commutator pairing to $U_E^1K_h/H^1$. This line is Lagrangian by Lemma~\ref{lem:even-adapted-character-model}, whence $u\in U_E^1K_h$ and $g\in I$. In either parity $\lambda=\lambda'$.

In particular $I_G(\lambda)=I$. The subgroup $I$ is open and compact modulo $F^\times$, and $\lambda$ is smooth. The compact-induction criterion~\cite[Section~1.1]{Bus14} gives an irreducible supercuspidal representation. The inducing function supported on $I$ with value one at the identity transforms under $H^1$ by $\theta$. If two such inductions are isomorphic, the image of this function under an isomorphism is nonzero at some $g\in G$. Its two transformation laws give intertwining of the inducing characters, so the preceding argument gives equality of their restrictions to $E^\times$. Finally, the scalar action in the induction is $\xi|_{F^\times}$. This proves the parametrization of~\cite[Section~2.4, Proposition]{BH19Char}.
\end{proof}

\subsection{Character-twisted epsilon factors}
For these adapted cubic data, let $\nu:F^\times\to\C^\times$ be a quasi-character. If $\nu$ is wild, put $d=\Sw_F(\nu)=a_F(\nu)-1$. Since $c(\psi_F)=1$, Lemma~\ref{lem:stationary} applied to $\nu$ supplies $c\in F^\times$ with $v_F(c)=-d$ such that
\begin{equation}\label{eq:general-twist-linearizer}
 \nu(1+x)=\psi_F(cx)
 \qquad\bigl(x\in\mathfrak p_F^{\lceil(d+1)/2\rceil}\bigr).
\end{equation}
For tame $\nu$, put $d=0$ and $c=0$. Put $\beta_\nu=\beta+cI_3\in E^\times$ and $P_c=\det(\beta_\nu)\in F^\times$; neither vanishes because $m\ne3d$. If $m$ is even, let $c_\beta=\overline{\beta\varpi_E^m}\in k^\times$, where $\varpi_E$ is the uniformizer fixed above. Recall  the residue-field additive
character  $\Psi:k\to\C^\times$ with $\Psi(\bar x)=\psi_F(x)$ for
$x\in\mathcal O_F$.

\begin{theorem}[Character-twisted automorphic local factors]\label{thm:general-automorphic-factors}
If $3d<m$, then
\begin{equation}\label{eq:general-automorphic-core}
\begin{split}
 \varepsilon(s,\pi\otimes(\nu\circ\det),\psi_F)
 ={}&\xi(\beta+c)^{-1}\nu(P_c)^{-1}
       \psi_F(\tr(\beta+cI_3))\,g_\beta\,
       q^{m(1/2-s)},\\
 g_\beta={}&
 \begin{cases}
  1,&m\text{ odd},\\
  q^{-1/2}\displaystyle\sum_{z\in k}\Psi(c_\beta z^2),&m\text{ even},
 \end{cases}
\end{split}
\end{equation}
If $3d>m$, then
\begin{equation}\label{eq:general-automorphic-scalar}
 \varepsilon(s,\pi\otimes(\nu\circ\det),\psi_F)
 =\xi(\beta+c)^{-1}\psi_F(\tr\beta)
       \nu(P_c/c^3)^{-1}\varepsilon(s,\nu,\psi_F)^3.
\end{equation}
In particular, $\Sw_F(\pi\otimes(\nu\circ\det))=\max(m,3d)$.
\end{theorem}
\begin{proof}
Put $S=\max(m,3d)$ and $N=\lfloor S/2\rfloor+1$. Since the two terms in $\beta_\nu$ have different valuations in $E$, multiplication by $\beta_\nu$ carries $\mathfrak p_{\mathfrak a}^j$ onto $\mathfrak p_{\mathfrak a}^{j-S}$, and $|P_c|_F=q^S$.

Using the compact-induction model of Lemma~\ref{lem:adapted-character-parametrization}, take the matrix coefficient $f$ which is $\lambda$ on $I$ and zero elsewhere. Define a Schwartz function on $M_3(F)$ by
\[
 \Phi(1+X)=\psi_F(-\tr(\beta_\nu X))\quad(X\in\mathfrak p_{\mathfrak a}^N),
 \qquad \Phi=0\text{ off }U_{\mathfrak a}^N.
\]
The trace-pairing annihilator of $\mathfrak p_{\mathfrak a}^N$ is $\mathfrak p_{\mathfrak a}^{1-N}$. Consequently
\begin{equation*}
 \widehat\Phi(Y)=\vol(\mathfrak p_{\mathfrak a}^N)\psi_F(\tr Y)
      \one_{\beta_\nu+\mathfrak p_{\mathfrak a}^{1-N}}(Y),\qquad
 \beta_\nu+\mathfrak p_{\mathfrak a}^{1-N}=\beta_\nu U_{\mathfrak a}^{S+1-N}.
\end{equation*}
On $U_{\mathfrak a}^N$ the type character is linear. Also
\[
 \nu(\det(1+X))=\psi_F(c\tr X)\qquad(X\in\mathfrak p_{\mathfrak a}^N).
\]
Indeed $\tr X\in\mathfrak p_F^{\lceil N/3\rceil}$, whereas the second and third determinant coefficients have valuations at least $\lceil2N/3\rceil$ and $N$, respectively. The first depth is at least $\lceil(d+1)/2\rceil$, and the other two are greater than $d$. Thus $Z(s,\Phi,f,\nu)=\vol_G(U_{\mathfrak a}^N)$.

The constant character factor in $Z(1-s,\widehat\Phi,\check f,\nu^{-1})$ is
\begin{equation}\label{eq:general-GJ-central-value}
 C_{\nu}=\xi(\beta_\nu)^{-1}\nu(P_c)^{-1}\psi_F(\tr\beta_\nu).
\end{equation}
The self-dual additive measure gives
\[
 \vol(\mathfrak p_{\mathfrak a}^j)=q^{3/2-3j}\qquad(j\in\Z).
\]
For $j=1$ this is the entry-by-entry trace-dual calculation for the Iwahori radical; multiplication by an $E$-uniformizer has additive modulus $q^{-3}$ and proves the general formula.

If $S$ is odd, then $S+1-N=N$. On the Fourier support the character phases cancel as in $Z(s,\Phi,f,\nu)$. The functional equation therefore gives
\begin{equation}\label{eq:general-odd-stationary-factor}
 \varepsilon(s,\pi\otimes(\nu\circ\det),\psi_F)
   =C_{\nu}\,\vol(\mathfrak p_{\mathfrak a}^N)q^{S(2-s)}
   =C_{\nu}q^{S(1/2-s)}.
\end{equation}

Suppose next that $S=m=2h>3d$. The intersection of the Fourier support with $I$ is $\beta_\nu K_h$. Its quotient by $\beta_\nu U_{\mathfrak a}^{h+1}$ is the plane defining $K_h$. The quasi-character $\nu\circ\det$ satisfies $\nu(\det(1+X))=\psi_F(c\tr X)$ for $X\in\mathfrak p_{\mathfrak a}^h$: here $\lceil h/3\rceil\geq\lceil(d+1)/2\rceil$ and $\lceil2h/3\rceil>d$. After cancellation of the linear terms, the summand is
\[
 \psi_F\bigl(\tr(\beta X^2)/2\bigr).
\]
As $3\nmid h$, cyclic permutation of the graded diagonal coordinates gives
\[
 \overline{\tr(\beta X^2)}
  =c_\beta(x_1x_2+x_2x_3+x_3x_1).
\]
Each coset has multiplicative volume $\vol_G(U_{\mathfrak a}^{h+1})$. The remaining measure factor is
\[
 \vol(\mathfrak p_{\mathfrak a}^{h+1})q^{m(2-s)}
   =q^{m(1/2-s)}q^{-3/2}.
\]
Since $x_3=-x_1-x_2$, characteristic three gives
\[
 \frac{c_\beta}{2}(x_1x_2+x_2x_3+x_3x_1)
   =c_\beta(x_1-x_2)^2.
\]
Each value of $x_1-x_2$ has $q$ preimages on the plane. Hence its normalized sum is exactly $g_\beta$, proving~\eqref{eq:general-automorphic-core}. Replacing $\varpi_E$ by another $E$-uniformizer multiplies $c_\beta$ by an $m$th power in $k^\times$, a square because $m$ is even; the Gaussian is therefore independent of that choice.

It remains to treat $S=3d>m$. If $d$ is odd, Lemma~\ref{lem:stationary}, applied at $c$, gives
\[
 \varepsilon(s,\nu,\psi_F)
   =\nu(c)^{-1}\psi_F(c)q^{d(1/2-s)}.
\]
Together with~\eqref{eq:general-odd-stationary-factor}, this gives~\eqref{eq:general-automorphic-scalar}.

If $d=2a$ is even, put $h=3a$. Then $h\geq\lfloor m/2\rfloor+1$, so $\lambda$ is linear on the entire Fourier unit subgroup $U_{\mathfrak a}^h$. The type's linear phase cancels the $\beta$-part of the Fourier phase, leaving
\[
 \nu(\det(1+X))^{-1}\psi_F(c\tr X),
 \qquad X\in\mathfrak p_{\mathfrak a}^h.
\]
For $Z\in\mathfrak p_{\mathfrak a}^{h+1}$, one has $\nu(\det(1+Z))=\psi_F(c\tr Z)$, since $N=h+1$. Right multiplication by $1+Z$ therefore multiplies this phase by $\psi_F(c\tr(XZ))=1$, because $cXZ\in\mathfrak p_{\mathfrak a}$ and $\tr(\mathfrak p_{\mathfrak a})\subset\mathfrak p_F$. Thus the phase descends to $U_{\mathfrak a}^h/U_{\mathfrak a}^{h+1}$. As $\mathfrak p_{\mathfrak a}^h=\varpi^a\mathfrak a$, choose diagonal representatives
\[
 X=\varpi^a\operatorname{diag}(\widetilde x_1,\widetilde x_2,\widetilde x_3),
 \qquad x_i\in k,\quad \widetilde x_i\in\mathcal O_F,
\]
where $\widetilde x_i$ lifts $x_i$. Then $\det(1+X)=\prod_{i=1}^3(1+\varpi^a\widetilde x_i)$, so the remaining normalized sum is
\[
 \left(q^{-1/2}\sum_{x\in k}
      \nu(1+\varpi^a\widetilde x)^{-1}
      \psi_F(c\varpi^a\widetilde x)\right)^3.
\]
The summand is independent of the chosen lift by~\eqref{eq:general-twist-linearizer}. Apply Lemma~\ref{lem:stationary} with $\xi=\nu$, conductor exponent $d+1=2a+1$, coefficient $c$, and representatives $y=1+\varpi^a\widetilde x$ of $U_F^a/U_F^{a+1}$. It expresses $\varepsilon(s,\nu,\psi_F)$ as $\nu(c)^{-1}\psi_F(c)q^{d(1/2-s)}$ times the expression in parentheses. Restoring the constant~\eqref{eq:general-GJ-central-value} proves~\eqref{eq:general-automorphic-scalar} also in this parity. The identity
\[
 \psi_F(\tr(\beta+cI_3))=\psi_F(\tr\beta)\psi_F(c)^3
\]
accounts for the scalar additive phase.

The powers of $q$ in the formulas give the asserted Swan conductors.
\end{proof}

\subsection{Local constants under norm pullback}
\begin{lemma}[Norm pullback of local constants]\label{lem:norm-pullback-local-constants}
Let $E/F$ be finite, let $T/F$ be finite separable of degree $a$, and suppose $K=E\otimes_FT$ is a field. For quasi-characters $\xi$ of $E^\times$ and $\nu$ of $F^\times$, put
\[
 \xi_T=\xi\circ \Nm_{K/E},\qquad
 \nu_T=\nu\circ \Nm_{T/F},\qquad
 \psi_T=\psi_F\circ\Tr_{T/F}.
\]
Let $\pi$ and $\pi_T$ be representations of $\GL_n(F)$ and $\GL_n(T)$ for some $n\ge1$, and let $g_F,g_T\in\C^\times$. Suppose that, for some $X\in E^\times$,
\begin{equation}\label{eq:conceptual-matrix-factor}
 \begin{aligned}
 \Delta_F(\pi\nu)
 &=\xi(X)^{-1}\nu(\Nm_{E/F}X)^{-1}\psi_F(\Tr_{E/F}X)g_F,\\
 \Delta_T(\pi_T\nu_T)
 &=\xi_T(X)^{-1}\nu_T(\Nm_{K/T}X)^{-1}\psi_T(\Tr_{K/T}X)g_T.
 \end{aligned}
\end{equation}
Then
\begin{equation}\label{eq:boundary-18-5}
 \Delta_T(\pi_T\nu_T)
 =\Delta_F(\pi\nu)^a\,g_T/g_F^a.
\end{equation}
\end{lemma}
\begin{proof}
Extension of scalars gives $\Nm_{K/T}X=\Nm_{E/F}X$ and $\Tr_{K/T}X=\Tr_{E/F}X$, also when $E/F$ is inseparable, while $\Nm_{K/E}X=X^a$. Thus
\[
 \xi_T(X)=\xi(X)^a,\qquad
 \nu_T(\Nm_{K/T}X)=\nu(\Nm_{E/F}X)^a,
 \qquad \psi_T(b)=\psi_F(b)^a\quad(b\in F).
\]
Substitution into~\eqref{eq:conceptual-matrix-factor} gives~\eqref{eq:boundary-18-5}.
\end{proof}

\section{The unramified-cubic correspondence}\label{sec:unramified-cubic}
The assertions and calculations in this section hold in every residue characteristic. Let $L/F$ be the unramified cubic extension and let $\phi\in\Gal(L/F)$ be a generator. Put $\psi_L=\psi_F\circ\Tr_{L/F}$. For a quasi-character $\xi:L^\times\to\C^\times$, define $\xi^\phi(x)=\xi(\phi^{-1}x)$ for $x\in L^\times$. The quasi-character $\xi$ is regular if $\xi,\xi^\phi,\xi^{\phi^2}$ are distinct. Fix a regular $\xi$.

Let $\pi_\xi$ be the compact-induction representation attached to $(L/F,\xi)$ by the admissible-pair parametrization of~\cite[Section~2.3, Proposition and Theorem]{BH05I}, and put
\[
 \sigma_\xi=\Ind_{W_L}^{W_F}\xi.
\]
\begin{theorem}[Unramified-cubic correspondence]\label{thm:unramified-cubic-pairing}
The assignments $\xi\mapsto\pi_\xi$ and $\xi\mapsto\sigma_\xi$ give bijections from the Galois orbits of regular quasi-characters of $L^\times$ to, respectively, the supercuspidal representations of $\GL_3(F)$ with three unramified self-twists and the irreducible cubic Weil representations with three unramified self-twists. They satisfy
\[
\omega_{\pi_\xi}=\det\sigma_\xi=\xi|_{F^\times},
\qquad
\Sw_F(\pi_\xi)=\Sw_F(\sigma_\xi)=3(a_L(\xi)-1).
\]
For every quasi-character $\nu$ of $F^\times$,
\begin{equation}\label{eq:unram-all-twists}
\varepsilon(s,\pi_\xi\otimes(\nu\circ\det),\psi_F)=\varepsilon\bigl(s,\xi(\nu\circ\Nm_{L/F}),\psi_L\bigr)=\varepsilon(s,\sigma_\xi\otimes\nu,\psi_F).
\end{equation}
All the corresponding standard $L$-factors are one.
\end{theorem}

\begin{proof}
Consider first the map from regular orbits to Weil representations. Proposition~\ref{prop:imprimitive-list} gives irreducibility and injectivity on orbits. All three characters of $W_F/W_L$ are unramified self-twists of $\sigma_\xi$ by the projection formula, and every unramified self-twist has cube one by determinants.

Conversely, let $(\sigma,V)$ be an irreducible cubic Weil representation with three unramified self-twists and choose a nontrivial one $\eta$. It has order three and kernel $W_L$. Choose an intertwiner $A$ satisfying
\[
 A\sigma(g)=\eta(g)\sigma(g)A\qquad(g\in W_F).
\]
By Schur's lemma we may rescale $A$ to have $A^3=1$. For a Frobenius lift $\Phi$, put $\zeta=\eta(\Phi)$ and $V_j=\ker(A-\zeta^j)$, $j\in\Z/3\Z$. Then
\[
 V=V_0\oplus V_1\oplus V_2,\qquad
 \sigma(\Phi)V_j=V_{j+1},\qquad \dim V_j=1.
\]
The lines are $W_L$-stable, so $\sigma$ is induced from the character on $V_0$. This character is regular by Proposition~\ref{prop:imprimitive-list}. This proves the Weil bijection.

The pair $(L/F,\xi)$ is admissible. Indeed, a norm pullback is
Galois invariant, and the condition on principal units is automatic
since $L/F$ is unramified. For an essentially tame pair $(E/F,\theta)$,
twisting either of the two local parametrizations amounts to replacing
$\theta$ by $\theta(\nu\circ\Nm_{E/F})$, by the projection formula
and~\cite[Proposition~2.4(3)]{BH05I}. By injectivity on isomorphism
classes of pairs, the groups of unramified self-twists are therefore
the same. Now a supercuspidal representation with three unramified
self-twists is essentially tame, since $p\nmid3/t(\pi)$.
Applying the local parametrizations of~\cite[Theorem~2.3 and
Appendix~A.3]{BH05I} and the Weil bijection just proved gives the
asserted automorphic bijection in every residue characteristic.

By~\cite[Proposition~2.4(2)]{BH05I} and
Proposition~\ref{prop:induction-duality}, the central character and
determinant are both $\xi|_{F^\times}$, since $\delta_{L/F}=1$.
Write $\Ind_{W_L}^{W_F}1=1\oplus\eta\oplus\eta^{-1}$ with $\eta$
a nontrivial character of $\Gal(L/F)$. Since $\eta(-1)=1$,
duality~\eqref{eq:epsilon-duality} and multiplicativity give
$\lambda_{L/F}(\psi_F)=1$. For every $\nu$, the character
$\xi(\nu\circ\Nm_{L/F})$ remains regular. The projection formula and
epsilon induction give the second equality in~\eqref{eq:unram-all-twists}.
The first is the local calculation of
Proposition~\ref{prop:unramified-direct-epsilon} below. As $L/F$ is
unramified, conductor induction gives $a_F(\sigma_\xi)=3a_L(\xi)$.
Taking $\nu=1$ and comparing exponents of $q^{-s}$ gives the same
conductor exponent on the automorphic side, hence both asserted
Swan conductors.

A regular character of $L^\times$ is ramified, since an unramified character is Galois invariant. Thus the twisted line has standard $L$-factor one. The twisted Weil representation has no inertia invariants and the twisted automorphic representation is supercuspidal of rank three, so their standard $L$-factors are also one~\cite{GJ72}.
\end{proof}

\subsection{A local calculation for the unramified cubic types}
\label{subsec:unramified-local-calculation}
The calculation in this subsection is valid in every residue characteristic.
We use only the construction and character formulas for representations of
finite matrix groups over quotient rings, followed by the local
Godement--Jacquet functional equation.

Choose a uniformizer $\varpi$ of $F$, put $q=q_F$, and first take
$c(\psi_F)=0$.  Set
\[
 A=\operatorname{End}_{\mc O_F}(\mc O_L),\qquad
 K=A^\times,\qquad K^i=1+\varpi^i A\quad(i\geq1).
\]
We identify $K$ with $\GL_3(\mc O_F)$ by an integral basis of $L/F$.
For $M\geq1$ write
\[
 G_M=\GL_3(\mc O_F/\mf p_F^M),\qquad
 T_M=(\mc O_L/\mf p_L^M)^\times,
 \qquad \psi_M(x)=\psi_F(\varpi^{-M}x).
\]
The trace of an $F$-linear endomorphism is denoted by
$\operatorname{tr}$; on multiplication by $t\in L$ it is
$\Tr_{L/F}(t)$.

Let $\theta$ be a regular quasi-character of $L^\times$ of conductor
$r\geq1$, minimal under multiplication by characters
$\chi\circ\Nm_{L/F}$ with $\chi$ a quasi-character of $F^\times$.
If $r>1$, minimality means that the character of
$U_L^{r-1}/U_L^r$ is given by a residue coefficient in
$k_L\setminus k_F$ under the trace pairing.  Let $\rho_\theta$ be
the corresponding representation of $G_r$.  Its normalization is specified
by
\begin{equation}\label{eq:unramified-finite-type-values}
 \dim\rho_\theta=(q-1)(q^2-1)q^{3(r-1)},\qquad
 \operatorname{tr}\rho_\theta(t)
 =\sum_{i=0}^2\theta(t^{\phi^i})
 \quad(\ol t\in k_L\setminus k_F).
\end{equation}
At $r=1$ this is the finite cuspidal representation.  For $r>1$
these are the finite types of
\cite[Lemmas~5.5--5.6 and Theorems~5.9--5.10]{AOPS10}; the sign
$(-1)^{r(3-1)}$ in that reference is one.  Their constructions take place
inside finite groups over $\mc O_F/\mf p_F^r$ and apply also when
the residue characteristic divides three.

These normalizations agree with the local admissible-pair construction
used in defining $\pi_\theta$.  To check the only possible ambiguity,
remove the tame factor of $\theta$ from the extension of the
Heisenberg representation when $r>1$.  If $r$ is odd, the resulting extension has
dimension $q^3$.  On the cyclic group
$\Gamma=k_L^\times/k_F^\times$, its character is $q^3$ at the
identity and one elsewhere, by
\cite[Lemma~5.6]{AOPS10}.  It is therefore
$1+(q-1)\operatorname{Reg}_\Gamma$.  The order
$q^2+q+1$ of $\Gamma$ is odd, so its regular representation has
determinant one.  The extension thus has determinant of $p$-power
order, and is the unique extension specified in
\cite[Section~2.3, Lemmas~1--2]{BH05I}.  The scalar uniformizer acts
trivially on this wild factor.  If $r$ is even, the extension is
one-dimensional and the same conclusion follows directly from its
definition.  Restoring the tame factor identifies the two constructions.

Extend $\rho_\theta$ to $F^\times K$ by making $\varpi I_3$ act
as $\theta(\varpi)$, and compactly induce to $\GL_3(F)$.  The
result is $\pi_\theta$.  Its central character is
$\theta|_{F^\times}$.  The irreducibility and supercuspidality of
this compact induction follow from the local intertwining argument of
\cite[Theorem~4.2]{Car84}.  No exhaustion result from Section~8 of
that reference is used here.

For later use, put $h=\lfloor r/2\rfloor$ and
$j=\lceil r/2\rceil$ when $r>1$.  The construction is
\[
 \rho_\theta=\Ind_{T_rK^h/K^r}^{G_r}\tau_\theta,
 \qquad \dim\tau_\theta=q^{3(j-h)}.
\]
The central character and \cite[Lemma~5.5]{AOPS10} give the
following particular character value.  Let
$C\subset A$ be the orthogonal complement of $\mc O_L$ for the
matrix trace pairing.  If $t\in T_M$ has scalar nonzero residue and
$Y\in\varpi^h C/\varpi^M C$, then
\begin{equation}\label{eq:unramified-scalar-type-values}
 \frac{\operatorname{tr}\tau_\theta\bigl((t(1+Y))^{-1}\bigr)}
 {\dim\tau_\theta}
 =\begin{cases}
 \theta(t)^{-1},&Y\in\varpi^j C/\varpi^M C,\\
 0,&Y\notin\varpi^j C/\varpi^M C.
 \end{cases}
\end{equation}
Here the type is inflated if $M>r$.  Indeed, a unit of $L$ with scalar
residue is a product of a central unit and a principal unit of $L$.
The representation on $K^hU_L^1$ is the Heisenberg representation of
\cite[Lemma~5.5]{AOPS10}.  Its character vanishes away from
$K^jU_L^1$ and equals its dimension times the prescribed character
there.  On $1+\varpi^j C$ that prescribed character is trivial,
because its coefficient lies in $L$ and $C$ is trace-orthogonal to $L$.
For even $r$, the same statement is just the defining one-dimensional
character of $T_rK^h/K^r$.

\begin{lemma}[The transverse determinant sum]
\label{lem:unramified-transverse-sum}
Let $\nu$ have conductor $M$, and let $b\geq1$ satisfy $M\geq2b$.
Then
\[
 \sum_{Y\in\varpi^b C/\varpi^M C}
       \nu(\det(1+Y))^{-1}=q^{3M}.
\]
\end{lemma}
\begin{proof}
The unramified Galois extension gives the integral decomposition
\[
 A=\mc O_L\oplus\mc O_L\phi\oplus\mc O_L\phi^2,
 \qquad C=\mc O_L\phi\oplus\mc O_L\phi^2.
\]
Here $x\phi^i$ denotes $v\mapsto x\phi^i(v)$.  To verify this
decomposition, reduce modulo $\varpi$: the skew group algebra of
$k_L/k_F$ acts faithfully on $k_L$ and both sides have dimension nine.
The assertion over $\mc O_F$ follows by lifting an invertible matrix.
After extending scalars so that $L$ splits, $x\phi$ and $y\phi^2$
have zero diagonal, which also proves the asserted trace orthogonality.

Put $B_i=\mf p_L^i/\mf p_L^M$ for $0\leq i\leq M$.  Write
$Y=x\phi+\phi^2(y)\phi^2$ with $x,y\in B_b$.  In the three
coordinates given by $1,\phi,\phi^2$ the matrix of $1+Y$ is
\[
 \begin{pmatrix}
  1&x&\phi^2(y)\\
  y&1&\phi(x)\\
  \phi^2(x)&\phi(y)&1
 \end{pmatrix}.
\]
Its determinant is
\[
 D(x,y)=1-\Tr_{L/F}(xy)+\Nm_{L/F}(x)+\Nm_{L/F}(y).
\]
For $1\leq a\leq d\leq a+1$ and $a+d\leq M$, put
\[
 S(a,d)=\sum_{x\in B_a}\sum_{y\in B_d}\nu(D(x,y))^{-1}.
\]
We claim that $S(a,d)=S(d,a+1)$ if $a+d<M$.

Indeed, fix $x\in B_a\setminus B_{a+1}$.  Since $a_F(\nu)=M$
and the trace pairing is perfect, there is a $z\in B_{M-1}$ with
$\nu(1-\Tr_{L/F}z)\ne1$.  Write $z=xu$ with $u\in B_{M-1-a}
\subset B_d$.  For $y\in B_d$ we have
$\Nm_{L/F}(y+u)=\Nm_{L/F}(y)$ modulo $\mf p_F^M$, since each
new term has valuation at least $M-1-a+2d\geq M$.  Thus
\[
 D(x,y+u)\equiv D(x,y)(1-\Tr_{L/F}z)\pmod{\mf p_F^M},
\]
as $D(x,y)\equiv1\pmod{\mf p_F}$.  Translation by $u$ makes
the sum in $y$ vanish.  Interchanging $x$ and $y$ gives the claim.

Starting with $S(b,b)$, we arrive at $a+d=M$ with $a\leq d\leq a+1$.
Then $3d\geq3a\geq M$, so $D(x,y)=1$ modulo $\mf p_F^M$ throughout
$B_a\times B_d$.  The required sum is therefore
$|B_a||B_d|=q^{3(M-a)+3(M-d)}=q^{3M}$.
\end{proof}

\begin{lemma}[The finite matrix Gauss sum]
\label{lem:unramified-matrix-Gauss}
Let $\theta$ be as above, let $\nu$ be any quasi-character of
$F^\times$, and put
\[
 M=\max(r,a_F(\nu)),\qquad
 \theta_\nu=\theta(\nu\circ\Nm_{L/F}),\qquad
 D=\dim\rho_\theta.
\]
Inflate $\rho_\theta$ to $G_M$.  Then
\begin{equation}\label{eq:unramified-matrix-Gauss}
 \frac1D\sum_{g\in G_M}
 \psi_M(\operatorname{tr}g)\nu(\det g)^{-1}
 \operatorname{tr}\rho_\theta(g^{-1})
 =q^{3M}\sum_{t\in T_M}
       \theta_\nu(t)^{-1}\psi_M(\Tr_{L/F}t).
\end{equation}
\end{lemma}
\begin{proof}
Suppose first that $M=r>1$.  Average the summand on each right coset
of $K^{r-1}/K^r$.  On this group the constituents of $\rho_\theta$
are the additive characters associated with one conjugacy orbit of
regular elliptic matrices in $M_3(k_F)$.  The character $\nu\circ\det$
adds a scalar matrix to that orbit.  The additive Fourier character
contributes the residue of $g$.  Orthogonality therefore kills every
coset for which $\ol g$ is not regular elliptic.  Addition of a scalar
preserves regular ellipticity, including in residue characteristic three.

Every matrix with regular elliptic residue is conjugate in $G_r$ to an
element of $T_r$; this follows by lifting its irreducible residue
polynomial and choosing an integral cyclic basis.  Its centralizer is
$T_r$, and its intersection with $T_r$ consists of the three Galois
conjugates.  The character formula
\eqref{eq:unramified-finite-type-values} thus changes the left side of
\eqref{eq:unramified-matrix-Gauss} into
\[
 \frac{|G_r:T_r|}{D}
 \sum_{\substack{t\in T_r\\\ol t\notin k_F}}
 \theta_\nu(t)^{-1}\psi_r(\Tr_{L/F}t).
\]
The index and dimension formulas give $|G_r:T_r|/D=q^{3r}$.
The omitted terms on the right side vanish after averaging over
$U_L^{r-1}/U_L^r$, since the leading coefficient of $\theta_\nu$
is a regular residue coefficient plus a scalar.  This proves the formula
when $M=r>1$.

When $M=r=1$, the formula is the cubic cuspidal case of
\cite[Theorem, p.~245, proved in Section~2.2]{Kondo63}.  It can also
be read directly from the finite character calculation as follows.
Absorb the tame twist into $\theta$, and put $D=(q-1)(q^2-1)$.
The character vanishes except on regular elliptic classes and on
scalar multiples of unipotent classes.  The regular elliptic classes
give $q^3$ times the sum over $k_L^\times\setminus k_F^\times$.
For the three unipotent classes with partitions
$(1,1,1)$, $(2,1)$ and $(3)$, the character values are
$D$, $1-q$ and $1$, while the class sizes are
\[
 1,\qquad(q+1)(q^3-1),\qquad q(q^2-1)(q^3-1).
\]
Their weighted sum is $q^3D$.  For each scalar $z$, all three classes
have trace $3z$ and character multiplier $\theta(z)^{-1}$ in the
contragredient.  They therefore supply exactly the missing
$q^3\sum_{z\in k_F^\times}\theta(z)^{-1}\psi_1(3z)$.

It remains to treat $M>r$, so $a_F(\nu)=M$.  Choose
$c\in k_F^\times$ such that
\[
 \nu(1+\varpi^{M-1}x)=\psi_F(\varpi^{-1}cx)
 \quad(x\in\mc O_F).
\]
Averaging over $K^{M-1}/K^M$, on which $\rho_\theta$ is trivial,
shows that only the matrices with residue $cI_3$ contribute to the
left side.  Averaging over $U_L^{M-1}/U_L^M$ shows that only
$t\in T_M$ with residue $c$ contribute to the right side.

For $r>1$, the character formula for induction changes the left side
into
\[
 \frac1{\dim\tau_\theta}
 \sum_{\substack{g\in T_MK^h/K^M\\\ol g=cI_3}}
 \psi_M(\operatorname{tr}g)\nu(\det g)^{-1}
 \operatorname{tr}\tau_\theta(g^{-1}).
\]
Every element in this sum has a unique expression $g=t(1+Y)$ with
$\ol t=c$ and $Y\in\varpi^h C/\varpi^M C$.
Indeed, the projection of $g$ onto $L$ along $C$ is the required $t$;
the complement $C$ is stable under multiplication on either side by
$L$.  Consequently
\[
 \operatorname{tr}(t(1+Y))=\Tr_{L/F}(t),\qquad
 \det(t(1+Y))=\Nm_{L/F}(t)\det(1+Y).
\]
Equation~\eqref{eq:unramified-scalar-type-values} reduces the displayed
sum to the torus sum multiplied by
\[
 \sum_{Y\in\varpi^j C/\varpi^M C}\nu(\det(1+Y))^{-1}.
\]
Since $M>r$, one has $M\geq2j$, and
Lemma~\ref{lem:unramified-transverse-sum} makes this factor $q^{3M}$.
For $r=1$, the inflated finite cuspidal character is scalar on every
matrix with residue $cI_3$.  The same decomposition applies with
$Y\in\varpi C/\varpi^M C$, and the same lemma applies because
$M\geq2$.  This proves all the cases.
\end{proof}

\begin{proposition}[Local factors of an unramified cubic type]
\label{prop:unramified-direct-epsilon}
For every regular $\xi:L^\times\to\C^\times$ and every
quasi-character $\nu:F^\times\to\C^\times$,
\[
 \varepsilon(s,\pi_\xi\nu,\psi_F)
 =\varepsilon\bigl(s,\xi(\nu\circ\Nm_{L/F}),\psi_L\bigr).
\]
\end{proposition}
\begin{proof}
First suppose that $\xi=\theta$ is minimal as above and
$c(\psi_F)=0$.  Set $M=\max(r,a_F(\nu))$ and
$\theta_\nu=\theta(\nu\circ\Nm_{L/F})$.
Then $a_L(\theta_\nu)=M$: at equal conductors its leading residue
coefficient is regular plus scalar, and at unequal conductors the
larger conductor survives.

Normalize multiplicative Haar measure by $\operatorname{vol}(K)=1$.
Use the normalized trace matrix coefficient $f$ of $\pi_\theta\nu$
supported on $F^\times K$; on $K$ it is
$D^{-1}\operatorname{tr}\rho_\theta(g)\nu(\det g)$.
Take $\Phi=1_{I_3+\varpi^M A}$.  The Godement--Jacquet integral
of $\Phi$ and $f$ is $\operatorname{vol}(K^M)=|G_M|^{-1}$.
Self-dual additive measure gives
\[
 \widehat\Phi(y)=q^{-9M}\psi_F(\operatorname{tr}y)
                    1_{\varpi^{-M}A}(y).
\]
In the dual integral only the scalar shell
$\varpi^{-M}K$ contributes.  For $M>1$, averaging over
$K^{M-1}/K^M$ kills every shell $\varpi^aK$ with $a>-M$:
the highest character of the type is either a nonzero regular elliptic
matrix or a nonzero scalar, whereas the Fourier character on such a
shell has zero highest coefficient.  For $M=1$, the same assertion
follows from the absence of invariant vectors in the nontrivial finite
cuspidal representation.  Shells with $a<-M$ are outside the support
of $\widehat\Phi$.

The central value on $\varpi I_3$ is
$\theta_\nu(\varpi)$.  Dividing the dual integral by the original
one, with the factor $|\det g|_F^{(1-s)+1}$ in rank three, therefore
gives
\[
 \varepsilon(s,\pi_\theta\nu,\psi_F)
 =\theta_\nu(\varpi)^M
 q^{-3M(s-1/2)}q^{-9M/2}
 \frac1D\sum_{g\in G_M}
 \psi_M(\operatorname{tr}g)\nu(\det g)^{-1}
 \operatorname{tr}\rho_\theta(g^{-1}).
\]
Both standard $L$-factors of this supercuspidal representation are one,
so the local functional-equation coefficient is its epsilon factor.
Lemma~\ref{lem:unramified-matrix-Gauss} turns the last expression into
\[
 \theta_\nu(\varpi)^M q^{-3M(s-1/2)}q^{-3M/2}
 \sum_{t\in T_M}\theta_\nu(t)^{-1}
                  \psi_F(\varpi^{-M}\Tr_{L/F}t).
\]
This is precisely the rank-one finite formula of
Lemma~\ref{lem:rank-one-finite-formula} over $L$, where
$q_L=q^3$, $c(\psi_L)=0$ and $a_L(\theta_\nu)=M$.

Every regular $\xi$ can be written
$\xi=\theta(\chi\circ\Nm_{L/F})$ with $\theta$ minimal.
Indeed, whenever its highest unit character is scalar under the trace
pairing, extend that character on the corresponding unit layer of $F$
to $F^\times$ and divide its norm pullback out of $\xi$.  The conductor
decreases, and regularity is preserved.  The process terminates with
the stated minimal character.  The local admissible-pair construction
commutes with these determinant twists by
\cite[Proposition~2.4(3)]{BH05I}, whose proof follows directly from
the construction of types, so
$\pi_\xi=\pi_\theta\chi$.  Applying the formula already proved to
$\chi\nu$ proves the assertion for $\xi$.

Finally, replace $\psi_F$ by $x\mapsto\psi_F(ax)$.
The local change-of-character formula multiplies the two sides by the
same factor
\[
 \xi(a)\nu(a^3)|a|_F^{3(s-1/2)},
\]
because $|a|_L=|a|_F^3$.  Hence the identity holds for every nontrivial
additive character in the normalization of the manuscript.
\end{proof}

\section{Stationary phase and direct cubic induction}\label{sec:separable-cubic-ranges}
We first calculate the local factors of a quadratically normalized character of a totally ramified cubic extension, then apply it to induction from the original parameter field. The equal-characteristic deformation in Section~\ref{sec:unified-source-deformation} uses that comparison.

\subsection{Quadratic Gauss sums}\label{subsec:cubic-quadratic-constants}
Let $E/F$ be separable and totally ramified cubic, put $w=d_{E/F}-2$, and use the fixed additive character $\psi_F$ and its trace pullback $\psi_E$. Choose a uniformizer $\varpi_E$ of $E$, and let $f_{\varpi_E}\in F[X]$ be its monic minimal polynomial. Define
\begin{equation}\label{eq:sep-residue-data}
 D_0=\overline{f_{\varpi_E}'(\varpi_E)/\varpi_E^{w+2}}\in k^\times,\qquad
 G_k(z)=q^{-1/2}\sum_{x\in k}\Psi(zx^2)\quad(z\in k^\times).
\end{equation}
\begin{lemma}[Quadratic constants for a totally ramified cubic extension]\label{lem:cubic-quadratic-constants}
For $z\in k^\times$, one has
\[
 G_k(z)=\chi_2(z)G_k(1),\qquad
 G_k(1)^2=\chi_2(-1),\qquad
 G_k(z/2)^3=G_k(z).
\]
Moreover,
\[
 \Tr_{E/F}(\mathfrak p_E^j)=\mathfrak p_F^{\lfloor(j+w+2)/3\rfloor}
\]
for every integer $j$, and
\[
 \psi_E([z]\varpi_E^{-w})=\Psi(D_0z)\qquad(z\in k).
\]
For $y\in E^\times$, put $S=-v_E(y)$ and $a_* =\overline{y\varpi_E^S}$, and let $g_E=1$ if $S-w$ is odd and $g_E=G_k(D_0a_*/2)$ otherwise. Then
\begin{equation}\label{eq:sep-low-gauss-match}
 \lambda_{E/F}(\psi_F)\delta_{E/F}(\Nm_{E/F}(y))^{-1}g_E
 =\begin{cases}1,&S\text{ odd},\\G_k(a_*),&S\text{ even}.\end{cases}
\end{equation}
\end{lemma}
\begin{proof}
Put $S_z=\sum_{x\in k}\Psi(zx^2)$ for $z\ne0$. Counting the square roots of each nonzero element and using $\sum_{t\in k}\Psi(zt)=0$ gives $S_z=\sum_{t\in k^\times}\chi_2(t)\Psi(zt)=\chi_2(z)S_1$. To determine the phase, use the invertible change of variables $(u,v)=(x-y,x+y)$ in $S_z\ol{S_z}$. The result is $\sum_{u,v\in k}\Psi(zuv)=q$ by orthogonality. Thus $G_k(z)$ has absolute value one, and $\ol{G_k(z)}=G_k(-z)=\chi_2(-1)G_k(z)$ gives $G_k(z)^2=\chi_2(-1)$. Since $2=-1$ in $k$, it follows that $G_k(z/2)^3=\chi_2(-1)G_k(-z)=G_k(z)$.

Write $f=f_{\varpi_E}$, $D=w+2$ and $b=\varpi_E^2/f'(\varpi_E)$. We have $v_E(b)=2-D$ and $\Tr_{E/F}(b)=1$, the latter by comparing the coefficients of $X^2$ in the Lagrange interpolation formula for $X^2$ at the three roots of $f$. For $a=\lfloor(j+D)/3\rfloor$ the inclusion $\mf p_E^{j-3a}\subseteq\mathfrak D_{E/F}^{-1}$ gives $\Tr_{E/F}(\mf p_E^j)\subseteq\mf p_F^a$. Conversely, if $c\in\mf p_F^a$, then $v_E(cb)\geq3a+2-D\geq j$ and $\Tr_{E/F}(cb)=c$. This proves the trace-ideal formula for every integer $j$.

Put $u=f'(\varpi_E)/\varpi_E^D$, so that $\ol u=D_0$ and $ub=\varpi_E^{-w}$. The difference $([z]u-[D_0z])b$ lies in $\mf p_E^{1-w}$, whose trace is $\mf p_F$. Taking traces and using $\Tr_{E/F}(b)=1$ gives $\psi_E([z]\varpi_E^{-w})=\Psi(D_0z)$.

Write $\varpi_0=\Nm_{E/F}(\varpi_E)$, a uniformizer of $F$. The discriminant identity $\operatorname{disc}(f)=-\Nm_{E/F}(f'(\varpi_E))$ gives
\[
 \operatorname{disc}(E/F)=-[D_0]\varpi_0^w\pmod{F^{\times2}},
\]
since $\overline{\Nm_{E/F}(u)}=D_0^3$, principal units are squares, and $\varpi_0^2$ is a square.

For even $w$ the discriminant character is unramified, possibly trivial, and has value $\chi_2(-D_0)$ on $\varpi_0$. For odd $w$ the associated quadratic extension is $F(\sqrt{-[D_0]\varpi_0})$. Norms of units in this ramified quadratic extension have square residue, and every unit of square residue is already a square in $F$. The norm of $\sqrt{-[D_0]\varpi_0}$ is $[D_0]\varpi_0$, giving $\delta_{E/F}(\varpi_0)=\chi_2(D_0)$. The conductor-zero and conductor-one evaluations~\cite[Lemma~2.9]{UedaFML}, with $c(\psi_F)=1$, and Lemma~\ref{lem:sep-induction-constant} now give
\[
\begin{array}{c|c|c|c}
 &\delta_{E/F}|_{\mathcal O_F^\times}&\delta_{E/F}(\varpi_0)&\lambda_{E/F}(\psi_F)\\ \hline
 w\text{ even}&1&\chi_2(-D_0)&\chi_2(-D_0)\\
 w\text{ odd}&\chi_2&\chi_2(D_0)&G_k(1)
\end{array}
\]

The unit $y\varpi_E^S$ has norm of residue $a_*^3$. Thus for any integer $S$, $\delta_{E/F}(\Nm_{E/F}(y))$ equals $\chi_2(-D_0)^S$ for even $w$ and $\chi_2(D_0)^S\chi_2(a_*)$ for odd $w$. If $S-w$ is odd, substitution with $g_E=1$ gives~\eqref{eq:sep-low-gauss-match}. Otherwise $g_E=\chi_2(-D_0a_*)G_k(1)$. For even $w$ the product reduces to $\chi_2(a_*)G_k(1)$, and for odd $w$ it reduces to $\chi_2(-1)G_k(1)^2=1$, as required.
\end{proof}

\subsection{Cubic stationary phase for character twists}\label{subsec:cubic-stationary}
\begin{lemma}[Cubic stationary summation]\label{lem:cubic-stationary-sum}
Let $E/F$, $w$, $\varpi_E$ and $D_0$ be as above. Let $m$ be a positive integer, and assume that $m\geq2w$ and $3\nmid m$. Let $\beta\in E$ satisfy $v_E(\beta)=-m$, and let $\chi:E^\times\to\C^\times$ be a quasi-character with Swan conductor $m-w$. Let $\nu$ be a quasi-character of $F^\times$ with Swan conductor $d$. For $d>0$, choose $c\in F$ with $v_F(c)=-d$ such that
\[
 \nu(1+y)=\psi_F\bigl(c(y-y^2/2)\bigr)
 \quad\bigl(y\in\mathfrak p_F^{\lfloor d/3\rfloor+1}\bigr);
\]
for tame $\nu$, put $c=0$. Set
\[
 S=\max(m,3d),\qquad x_\nu=\beta+c,\qquad
 j=\min\{S-w-d,\lfloor(S-w+1)/2\rfloor\}.
\]
Assume
\[
 \chi(1+x)=\psi_E\bigl(\beta(x-x^2/2)\bigr)
 \qquad(x\in\mathfrak p_E^j).
\]
There is $q_c\in E$, which may be taken to be zero when $j>d$, such that
\begin{equation}\label{eq:strict-norm-dual}
 v_E(q_c)\geq-w-d,\qquad
 \psi_E(q_cx)=\psi_F(c\Nm_{E/F}(x))\quad(x\in\mathfrak p_E^j).
\end{equation}
The character $\chi(\nu\circ \Nm_{E/F})$ has Swan conductor $S-w$, and
\begin{equation}\label{eq:cubic-stationary-sum}
\Delta_E\bigl(\chi(\nu\circ \Nm_{E/F})\bigr)=\chi(x_\nu)^{-1}\nu(\Nm_{E/F}(x_\nu))^{-1}\psi_E(x_\nu)g_E\psi_E\left(-\frac{q_c^2}{2x_\nu}\right),
\end{equation}
where $g_E$ is the Gaussian in~\eqref{eq:sep-low-gauss-match} for $y=x_\nu$.
\end{lemma}
\begin{proof}
The stationary-class and Lamprecht steps follow the method of~\cite[Lemmas~4.2--4.3 and Theorem~4.5]{UedaFML}; the norm-linearization step is the cubic analogue of~\cite[Corollary~6.3 and Lemma~6.7]{UedaFML}. Since $E/F$ need not be cyclic, we give the required norm calculation directly.

The quadratic logarithm is additive modulo $\mathfrak p_F^{d+1}$ on $\mathfrak p_F^{\lfloor d/3\rfloor+1}$, so additive duality supplies $c$ with the displayed quadratic linearization. On $\mathfrak p_F^{\lceil(d+1)/2\rceil}$ the quadratic term is killed, so $c$ is a linearizing coefficient as in~\eqref{eq:general-twist-linearizer}; since $d$ is the Swan conductor of $\nu$, this gives $v_F(c)=-d$. Put $n_*=S-w$ and $k_*=S-w-d$. Since $m\geq2w$ and $m\ne3d$, one has $n_*>d$ and $j\geq1$. The depth bounds are
\[
 3j>n_*,\qquad 2j>d,\qquad
 \left\lfloor\frac{j+w+2}{3}\right\rfloor\geq\lfloor d/2\rfloor+1.
\]
If $j=k_*$, then
\[
 3j-n_*=2j-d=2S-2w-3d=(m-2w)+|m-3d|\geq1.
\]
If $j=\lfloor(n_*+1)/2\rfloor$, the first two inequalities follow from $n_*>d$ and $n_*\geq1$. For the trace bound, the two choices give $j+w\geq2d$ and $j+w\geq(3d+1)/2$, respectively. Integer rounding proves the assertion for $d>0$; for $d=0$, use $j,w\geq1$.

For $x\in\mathfrak p_E^j$, regard $x$ as its multiplication operator on $E$ and put
\[
 A=\Tr_{E/F}x,\qquad
 B=s_2(x)=\frac{(\Tr_{E/F}x)^2-\Tr_{E/F}(x^2)}2,\qquad
 C=\Nm_{E/F}(x).
\] The trace bound and $2j>d$ put $A,B,C$ in $\mathfrak p_F^{\lfloor d/2\rfloor+1}$. The identity
\[
 (A+B+C)-(A+B+C)^2/2-\Tr_{E/F}(x-x^2/2)
 =C-A(B+C)-(B+C)^2/2
\]
therefore gives
\[
 \nu(\Nm_{E/F}(1+x))=\psi_E\bigl(c(x-x^2/2)\bigr)\psi_F(c\Nm_{E/F}(x)).
\]
For tame $\nu$ both sides are one.

If $j>d$, the norm phase is trivial, so take $q_c=0$. Otherwise $j=k_*$, $m<3w$, $d\leq w$, and
\[
 0\leq d-j\leq R:=\lfloor(3w-m)/3\rfloor<\lceil w/3\rceil.
\]
To see the middle bound, write $m=3a_0+\epsilon$, $\epsilon\in\{1,2\}$. In the ranges $d\leq a_0$ and $d\geq a_0+1$, respectively, $d-k_*=2d-m+w$ and $d-k_*=w-d$ are at most $w-a_0-1=R$. The last strict inequality uses $m\geq2w$ and $3\nmid m$.
For nonzero $x,y\in\mathfrak p_E^j$, the identity
\[
\Nm_{E/F}(x+y)-\Nm_{E/F}(x)-\Nm_{E/F}(y)=\Nm_{E/F}(x)\Tr_{E/F}(y/x)+\Nm_{E/F}(y)\Tr_{E/F}(x/y)
\]
puts each cross term in $\mathfrak p_F^{j+\lceil w/3\rceil}\subseteq\mathfrak p_F^{d+1}$. Thus the norm phase is additive and trivial on $\mathfrak p_E^{d+1}$. Additive duality gives~\eqref{eq:strict-norm-dual}, with $q_c$ determined modulo $\mathfrak p_E^{1-w-j}$.

Put $\theta_c=\chi(\nu\circ \Nm_{E/F})$. Since $2j>d$, the term $q_cx^2$ is killed by $\psi_E$, and $\theta_c$ is quadratically linearized at $x_\nu+q_c$ on $\mathfrak p_E^j$. Its coefficient has valuation $-S$, because $n_*>d$, so its Swan conductor is exactly $n_*$. The stationary depth $\lfloor(n_*+1)/2\rfloor$ is at least $j$. Lemma~\ref{lem:stationary} gives the Gaussian $g_E$: when $n_*$ is even its phase on $x=\varpi_E^{n_*/2}[z]$ is $\psi_E(x_\nu \varpi_E^{n_*}[z]^2/2)=\Psi(D_0a_*z^2/2)$, with $a_* =\overline{x_\nu \varpi_E^S}$; when $n_*$ is odd the stationary sum has one term.

The unit $1+q_c/x_\nu$ lies in $U_E^{k_*}\subseteq U_E^j$. Evaluating $\theta_c$ there changes its stationary scalar to
\[
 \theta_c(x_\nu)^{-1}\psi_E(x_\nu)
 \psi_E\left(-\frac{q_c^2}{2x_\nu}+\frac{q_c^3}{2x_\nu^2}\right).
\]
The cubic term has valuation at least $2S-3w-3d\geq1-w$, since $k_*\geq j$ and $2j>d$, and hence is killed. This proves~\eqref{eq:cubic-stationary-sum}. Changing $q_c$ by $\mathfrak p_E^{1-w-j}$ changes its quadratic correction only in $\mathfrak p_E^{1-w}$, using $j\leq k_*$ and $2j\leq n_*+1$.
\end{proof}

\subsection{Direct cubic induction in the deep range}

\begin{proposition}[Deep separable normal form]\label{prop:sep-normal-form}
Let $\pi$ be a supercuspidal representation of $\GL_3(F)$ of Swan conductor $m>0$, with $3\nmid m$. Choose a minimal simple stratum $[\mathfrak a,m,0,\alpha]$ contained in $\pi$ as in Proposition~\ref{prop:minimal-cubic-types}, let $\theta\in\mathcal C(\mathfrak a,\alpha,\psi_F)$ occur in $\pi$, and assume that $E_0=F[\alpha]$ is separable. Put $w=d_{E_0/F}-2$ and assume $m>3w$.

Then the same simple character has a parameter $\beta$ with separable totally ramified cubic field $E=F[\beta]$ such that
\begin{equation}\label{eq:sep-normal-form}
\begin{gathered}
v_E(\beta)=-m,\qquad d_{E/F}=w+2,\\
\theta(1+x)=\psi_E\bigl(\beta(x-x^2/2)\bigr)
\quad\bigl(x\in\mathfrak p_E^{\lfloor(m+1-w)/2\rfloor}\bigr).
\end{gathered}
\end{equation}
There is a quasi-character $\xi:E^\times\to\C^\times$ such that $(E,\beta,\xi)$ is adapted data and $\pi(E,\beta,\xi)\simeq\pi$.
Moreover
\[
 \xi|_{U_E^1}=\theta|_{U_E^1},\qquad
 a_E(\xi)=m+1-w,\qquad
 \xi|_{F^\times}=\omega_\pi.
\]
\end{proposition}
\begin{proof}
The local parameter adjustment in \cite[Section~10.6, Lemma~1]{BH19Car}, proved in its Section~7.1, supplies an element $\beta\in M_3(F)$ defining the same simple character. Its parameter field $E=F[\beta]$ is separable and totally ramified, $v_E(\beta)=-m$, and the quadratic normal form in~\eqref{eq:sep-normal-form} holds. The equality $d_{E/F}=w+2$ follows from \cite[Section~6.2, Proposition]{BH19Car}, since $m>2w$.

Put $j_0=\lfloor(m+1-w)/2\rfloor$. For even $m=2j$, one has $j_0\leq j$, so~\eqref{eq:sep-normal-form} applies to $x\in\mathfrak p_E^j$. The quadratic term has valuation $v_E(\beta x^2)\geq0\geq c(\psi_E)=1-w$ and is killed by $\psi_E$. Together with the deep matrix-character identity, this verifies the even adaptedness condition. For odd $m$ no additional condition is needed.

Lemma~\ref{lem:adapted-character-parametrization} now supplies $\xi$ with $\pi\simeq\pi(E,\beta,\xi)$ and the stated restrictions and central character. Its conductor follows from~\eqref{eq:sep-normal-form}.
\end{proof}

\begin{theorem}[Deep separable comparison]\label{thm:sep-deep}
Let $F$ be a nonarchimedean local field of residue characteristic three, with the fixed additive character $\psi_F$ of conductor $\mathfrak p_F$. Let $(E,\beta,\xi)$ be adapted minimal totally ramified cubic data over $F$, with $E/F$ separable. Put $m=-v_E(\beta)$, $w=d_{E/F}-2$, $\psi_E=\psi_F\circ\Tr_{E/F}$ and $\pi=\pi(E,\beta,\xi)$. Assume $3\nmid m$, $m>3w$, and
\begin{equation}\label{eq:sep-deep-quadratic}
 \xi(1+x)=\psi_E\bigl(\beta(x-x^2/2)\bigr)
 \quad\bigl(x\in\mathfrak p_E^{\lfloor(m+1-w)/2\rfloor}\bigr).
\end{equation}
 The Weil representation $\sigma=\delta_{E/F}\otimes\Ind_{W_E}^{W_F}\xi$ is irreducible, with determinant $\omega_\pi$ and Swan conductor $m$, and, for every quasi-character $\nu:F^\times\to\C^\times$ and every $s\in\C$, satisfies
\[
 \varepsilon(s,\sigma\otimes\nu,\psi_F)
 =\varepsilon(s,\pi\otimes(\nu\circ\det),\psi_F).
\]
\end{theorem}
\begin{proof}
Choose an $E$-uniformizer $\varpi_E$, and use the quadratic constants of Lemma~\ref{lem:cubic-quadratic-constants} and the stationary notation of Lemma~\ref{lem:cubic-stationary-sum}.
The additive conductor exponent of $\psi_E$ is $1-w$. Thus~\eqref{eq:sep-deep-quadratic} gives $a_E(\xi)=m+1-w$, and epsilon induction gives $a_F(\Ind\xi)=m+3$. The induction determinant is $\delta_{E/F}\,\xi|_{F^\times}$. Since $\delta_{E/F}^2=1$, twisting the cubic representation by $\delta_{E/F}$ gives
\[
 \det(\delta_{E/F}\otimes\Ind\xi)=\xi|_{F^\times}=\omega_\pi.
\]
Since $\Sw_E(\xi)=m-w>w/2$ and $3\nmid m$, Proposition~\ref{prop:imprimitive-list} proves irreducibility on wild inertia.

For a twisting character $\nu$, choose $c$ and use $d,S,x_\nu,j$ as in Lemma~\ref{lem:cubic-stationary-sum}; put $n_*=S-w$. If $3d<m$, then $n_*=m-w>2d$; if $3d>m$, then $d>w$ and $n_*=3d-w>2d$. Consequently
\[
 j=\lfloor(n_*+1)/2\rfloor\geq\lfloor(m+1-w)/2\rfloor,
 \qquad j>d.
\]
The quadratic identity~\eqref{eq:sep-deep-quadratic} therefore supplies the lemma's character hypothesis, and $q_c=0$. By~\eqref{eq:cubic-stationary-sum}, tame twisting and epsilon induction,
\[
\Delta_F(\sigma\nu)=\xi(x_\nu)^{-1}\nu(\Nm_{E/F}(x_\nu))^{-1}\psi_E(x_\nu)\lambda_{E/F}(\psi_F)\delta_{E/F}(\Nm_{E/F}(x_\nu))^{-1}g_E.
\]
Equation~\eqref{eq:sep-low-gauss-match} makes the last three factors $1$ for odd $S$ and $G_k(a_*)$ for even $S$, where $a_* =\overline{x_\nu \varpi_E^S}$. If $3d<m$, this is the Gaussian in~\eqref{eq:general-automorphic-core}. If $3d>m$, then $a_*=\overline{c\Nm_{E/F}(\varpi_E)^d}$, since $\Nm_{E/F}(\varpi_E)/\varpi_E^3\in U_E^1$, and $G_k(a_*/2)^3=G_k(a_*)$ identifies it with the cube of the rank-one Gaussian in~\eqref{eq:general-automorphic-scalar}. The common scalar is $\xi(x_\nu)^{-1}\nu(\Nm_{E/F}(x_\nu))^{-1}\psi_E(x_\nu)$; in particular $\psi_E(c)=\psi_F(3c)$ remains in mixed characteristic. Thus Theorem~\ref{thm:general-automorphic-factors} gives equality at $s=1/2$. Both twisted Swan conductors are $S$, so~\eqref{eq:epsilon-exponent} proves the asserted identity for every $s$.
\end{proof}

\addtocontents{toc}{\protect\newpage}
\part{The equal-characteristic case}

\section{The Fourier construction from adapted cubic data}\label{sec:critical-data}
Let $F=k((t))$, where $k$ is a finite field of characteristic three, and put
\[
\Psi(z)=\exp\left(\frac{2\pi i}{3}\Tr_{k/\F_3}(z)\right),\qquad z\in k,
\]
and
\[
\psi_F(x)=\Psi\bigl(\Res_t(x\,dt/t)\bigr),\qquad x\in F.
\]

\subsection{Artin--Schreier--Witt characters and unit evaluations}\label{subsec:Witt-unit-evaluations}
For a finite extension $E/F$ with residue field $k_E$ and an integer $n_{\mathrm W}\geq1$, let $W_{n_{\mathrm W}}(E)$ be the ring of length-$n_{\mathrm W}$ Witt vectors, let $\operatorname{Fr}$ and $\operatorname V$ denote Witt Frobenius and Verschiebung, and, for $n\in\Z$, put
\[
\operatorname{fil}_n W_{n_{\mathrm W}}(E)=
\{(a_0,\ldots,a_{n_{\mathrm W}-1}):3^{n_{\mathrm W}-1-i}v_E(a_i)\geq-n\text{ for }0\leq i<n_{\mathrm W}\}.
\]
For $\mathbf a\in W_{n_{\mathrm W}}(E)$, the Artin--Schreier--Witt exact sequence supplies $\mathbf y\in W_{n_{\mathrm W}}(E^{\mathrm{sep}})$ with $\operatorname{Fr}(\mathbf y)-\mathbf y=\mathbf a$, where $E^{\mathrm{sep}}$ is a separable closure. For $x\in E^\times$, let $g_x\in\Gal(E^{\mathrm{sep}}/E)$ lift its reciprocity image. Identify $W_{n_{\mathrm W}}(\F_3)$ with $\Z/3^{n_{\mathrm W}}\Z$ and define the Artin--Schreier--Witt character
\[
 \chi_{\mathbf a}(x)=
 \exp\!\left(-\frac{2\pi i}{3^{n_{\mathrm W}}}(g_x\mathbf y-\mathbf y)\right).
\]
Here an integer representative of $g_x\mathbf y-\mathbf y\in\Z/3^{n_{\mathrm W}}\Z$ is used in the exponential. The character is independent of the choices and depends only on $\mathbf a$ modulo $(\operatorname{Fr}-1)W_{n_{\mathrm W}}(E)$. When $n_{\mathrm W}=1$ and $\mathbf a=(f)$ with $f\in E$, write $\chi_f=\chi_{(f)}$. Equation~(8.11.3) of~\cite{AS10}, with reciprocity normalized by geometric Frobenius, gives
\[
 \chi_f(x)=\exp\left(\frac{2\pi i}{3}
 \Tr_{k_E/\F_3}\Res_E(f\,d\log x)\right),\qquad x\in E^\times.
\]
Addition of vectors below always means Witt addition. For $\mathbf a=(a_0,\ldots,a_{n_{\mathrm W}-1})$, define
\begin{equation}\label{eq:Witt-differential}
D_{n_{\mathrm W}}\mathbf a=\sum_{i=0}^{n_{\mathrm W}-1}a_i^{3^{n_{\mathrm W}-1-i}-1}\,da_i.
\end{equation}
The value of $D_{n_{\mathrm W}}\mathbf a$ depends on the chosen Witt representative.

\begin{lemma}[Standard Artin--Schreier--Witt representatives and unit evaluation]\label{lem:full-Witt-quadratic-depth}
For every $n_{\mathrm W}\ge1$, the formula for $D_{n_{\mathrm W}}$ is additive for Witt addition over characteristic-three rings, with absolute or relative differentials. Let $E=k_E((u))$. Every quasi-character $\chi:E^\times\to\C^\times$ can be written
\[
 \chi=\chi^{\mathrm t}\chi_{\mathbf a},
\]
where $\chi^{\mathrm t}$ is tame and $\mathbf a\in W_{n_{\mathrm W}}(E)$ for some $n_{\mathrm W}\geq1$. If $n=\Sw_E(\chi)>0$, one may choose $\mathbf a\in\operatorname{fil}_nW_{n_{\mathrm W}}(E)$ in the form
\[
 a_i=\sum_{\substack{j>0\\3\nmid j}}c_{ij}u^{-j},\qquad c_{ij}\in k_E,
\]
with only finitely many nonzero coefficients, such that $D_{n_{\mathrm W}}\mathbf a$ has pole order $n+1$. We call such $\mathbf a$ a \emph{standard polar Witt representative} of the wild part of $\chi$.

Let $n_{\mathrm W}\ge1$ and $N\ge0$ be integers. Suppose $\mathbf b\in\operatorname{fil}_N W_{n_{\mathrm W}}(E)$ and $\chi\chi_{\mathbf b}^{-1}$ is tame. If $x\in\mathfrak p_E$ satisfies $3v_E(x)>N$, then
\[
\chi(1+x)=\exp\left(\frac{2\pi i}{3}\Tr_{k_E/\F_3}
 \Res_E\bigl(-D_{n_{\mathrm W}}\mathbf b\,(x-x^2/2)\bigr)\right).
\]
\end{lemma}
\begin{proof}
For indeterminates $X_0,\ldots,X_{n_{\mathrm W}-1}$, the integral ghost polynomial is $\operatorname{gh}_{n_{\mathrm W}-1}(\mathbf X)=\sum_{i=0}^{n_{\mathrm W}-1}3^iX_i^{3^{n_{\mathrm W}-1-i}}$. Its differential is $3^{n_{\mathrm W}-1}\sum_iX_i^{3^{n_{\mathrm W}-1-i}-1}dX_i$. Differentiate the ghost-polynomial identity defining Witt addition over $\Z[\mathbf X,\mathbf Y]$, cancel $3^{n_{\mathrm W}-1}$ in its torsion-free module of differentials, and reduce modulo three. This proves the asserted additivity. The same polynomial identity holds for relative differentials over any characteristic-three coefficient ring.

The group $U_E^1$ is pro-$3$, so the restriction of a quasi-character to $U_E^1$ has finite $3$-power image. Extend $\chi|_{U_E^1}$ to a finite $3$-power character of $E^\times$ by making it trivial on $u^\Z k_E^\times$. Local reciprocity and the Artin--Schreier--Witt exact sequence represent this extension as $\chi_{\mathbf a}$ for some $\mathbf a$; hence $\chi^{\mathrm t}=\chi\chi_{\mathbf a}^{-1}$ is trivial on $U_E^1$ and is tame. Reducing Laurent monomials successively modulo $(\operatorname{Fr}-1)W_{n_{\mathrm W}}(E)$ removes negative exponents divisible by three. Constant Witt classes are unramified and are absorbed into $\chi^{\mathrm t}$, giving the displayed polar form. The filtration on $H^1(E,\Z/3^{n_{\mathrm W}}\Z)$ induced from $\operatorname{fil}_nW_{n_{\mathrm W}}(E)$ is the Swan filtration, and its degree-$n$ refined Swan map is induced by $-D_{n_{\mathrm W}}$~\cite[Equations~(2.5.3)--(2.5.5)]{AS10}. Hence a standard polar representative of a character of Swan conductor $n$ has $D_{n_{\mathrm W}}\mathbf a$ of pole order $n+1$.

For the unit formula, put $e_2(X)=1+X+X^2/2$. One has
\[
 d\log e_2(X)-dX=-\frac{X^2}{2e_2(X)}\,dX.
\]
In the ghost-residue formula~\cite[Equations~(8.11.3)--(8.11.4)]{AS10}, this error has zero residue against a representative in $\operatorname{fil}_N$ when $3v_E(X)>N$. Integration by parts, with
$d\operatorname{gh}_{n_{\mathrm W}-1}(\mathbf b)=3^{n_{\mathrm W}-1}D_{n_{\mathrm W}}\mathbf b$, therefore gives
\[
 \chi(e_2(X))=
 \exp\!\left(\frac{2\pi i}{3}\Tr_{k_E/\F_3}
                 \Res_E(-X D_{n_{\mathrm W}}\mathbf b)\right).
\]
For $X=x-x^2/2$, one has $v_E(X)=v_E(x)$ and
$e_2(X)/(1+x)\in U_E^{3v_E(x)}$. Since $\Sw_E(\chi)\le N<3v_E(x)$, the character is trivial on this quotient. Substitution proves the unit formula.
\end{proof}

\subsection{Dependence on the cubic embedding}
Let $E=k((u))$. For $i=0,1$, let $t_i\in E$ have valuation three, and let $E_i$ denote $E$ with the $F=k((t))$-structure defined by $t\mapsto t_i$. Let $m$ be a positive integer, and assume $3\nmid m$. Put $a=\lfloor m/2\rfloor+1$, and choose $b\in E$ of valuation $3-m$. For $i=0,1$ put $\beta_i=b/t_i$.

\begin{proposition}[Change of cubic embedding]\label{prop:near-embedding-full-type}
Suppose $t_1/t_0\in U_E^a$ and $(E_0,\beta_0,\xi_0)$ is adapted minimal type data as in Section~\ref{sec:general-automorphic-factors}. Define the quasi-character
\[
\xi_1=\xi_0\chi_{\beta_1-\beta_0}:E^\times\longrightarrow\C^\times.
\]
Then $(E_1,\beta_1,\xi_1)$ is adapted type data and
\[
\pi(E_1,\beta_1,\xi_1)\simeq\pi(E_0,\beta_0,\xi_0)
\]
as representations of the same group $\GL_3(F)$. Either embedding may be inseparable.
\end{proposition}
\begin{proof}
Put $h=\lceil m/2\rceil$. The elements $1,u,u^2$ form an $F$-basis for either embedding, since their valuations are distinct modulo three. Define an $F$-linear map $\Phi:E_0\to E_1$ by
\[
\Phi\left(\sum_{j=0}^2 f_j(t_0)u^j\right)=\sum_{j=0}^2f_j(t_1)u^j,
\qquad f_j\in k((t)).
\]
Laurent expansion gives $v_E(\Phi(x)-x)\geq v_E(x)+a$. Thus $\Phi$ preserves the entire lattice chain. In $A=\operatorname{End}_F(E_0)$, let $i_0(x):E_0\to E_0$ be multiplication by $x$ and let $i_1(x)=\Phi^{-1}M_x\Phi$, where $M_x:E_1\to E_1$ is multiplication by $x$. Both $\Phi-1$ and $\Phi^{-1}-1$ raise valuations by at least $a$. Hence $i_1(x)-i_0(x)$ raises valuations by at least $v_E(x)+a$. Since $v_E(\beta_1-\beta_0)\geq a-m$, we obtain for the common radical filtration
\begin{equation}\label{eq:near-embedding-matrix-bounds}
i_0(x)^{-1}i_1(x)\in1+\mathfrak p_{\mathfrak a}^a\quad(x\in E^\times),
\qquad i_1(\beta_1)-i_0(\beta_0)\in\mathfrak p_{\mathfrak a}^{a-m}=\mathfrak p_{\mathfrak a}^{1-h}.
\end{equation}

Define the $k$-linear connection $\nabla:E_0\to E_0$ by
\[
 \nabla\left(\sum_{j=0}^2 f_j(t_0)u^j\right)
 =\sum_{j=0}^2 f_j'(t_0)u^j,
 \qquad f_j\in k((t)),
\]
where the prime denotes differentiation with respect to $t$. For $x\in E^\times$ and $z\in E$, one has
\begin{equation}\label{eq:connection-residue-identity}
\Res_t\tr\bigl(i_0(z)i_0(x)^{-1}[\nabla,i_0(x)]\bigr)\,dt
=\Res_E(z\,dx/x).
\end{equation}
To compute the residue, let $P$ be a $k$-linear projection of $E$ onto $\mathcal O_E$ and write $T_P(f)y=P(fy)$ for $y\in\mathcal O_E$. The operator
\[
 T_P(fg)-T_P(f)T_P(g)=P M_f(1-P)M_g|_{\mathcal O_E}
\]
has finite rank, since the image of $g\mathcal O_E$ modulo $\mathcal O_E$ is finite dimensional. The same holds for $T_P(f)-T_{P'}(f)$ for any two such projections. Thus $[T_P(f),T_P(g)]$ has finite rank and its $k$-trace is independent of $P$, by cyclicity whenever one factor has finite rank.

For the projection onto nonnegative powers of $u$, the trace of the displayed operator is $\sum_{j>0}j f_jg_{-j}$, where the subscripts denote Laurent coefficients. Indeed, multiplication by $u^{-j}$ carries exactly the powers $1,u,\ldots,u^{j-1}$ across the cutoff, and only the term in $u^j$ can return them to the diagonal. Subtracting in the opposite order gives
\[
 \tr_k[T_P(f),T_P(g)]=\sum_{j\in\Z}j f_{-j}g_j=\Res_E(f\,dg).
\]
Now project onto nonnegative powers of $t$ in each of the coordinates $1,u,u^2$. This again projects onto $\mathcal O_E$. In these coordinates the same computation, summed over pairs of matrix entries, gives $\Res_t\tr(i_0(f)i_0(g)')\,dt$, since the multiplication matrices commute. As $i_0(g)'=[\nabla,i_0(g)]$, taking $f=z/x$ and $g=x$ proves~\eqref{eq:connection-residue-identity} without a separability assumption.

Write $t_1=t_0(1+\epsilon_t)$ and $\Delta_t=t_1-t_0$. Identify the underlying $k$-vector spaces of $E_0$ and $E_1$ with $E$. As filtered $k$-linear operators on $E$,
\[
\Phi=1+i_0(\Delta_t)\nabla+R,
\]
where $R$ raises valuation by at least $2a$. Consequently
\[
i_0(x)^{-1}i_1(x)-1=-i_0(\Delta_t/x)[\nabla,i_0(x)]
\pmod{\mathfrak p_{\mathfrak a}^{2a}}.
\]
Pairing with $\beta_0$ and applying~\eqref{eq:connection-residue-identity} gives the value
$\Psi(-\Res_E(\beta_0\epsilon_t\,dx/x))$ of the original inducing character on this quotient. The error has degree $2a-m\geq1$ and has trivial additive phase. Moreover
$\beta_1-\beta_0+\beta_0\epsilon_t\in\mathfrak p_E^{2a-m}$, so this value is exactly $\chi_{\beta_1-\beta_0}(x)$ for every $x$.

It remains to compare the inducing lines. In odd depth the subgroup $U_{\mathfrak a}^a$ is common to the two models. In even depth $m=2h$ the images of the prime element act identically on the degree-$h$ quotient by~\eqref{eq:near-embedding-matrix-bounds}. Thus the inverse image $K_h$ of the plane $x_1+x_2+x_3=0$ in Lemma~\ref{lem:even-adapted-character-model} is common to both models and contains $U_{\mathfrak a}^a$. In either case adjoining $i_0(E^\times)$ or $i_1(E^\times)$ gives the same subgroup. On the indicated compact factor the trace formulas agree, since pairing the second difference in~\eqref{eq:near-embedding-matrix-bounds} with $X$ in odd depth, or with $X-X^2/2$ in~\eqref{eq:general-even-character-model} in even depth, gives an element of $\mathfrak p_{\mathfrak a}$. On $i_1(x)$ the old character takes the value $\xi_0(x)\chi_{\beta_1-\beta_0}(x)=\xi_1(x)$ by the calculation above. Hence the same character realizes the new adapted data. Compact induction proves the assertion.
\end{proof}

\subsection{The Fourier parameter and its normalization}\label{subsec:fourier-construction}
Fix a prime $\ell\ne3$ and an identification of algebraically closed coefficient fields $\overline\Q_\ell\simeq\C$.

All constructions with etale sheaves and finite coefficient rings are
first made after removing the unramified factors of the input
quasi-characters.  More explicitly, for $K=k_K((v))$ and a
quasi-character $\chi$ of $K^\times$, write
\[
 \chi=\chi^0\mu_\alpha,\qquad
 \chi^0(v)=1,\quad \alpha=\chi(v),\quad
 \mu_\alpha(v^j a)=\alpha^j
 \quad(j\in\Z, a\in\mathcal O_K^\times).
\]
The character $\chi^0$ has finite image and therefore defines an
etale lisse sheaf with a lattice over the integers of a finite
extension of $\Q_\ell$.  We use $\mathcal U_\alpha$ for the
geometrically constant rank-one \emph{Weil} sheaf with geometric
Frobenius value $\alpha$.  If $\alpha$ is not an $\ell$-adic unit,
this is not an etale lisse sheaf on $\operatorname{Spec}k_K$;
it is retained only as a separate Frobenius factor.  Thus
expressions involving $\mathcal U_\alpha$ mean the etale
construction for the normalized inputs, followed by tensoring
the resulting Frobenius module by $\mathcal U_\alpha$.

The projection formula makes this convention compatible with
finite direct image and local Fourier transformation.  In
particular, for a local Weil representation $V$ with finite
inertia and an unramified character $\mu_\alpha$,
\[
 \mathcal F^{(0,\infty)}(V\mu_\alpha)
 =\mathcal F^{(0,\infty)}(V)\otimes\mathcal U_\alpha,
 \qquad
 D_K^v(V\mu_\alpha)
 =\alpha^{\dim V+\Sw_K(V)}D_K^v(V).
\]
The analogous projection formula holds for the other local
Fourier functors.  Every irreducible input is an unramified
twist of a finite-image representation by
Lemma~\ref{lem:general-inertia}.  Over a residue extension of
degree $f$, the removed factor is $\alpha^f$.

For the deformation below, normalize the fixed complementary
tame character of $\Gamma$ and the twisting character $\nu$ to
have value one at $u$ and $t$, respectively.  All their remaining
factors, including the Gaussian lines, have etale integral
coefficients.  The lissity, base-change and finite-coefficient
arguments apply to these normalized families.  The removed
factors are constant on the parameter space and are restored
afterward: if the removed Frobenius values are $\alpha$ and
$\zeta$, respectively, then $\Sigma_y$ acquires
$\alpha^{[k(y):k]}$, its determinant acquires
$\alpha^{3[k(y):k]}$, and the second Fourier determinant
acquires $(\alpha\zeta)^{N[k(y):k]}$, with
$N=\Sw_{F_y}(\Sigma_y\nu_y)+3$.  In the determinant--epsilon
identity the determinant evaluation removes the third power,
leaving $(\alpha\zeta)^{(N-3)[k(y):k]}$.  This is exactly the
unramified twisting factor of the numerical local constant for
the additive character $\psi_{dt/t}$ of conductor one.
Consequently every application of
Lemma~\ref{lem:unified-affine-detection} may be made to genuine
etale lisse lines with integral coefficients, and its conclusion
then extends to arbitrary quasi-characters.

Let
\[
 p:\mathbb A^1_{k,Z}\longrightarrow\mathbb A^1_{k,X}
\]
be the Artin--Schreier cover defined by $X=Z^3-Z$, and let $\AS_\Psi$ be the rank-one summand of $p_*\overline\Q_\ell$ on which the Galois automorphism $Z\mapsto Z+a$, for $a\in\F_3$, acts as $\exp(2\pi ia/3)$. For a $k$-scheme $Y$ and $f\in\Gamma(Y,\mathcal O_Y)$, let $f:Y\to\mathbb A^1_{k,X}$ be the morphism determined by the $k$-algebra homomorphism $k[X]\to\Gamma(Y,\mathcal O_Y)$, $X\mapsto f$, and put $\AS_\Psi(f)=f^*\AS_\Psi$. If $E/F$ is finite and $Y=\operatorname{Spec}E$, so that $f\in E=\Gamma(Y,\mathcal O_Y)$, base change of $p$ along this morphism gives
\[
 q_f:\operatorname{Spec}\bigl(E[Z]/(Z^3-Z-f)\bigr)\longrightarrow\operatorname{Spec}E.
\]
Thus $\AS_\Psi(f)$ is the rank-one summand of $(q_f)_*\overline\Q_\ell$ on which $Z\mapsto Z+a$ acts as $\exp(2\pi ia/3)$. Under the reciprocity convention of Subsection~\ref{subsec:conventions-epsilon}, the associated one-dimensional Weil representation of $W_E$ corresponds to the character $\chi_f:E^\times\to\C^\times$ defined in Subsection~\ref{subsec:Witt-unit-evaluations}.

For $a\in E^\times$, let $\mathcal K_E(a)$ denote the quadratic Kummer character defined by the square class of $a$. With $X$ the coordinate on $\mathbb A^1_k$, let
\[
\mathcal Q=H_c^1(\mathbb A^1_{\bar k},\AS_\Psi(X^2))
\]
with its geometric Frobenius action. This is a one-dimensional unramified Weil representation; its Frobenius value is $-q^{1/2}G_k(1)$, with $G_k$ as in~\eqref{eq:sep-residue-data}.

For adapted minimal type data $(E,\beta,\xi)$, choose a uniformizer $u$ of $E$, so that $E=k((u))$, and put $m=-v_E(\beta)$ and $b=t\beta$. Then $v_E(b)=3-m$. Since $U_E^1$ is pro-three and $3\nmid(3-m)$, the map $z\mapsto z^{3-m}$ is an automorphism of $U_E^1$. Replacing $u$ by $uv$ for a suitable $v\in U_E^1$, we may therefore arrange $b=b_0u^{3-m}$ with $b_0\in k^\times$. Put $r=|3-m|$. If $m<3$, set $B=k((b))$; if $m>3$, set $B=k((b^{-1}))$. In either case $E/B$ is a totally ramified tame extension of degree $r$.

Let $\mathcal F_\Psi^{(0,\infty)}$ and $\mathcal F_\Psi^{(\infty,\infty)}$ denote Laumon's local Fourier transform functors from $0$ to $\infty$ and from $\infty$ to $\infty$, respectively, in the normalization of~\cite[Section~2.4]{Lau87}. Put $\mathcal F_\Psi=\mathcal F_\Psi^{(0,\infty)}$ if $m<3$ and $\mathcal F_\Psi=\mathcal F_\Psi^{(\infty,\infty)}$ if $m>3$. We apply this functor to a representation of $W_B$, with target field $F=k((t))$ and kernel $\AS_\Psi(b/t)$. Define
\begin{equation}\label{eq:Fourier-construction}
\Gamma=\xi\chi_{-\beta}\mathcal K_E(-m\beta),\qquad
\Sigma(E,\beta,\xi)=\mathcal Q^{-1}\otimes
\mathcal F_\Psi\bigl(\Ind_{W_E}^{W_B}\Gamma\bigr).
\end{equation}

\begin{lemma}[Tame induction and the Fourier parameter]\label{lem:Fourier-basic-properties}
Let $E/B$ be a totally ramified tame extension of degree $r$ in characteristic three, and let $\Gamma$ be a quasi-character of $E^\times$. Put $m=\Sw_E(\Gamma)$, and assume $m>0$ and $\gcd(r,m)=1$. Then $\Ind_{W_E}^{W_B}\Gamma$ is irreducible on inertia, with dimension $r$ and Swan conductor $m$.

For the adapted cubic data in~\eqref{eq:Fourier-construction}, the representation $\Sigma(E,\beta,\xi)$ is irreducible of dimension three and Swan conductor $m$, and its restriction to $P_F$ is irreducible.
\end{lemma}
\begin{proof}
For the first assertion, choose uniformizers $v$ of $B$ and $u$ of $E$ such that $u^r=c v$ for $c\in k_B^\times$; the principal-unit $r$th-power map is an automorphism since $3\nmid r$. Over a finite unramified extension $B'/B$ containing all $r$th roots of unity, $E'=EB'$ is cyclic of degree $r$. Its generator sends $u$ to $\zeta u$ for a primitive $r$th root $\zeta$. The character $\Gamma\circ\Nm_{E'/E}$ has Swan conductor $m$; on $U_{E'}^m/U_{E'}^{m+1}$, conjugation multiplies its nonzero leading coefficient by $\zeta^{-m}$. Thus the $r$ inertia characters are distinct, since $\gcd(r,m)=1$. Mackey's criterion proves that the inertia restriction of $\Ind_{W_E}^{W_B}\Gamma$ is irreducible. The different exponent is $r-1$, so~\eqref{eq:induction} gives Artin conductor $m+r$ and hence Swan conductor $m$.

Return to the adapted cubic data. If $x\in\mathfrak p_E^m$, view $x$ as its multiplication operator on $E$. Since $m\geq\lfloor m/2\rfloor+1$, the adapted character model and Proposition~\ref{prop:minimal-cubic-types} give $\xi(1+x)=\psi_F(\Tr_{E/F}(\beta x))$. Here $\beta x\in\mathcal O_E$, and $\Tr_{E/F}(\mathcal O_E)\subset\mathfrak p_F$: in the separable case this follows by reducing the trace modulo $\mathfrak p_F$, where it is multiplication by the ramification degree three, and in the purely inseparable case the field trace is zero. Hence $\xi$ is trivial on $U_E^m$, so $\Sw_E(\xi)\leq m-1$.

Since $v_E(\beta)=-m$ and $3\nmid m$, the leading polar term of $-\beta$ has order $m$ prime to three and cannot be removed modulo $(\operatorname{Fr}-1)E$. The Swan filtration recalled in Lemma~\ref{lem:full-Witt-quadratic-depth} therefore gives $\Sw_E(\chi_{-\beta})=m$. The quadratic Kummer character $\mathcal K_E(-m\beta)$ is tame, so $\Sw_E(\Gamma)=m$.

The first assertion applies with $r=|3-m|$. Laumon's rank and Swan-conductor formulas and local Fourier equivalences~\cite[Theorem~2.4.3]{Lau87} give an irreducible transform of Swan conductor $m$ and rank $r+m=3$ if $m<3$, or $m-r=3$ if $m>3$. The unramified twist by $\mathcal Q^{-1}$ preserves these properties. Since $3\nmid m$, Lemma~\ref{lem:general-inertia} gives irreducibility on $P_F$.
\end{proof}

\begin{proposition}[Normalization of the cubic parameter]\label{prop:critical-normalization}
There are adapted data $(E_c,\beta_c,\xi_c)$ with $E_c=E$ as $k$-local fields and $F$-structure given by an embedding $\iota_c:F\hookrightarrow E_c$. Put $t_c=\iota_c(t)$. They satisfy
\[
 \pi(E_c,\beta_c,\xi_c)\simeq\pi(E,\beta,\xi),\qquad
 t_c\beta_c=b,
\]
and
\[
 \xi_c\chi_{-\beta_c}\mathcal K_{E_c}(-m\beta_c)=\Gamma.
\]
Consequently the field $B$ and the character entering the Fourier transform are unchanged, so
\[
 \Sigma(E_c,\beta_c,\xi_c)=\Sigma(E,\beta,\xi).
\]
The wild part of $\xi_c$ has a Witt representative $\mathbf a_c\in W_{n_{\mathrm W}}(E_c)$ for some $n_{\mathrm W}\geq1$ satisfying
\[
 D_{n_{\mathrm W}}\mathbf a_c=-\beta_c\,d\log t_c.
\]
If $E_c/F$ is separable and $d_{E_c/F}=w_c+2$, then
\[
 1\leq w_c\leq m-1,\qquad \Sw_{E_c}(\xi_c)=m-w_c.
\]
If $E_c/F$ is purely inseparable, then $\xi_c$ is tame.
\end{proposition}
\begin{proof}
By Lemma~\ref{lem:full-Witt-quadratic-depth}, choose a standard polar Witt representative $\mathbf a\in W_{n_{\mathrm W}}(E)$ of the wild part of $\Gamma$, with $n_{\mathrm W}\geq1$, and write $D_{n_{\mathrm W}}\mathbf a=\alpha(u)du$. Put
\[
\beta_c=\frac{u\alpha(u)}m,\qquad t_c=\frac{b}{\beta_c},
\qquad \xi_c=\Gamma\chi_{\beta_c}\mathcal K_E(-m\beta_c)^{-1}.
\]
Let $\iota_c:F=k((t))\hookrightarrow E$ be the $k$-embedding determined by $\iota_c(t)=t_c$, and let $E_c$ denote $E$ with this $F$-structure. Put $\mathbf a_c=\mathbf a+\operatorname V^{n_{\mathrm W}-1}(\beta_c)$. Put $w_c=v_E(ut_c'/t_c)$ if $t_c'\ne0$ and $w_c=\infty$ otherwise.

For a Laurent differential $f(u)du$ on $E$, put $\operatorname{ord}_u(f(u)du)=v_E(f)$. Put $h=\lceil m/2\rceil$ and $a=\lfloor m/2\rfloor+1$. Evaluating $\Gamma$ on $1+x+x^2/2$, for $x\in\mathfrak p_E^h$, and using the adapted restriction of $\xi$ gives
\[
\operatorname{ord}_u\left(\alpha(u)du+\frac{db}{t}\right)\geq-h.
\]
The logarithmic remainder has order at least $3h-m-1\geq0$; the tame Kummer character is trivial there. Residue duality proves the displayed inequality for all coefficients of $x$. Since $\operatorname{ord}_u(db)=2-m$, it follows that $t_c/t\in U_E^a$. Proposition~\ref{prop:near-embedding-full-type} applies. The quotient $\beta_c/\beta$ is a principal square, so the Kummer factors agree.

To calculate the residual conductor, let $f$ be the last coordinate of $\mathbf a$. A nonzero lower coordinate with leading pole $n_i$ contributes weight $3^{n_{\mathrm W}-1-i}n_i$. If any lower coordinate is nonzero, the largest such weight is attained uniquely, is divisible by three, and is less than $m$. Write $\alpha=\sum_j q_j u^{-j-1}$.

First suppose $q_j=0$ for every $j\not\equiv m\pmod3$. Then there are no nonzero lower coordinates, and $f+\beta_c=0$. Thus the residual quasi-character is tame and $t_c'=0$, so $E_c/F$ is purely inseparable.

Otherwise, let $j_*$ be the largest index with $q_j\ne0$ and $j\not\equiv m\pmod3$. Differentiating $t_c$ gives $w_c=m-j_*$. The residual vector for $\Gamma\chi_{\beta_c}$ has unchanged lower coordinates and last coordinate $f+\beta_c$. Above $j_*$ only $f$ contributes, and its coefficient at pole $j$ is multiplied by $1-j/m=0$. At $j_*$ either a nonzero reduced last-coordinate term or the unique largest lower-coordinate term remains. Its Swan conductor is therefore $j_*=m-w_c$. Here $t_c'\ne0$, and the different formula is $\operatorname{ord}_u(dt_c)=w_c+2$.

In both cases, differentiation gives $D_{n_{\mathrm W}}\mathbf a+d\beta_c=-\beta_c\,d\log t_c$, as required.
\end{proof}

We call the data supplied by Proposition~\ref{prop:critical-normalization} \emph{normalized cubic data}.

\section{Local Fourier determinants and local constants}\label{sec:unified-local-bridge}
Let $F=k((t))$, where $k$ is a finite field of characteristic $p>0$ and cardinality $q$. Fix a nontrivial character $\psi_0:\F_p\to\C^\times$ and put $\Psi=\psi_0\circ\Tr_{k/\F_p}$. When $p=3$, take $\psi_0(a)=\exp(2\pi ia/3)$, so that $\Psi$ and the Artin--Schreier sheaf below are those already fixed in Section~\ref{sec:critical-data}. Choose a prime $\ell\ne p$ and identify $\overline\Q_\ell$ with $\C$.

For a finite extension $L=k_L((v))$ of $F$ and a meromorphic differential $\omega$ on $L$, define
\[
 \psi_\omega(x)=
 \psi_0\!\left(\Tr_{k_L/\F_p}\Res_v(x\omega)\right),
 \qquad x\in L.
\]

Let $\AS_\Psi$ be the $\psi_0$-eigensheaf of the Artin--Schreier cover $X=Z^p-Z$; for a regular function $g$, write $\AS_\Psi(g)$ for its pullback along $g$, as in Subsection~\ref{subsec:fourier-construction}. All Frobenius traces below use geometric Frobenius. Swan conductors at $0$ or $\infty$ are those of the corresponding local inertia representations on geometric generic stalks.

Let $\mathcal F_\Psi^{(0,\infty)}$ denote Laumon's local Fourier transform from $0$ to $\infty$, in the normalization of~\cite[Section~2.4]{Lau87}, with kernel $\AS_\Psi(t/z)$. For a Weil representation $(\sigma,V)$ of $W_F$, define
\begin{equation}\label{eq:unified-two-functionals}
\begin{aligned}
D_F^t(\sigma)&=\det\mathcal F_\Psi^{(0,\infty)}(\sigma)(z),\\
\Phi_F^t(\sigma)&=(-1)^{\dim V+\Sw_F(\sigma)}D_F^t(\sigma),\\
\mathcal E_F^t(\sigma)&=q^{a_F(\sigma)/2}\Delta_F(\sigma,\psi_{dt})
 \det(-\operatorname{Fr}_k\mid V^{I_F}).
\end{aligned}
\end{equation}
Here $D_F^t(\sigma)$ is the value on the target uniformizer $z$ of the determinant character of the local Fourier transform. The unramified factor $\mathcal Q^{-1}$ in~\eqref{eq:Fourier-construction} is part of the definition of $\Sigma(E,\beta,\xi)$ and does not enter $D_F^t$. For a finite extension $E=k_E((u))$ of $F$, define $D_E^u$, $\Phi_E^u$ and $\mathcal E_E^u$ by the same formulas over $E$.

\begin{lemma}[Multiplicativity of Fourier invariants]\label{lem:Fourier-invariant-multiplicativity}
The three expressions in~\eqref{eq:unified-two-functionals} are multiplicative on exact sequences and therefore extend multiplicatively to virtual Weil representations.
\end{lemma}
\begin{proof}
The exactness and rank formula for local Fourier transformation are~\cite[Theorem~2.4.3(i)]{Lau87}. They give the assertion for $D_F^t$ and $\Phi_F^t$. Inertia has finite image, so its invariant functor is exact over the characteristic-zero coefficient field. Together with multiplicativity of epsilon factors, this gives the assertion for $\mathcal E_F^t$.
\end{proof}

\subsection{Rank-one Fourier determinants}\label{subsec:rank-one-Fourier-determinants}
Let $\chi:F^\times\to\C^\times$ be a quasi-character. Write $W_{n_{\mathrm W}}$ for the length-$n_{\mathrm W}$ $p$-typical Witt-vector functor. Choose a polar Witt representative
\[
 \boldsymbol a(X)=(a_0(X),\ldots,a_{n_{\mathrm W}-1}(X))\in W_{n_{\mathrm W}}(k[X])
\]
of the wild part of $\chi$, with each $a_i(X)$ a finite sum of monomials $cX^j$ with $j>0$ and $p\nmid j$, such that the Artin--Schreier--Witt character of $\boldsymbol a(t^{-1})$ agrees with $\chi$ on $U_F^1$ and is trivial on $t^\Z k^\times$. This is the $p$-typical form of the polar reduction used in Lemma~\ref{lem:full-Witt-quadratic-depth}; see~\cite[Equations~(2.5.3)--(2.5.5) and~(8.11.3)--(8.11.4)]{AS10}.

Let $\mathcal L_{\boldsymbol a}$ be the rank-one eigensheaf of the Artin--Schreier--Witt cover
\[
 \operatorname{Fr}(\boldsymbol Z)-\boldsymbol Z=\boldsymbol a(X)
\]
for the character $W_{n_{\mathrm W}}(\F_p)\simeq\Z/p^{n_{\mathrm W}}\Z\to\C^\times$ sending $1$ to $\exp(2\pi i/p^{n_{\mathrm W}})$. For a character $\eta:k^\times\to\C^\times$, consider the finite etale Galois cover
\[
 \pi:\mathbb G_{m,k}\longrightarrow\mathbb G_{m,k},
 \qquad Y\longmapsto Y^{q-1},
\]
whose Galois group is $k^\times$, acting by $a\cdot Y=aY$. Using the fixed identification $\overline{\Q}_\ell\simeq\C$, define $\mathcal K_\eta$ to be the $\eta^{-1}$-isotypic direct summand of $\pi_*\overline{\Q}_\ell$. It is a lisse rank-one $\overline{\Q}_\ell$-sheaf on $\mathbb G_{m,k}$.
Let $\mathcal U_{\chi(t)}$ be the geometrically constant rank-one Weil sheaf on which geometric Frobenius over $k$ acts by $\chi(t)$, interpreted using the unramified normalization of Subsection~\ref{subsec:fourier-construction}, and let $m_{-1}:\mathbb G_{m,k}\to\mathbb G_{m,k}$ be the morphism $X\mapsto-X$. Define
\[
 \mathcal A_\chi=
 \mathcal U_{\chi(t)}\otimes
 m_{-1}^*\mathcal K_{\chi|_{k^\times}}\otimes
 \mathcal L_{\boldsymbol a}.
\]

For an effective zero-cycle
$Z=\sum_i n_i[x_i]$ on $\mathbb G_{m,k}$, with closed points
$x_i$ and residue fields $k_i=k(x_i)$, define
\[
 P_Z(t)=\prod_i\Nm_{k_i/k}(1-x_it)^{n_i}\in1+t\,k[t],
 \qquad
 \operatorname{Tr}_Z(\mathcal A_\chi)=
 \prod_i
 \operatorname{Tr}\!\left(\operatorname{Fr}_{k_i}\mid
   (\mathcal A_\chi)_{\bar x_i}\right)^{n_i}.
\]
The degree of $Z$ is $\sum_i n_i[k_i:k]$.

\begin{lemma}[Local monodromy and zero-cycle traces]\label{lem:rank-one-extension-traces}
The local monodromy of $\mathcal A_\chi$ at $X=0$ is tame. Under the identification of the punctured neighborhood of $X=\infty$ with $\operatorname{Spec}F$ by $t=X^{-1}$, its local monodromy character is $\chi$.

Let $k_d/k$ be finite, put $F_d=k_d((t))$, and let
$\chi_d=\chi\circ\Nm_{F_d/F}$. For $x\in k_d^\times$,
\[
 \operatorname{Tr}\!\left(\operatorname{Fr}_{k_d}\mid
   (\mathcal A_\chi)_{\bar x}\right)
 =
 \chi(t)^d\chi\bigl(\Nm_{k_d/k}(-x)\bigr)
 \chi_d(1-xt)^{-1}.
\]
If $Z$ has degree $j\ge1$ and
\[
 P_Z(t)=1+p_1t+\cdots+p_jt^j,\qquad p_j\ne0,
\]
then
\[
 \operatorname{Tr}_Z(\mathcal A_\chi)
 =\chi(t)^j\chi(p_j)\chi(P_Z(t))^{-1}.
\]
\end{lemma}
\begin{proof}
Use the coordinate $t=X^{-1}$ on the torus. At $t=0$ the Artin--Schreier--Witt factor has the prescribed character on $U_F^1$ and is trivial on $t^\Z k^\times$. The Kummer factor pulled back by $X\mapsto-X$ has character $\chi|_{k^\times}$ on the constants and value $1$ on $t$, by the tame symbol for $-t^{-1}$. The constant factor gives the value $\chi(t)$ on $t$. At $t=\infty$ the Witt factor is lisse, since $\boldsymbol a(0)=0$, and the remaining factors are tame.

We compute the traces by the principal id\`ele relation on the projective line. For a rank-one system lisse on the $t$-torus, with character $\chi$ at $t=0$ and tame at $t=\infty$, write $\lambda$ for the value at infinity on $1/t$. Applying reciprocity to $t$ gives $\lambda=\chi(t)$. If $H(t)$ is monic of degree $j$ with $H(0)\ne0$, its local contribution at infinity is $\lambda^{-j}$, since $t^{-j}H(t)$ is a principal unit there. Thus the trace product over the zero divisor of $H$ is
\[
 \chi(t)^j\,\chi(H(t))^{-1}.
\]
The valuation at each closed point enters with its full multiplicity.

For $x\in k_d^\times$ take the monic polynomial
\[
 H(t)=\prod_{\sigma\in\Gal(k_d/k)}(t-\sigma(x)^{-1}).
\]
Its coefficients descend to $k$, and
$\Nm_{F_d/F}(1-xt)=\Nm_{k_d/k}(-x)H(t)$. If $[k(x):k]=e$, each of the $e$ conjugates occurs $d/e$ times. The trace product is therefore the trace of geometric Frobenius over $k_d$ at $x$, since the stalk has rank one. Substitution gives the three factors in the first formula. For $Z$ the corresponding monic polynomial is $P_Z(t)/p_j$. Applying the same relation proves the second formula.
\end{proof}

Let $p_y:\mathbb G_{m,X}\times\mathbb G_{m,y}\to\mathbb G_{m,y}$ and $\operatorname{pr}_X:\mathbb G_{m,X}\times\mathbb G_{m,y}\to\mathbb G_{m,X}$ be the projections. Define the relative cohomology sheaf
\[
 \mathcal H_\chi=R^1(p_y)_!
 \bigl(\operatorname{pr}_X^*\mathcal A_\chi\otimes\AS_\Psi(y/X)\bigr).
\]
\begin{lemma}[Relative Fourier transform and determinant evaluation]\label{lem:Fourier-cohomology-evaluation}
The sheaf $\mathcal H_\chi$ is lisse of rank $\Sw_F(\chi)+1$, with local monodromy $\mathcal F_\Psi^{(0,\infty)}(\chi)$ at $y=\infty$ and determinant tame at $0$ and $\infty$. Write $H_{\chi,y}$ for its geometric stalk at $y$. More generally, let $\mathcal B$ be a rank-one lisse sheaf on $\mathbb G_{m,y}$ tame at both ends, and let $\rho_\infty$ be its local quasi-character at infinity, with parameter $z=1/y$. Then
\begin{equation}\label{eq:unified-minus-one-evaluation}
\begin{gathered}
D_F^t(\chi)=\det\bigl(\operatorname{Fr}_k\mid H_{\chi,-1}\bigr),\\
\rho_\infty(z)=\operatorname{Tr}\!\left(\operatorname{Fr}_k\mid\mathcal B_{\overline{-1}}\right).
\end{gathered}
\end{equation}
\end{lemma}
\begin{proof}
Put $n_\chi=\Sw_F(\chi)$. For $y\in\bar k^\times$, compact-support base change identifies the geometric stalk with
\[
H_{\chi,y}=H_c^1(\mathbb G_{m,\bar k},
 \mathcal B_{\chi,y}),\qquad
 \mathcal B_{\chi,y}=\mathcal A_\chi\otimes\AS_\Psi(y/X).
\]
The Grothendieck--Ogg--Shafarevich Euler-characteristic formula~\cite[Theorem~2.2.1.2]{Lau87}, applied to its extension by zero on $\mathbb P^1$, gives
\[
 \chi_c(\mathbb G_{m,\bar k},\mathcal B_{\chi,y})
 =-\Sw_0(\mathcal B_{\chi,y})-\Sw_\infty(\mathcal B_{\chi,y})
 =-1-n_\chi.
\]
Here $H_c^0=0$ because a lisse sheaf on the connected nonproper curve has no nonzero compactly supported section. Poincare duality identifies $H_c^2$ with the dual of the geometrically invariant sections of $\mathcal B_{\chi,y}^\vee(1)$, which vanish because its wild monodromy at zero is nontrivial. Hence $\dim H_{\chi,y}=n_\chi+1$.

Separate a constant Weil twist so that the remaining rank-one system has finite monodromy. In the coordinate $t=1/X$ it is extended by zero at $t=0$ and is tame at $t=\infty$. Its Fourier transform is lisse on the $y$-torus and tame at $y=0$, with germ at infinity given by the local transform at $t=0$~\cite[Section~2.5.5]{Lau87}. Lissity also follows from the constant-conductor criterion~\cite[Theorem~2.1.1 and Corollary~2.1.2]{Lau81}. The projection formula restores the constant twist both on the stalks and on the germ.

Indeed, in stationary phase there is just the term from $t=0$. There are no other finite singularities, and the tame germ at $t=\infty$ has zero $(\infty,\infty)$-transform~\cite[Propositions~2.3.2.1 and~2.3.3.1, Theorem~2.4.3]{Lau87}. Thus the action at $y=\infty$ is that of $\mathcal F_\Psi^{(0,\infty)}(\chi)$. All its breaks are less than one. The determinant has the same upper bound on its breaks and, being of rank one, is tame by Hasse--Arf.

For a rank-one system $\mathcal B$ tame at $y=0$, apply the principal id\`ele calculation of Lemma~\ref{lem:rank-one-extension-traces} in the coordinate $z=1/y$ to $z+1$. It gives
\[
 \operatorname{Tr}(\operatorname{Fr}_k\mid\mathcal B_{\overline{-1}})
 =\rho_\infty(z)\rho_\infty(1+z)^{-1}.
\]
If $\mathcal B$ is tame also at $y=\infty$, the second factor is $1$. For $\mathcal B=\det\mathcal H_\chi$ stationary phase gives the values $D_F^t(\chi)$ and $1$ on $z$ and $1+z$, respectively. This proves both identities in~\eqref{eq:unified-minus-one-evaluation}.
\end{proof}

\begin{proposition}[Rank-one determinant--epsilon identity]\label{prop:unified-rank-one-bridge}
For every quasi-character $\chi$ of $F^\times$,
$\Phi_F^t(\chi)=\mathcal E_F^t(\chi)$. For another uniformizer $v$ of $F$,
\begin{equation}\label{eq:unified-rank-one-coordinate}
\frac{D_F^v(\chi)}{D_F^t(\chi)}=\chi(dv/dt).
\end{equation}
\end{proposition}
\begin{proof}
Put $j=\Sw_F(\chi)+1$. We compute the coefficient of $T^j$ in
$\det(1-T\operatorname{Fr}_k\mid H_{\chi,-1})$. By Lemma~\ref{lem:Fourier-cohomology-evaluation} this coefficient is $(-1)^jD_F^t(\chi)$.

The passage from zero-cycles to the cohomological determinant
is the Grothendieck trace formula~\cite[Equation~(1.1.1.3)]{Lau87}.
For the rank-one sheaf $\mathcal B_{\chi,y}$, whose compactly
supported cohomology is concentrated in degree one, it gives
\[
 \det(1-T\operatorname{Fr}_k\mid H_{\chi,y})
 =\prod_{x\in|\mathbb G_{m,k}|}
 \left(1-
  \operatorname{Tr}(\operatorname{Fr}_{k(x)}\mid
          (\mathcal B_{\chi,y})_{\bar x})
  T^{[k(x):k]}\right)^{-1}.
\]
For $y=-1$ the coefficient of $T^j$ in this product is the sum over
effective zero-cycles of degree $j$. The same argument applies to every
polynomial phase in Lemma~\ref{lem:unified-polynomial-ratio}.

Write $P_Z(t)=\sum_{i=0}^j p_it^i$ with $p_0=1$, $p_j\ne0$. These polynomials parametrize the cycles bijectively. The sum of the reciprocals of their geometric points in the $X$-coordinate, counted with multiplicity, is $-p_{j-1}/p_j$. Lemma~\ref{lem:rank-one-extension-traces} therefore gives
\[
 (-1)^jD_F^t(\chi)=\chi(t)^j
 \sum_{\substack{p_1,\ldots,p_j\in k\\p_j\ne0}}
 \chi(p_j)\chi(P_Z(t))^{-1}\Psi(p_{j-1}/p_j).
\]
The map
\[
 (p_1,\ldots,p_j)\longmapsto
 w=p_j^{-1}(1+p_1t+\cdots+p_{j-1}t^{j-1})\pmod {t^j}
\]
is a bijection onto $\mathcal O_F^\times/U_F^j$, since $w(0)=p_j^{-1}$. As $\chi$ is trivial on $U_F^j$, the right hand side equals
\[
 \chi(t^j)\sum_{w\in\mathcal O_F^\times/U_F^j}
       \chi(w)^{-1}\psi_{dt}(w/t^j).
\]
For ramified $\chi$ one has $j=a_F(\chi)$. Taking $\gamma=t^j$ in Lemma~\ref{lem:rank-one-finite-formula}, since $c(\psi_{dt})=0$, gives $q^{j/2}\Delta_F(\chi,\psi_{dt})$.

For unramified $\chi$ one has $j=1$, and the sum over $k^\times$ is $-1$. The conductor-zero formula~\cite[Lemma~2.9]{UedaFML} gives $\Delta_F(\chi,\psi_{dt})=1$, while the inertia-invariant factor is $-\chi(t)$. Thus in both cases $(-1)^jD_F^t(\chi)=\mathcal E_F^t(\chi)$.

Changing $t$ to $v$ replaces $dt$ by $(dv/dt)\,dt$. The derivative is a unit, so the local constant acquires the factor $\chi(dv/dt)$ and the other factors are unchanged. Applying the identity in both coordinates gives~\eqref{eq:unified-rank-one-coordinate}.
\end{proof}

\Needspace{6\baselineskip}
\subsection{Fourier determinants under finite extensions}

Let $f(t)=a_1t+\cdots+a_nt^n\in k[t]$, with $a_n\ne0$ and $p\nmid n$. For $y\in k^\times$, define
\[
Q_{\chi,f}(y)=\det\!\left(\operatorname{Fr}_k\mid
 H_c^1(\mathbb G_{m,\bar k},\mathcal A_\chi\otimes\AS_\Psi(yf(1/X)))\right).
\]
\begin{lemma}[Determinant ratios for polynomial phases]\label{lem:unified-polynomial-ratio}
For quasi-characters $\chi_1,\chi_2$ of $F^\times$, put $\varphi=\chi_1/\chi_2$. Then
\begin{equation}\label{eq:unified-polynomial-ratio}
\frac{Q_{\chi_1,f}(-1)}{Q_{\chi_2,f}(-1)}
=\varphi(na_nt^{n-1})
 \frac{D_F^t(\chi_1)}{D_F^t(\chi_2)}.
\end{equation}
\end{lemma}
\begin{proof}
For $j\ge1$, let $s_j(q_1,\ldots,q_j)$ be the Newton polynomial defined by
\[
s_j+q_1s_{j-1}+\cdots+q_{j-1}s_1+jq_j=0.
\]
Define
\[
G_f(y)=\sum_{q_1,\ldots,q_{n-1}\in k}
\Psi\left(
y\left(
\sum_{j=1}^{n-1}a_js_j(q_1,\ldots,q_j)
+a_ns_n(q_1,\ldots,q_{n-1},0)
\right)\right).
\]

We first prove
\begin{equation}\label{eq:fourier-polynomial-scalar}
\frac{Q_{\chi,f}(-1)}{D_F^t(\chi)}
=(-1)^{n-1}G_f(-1)\chi(na_nt^{n-1}).
\end{equation}
For $y\in k^\times$, put $n_\chi=\Sw_F(\chi)$ and
\[
 H_{\chi,f,y}=H_c^1(\mathbb G_{m,\bar k},
 \mathcal A_\chi\otimes\AS_\Psi(yf(1/X))).
\]
The Grothendieck--Ogg--Shafarevich formula~\cite[Theorem~2.2.1.2]{Lau87} gives Euler characteristic $-n_\chi-n$, from the Swan conductors $n$ at zero and $n_\chi$ at infinity. Compactly supported degree-zero cohomology vanishes on $\mathbb G_m$, and Poincare duality gives vanishing in degree two because the monodromy at zero is nontrivial. Thus the cohomology is concentrated in degree one, of dimension $n_\chi+n$.

Set $d=n_\chi$, $N=d+n$, and $b=na_n\in k^\times$. For a cycle with geometric points $x_1,\ldots,x_N$ counted with multiplicity, put
\[
 P(t)=\prod_{r=1}^N(1-x_rt)=\sum_{j=0}^N p_jt^j,\qquad p_0=1.
\]
The coefficients of $\prod_r(1-x_r^{-1}t)$ are $p_{N-j}/p_N$. By Newton's identities,
\[
 \sum_{r=1}^N f(x_r^{-1})
 =\sum_{j=1}^n a_j s_j(p_{N-1}/p_N,\ldots,p_{N-j}/p_N).
\]
At $y=-1$ the trace formula and Lemma~\ref{lem:rank-one-extension-traces} give $(-1)^N Q_{\chi,f}(-1)$ as the sum over these polynomials of
\[
 \chi(t)^N\chi(p_N)\chi(P(t))^{-1}
 \Psi\left(-\sum_{r=1}^N f(x_r^{-1})\right).
\]

Keep $p_1,\ldots,p_d$ and write
\[
 p_N=ba,\qquad p_{N-j}=baq_j\quad(1\leq j<n).
\]
This is a bijective change of variables with $a\in k^\times$ and $q_j\in k$. Put $R(t)=1+p_1t+\cdots+p_dt^d+at^{d+1}$. Since $\chi$ is trivial on $U_F^{d+1}$, we have $\chi(P)=\chi(R)$. The last argument of $s_n$ occurs linearly with coefficient $-n$, so the negative phase is
\[
 -\sum_{j=1}^{n-1}a_js_j(q_1,\ldots,q_j)
 -a_ns_n(q_1,\ldots,q_{n-1},0)+p_d/a.
\]
Here $p_d=1$ if $d=0$. The $q_j$-sum is $G_f(-1)$. After taking out $\chi(bt^{n-1})$, the remaining sum is exactly the degree-$(d+1)$ coefficient for the linear phase at $-1$, with polynomial $R$. By Lemma~\ref{lem:Fourier-cohomology-evaluation} it equals $(-1)^{d+1}D_F^t(\chi)$. This proves~\eqref{eq:fourier-polynomial-scalar}.

For completeness, write $A=1+\sum_{i=1}^{n-1}A_it^i$ and denote by $S(A)$ the phase in the definition of $G_f(1)$. For series of constant term one the Newton sums are the coefficients of $-tA'/A$, hence are additive on products. If $A*B$ denotes the representative of $AB\bmod t^n$ of degree less than $n$, discarding the coefficient of $t^n$ gives
\[
 S(A*B)=S(A)+S(B)+b\sum_{i=1}^{n-1}A_{n-i}B_i.
\]
For fixed $A$, multiplication by $A$ permutes the truncated units. Consequently
\[
 |G_f(-1)|^2=\sum_B\sum_A\Psi\bigl(S(A)-S(A*B)\bigr).
\]
For $B\ne1$ choose $i$ with $B_i\ne0$. Summation in $A_{n-i}$ gives zero, since $bB_i\ne0$. The term $B=1$ gives $q^{n-1}$. Thus $G_f(-1)\ne0$, and dividing the two scalar identities proves~\eqref{eq:unified-polynomial-ratio}.
\end{proof}

\begin{theorem}[Finite-extension formula for Fourier determinants]\label{thm:unified-finite-extension-fourier}
Let $E/F$ be finite, separable, and totally ramified. Choose a uniformizer $u$ of $E$ and write $t=f(u)$. For any two quasi-characters $\chi_1,\chi_2$ of $E^\times$,
\begin{equation*}
\frac{D_F^t(\Ind_{W_E}^{W_F}\chi_1)}
 {D_F^t(\Ind_{W_E}^{W_F}\chi_2)}
=\left(\frac{\chi_1}{\chi_2}\right)(f'(u))
 \frac{D_E^u(\chi_1)}{D_E^u(\chi_2)}.
\end{equation*}
\end{theorem}
\begin{proof}
First suppose $f\in k[u]$ has degree $n$ prime to $p$, and let $a_n$ be its leading coefficient. Apply Lemma~\ref{lem:unified-polynomial-ratio} over $E$, with uniformizer $u$. The degree $n$ need not equal $e(E/F)=v_u(f)$. Put $d_0=v_u(f')$.

For each $\chi\in\{\chi_1,\chi_2\}$, pull $\mathcal A_\chi$ back along $\mathbb G_{m,u}\to\mathbb G_{m,X}$, $u\mapsto u^{-1}$, extend this sheaf by zero at $u=0$, and take its finite direct image under $f$. At a nonzero closed critical point $a$, write $k_a=k(a)$, $f_a=[k_a:k]$, let $e_a$ be the local ramification index of $f$ at $a$, and put $d_a=\operatorname{ord}_a(f')$. By Lemma~\ref{lem:rank-one-extension-traces}, geometric Frobenius acts on $(\mathcal A_\chi)_{\overline{1/a}}$ by the scalar
\[
\eta_{\chi,a}=\chi(u)^{f_a}
 \chi\bigl(\Nm_{k_a/k}(-1/a)\bigr)
 \chi\bigl(\Nm_{k_a((u))/k((u))}(1-u/a)\bigr)^{-1}.
\]

Let $\rho_{\chi,f}$ be the determinant character at $y=\infty$ of the Fourier transform of this direct image, with parameter $z=1/y$. The germ at source infinity is tame, since $p\nmid n$. Thus the transform is lisse on the $y$-torus and tame at zero~\cite[Proposition~2.3.2.1]{Lau87}. Compact-support base change and the projection formula give the stalk used in $Q_{\chi,f}(-1)$. The principal relation for $1+z$ in the proof of Lemma~\ref{lem:Fourier-cohomology-evaluation} gives
\[
 Q_{\chi,f}(-1)=\rho_{\chi,f}(z)\rho_{\chi,f}(1+z)^{-1}.
\]
We compute the two values separately.

Choose lifts of $z$ and $1+z$ under reciprocity. For either lift $g$ apply stationary phase~\cite[Proposition~2.3.3.1(iii)]{Lau87} to the traces of the powers $g^j$, $j\geq0$. Finite proper base change splits the contributions above each finite value into its source branches, including when several critical points have the same image. The branch at $u=0$ has zero special stalk and contributes $\mathcal F_\Psi^{(0,\infty)}(\Ind_{W_E}^{W_F}\chi)$. There is no $(\infty,\infty)$ contribution.

At a nonzero branch $a$, work first over $k_a$ with parameter $t-f(a)$. The generic direct image of the constant line is the permutation representation of degree $e_a$, and its special stalk is one copy of the constant line. By localization the power trace of the stationary contribution is the trace for the punctured generic direct image less the trace for the punctured constant line. Indeed, the constant line extending over the trait contributes no vanishing cycles. Both local transforms carry the same translation factor $\AS_\Psi(yf(a))$ and the same unramified twist with value $\eta_{\chi,a}$. The generic permutation representation has Artin conductor $d_a$ by~\eqref{eq:induction}, since its different is generated by $f'(u)$ locally at $a$. Its inertia invariants have dimension one. Hence the ranks of the two local transforms are
\[
 e_a+(d_a-e_a+1)=d_a+1,\qquad 1,
\]
by~\cite[Theorem~2.4.3(i)]{Lau87}. In particular a noncritical branch gives zero difference.

Moving the subtracted terms to the other side gives equal power traces of two direct sums. Equality of characteristic polynomials, hence of determinants, follows by Newton's identities. For the lift of $1+z$ the unramified twists are trivial. The determinant from $u=0$ is tame, since its breaks are less than one and the Swan conductor of a character is integral. Thus $\rho_{\chi_1,f}(1+z)=\rho_{\chi_2,f}(1+z)$. For the lift of $z$ the $f_a$ conjugate summands are permuted cyclically. The twist multiplies the return map by $\eta_{\chi,a}$, and hence multiplies the determinant by $\eta_{\chi,a}$ raised to the rank of a single summand. The permutation signs and the untwisted return determinants cancel in the ratio. Taking the difference of the two ranks at each branch gives
\begin{equation*}
\frac{Q_{\chi_1,f}(-1)}{Q_{\chi_2,f}(-1)}
=\frac{D_F^t(\Ind\chi_1)}{D_F^t(\Ind\chi_2)}
 \prod_{a\ne0}\left(\frac{\eta_{\chi_1,a}}{\eta_{\chi_2,a}}\right)^{d_a},
\end{equation*}
where the product is over the nonzero closed critical points.

Put $C_a=\Nm_{k_a/k}(-a)$ and $P_a(u)=\Nm_{k_a((u))/k((u))}(1-u/a)$. Factorization of the derivative gives
\[
f'(u)=na_nu^{d_0}\prod_a(C_aP_a(u))^{d_a},\qquad
n-1=d_0+\sum_a f_ad_a.
\]
Writing $\varphi=\chi_1/\chi_2$, the residue-line quotient is
$\varphi(u)^{f_a}\varphi(C_a)^{-1}\varphi(P_a)^{-1}$. Consequently
\[
\frac{\varphi(na_nu^{n-1})}
 {\prod_a(\eta_{\chi_1,a}/\eta_{\chi_2,a})^{d_a}}
=\varphi(f'(u)).
\]
The preceding factorization, together with~\eqref{eq:unified-polynomial-ratio}, proves the theorem for polynomial $f$.

For a formal $f_0(u)$, let $d_0=v_u(f_0')<\infty$. Truncate beyond an integer $M>\max(2d_0,v_u(t),d_0+1)$ and append a nonzero term of degree $n>M$ prime to $p$. The resulting polynomial $P$ satisfies $v_u(P(u)-t)>M$ and $v_u(P'(u))=d_0$. Hensel's lemma gives a uniformizer $v\in E$ with $P(v)=t$ and $v_u(v-u)>1$. Thus $E=F(v)$ with $P(v)=t$. Apply the polynomial result in $v$, then use~\eqref{eq:unified-rank-one-coordinate} over $E$ and
$f_0'(u)=P'(v)\,dv/du$. This proves the formula in the original coordinate.
\end{proof}

\subsection{Local induction and the determinant--epsilon identity}
\begin{lemma}[Induction compatibility of Fourier and epsilon invariants]\label{lem:Fourier-induction-compatibility}
Let $E/F$ be finite and separable. For quasi-characters $\chi_1,\chi_2$ of $E^\times$,
\begin{equation}\label{eq:unified-induction-compatibility}
\frac{\Phi_F^t(\Ind_{W_E}^{W_F}\chi_1)}
     {\Phi_F^t(\Ind_{W_E}^{W_F}\chi_2)}
=
\frac{\mathcal E_F^t(\Ind_{W_E}^{W_F}\chi_1)}
     {\mathcal E_F^t(\Ind_{W_E}^{W_F}\chi_2)}.
\end{equation}
\end{lemma}
\begin{proof}
First suppose $E/F$ is totally ramified, and write $t=f(u)$ as in Theorem~\ref{thm:unified-finite-extension-fourier}. Trace--residue compatibility and the scaling law at the central point give
\[
 \psi_{dt}\circ\Tr_{E/F}=\psi_{f'(u)du},\qquad
 \Delta_E(\chi,\psi_{f'(u)du})=\chi(f'(u))\Delta_E(\chi,\psi_{du}).
\]
By~\eqref{eq:induction},
\[
 a_F(\Ind_{W_E}^{W_F}\chi)=a_E(\chi)+d_{E/F}.
\]
Since the residue degree is one, $I_F$ acts transitively on $W_F/W_E$ with stabilizer $I_E$ at the identity coset. Evaluation there identifies the inertia invariants of the induced module with the $I_E$-invariants of $\chi$. A lift of geometric Frobenius in $W_E$ acts on both sides by the same operator, and $q_E=q_F$. In the quotient of the two expressions~\eqref{eq:unified-two-functionals}, epsilon induction~\eqref{eq:induction} therefore cancels the common factors $\lambda_{E/F}(\psi_{dt})$ and $q^{d_{E/F}/2}$ and gives
\[
\frac{\mathcal E_F^t(\Ind_{W_E}^{W_F}\chi_1)}
     {\mathcal E_F^t(\Ind_{W_E}^{W_F}\chi_2)}
=
\left(\frac{\chi_1}{\chi_2}\right)(f'(u))
\frac{\mathcal E_E^u(\chi_1)}{\mathcal E_E^u(\chi_2)}.
\]
If $h_i=\Sw_E(\chi_i)$, then
\[
\dim\Ind_{W_E}^{W_F}\chi_i+
\Sw_F(\Ind_{W_E}^{W_F}\chi_i)
=h_i+d_{E/F}+1,
\]
so the signs in the ratio of the two $\Phi_F^t$-values agree with those in the ratio of the two $\Phi_E^u$-values. Proposition~\ref{prop:unified-rank-one-bridge} and Theorem~\ref{thm:unified-finite-extension-fourier} now give~\eqref{eq:unified-induction-compatibility}.

Now put $K=k_E((t))$ and $f=[k_E:k]$. We compare induction from $K$ to $F$ for two representations $A,B$ of $W_K$ of the same dimension. For an endomorphism $R$ of a space $W$, let
\[
 C_R(w_0,\ldots,w_{f-1})=(Rw_{f-1},w_0,\ldots,w_{f-2}).
\]
The sign of the cyclic permutation gives $\det(-C_R)=\det(-R)$.

First apply this calculation to the local Fourier transform of $A$. By finite proper base change for vanishing cycles and the projection formula for the kernel defined over $k$, the transform of $\Ind_{W_K}^{W_F}A$ is the direct sum of the $f$ conjugate transforms, with a lift of $z$ acting by $C_R$. The return element has reciprocity class $z$ over $k_E$, by transfer. Since the exponent in the sign of $\Phi$ is the rank of the transform, this gives
\[
 \Phi_F^t(\Ind_{W_K}^{W_F}A)=\Phi_K^t(A).
\]
Next apply the calculation to $W=A^{I_K}$. The inertia groups over $F$ and $K$ agree, so Frobenius acts on the induced inertia invariants by the same cyclic construction with return map $\operatorname{Fr}_{k_E}$ on $W$. This proves equality of the inertia-invariant determinants. The trace pullback of $\psi_{dt}$ is the character defined by $dt$ over $K$. Applying~\eqref{eq:induction} to $A-B$, of dimension zero, cancels the induction constant. As $q_K=q_F^f$ and $d_{K/F}=0$, the conductor powers agree as well. We obtain
\[
 \frac{\mathcal E_F^t(\Ind_{W_K}^{W_F} A)}{\mathcal E_F^t(\Ind_{W_K}^{W_F} B)}
 =\frac{\mathcal E_K^t(A)}{\mathcal E_K^t(B)}.
\]
Finally take $A=\Ind_{W_E}^{W_K}\chi_1$ and $B=\Ind_{W_E}^{W_K}\chi_2$. Their common dimension is $[E:K]$. The totally ramified case over $K$ and transitivity of induction give~\eqref{eq:unified-induction-compatibility}.
\end{proof}

\begin{theorem}[Determinant--epsilon identity]\label{thm:unified-cubic-epsilon-bridge}
Let $(\sigma,V)$ be an irreducible $n$-dimensional Weil representation of $W_F$, where $n>1$. Put $S=\Sw_F(\sigma)$. Then
\begin{equation*}
D_F^t(\sigma)=(-1)^{S+n}q^{(S+n)/2}\det\sigma(t)
 \Delta_F(\sigma,\psi_{dt/t}).
\end{equation*}
\end{theorem}
\begin{proof}
Suppose first that $\sigma$ has finite image. Apply the induced-character construction to $\sigma-n1$~\cite[Theorem~2.1 and Lemma~2.2, pp.~7--9]{Langlands}\cite[Theorem~1.1]{UedaFML,UedaSML}. Lemma~\ref{lem:Fourier-induction-compatibility} shows that the multiplicative quotient $\Phi_F^t/\mathcal E_F^t$ is unchanged under each induced character difference, while Proposition~\ref{prop:unified-rank-one-bridge} gives the rank-one value. Hence $\Phi_F^t(\sigma)=\mathcal E_F^t(\sigma)$.

For general $\sigma$, Lemma~\ref{lem:general-inertia} writes $\sigma$ as a finite-image representation tensored with an unramified character of Frobenius value $\alpha_{\mathrm{ur}}$. Restoring it multiplies the Fourier determinant by $\alpha_{\mathrm{ur}}^{n+\Sw_F(\sigma)}$. It multiplies the numerical epsilon factor at $\psi_{dt}$ by $\alpha_{\mathrm{ur}}^{a_F(\sigma)}$ and the invariant correction by $\alpha_{\mathrm{ur}}^{\dim V^{I_F}}$, the same total power. This proves $\Phi_F^t(\sigma)=\mathcal E_F^t(\sigma)$ without a finite-image restriction.

Irreducibility in dimension $n>1$ gives $V^{I_F}=0$, so $a_F(\sigma)=S+n$. Finally
$\Delta_F(\sigma,\psi_{dt})=\det\sigma(t)\Delta_F(\sigma,\psi_{dt/t})$ by additive scaling. Substitution in~\eqref{eq:unified-two-functionals} proves the formula.
\end{proof}

\section{Specialization of determinants and local factors}\label{sec:unified-source-deformation}
Throughout this section let $F=k((t))$, with $k$ finite of characteristic three, and use the Fourier normalization of Section~\ref{sec:critical-data}. We compare the local factors in a family of normalized cubic data. The determinant and the character-twisted identities will both follow from their values on the separable open set.

\subsection{Frobenius values and character evaluation}
\begin{lemma}\label{lem:unified-affine-detection}
Let $Y=\mathbb A^1_{k,x}$, with $k$ finite of characteristic
$p>0$, and let $Y^\circ\subset Y$ be nonempty and open. A lisse
rank-one sheaf on $Y$ whose geometric Frobenius value is one at
every closed point of $Y^\circ$ is trivial. The same statement
holds for compatible finite coefficient reductions of a rank-one
$\ell$-adic sheaf.
\end{lemma}
\begin{proof}
We first prove the assertion for a continuous character
$\alpha:\pi_1(Y)\to A$ with finite abelian image. If its image is
nontrivial, it has a nontrivial quotient of prime order. Composing
with this quotient gives a nontrivial character of order $r$, for
some prime $r$, still trivial on the indicated Frobenius elements.
It suffices to exclude this possibility.

Suppose first that $r\ne p$. After a finite extension $k'/k$
containing the $r$th roots of unity, the Kummer exact sequence and
$k'[x]^\times=k'^\times$, $\operatorname{Pic}(\mathbb A^1_{k'})=0$
show that every character of order dividing $r$ on
$\mathbb A^1_{k'}$ is geometrically constant. The original
character is consequently geometrically constant too. If its
value at geometric Frobenius of $k$ is $\lambda$, then
$\lambda^n=1$ for every sufficiently large integer $n$: choose a
point of $Y^\circ$ rational over the degree-$n$ extension of $k$,
which exists because the omitted set has bounded cardinality.
Its Frobenius value over that extension is a power of the value
at the underlying closed point and therefore is one. Taking two
consecutive such integers gives $\lambda=1$.

Suppose now that $r=p$. The Artin--Schreier exact sequence, and
the vanishing of $H^1(\mathbb A^1_k,\mathcal O)$, represent the
character by a polynomial
\[
 f(x)=c+\sum_{j\in J}c_jx^j\in k[x],
 \qquad c_j\ne0,\quad j>0,\quad p\nmid j.
\]
Indeed terms whose exponents are divisible by $p$ can be removed
successively modulo polynomials $g^p-g$, since $k$ is perfect.
Let $B$ be the number of geometric points omitted from
$Y^\circ$. Choose an integer $D$ with $j<p^D$ for every $j\in J$.
For an arbitrarily large integer $N>2D$ divisible by
$[k:\mathbb F_p]$, form the polynomial function
\[
 T_N(x)=\sum_{i=0}^{N-1}f(x)^{p^i}
       =\operatorname{Tr}_{\mathbb F_{p^N}/\mathbb F_p}(f(x))
       \quad(x\in\mathbb F_{p^N}).
\]
Represent this function by reducing each positive exponent
modulo $p^N-1$ to an integer between $1$ and $p^N-1$.
The exponents $jp^i$, for $j\in J$ and $0\le i<N$, have
pairwise distinct reductions. To verify this, write $j$ in base
$p$ as a word of length $N$. Its nonzero digits lie in the first
$D$ places and its units digit is nonzero. Multiplication by $p$
modulo $p^N-1$ rotates the word. A nontrivial rotation which still
has a nonzero units digit places the original units digit beyond
the first $D$ places, because $N>2D$. It therefore cannot give
another member of $J$; this also proves that each orbit has length
$N$.

Every such rotated word has at most $D$ nonzero digits. Its value
is at most $p^N-p^{N-D}$. Consequently, if $J\ne\varnothing$,
the reduced polynomial $T_N$ is nonzero and has degree at most
$p^N-p^{N-D}$. Its positive-degree coefficients are nonzero
because the exponent orbits just described are disjoint.
The Frobenius hypothesis, applied also to rational points over
$\mathbb F_{p^N}$, says that this polynomial vanishes at all but
at most $B$ elements of $\mathbb F_{p^N}$. Choosing
$p^{N-D}>B$ contradicts the elementary bound on the number of
roots of a nonzero polynomial.

It follows that $J=\varnothing$. For a degree-$n$ extension of
$k$, the trace of $c$ is $n\operatorname{Tr}_{k/\mathbb F_p}(c)$.
The Frobenius hypothesis holds over every sufficiently large
such extension, so $\operatorname{Tr}_{k/\mathbb F_p}(c)=0$.
The image of $z\mapsto z^p-z$ on $k$ is exactly the kernel of
this trace, and the Artin--Schreier class of $c$ is therefore
zero. This excludes a nontrivial order-$p$ character and proves
the finite-image assertion.

For a finite coefficient ring, the image of a rank-one monodromy
character is finite abelian, so the preceding argument applies.
For an $\ell$-adic lisse sheaf, realize it over a finite extension
of $\mathbb Q_\ell$. Its continuous monodromy on the profinite
group $\pi_1(Y)$ has compact image and preserves a lattice.
All reductions of that lattice have trivial monodromy by the
finite coefficient assertion. Their inverse limit, and hence
the original sheaf, is trivial. This argument uses only Kummer
and Artin--Schreier theory on the affine line and polynomial
identities over finite fields.
\end{proof}

Let $X$ be a smooth relative curve over $Y=\mathbb A^1_k$, let $z=0$ define a section, and let $\mathcal D$ be a lisse rank-one sheaf on its complement, tamely ramified along that section. 

\begin{lemma}[Frobenius traces of tame-symbol lines]\label{lem:tame-symbol-line}
There is a lisse rank-one sheaf $\langle\mathcal D,z\rangle$ on $Y$, called the \emph{tame-symbol line}, whose geometric Frobenius eigenvalue at a closed point $y\in Y$ is the value at $z$ of the local character corresponding to the fibre of $\mathcal D$ at $y$. The construction commutes with parameter base change, and compatible finite coefficient reductions define its $\ell$-adic version.
\end{lemma}
\begin{proof}
With finite coefficients, the tame inertia image has order prime to three, so choose an even integer $n$, prime to three, divisible by that order. Abhyankar's lemma extends the pullback of $\mathcal D$ on the cover $v^n=-z$ to a lisse sheaf $\mathcal D_n$ across $v=0$. Put $\langle\mathcal D,z\rangle=\mathcal D_n|_{v=0}$~\cite[Section~1.7.8]{Del80}.

If $n$ divides $n'$, the map $v=w^{n'/n}$ identifies the two restrictions by uniqueness of the lisse extension. Passing to a common multiple proves independence of $n$. Pulling back the cover and its lisse extension shows that this line commutes with parameter base change. Compatible finite coefficient reductions give the $\ell$-adic line.

At a closed point $y$ of $Y$, put $F_y=k(y)((z))$ and $E_y=F_y(v)$, with $v^n=-z$, and let $\chi_y$ be the quasi-character of $F_y^\times$ corresponding to the fibre of $\mathcal D$. Under local reciprocity the pulled-back character is $\chi_y\circ\Nm_{E_y/F_y}$ and is unramified. Since $n$ is even, $\Nm_{E_y/F_y}(v)=z$, so its value at geometric Frobenius is $\chi_y(z)$, as claimed.
\end{proof}

\begin{lemma}[Character evaluation in a family]\label{lem:character-evaluation-family}
Let $Y=\mathbb A^1_k$, and let $\mathcal L$ be a lisse rank-one sheaf on a punctured neighborhood of a section of a smooth relative curve over $Y$, with uniformly bounded Swan conductor. If $g$ is a Laurent series along the section whose valuation is constant on $Y$, there is a lisse rank-one sheaf $\operatorname{Ev}_{\mathcal L}(g)$ on $Y$ whose Frobenius eigenvalue at every closed point $y$ is the value of the character attached to $\mathcal L_y$ at $g_y$. The construction is compatible with finite extensions of the constant field.
\end{lemma}
\begin{proof}
Choose a local parameter $v$ along the section and write $g=v^ju$, where $j\in\Z$ is constant and $u$ is a unit. For each closed point $y\in Y$, put $F_y=k(y)((v))$ and let $\chi_y:F_y^\times\to\C^\times$ be the quasi-character corresponding by local reciprocity to the fibre of $\mathcal L$. Let $c$ bound the geometric Swan conductors. Work first with finite coefficients. Choose an integer $N>c$ with $N\equiv1\pmod3$. The three maps
\[
 z=v^Nu,\qquad z=v^N,\qquad z=v^{N+1}
\]
are finite locally free near their sections and finite etale on sufficiently small punctured neighborhoods. Indeed successive division gives a free basis $1,v,\ldots,v^{N-1}$ for the first map, and its derivative is $v^{N-1}(Nu+vu')$, whose parenthesized factor is a unit along the section. The other two maps are treated in the same way; both $N$ and $N+1$ are prime to three.

For one of these maps $z=f(v)$, take finite-etale corestriction of the frame torsor of $\mathcal L$. This gives a lisse rank-one sheaf $\mathcal C_f$ on the punctured target neighborhood, compatible with base change. It is corestriction of a rank-one torsor, not the determinant of a direct image. Local reciprocity identifies its fibre character with the restriction of $\chi_y$ along $k(y)((z))\hookrightarrow k(y)((v))$. A target principal unit pulls back to depth at least $N>c$, so this character is tame. The same bound applies at the geometric generic parameter, so $\mathcal C_f$ is tamely ramified along $z=0$. Put
\[
 T_{\mathcal L}(f)=\langle\mathcal C_f,z\rangle.
\]
By Lemma~\ref{lem:tame-symbol-line}, this line has Frobenius value $\chi_y(f_y)$ and commutes with base change. Define
\[
 \operatorname{Ev}_{\mathcal L}(g)=
 T_{\mathcal L}(v^Nu)\otimes T_{\mathcal L}(v^N)^{-1}
 \otimes\left(T_{\mathcal L}(v^{N+1})\otimes T_{\mathcal L}(v^N)^{-1}\right)^{\otimes j}.
\]
Negative tensor powers mean duals. Its value is $\chi_y(u_y)\chi_y(v)^j$. Lemma~\ref{lem:unified-affine-detection} proves independence and multiplicativity as isomorphism classes, also after a finite constant-field extension. Compatible finite coefficient reductions give the integral $\ell$-adic statement. The conductor bound permits replacing a formal $g$ by a sufficiently long finite jet.
\end{proof}

\subsection{Deformation of the cubic parameter}\label{subsec:cubic-deformation}
By Proposition~\ref{prop:critical-normalization}, it suffices to treat normalized adapted cubic data. For the rest of this section fix such data $(E,\beta,\xi)$ over $F$ with $m=-v_E(\beta)>3$ and $3\nmid m$, and put $\pi=\pi(E,\beta,\xi)$. Put $b=t\beta$ and let $\Gamma$ be the quasi-character defined by the first formula in~\eqref{eq:Fourier-construction}. Write $E=k((u))$ and normalize $u$ so that $b=b_0u^{3-m}$, with $b_0\in k^\times$.

By Lemma~\ref{lem:full-Witt-quadratic-depth}, choose a standard polar Witt representative $\boldsymbol a\in W_{n_{\mathrm W}}(E)$ of the wild part of $\Gamma$ and retain the complementary tame factor. Write $m-1=3^{a_W}m_0$, with $3\nmid m_0$. Choose an integer $s\ge\max(n_{\mathrm W},a_W+1)$ and replace $\boldsymbol a$ by $\operatorname V^{s-n_{\mathrm W}}\boldsymbol a\in W_s(E)$. Put $Y=\mathbb A^1_{k,x}$ and $\mathcal R_Y=k[x][[u]][u^{-1}]$. In this family, differentiation of Laurent series means continuous $k[x]$-linear differentiation in $u$, so $dx=0$. Equation~\eqref{eq:Witt-differential}, interpreted with relative differentials over $k[x]$, defines $D_s:W_s(\mathcal R_Y)\to\mathcal R_Y\,du$; the filtration is defined by the same coordinate inequalities using the $u$-adic order. Define
\[
\boldsymbol a_x=\boldsymbol a+\operatorname V^{s-1-a_W}[x u^{-m_0}],
\qquad \beta_x=\frac{u}{m}\frac{D_s\boldsymbol a_x}{du}.
\]
Here $[xu^{-m_0}]\in W_{a_W+1}(\mathcal R_Y)$ is the Teichmueller representative, and the sum is taken in $W_s(\mathcal R_Y)$. The leading coefficient of $\beta_x$ is constant and nonzero, so $\beta_x$ is a unit of $\mathcal R_Y$. Put $t_x=b/\beta_x$.

On $\operatorname{Spec}\mathcal R_Y$, let $\mathcal L_{\boldsymbol a_x}$ be the rank-one eigensheaf of the Artin--Schreier--Witt cover
\[
 \operatorname{Fr}(\boldsymbol Z)-\boldsymbol Z=\boldsymbol a_x
\]
for the character $W_s(\F_3)\simeq\Z/3^s\Z\to\C^\times$, $1\mapsto\exp(2\pi i/3^s)$. Let $\mathcal T_\Gamma$ be the tensor product of the constant Frobenius line and the Kummer sheaf determined by the fixed complementary tame character of $\Gamma$, as in the construction of $\mathcal A_\chi$ in Subsection~\ref{subsec:rank-one-Fourier-determinants}. Put $\mathcal L_\Gamma=\mathcal T_\Gamma\otimes\mathcal L_{\boldsymbol a_x}$. Let $\mathcal K_{\mathcal R_Y}(-m\beta_x)$ be the quadratic Kummer sheaf, namely the $(-1)$-eigensummand of the direct image of the constant sheaf under the double cover $w^2=-m\beta_x$. Define the rank-one sheaf
\[
\mathcal L_\xi=\mathcal L_\Gamma\AS_\Psi(\beta_x)\mathcal K_{\mathcal R_Y}(-m\beta_x)^{-1}.
\]
For each closed point $y\in Y$, use subscripts $y$ for specialization at $y$. Put $E_y=k(y)((u))$ and $F_y=k(y)((t))$, with the embedding $F_y\hookrightarrow E_y$ given by $t\mapsto t_y$. Let $\Gamma_y$ and $\xi_y$ be the quasi-characters of $E_y^\times$ corresponding by local reciprocity to the fibres $(\mathcal L_\Gamma)_y$ and $(\mathcal L_\xi)_y$, respectively. Let $\Sigma_y$ denote the Weil representation $\Sigma(E_y,\beta_y,\xi_y)$ defined by~\eqref{eq:Fourier-construction} for these specialized data.

\begin{proposition}[Deformation of normalized cubic data]\label{prop:cubic-deformation}
There is a nonempty open subset $Y^\circ\subset Y$ such that, for every closed point $y\in Y^\circ$, the extension $E_y/F_y$ is separable, totally ramified cubic, with different exponent three, and $\Sw_{E_y}(\xi_y)=m-1$. These fibres are adapted and satisfy
\begin{equation}\label{eq:unified-generic-adaptedness}
\xi_y(1+z)=\psi_{E_y}\bigl(\beta_y(z-z^2/2)\bigr)
\quad(z\in\mathfrak p_{E_y}^{\lfloor m/2\rfloor}).
\end{equation}
Their supercuspidal representations are $\pi_y=\pi(E_y,\beta_y,\xi_y)$, and the datum at $x=0$ is adapted and defines $\pi_0\simeq\pi$. For each closed point $y\in Y^\circ$,
\begin{equation}\label{eq:unified-generic-induction}
\Sigma_y=\delta_{E_y/F_y}\otimes\Ind_{W_{E_y}}^{W_{F_y}}\xi_y.
\end{equation}
\end{proposition}
\begin{proof}
We work first over $\mathcal R_Y$. Since $3\nmid m$, only the last Witt coordinate of $\boldsymbol a$ can have weight $m$. Write $g\in k^\times$ for its coefficient at $u^{-m}$. Then $\beta_0=-gu^{-m}+O(u^{1-m})$. The differential of the added vector is
\[
 (xu^{-m_0})^{3^{a_W}-1}d(xu^{-m_0})
 =-m_0x^{3^{a_W}}u^{-m}du.
\]
Thus $\beta_x=\beta_0-(m_0/m)x^{3^{a_W}}u^{1-m}$, and both $\beta_x$ and $t_x=b/\beta_x$ are invertible in $\mathcal R_Y$. We claim that
\begin{equation}\label{eq:unified-exact-residual-vector}
\begin{gathered}
\boldsymbol c_x=\boldsymbol a_x+\operatorname V^{s-1}(\beta_x)
 \in\operatorname{fil}_{m-1}W_s(\mathcal R_Y),\\
D_s\boldsymbol c_x=-\beta_x\,d\log t_x.
\end{gathered}
\end{equation}
Indeed, in $\boldsymbol c_0$ the leading last-coordinate terms cancel by ordinary addition. The vector added to $\boldsymbol a$ and the last-coordinate correction $\operatorname V^{s-1}(\beta_x-\beta_0)$ both lie in $\operatorname{fil}_{m-1}$. This filtration is additive over the relative ring by the weighted homogeneity of the Witt addition polynomials. Also $u\,db=-mb\,du$, so $db=-t_xD_s\boldsymbol a_x$. Differentiating $b=t_x\beta_x$ and using $D_s\boldsymbol c_x=D_s\boldsymbol a_x+d\beta_x$ proves the second identity.

Every specialization has $v_u(t_y)=3$ and $v_u(\beta_y)=-m$. The first equality gives a totally ramified cubic extension, and the second implies $F_y[\beta_y]=E_y$. The vector $\boldsymbol c_y$ represents $\xi_y$ on principal units. Put $j=\lfloor m/2\rfloor$. Since $3j>m-1$, Lemma~\ref{lem:full-Witt-quadratic-depth} and~\eqref{eq:unified-exact-residual-vector} give, for $z\in\mathfrak p_{E_y}^j$,
\[
 \xi_y(1+z)=\psi_0\!\left(\Tr_{k(y)/\F_3}\Res_u
       \left(\beta_y(z-z^2/2)\frac{dt_y}{t_y}\right)\right).
\]
This is the trace phase for $\beta_y(z-z^2/2)$, by~\eqref{eq:connection-residue-identity} with $x=t_y$. In particular the formula holds even if $t_y'=0$. At depth $\lceil m/2\rceil$ the quadratic term is trivial, since $v_u(t_y'/t_y)\geq0$. These are the unit restrictions of the adapted model of Subsection~\ref{subsec:adapted-character-model}. They give the simple character on $U_{E_y}^1U_{\mathfrak a}^{j+1}$ by the formula there, and in even depth the additional linear restriction at depth $j$ gives adaptedness. Lemma~\ref{lem:adapted-character-parametrization} supplies $\pi_y$. At $x=0$ the critical parameter and the character are the original normalized ones, since Verschiebung preserves the differential and the character. Thus the original inducing line works at zero, by Proposition~\ref{prop:critical-normalization} and the change of embedding in Proposition~\ref{prop:near-embedding-full-type}.

Division gives
\[
 t_x=-\frac{b_0}{g}u^3(1+l_xu+\cdots),\qquad
 l_x=l_0-\frac{m_0}{mg}x^{3^{a_W}}.
\]
The open $Y^\circ=\{l_x\ne0\}$ contains at least one of $0,1$. On it $v_u(t_y')=3$, so the extension is separable with different exponent three. The differential $D_s\boldsymbol c_y$ has order $-m$. The unit formula is trivial at depth $m$ and nontrivial at depth $m-1$, by nondegeneracy of the residue trace pairing. Thus $\Sw_{E_y}(\xi_y)=m-1$, and the displayed unit formula gives~\eqref{eq:unified-generic-adaptedness}, hence~\eqref{eq:sep-deep-quadratic} with $w=1$.

Fix $y\in Y^\circ$. For the Legendre calculation replace $\boldsymbol a_y$ by $\operatorname V\boldsymbol a_y$ of length $s+1$. Add a constant Witt vector with first coordinate of absolute trace one, compensating by its inverse character in the tame factor. The resulting vector $\boldsymbol A$ has unchanged differential and filtration bound. Its character has order $3^{s+1}$, since the $3^s$-th power is the Artin--Schreier character of its first coordinate. Thus it gives a cyclic trivializing extension of that degree. We may also twist $\Gamma_y$ by a constant line $\nu$ so that $\Gamma_y\nu$ has finite image, by making its value on $u$ equal to one. With $B_y=k(y)((b^{-1}))$, its induction to $W_{B_y}$ is irreducible of rank $m-3$ and Swan conductor $m$ by Lemma~\ref{lem:Fourier-basic-properties}.

The functions $b$ and $1/t_y$ are rational in $u$, since the original polar coordinates are Laurent polynomials. We have
\[
 D_{s+1}\boldsymbol A+t_y^{-1}db=0,\qquad
 uD_{s+1}\boldsymbol A=m\beta_y\,du.
\]
The logarithmic derivative orders $v_u(ub'/b)$ and $v_u(ut_y'/t_y)$ are zero and one, respectively, and the remaining Legendre inequality is $3<m$. Hence~\cite[Theorem~3.9]{AS10} gives the induction from $E_y$ of the line
\[
 \Gamma_y\nu\,\chi_{b/t_y}\,
 \mathcal K_{E_y}\!\left(-\frac12\frac{d(1/t_y)}{db}\right)
\]
tensored with the Gaussian line $\mathcal Q$.

The formula from~\cite[Theorem~3.9]{AS10} is the local
Legendre-transform formula.  Its proof in Sections~5.1--5.4
uses the local nearby-cycle calculation of Proposition~4.3
and the rank calculation of Proposition~5.2.  The latter has
the ramification-theoretic proof in Appendix~B,
Proposition~B.6.  Thus this application is independent of the
determinant--epsilon identities considered later in Section~9
of that paper.

The Artin--Schreier factors cancel. The two Kummer factors have product with parameter
\[
 (-m\beta_y)\left(-\frac12\frac{d(1/t_y)}{db}\right)
 =\frac{ut_y'}{2t_y^3}\equiv\frac{ut_y'}{2t_y}\pmod{E_y^{\times2}}.
\]

To identify this class, write the Eisenstein polynomial of $u$ as
$P(Z)=Z^3-\sum_{i=0}^2 c_i(t)Z^i$ and put $M=\sum_i c_i'(t_y)u^i$. Differentiation gives $P'(u)=Mt_y'$. Since $tc_i'(t)\equiv c_i(t)\pmod{t^2}$, we have $Mt_y\equiv u^3\pmod{u^6}$. The discriminant of the power basis is $-\Nm_{E_y/F_y}(P'(u))$. On pulling back to $E_y$ its square class is $-P'(u)$, since pullback on square classes is an isomorphism for a totally ramified odd-degree extension of odd residue characteristic and norm is its inverse. As $2=-1$ in $k(y)$ and principal units are squares, this is precisely the class of $ut_y'/(2t_y)$. Thus the remaining Kummer character is the pullback of $\delta_{E_y/F_y}$.

Both inductions are along totally ramified extensions, so the same constant twist $\nu$ passes through induction and the local Fourier transform. Removing it and cancelling $\mathcal Q$ against $\mathcal Q^{-1}$ in~\eqref{eq:Fourier-construction} gives~\eqref{eq:unified-generic-induction} by the projection formula.
\end{proof}

\subsection{Fourier cohomology and base change}\label{subsubsec:cohomological-families}
Use the fields $E_y/F_y$ and local Fourier representations $\Sigma_y$ of Subsection~\ref{subsec:cubic-deformation}. Fix a quasi-character $\nu$ of $F^\times$ and, at each closed point $y\in Y$, put $\nu_y=\nu\circ \Nm_{F_y/F}$. Put $d=\Sw_F(\nu)$, $S=\max(m,3d)$, $N=S+3$.

\begin{proposition}[Fourier determinant families]\label{prop:Fourier-determinant-families}
The representations $\Sigma_y$ are irreducible of dimension three and Swan conductor $m$, and $\Sw_{F_y}(\Sigma_y\nu_y)=S$ at every closed point $y\in Y$.

There is a lisse rank-one sheaf $\delta_\Sigma$ on the relative punctured $t$-neighborhood over $Y$ whose fibre at $y$ is $\det\Sigma_y$; its geometric Swan conductors are at most $\lfloor m/3\rfloor$. There is also a lisse rank-one sheaf $\mathcal D_{x,\nu}$ on the relative punctured $z$-neighborhood whose fibre at $y$ is $\det\mathcal F^{(0,\infty)}(\Sigma_y\nu_y)$, where the Fourier transform has rank $N$. These constructions commute with parameter base change and compatible finite coefficient change.
\end{proposition}
\begin{proof}
Put $r=m-3$. The leading coefficient of the polar Witt parameter $\boldsymbol a_x$ is nonzero at every geometric parameter, and $\gcd(r,m)=1$. The tame-induction and Fourier arguments of Lemma~\ref{lem:Fourier-basic-properties} therefore apply fibrewise, giving irreducibility, rank three, and Swan conductor $m$. Lemma~\ref{lem:single-break} gives $\Sw_{F_y}(\Sigma_y\nu_y)=S$, since the break $m/3$ differs from $d$.

Extend $\mathcal L_\Gamma$ by its polar Witt polynomial and fixed tame and constant factors to a sheaf $\mathcal A_\Gamma$ on $Y\times\mathbb G_{m,X}$, with $X=1/u$. Let $p_s:Y\times\mathbb G_{m,X}\times\mathbb A^1_s\to Y\times\mathbb A^1_s$ be the projection, and let $\operatorname{pr}_{Y,X}$ project the same product to $Y\times\mathbb G_{m,X}$. Define the sheaf on $Y\times\mathbb A^1_s$ by
\[
 \mathcal H=R^1(p_s)_!
 \bigl(\operatorname{pr}_{Y,X}^*\mathcal A_\Gamma
       \otimes\AS_\Psi(b_0sX^r)\bigr).
\]
For a geometric point $(y,s)$ valued in an algebraically closed field $\Omega$, its stalk is $H_c^1(\mathbb G_{m,\Omega,X},(\mathcal A_\Gamma)_y\otimes\AS_\Psi(b_0sX^r))$. A subscript $y$ on a relative sheaf will denote its restriction to the parameter fibre at $y$. Define the morphism $\iota:Y\times\mathbb G_{m,t}\to Y\times\mathbb A^1_s$ by $\iota(x,t)=(x,1/t)$, and put $\mathcal H^t=\iota^*\mathcal H$.
At $X=\infty$ the sheaf $\mathcal A_\Gamma\otimes\AS_\Psi(b_0sX^r)$ has Swan conductor $m$ for every $s\in\mathbb A^1(\bar k)$; at $X=0$ its germ is tame. The constant-conductor criterion~\cite[Theorem~2.1.1 and Corollary~2.1.2]{Lau81}, applied after extension by zero to $\mathbb P^1_X$, makes $\mathcal H$ a lisse sheaf of rank $m$ on $Y\times\mathbb A^1_s$. Proper base change gives compatibility with parameter base change. The wild germ eliminates $H_c^2$, and $H_c^0=0$. Let $T_0$ be the tame local Fourier contribution from $X=0$, a representation of $W_F$ of rank $r$, and write $T_{0,y}$ and $\mathcal Q_y$ for the unramified base changes of $T_0$ and $\mathcal Q$ to $F_y$. At $t=0$, stationary phase gives, in the Grothendieck group of local Weil representations,
\begin{equation*}
 \left.\mathcal H^t_y\right|_{\operatorname{Spec}F_y}
 =T_{0,y}+\mathcal Q_y\otimes\Sigma_y.
\end{equation*}
The Weil action on $T_0$ is independent of $x$. In $k[x,t,t^{-1}][[X]]$, the polar Witt vector together with the Fourier kernel has every coordinate in the ideal $(X)$. Denote this vector by $\boldsymbol f$. The $X$-adically convergent Witt sum $\boldsymbol h=-\sum_{j\ge0}\operatorname{Fr}^j(\boldsymbol f)$ satisfies $\operatorname{Fr}(\boldsymbol h)-\boldsymbol h=\boldsymbol f$ and has every coordinate in $(X)$. It is the unique such solution: the difference of two solutions is Frobenius-fixed, and the first nonzero coordinate would satisfy $z^3=z$ with positive $X$-adic order. This is impossible. For the specialization map $\operatorname{sp}_y:k[x]\to k(y)$ and a residue-field automorphism $\gamma$, the defining sum gives
\[
 \operatorname{sp}_y(\boldsymbol h)
 =-\sum_{j\ge0}\operatorname{Fr}^j(\operatorname{sp}_y\boldsymbol f),\qquad
 \gamma(\boldsymbol h)
 =-\sum_{j\ge0}\operatorname{Fr}^j(\gamma\boldsymbol f).
\]
These are the unique solutions with coordinates in $(X)$ for the specialized and conjugate torsors. The resulting trivialization therefore respects their arithmetic actions. The remaining tame and constant factors are the fixed factors of $\Gamma$. At $t=\infty$, the first family extends lisse. Regard the fixed Weil factors as sheaves on the punctured $t$-neighborhood and pull them back along the parameter space $Y$. Then
\[
 \delta_\Sigma=\det\mathcal H^t\otimes(\det T_0)^{-1}\otimes\mathcal Q^{-3}
\]
is a lisse rank-one sheaf on the relative punctured $t$-neighborhood, with fibre $\det\Sigma_y$ at every closed point $y$. Its Swan conductors are bounded by $\lfloor m/3\rfloor$, by Lemma~\ref{lem:single-break}.

Let $\mathcal N_\nu$ be the polar Witt--Kummer extension of $\nu$ on $\mathbb G_{m,t}$. Let $p_z:Y\times\mathbb G_{m,t}\times\mathbb G_{m,z}\to Y\times\mathbb G_{m,z}$ be the projection, and let $\operatorname{pr}_{Y,t}$ and $\operatorname{pr}_t$ be the projections from its domain to $Y\times\mathbb G_{m,t}$ and $\mathbb G_{m,t}$. Define
\begin{equation}\label{eq:unified-second-family}
 \mathcal J_\nu=R^1(p_z)_!
 \bigl(\operatorname{pr}_{Y,t}^*\mathcal H^t
       \otimes\operatorname{pr}_t^*\mathcal N_\nu
       \otimes\AS_\Psi(t/z)\bigr).
\end{equation}
For a geometric point $(y,z)$ valued in an algebraically closed field $\Omega$, proper base change gives
\[
 (\mathcal J_\nu)_{(y,z)}\simeq
 H_c^1(\mathbb G_{m,\Omega,t},
       \mathcal H_y^t\otimes\mathcal N_\nu\otimes\AS_\Psi(t/z)).
\]
For the integrand in~\eqref{eq:unified-second-family}, the Swan conductor at $t=0$ is $rd+S$. At $t=\infty$ the kernel has slope one and the other factors are tame or lisse, so the Swan conductor of this integrand is $m$. These values are constant on $Y\times\mathbb G_{m,z}$. The constant-conductor criterion~\cite[Theorem~2.1.1 and Corollary~2.1.2]{Lau81} therefore proves lissity and base change. The compact-support Euler characteristic is $-(rd+S+m)$, so degree-one concentration gives $\operatorname{rank}\mathcal J_\nu=rd+S+m$. At $z=0$, stationary phase identifies the local Weil representation of each fibre $\mathcal J_{\nu,y}$, in the Grothendieck group, with
\begin{equation}\label{eq:unified-second-stationary-phase}
 \left.\mathcal J_{\nu,y}\right|_{\operatorname{Spec}k(y)((z))}
 =\mathcal F^{(0,\infty)}(T_{0,y}\nu_y)
 +\mathcal Q_y\otimes\mathcal F^{(0,\infty)}(\Sigma_y\nu_y).
\end{equation}
The first term is fixed of rank $r(d+1)$; the second has rank $N$. On the relative punctured $z$-neighborhood define
\[
 \mathcal D_{x,\nu}
 =\det\mathcal J_\nu\otimes
  \bigl(\det\mathcal F^{(0,\infty)}(T_0\nu)\bigr)^{-1}
  \otimes\mathcal Q^{-N},
\]
where the fixed determinant and $\mathcal Q$ are pulled back from the punctured $z$-neighborhood over $k$. Taking determinants in~\eqref{eq:unified-second-stationary-phase} identifies its fibre at $y$ with $\det\mathcal F^{(0,\infty)}(\Sigma_y\nu_y)$.

These assertions may be made coefficientwise in a finite extension of $\Q_\ell$, $\ell\ne3$. Reduction preserves nontrivial wild characters and their Swan conductors, since their orders are powers of three. For the compactly supported complexes defining $\mathcal H$ and $\mathcal J_\nu$, parameter base change, finite Tor dimension and change of coefficients follow from~\cite[Expos\'e~XVII, 5.2.6, 5.2.8--5.2.10 and 5.3.6]{SGA4III}. On each geometric fibre after reduction, $H_c^0=0$ since $\mathbb G_m$ is connected and nonproper. At infinity the first integrand has break $m$ and the second has only break one. Thus neither has geometric coinvariants, so $H_c^2=0$ by duality.

For the local Fourier transform $\mathcal F^{(0,\infty)}$ with
finite coefficients, see~\cite[Definition~3.3 and Proposition~3.4(1)--(4),
pp.~14641--14642]{Tak23}. Parts~(1) and~(2) give compatibility
with coefficient change and arbitrary base change, respectively.
In particular the fixed transform above commutes with extension of the field of constants.
For a finite free input, part~(3) gives local constancy when the total dimension after reduction is locally constant, and
part~(4) preserves Tor amplitude $[0,0]$. We use no comparison
of epsilon factors from that paper.

Let $\Lambda$ be a finite local coefficient ring, with maximal ideal $\mathfrak m$ and residue field $k_\Lambda$, and let $C^\bullet$ be either compactly supported complex at a geometric point of its base. Choose a bounded complex $P^\bullet$ of finite free $\Lambda$-modules representing $C^\bullet$. A unit entry of a differential splits off a contractible summand $\Lambda\xrightarrow{1}\Lambda$. Repeating this operation gives a homotopy-equivalent complex $Q^\bullet$ with
\[
 d^i(Q^i)\subset\mathfrak m Q^{i+1},\qquad
 H^i(C^\bullet\otimes_\Lambda^{\mathbf L}k_\Lambda)
 =Q^i\otimes_{\Lambda} k_\Lambda.
\]
The degree-one concentration just established and Nakayama's lemma imply $Q^i=0$ for $i\ne1$. Hence $H^1(C^\bullet)\simeq Q^1$ is finite free, and for every finite coefficient $\Lambda$-algebra $\Lambda'$,
\[
 H^1(C^\bullet\otimes_\Lambda^{\mathbf L}\Lambda')
 \simeq H^1(C^\bullet)\otimes_\Lambda\Lambda'.
\]

For an unramified rank-one Weil representation $\mathcal U$ of $W_{F_y}$, the projection formula for the local Fourier transform gives
\[
 \det\mathcal F^{(0,\infty)}(\Sigma_y\nu_y\otimes\mathcal U)
 \simeq\det\mathcal F^{(0,\infty)}(\Sigma_y\nu_y)
       \otimes\mathcal U^{\otimes N}.
\]
Thus an arbitrary unramified twist may first be removed to obtain integral coefficients and then restored by the factor $\mathcal U^{\otimes N}$.
\end{proof}

\subsection{Specialization of determinants and twisted epsilon factors}
\begin{theorem}[Determinant and local factors of the Fourier parameter]\label{thm:unified-large-conductor-comparison}
Let $(E,\beta,\xi)$ be normalized adapted minimal cubic data over $F=k((t))$, with $m=-v_E(\beta)>3$ and $3\nmid m$. The Weil representation $\Sigma(E,\beta,\xi)$ defined by~\eqref{eq:Fourier-construction} has determinant $\xi|_{F^\times}$ and matches $\pi(E,\beta,\xi)$ in the sense of~\eqref{eq:combined-matching}.
\end{theorem}
\begin{proof}
For every closed point $y\in Y^\circ$, Proposition~\ref{prop:cubic-deformation} supplies adapted data with $w=d_{E_y/F_y}-2=1$ and the arithmetic identity~\eqref{eq:unified-generic-induction}. Since $m>3$ and $\lfloor(m+1-w)/2\rfloor=\lfloor m/2\rfloor$, equation~\eqref{eq:unified-generic-adaptedness} verifies~\eqref{eq:sep-deep-quadratic}. Theorem~\ref{thm:sep-deep} therefore proves~\eqref{eq:combined-matching} for $(\Sigma_y,\pi_y)$.

Fix a quasi-character $\nu$, and use $S,N,F_y,\nu_y$ and the determinant families of Proposition~\ref{prop:Fourier-determinant-families}. Every slope of a local $(0,\infty)$ transform is less than one~\cite[Theorem~2.4.3(i)(b)]{Lau87}. Its determinant is rank one and has no break at or above one; integrality of rank-one breaks therefore makes it tame. This applies to every geometric fibre of $\mathcal D_{x,\nu}$. Lemma~\ref{lem:tame-symbol-line} consequently gives a lisse line $\langle\mathcal D_{x,\nu},z\rangle$ on $Y$. Lemma~\ref{lem:character-evaluation-family} also applies to $\delta_\Sigma\otimes\mathcal N_\nu^{\otimes3}$. Consequently
\[
 \mathcal E_\nu=\langle\mathcal D_{x,\nu},z\rangle\otimes
 \operatorname{Ev}_{\delta_\Sigma\otimes\mathcal N_\nu^{\otimes3}}(t)^{-1}
\]
is lisse on $Y$. Theorem~\ref{thm:unified-cubic-epsilon-bridge} gives its Frobenius value at a closed point $y$ as
\[
 (-1)^N|k(y)|^{N/2}\Delta_{F_y}(\Sigma_y\nu_y,\psi_{dt/t}).
\]
By Lemma~\ref{lem:full-Witt-quadratic-depth}, choose a standard polar Witt representative $\boldsymbol a_\nu\in W_{n_{\mathrm W,\nu}}(F)$ of a wild $\nu$ whose differential has pole order $d+1$, where $d=\Sw_F(\nu)$, and define $c_\nu$ by $D_{n_{\mathrm W,\nu}}\boldsymbol a_\nu=-c_\nu\,dt/t$; put $c_\nu=0$ for tame $\nu$. Retain the complementary tame factor. Set
\[
 X_x=\beta_x+c_\nu(t_x),\qquad
 \mathcal L_\Theta=\mathcal L_\xi\otimes t_x^*\mathcal N_\nu,\qquad
 R_x=\Res_u(X_x\,dt_x/t_x).
\]
Since $m\ne3d$, the valuation of $X_x$ is the constant $-S$ and its leading coefficient is a unit on $Y$. The fibres of $\mathcal L_\Theta$ have bounded conductor. The residue $R_x$ is regular in $x$, since only finitely many coefficients of Laurent series with unit denominators contribute. These assertions apply also when $t_x$ is inseparable.

Let $g_\nu$ be the residual Gaussian factor of Theorem~\ref{thm:general-automorphic-factors} over $k$, equal to one when no residual Gaussian occurs. At a closed point $y\in Y$, put $\Psi_y=\Psi\circ\Tr_{k(y)/k}$, and let $g_{\nu,y}$ be the corresponding Gaussian factor over $k(y)$. Let $\Theta_y$ be the quasi-character of $E_y^\times$ corresponding to the fibre of $\mathcal L_\Theta$. For $y=0$ and for $y\in Y^\circ$, the adapted representation $\pi_y$, with $\pi_0=\pi$, is already constructed. Theorem~\ref{thm:general-automorphic-factors}, with the rank-one stationary formula when $3d>m$, gives the scalar identity on these fibres
\[
 \Delta_{F_y}(\pi_y\nu_y)
 =\Theta_y(X_y)^{-1}\Psi_y(R_y)g_{\nu,y}.
\]
For $d>0$, Lemma~\ref{lem:full-Witt-quadratic-depth} applies at the stationary depth $j=\lceil d/2\rceil$, since $3j>d$, and gives the quadratic character formula with no additional linear term. Tame twists are trivial on principal units. The leading coefficients of $\beta_x$ and $c_\nu$ are fixed, so every residual quadratic coefficient is fixed in the family. Let $\mathcal U_\nu$ be the geometrically constant rank-one sheaf on $Y$ with geometric Frobenius eigenvalue $(-1)^Nq^{N/2}g_\nu$ over $k$, constructed as follows. If no residual Gaussian occurs, $N$ is even and $\mathcal U_\nu=\overline\Q_\ell(-N/2)$. Otherwise let $\gamma_\nu\in k^\times$ be the coefficient of the residual quadratic form and put $\epsilon_\nu=1$ when $3d<m$ and $\epsilon_\nu=3$ when $3d>m$. Thus $g_\nu=G_k(\gamma_\nu)^{\epsilon_\nu}$, and put
\[
 \mathcal U_\nu=
 H_c^1(\mathbb A^1_{\bar k},\AS_\Psi(\gamma_\nu w^2))^{\otimes \epsilon_\nu}
 \otimes\overline\Q_\ell(-(N-\epsilon_\nu)/2).
\]
The parity of $N$ is that of $\epsilon_\nu$. This fixes the Gaussian signs over every finite residue extension. Thus
\[
 \mathcal A_\nu=\mathcal U_\nu\otimes
       \operatorname{Ev}_{\mathcal L_\Theta}(X_x)^{-1}\otimes\AS_\Psi(R_x)
\]
is a lisse realization of the normalized automorphic expression on all of $Y$.

The quotient $\mathcal E_\nu\otimes\mathcal A_\nu^{-1}$ has Frobenius one at every closed point of $Y^\circ$. Lemma~\ref{lem:unified-affine-detection} makes it trivial. At $x=0$, Proposition~\ref{prop:near-embedding-full-type} identifies the adapted datum with the original type. Evaluation there proves the equality of the central local constants for every $\nu$.

For the determinant, fix $g(t)\in k'((t))^\times$ over a finite extension $k'/k$. Apply Lemma~\ref{lem:character-evaluation-family} to
\[
 \operatorname{Ev}_{\delta_\Sigma}(g(t)),\qquad
 \operatorname{Ev}_{\mathcal L_\xi}(g(t_x)).
\]
Their Frobenius values agree on $Y^\circ$ by the generic determinant identity. Lemma~\ref{lem:unified-affine-detection} therefore makes them equal at $x=0$. Varying $g$ gives the full character equality $\det\Sigma=\xi|_{F^\times}$. Finally $\Sw_F(\Sigma\nu)=\Sw_F(\pi\nu)=S$, so equality at the central point gives every complex $s$ in~\eqref{eq:combined-matching}; determinant equality gives additive-character scaling.
\end{proof}

\section{Tame descent and the equal-characteristic comparison}\label{sec:unified-initial-conductors}
For $m=1,2$, we compare the Weil representation $\Sigma(E,\beta,\xi)$ defined by~\eqref{eq:Fourier-construction} over $F=k((t))$ with the representations obtained from the norm-pulled cubic data over tame extensions of $F$. Over the extensions of degrees four and thirteen used below, their Swan conductors exceed three. After normalizing the transported data by Proposition~\ref{prop:critical-normalization}, which preserves the supercuspidal and Fourier representations, we apply Theorem~\ref{thm:unified-large-conductor-comparison}. %The comparison uses the geometry of one quartic component, without evaluating its cohomology as an induced character. Tame extensions of coprime degrees then give the determinant and all twisted local factors over the original field.

%Fix normalized adapted cubic data $(E,\beta,\xi)$ over $F=k((t))$, as in Proposition~\ref{prop:critical-normalization}, with $m=-v_E(\beta)\in\{1,2\}$. %That proposition preserves both $\pi(E,\beta,\xi)$ and $\Sigma(E,\beta,\xi)$, so the resulting comparison gives Theorem~\ref{thm:equal-characteristic-comparison} for arbitrary adapted cubic data.

\subsection{A cohomological model for the Fourier parameter}\label{subsec:initial-Fourier-component}
The local Fourier transform in~\eqref{eq:Fourier-construction} has source field $B$ and target field $F=k((t))$; its kernel is $\AS_\Psi(b/t)$. Put $S=\operatorname{Spec}\mathcal O_F$. Fix an algebraic closure $\bar F$ of $F$, with residue field $\bar k$. Geometric generic and special fibres below mean base change to $\operatorname{Spec}\bar F$ and $\operatorname{Spec}\bar k$, respectively.

Let $f:\mathcal X\to S$ be a model of a smooth $F$-curve after a proper modification that is an isomorphism on the generic fibre, and complete along its proper exceptional fibre $Y\subset\mathcal X_k$. Let $\mathcal M$ be a rank-one lisse $\overline\Q_\ell$-sheaf on the complement of the horizontal poles in the generic fibre, extended by zero across those poles. Write $R\Psi_f\mathcal M$ for its geometric nearby-cycle complex on $\mathcal X_{\bar k}$, formed from $\mathcal M|_{\mathcal X_{\bar F}}$ over the strict henselization of $S$, with its $W_F$-action.

\begin{lemma}[Component maps for Fourier cohomology]\label{lem:Fourier-component-maps}
Suppose an open exceptional component $Z\simeq\mathbb A^1_{k}$ has a smooth neighborhood on which $\mathcal M$ extends lisse with reduction $\mathcal L$. There are component maps
\begin{equation}\label{eq:arithmetic-component-maps}
H_c^1(Z_{\bar k},\mathcal L)\longrightarrow H^1\!\left(Y_{\bar k},(R\Psi_f\mathcal M)|_{Y_{\bar k}}\right)\longrightarrow H^1(Z_{\bar k},\mathcal L).
\end{equation}
The composite is the compact-support map. If $\mathcal L=\AS_\Psi(P)$ for a polynomial $P$ of degree two or four with nonzero leading coefficient, this composite is an isomorphism, and $H_c^1(Z_{\bar k},\mathcal L)$ has dimension one or three, respectively. Its map to the middle group is a split injection. Contributions from disjoint components have zero cross-composites.
\end{lemma}
\begin{proof}
Put $A=(R\Psi_f\mathcal M)|_{Y_{\bar k}}$ and let $j:Z_{\bar k}\hookrightarrow Y_{\bar k}$ be the open immersion. Smooth base change gives an isomorphism $s:j^*A\xrightarrow{\sim}\mathcal L$. Under the two adjunctions $j_!\dashv j^*$ and $j^*\dashv Rj_*$, the maps $s^{-1}$ and $s$ give
\[
 j_!\mathcal L\longrightarrow A\longrightarrow Rj_*\mathcal L.
\]
The composite corresponds under the second adjunction to the canonical identification $j^*j_!\mathcal L\simeq\mathcal L$, since $ss^{-1}=1$. Taking $H^1$ on the proper fibre gives the maps $i_Z,r_Z$ of~\eqref{eq:arithmetic-component-maps} and $r_Zi_Z=\operatorname{can}_Z$, the compact-support map. For disjoint opens $Z,Z'$ the corresponding composite is zero, since $j^*(j_{Z'})_!=0$.

More generally, suppose $P$ has positive degree $d$ prime to three. At infinity the Artin--Schreier character has Swan conductor $d$, since the leading pole of $P$ is prime to three. Thus it has no inertia invariants, and the boundary sequence gives injectivity of $\operatorname{can}_Z$. We have $H_c^0=0$ by nonproperness and $H_c^2=0$ by duality and the nontrivial inertia action. The Grothendieck--Ogg--Shafarevich formula~\cite[Theorem~2.2.1.2]{Lau87} gives
\[
 \dim H_c^1(Z_{\bar k},\AS_\Psi(P))=d-1.
\]
The same calculation for $-P$ and Poincare duality give dimension $d-1$ for ordinary $H^1$ with phase $P$. Hence $\operatorname{can}_Z$ is bijective, with the asserted dimensions for $d=2,4$. The maps $\operatorname{can}_Z^{-1}r_Z$ retract the $i_Z$ and vanish on the other disjoint summands, so together they split the direct sum of the component maps.
\end{proof}

\begin{proposition}[Quartic component of the Fourier parameter]\label{prop:quartic-component-comparison}
Let $(E,\beta,\xi)$ be normalized cubic data with $m=-v_E(\beta)\in\{1,2\}$. After a finite extension $F'/F$, there is a smooth affine exceptional component $Z\simeq\mathbb A^1_{k_{F'}}$ for the integrand in~\eqref{eq:Fourier-construction} such that both maps~\eqref{eq:arithmetic-component-maps} are isomorphisms. With the rank-one factors and Gaussian normalization of~\eqref{eq:Fourier-construction}, its compactly supported first cohomology is $\Sigma(E,\beta,\xi)|_{W_{F'}}$.

The component has a chart $\widetilde u=u(1+x)$, $x=x_c+s_0z$, where $u$ is a critical point satisfying $t=b(u)/\beta(u)$. Normalize the valuation by $v(u)=1$. Let $P_0(x)=Ax^4+Jx^3+Bx^2$ be the degree-two through degree-four part of the wild phase $f_\Gamma(u(1+x))+\beta(u)(1+x)^{3-m}$, where $f_\Gamma$ is the polar Artin--Schreier parameter of $\Gamma$. The chart satisfies
\[
 v(x_c)=2m/9,\qquad v(s_0)=m/4,\qquad As_0^4=1,
\]
and, with $q_{x_c}=Bx_c-Ax_c^3$,
\begin{equation}\label{eq:quartic-centering-general}
 P_0(x_c+z)=P_0(x_c)+Az^4+Bz^2+(q_{x_c}z)^3-q_{x_c}z.
\end{equation}
\end{proposition}
\begin{proof}
Write $b=b_0u^{3-m}$ as in Subsection~\ref{subsec:fourier-construction}. In a standard polar vector of weight $m<3$, every coordinate except the last is zero. Thus $\Gamma=\tau\chi_{f_\Gamma}$ with $\tau$ tame, and for suitable $g_0\in k^\times$, $g_1\in k$ we have
\[
 h=g_0u^{-m},\qquad d=g_1u^{-1},\qquad
 f_\Gamma=h+d,\qquad \beta=-h+d,
\]
where $g_1=0$ for $m=1$. The last equality follows from $\beta=(u/m)f_\Gamma'(u)$ in Proposition~\ref{prop:critical-normalization}. Choose a critical point $u$ with $t=b(u)/\beta(u)$ in a finite extension, using the given embedding of $F$ in $E$. A purely inseparable part of this extension is understood through the equivalence of etale sites. Normalize the extended valuation by $v(u)=1$.

On writing $\widetilde u=u(1+x)$, the phase takes the form
\[
 \Phi(x)=f_\Gamma(u(1+x))+\beta(1+x)^{3-m}
        =C+P_0(x)+x^5\frac{\mu+\nu x}{(1+x)^2}.
\]
Indeed, multiplication by $(1+x)^2$ gives in characteristic three
\[
 \begin{array}{c|rrrrrr}
 m&C&A&J&B&\mu&\nu\\ \hline
 1&0&-\beta&\beta&0&\beta&\beta\\
 2&-d&\beta&-(h+d)&d&-d&-\beta
 \end{array}
\]
with $P_0(x)=Ax^4+Jx^3+Bx^2$. In both cases
\[
 v(A)=v(J)=-m,\qquad v(B)\geq-m/2,\qquad
 v(\mu),v(\nu)\geq-m.
\]

Adjoin a root $x_c$ of $A^3w^9-B^3w^3+Aw+J$ and a solution $s_0$ of $As_0^4=1$, and denote the resulting finite extension of $F$ by $F'$. The centre polynomial has derivative $A$. Its equation gives $q_{x_c}^3=J+Ax_c$, which proves~\eqref{eq:quartic-centering-general} by expansion. For $v(w)=r$, the two middle terms have valuations strictly above $\min(-3m+9r,-m)$. Thus $-3m+9v(x_c)=-m$. Similarly a nonzero difference $w$ of centres satisfies $A^3w^9-B^3w^3+Aw=0$. Unless $r=m/4$, one of the two outside terms has strictly smaller valuation than both others. Hence
\[
 v(x_c)=2m/9,\qquad v(s_0)=m/4,\qquad
 v(x_c'-x_c)=m/4\quad(x_c'\ne x_c).
\]

Put $b_c=u(1+x_c)$ and $r_0=us_0$. Both lie in the maximal ideal of $\mathcal O_{F'}$. In the blow-up of the source model at $(\widetilde u-b_c,r_0)$, take the chart
\[
 \widetilde u=b_c+r_0z=u(1+x_c+s_0z).
\]
Its ring is $\mathcal O_{F'}[z]$, so it is smooth, and the whole affine special fibre $Z$ lies over $\widetilde u=0$. Use the proper modification and complete along the exceptional fibre as above. In the completed chart ring $x=x_c+s_0z$ has valuation $2m/9$ and $1+x$ is a unit. Thus the remainder $\mathcal R=x^5(\mu+\nu x)/(1+x)^2$ has valuation at least $m/9>0$. The equation $w^3-w=\mathcal R$ has a unique solution reducing to zero, namely $w=-\sum_{j\geq0}\mathcal R^{3^j}$. Set
\[
 \kappa=C+P_0(x_c),\qquad H=q_{x_c}s_0z+w,\qquad
 P(z)=z^4+Bs_0^2z^2.
\]
Then $\Phi(x)=\kappa+P(z)+H^3-H$ and $v(Bs_0^2)\geq0$. Translation of the Artin--Schreier coordinate by $-H$ extracts the base line $\AS_\Psi(\kappa)$ and leaves the lisse model with reduction
$\AS_\Psi(z^4+\overline{Bs_0^2}z^2)$. The tame factor $\tau$ pulls back from its value at $u$ on this chart, since the prime-to-three roots of $1+x$ reducing to one exist uniquely. We retain both extracted lines with their Weil actions.

Before Gaussian normalization the middle group in~\eqref{eq:arithmetic-component-maps} is the first nearby cohomology at $\widetilde u=0$ for this integrand. Indeed the finite source map $\widetilde u\mapsto b_0\widetilde u^{3-m}$ has just this point above zero. Finite proper base change and the projection formula place the induced character in the local Fourier kernel. The special stalk is zero by extension by zero, so the nearby group gives the local vanishing cycles. Equivalently, in stationary phase the tame germ at source infinity and the smooth nonzero finite branches contribute nothing~\cite[Proposition~2.3.3.1(iii)]{Lau87}. Proper base change for the modification and smooth base change on the chart give the two component maps~\cite[Section~4.15]{AS10}. By Lemma~\ref{lem:Fourier-basic-properties} the middle space has dimension three. Lemma~\ref{lem:Fourier-component-maps} gives a bijective composite between spaces of dimension three. Thus both maps are isomorphisms. Restoring $\mathcal Q^{-1}$ gives $\Sigma(E,\beta,\xi)|_{W_{F'}}$.

We record also the effect of changing the chart by $g\in W_F$. Its disk $D$ in the source is given by $v(\widetilde u-b_c)\geq v(r_0)$, or $v(x-x_c)\geq m/4$. A distinct translate has the same radius and is disjoint. On a common proper refinement the cross-composite would then be zero by Lemma~\ref{lem:Fourier-component-maps}, whereas it is a composite of isomorphisms. Thus $gD=D$. In the coordinate $z$ the action is
\[
 z\longmapsto z'=\frac{g(b_c)-b_c}{r_0}+\frac{g(r_0)}{r_0}g(z),
\]
an integral affine change with unit slope. If $\alpha^3-\alpha=\kappa$, the translation on the coordinate obtained by subtracting $\alpha+H$ has additive part
\[
 g(\alpha)-\alpha+g(H(z))-H(z').
\]
Its cube minus itself is $P(z')-g(P(z))$, which is integral. Hence the translation is integral as well, since a negative valuation would be tripled. These coordinate changes act on the reduced cover. Functoriality of the two adjunctions gives the asserted comparison with the extracted lines and their actions, as in Lemma~\ref{lem:component-equivariance}.
\end{proof}

\begin{lemma}[Equivariance of component comparisons]\label{lem:component-equivariance}
Let $V_1,V_2$ be local Fourier representations of $W_F$, and let $D$ be a $W_F$-stable henselian disk. Suppose the full integrands $\mathcal I_1,\mathcal I_2$ are defined on $D$ and there is an isomorphism
\[
 \iota_D:\mathcal I_1|_D\xrightarrow{\sim}\mathcal I_2|_D
\]
such that $g(\iota_D)=\iota_D$ for every $g\in W_F$. If the component maps~\eqref{eq:arithmetic-component-maps} are isomorphisms, the induced isomorphism $V_1\simeq V_2$ is $W_F$-equivariant.
\end{lemma}
\begin{proof}
Let $C_i$ be the component cohomology of $\mathcal I_i|_D$, including the extracted constant, tame, and normalization factors, and let
\[
 j_i:C_i\xrightarrow{\sim}V_i
\]
be the component maps. The isomorphism $\iota_D$ induces an isomorphism $\iota_C:C_1\to C_2$. For $g\in W_F$, functoriality of adjunction and proper and smooth base change gives
\[
 g_i\circ j_i=j_i\circ g_{C_i}\qquad(i=1,2),
 \qquad
 g_{C_2}\circ\iota_C=\iota_C\circ g_{C_1}.
\]
Hence, for $\phi=j_2\iota_Cj_1^{-1}$,
\[
 g_2\phi
 =j_2g_{C_2}\iota_Cj_1^{-1}
 =j_2\iota_Cg_{C_1}j_1^{-1}
 =\phi g_1.
\]
Thus $\phi$ is $W_F$-equivariant.
\end{proof}

\subsection{Tame extension of the Fourier parameter}

\begin{proposition}[Tame extension of the Fourier construction]\label{prop:conceptual-tame-compatibility}
Let $(E,\beta,\xi)$ be normalized cubic data with $m=1$ or $2$. Let $a\ge4$ be an integer satisfying $a\equiv1\pmod3$, and set
\[
 T_a=k((\varpi_a)),\quad t=\varpi_a^a,\quad E_a=E\otimes_FT_a,\quad
 \xi_a=\xi\circ \Nm_{E_a/E}.
\]
The algebra $E_a$ is a totally ramified cubic field over $T_a$, and the transported data $(E_a,\beta,\xi_a)$ are adapted. Then
\[
 \Sigma(E,\beta,\xi)|_{W_{T_a}}\simeq\Sigma(E_a,\beta,\xi_a)
\]
as Weil representations. Both sides have dimension three and Swan conductor $am$ over $T_a$.
\end{proposition}
\begin{proof}
If the irreducible cubic defining a separable $E/F$ becomes reducible over $T_a$, it has a root $\alpha\in T_a$. Then $3=[F(\alpha):F]$ divides $[T_a:F]=a$, contrary to $3\nmid a$. If $E/F$ is purely inseparable, it is linearly disjoint from the separable extension $T_a/F$. Thus $E_a$ is a field and $[E_a:F]=3a$. Since
\[
 3\mid e(E_a/F),\qquad a\mid e(E_a/F),\qquad e(E_a/F)\le3a,
\]
one has $e(E_a/F)=3a$. Consequently $e(E_a/E)=a$, $e(E_a/T_a)=3$, and all residue degrees are one. In particular $E_a/E$ is totally tamely ramified.

Put $\psi_{T_a}=\psi_F\circ\Tr_{T_a/F}$. We first check adaptedness. For $y\in\mathfrak p_E^{\lceil m/2\rceil}$ the defining condition gives
\[
 \xi(1+y)=\psi_F(\Tr_{E/F}(\beta y)),
\]
using the adapted condition at the middle layer when $m=2$. For $x\in\mathfrak p_{E_a}^{\lceil am/2\rceil}$ write
\[
 \Nm_{E_a/E}(1+x)=1+\Tr_{E_a/E}x+R(x).
\]
Each conjugate of $x$ has extended $E$-valuation at least $m/2$. Thus $\Tr_{E_a/E}x\in\mathfrak p_E^{\lceil m/2\rceil}$ and $R(x)\in\mathfrak p_E^m$. Now $\beta R(x)$ is integral and $\Tr_{E/F}(\mathcal O_E)\subset\mathfrak p_F$, as is seen by reducing the multiplication trace modulo $\mathfrak p_F$ on the three successive residue lines. It follows that
\[
 \xi_a(1+x)=\psi_F\bigl(\Tr_{E/F}(\beta\Tr_{E_a/E}x)\bigr)
 =\psi_{T_a}\bigl(\Tr_{E_a/T_a}(\beta x)\bigr).
\]
This calculation includes the inseparable case. Since $v_{E_a}(\beta)=-am$, the two prescriptions on $U_{E_a}^1$ and $U_{\mathfrak a_a}^{\lfloor am/2\rfloor+1}$ agree on the intersection, where $\mathfrak a_a$ is the order of the $E_a$-lattice chain. When $am$ is even the displayed formula also gives the condition at depth $am/2$. This proves adaptedness.

Let $t_E\in E$ be the image of $t$ under the cubic embedding, and let $s_E\in E_a$ be the image of $\varpi_a$ under $T_a\hookrightarrow E_a$. Then $s_E^a=t_E$. The source map and character defining $\Sigma(E_a,\beta,\xi_a)$ are
\[
 b_a=s_E\beta,\qquad
 \Gamma_a=\xi_a\chi_{-\beta}\mathcal K_{E_a}(-am\beta).
\]
Since $am>3$, the construction uses the $(\infty,\infty)$ transform.

The source map $b_a$ has valuation $3-am$, prime to three. Since $a=1$ in $k$, $\Gamma_a$ is the pullback of $\Gamma$, including its Kummer and unramified factors, and has Swan conductor $am$. Lemma~\ref{lem:Fourier-basic-properties}, with induction degree $am-3$ and $\gcd(am,am-3)=1$, gives irreducibility on inertia and Swan conductor $am$ for the induction. The same lemma gives rank three and Swan conductor $am$ for $\Sigma(E_a,\beta,\xi_a)$. These are also the rank and Swan conductor of $\Sigma(E,\beta,\xi)|_{W_{T_a}}$ by tame restriction.

We now compare the Weil actions. For a source variable $v$, write $t_E(v)=b(v)/\beta(v)$. Use the embedding $F=k((t))\hookrightarrow T_a=k((\varpi_a))$ defined by $t\mapsto\varpi_a^a$. On the chart of Proposition~\ref{prop:quartic-component-comparison}, after this extension of scalars, write $\widetilde u=u(1+x)$ with $x=x_c+s_0z$ and $t_E(u)=t$, and put
\[
 \eta_t=t_E(\widetilde u)/t-1.
\]
Since $v(x_c)=2m/9$ and $v(s_0)=m/4$, this chart has $v(x)\ge2m/9$. If $m=1$, then $\eta_t=x^3$. If $m=2$, writing the polar parameter of $\Gamma$ as $g_0\widetilde u^{-2}+g_1\widetilde u^{-1}$ gives
\[
 t_E(\widetilde u)=\frac{b_0\widetilde u^3}{-g_0+g_1\widetilde u},\qquad
 \eta_t=\frac{x^3-cx}{1+cx},\qquad
 c=\frac{g_1u}{-g_0+g_1u},\quad v(c)\ge1.
\]
The denominator is a unit, so in both cases
\[
 v(\eta_t)\ge2m/3.
\]
In the completed affine chart the equation
\[
 \rho^a=1+\eta_t
\]
has a unique solution reducing to $1$ on the exceptional component, since $a$ is invertible. It selects the sheet $s_E=\varpi_a\rho$ of the finite source cover. Indeed the quotient $(\rho^a-1)/(\rho-1)$ is a unit at $\rho=1$, so this sheet is open and closed over the henselian chart. By proper base change for the finite map and the projection formula we may compute the second Fourier cohomology on the $\widetilde u$-line with the finite direct image from the cover. We use inclusion and projection of the summand belonging to this sheet in the component maps~\eqref{eq:arithmetic-component-maps}. Their composite on this summand is again the canonical map from compactly supported to ordinary cohomology.

On the selected sheet, the integrand defining $\Sigma(E,\beta,\xi)|_{W_{T_a}}$ and the integrand defining $\Sigma(E_a,\beta,\xi_a)$ are respectively
\[
 \xi_a\mathcal K_{E_a}(-m\beta)\AS_\Psi\bigl(\beta(\rho^a-1)\bigr),
 \qquad
 \xi_a\mathcal K_{E_a}(-am\beta)\AS_\Psi\bigl(\beta(\rho-1)\bigr).
\]
Their Kummer factors agree. Since $\rho\equiv1$ and $(\rho^a-1)/(\rho-1)$ is a unit, the equation $\rho^a=1+\eta_t$ gives $v(\rho-1)=v(\eta_t)\ge2m/3$. Put $n_a=(a-1)/3$. Then $v(\rho^{n_a}-1)\ge2m/3$, and the exact identity
\[
 \rho^a-\rho=\rho(\rho^{n_a}-1)^3
\]
gives
\[
 v\bigl(\beta(\rho^a-\rho)\bigr)\ge-m+3(2m/3)=m>0.
\]
On the henselian chart, the finite etale equation $z_0^3-z_0=\beta(\rho^a-\rho)$ has a unique section reducing to zero. Translation by that section identifies these two pulled-back Fourier integrands, including their extracted constant characters. The construction commutes with finite coefficient change and automorphisms of the coefficient field.

Let $D$ be the disk in the source coordinate $\widetilde u$ given by $v(\widetilde u-u(1+x_c))\ge1+m/4$. The maps for the first integrand are isomorphisms by Proposition~\ref{prop:quartic-component-comparison}. In particular $D$ is stable under $W_{T_a}$. Indeed a distinct translate of $D$ is disjoint from it, and on a common refinement Lemma~\ref{lem:Fourier-component-maps} would give a split injection from two spaces of dimension three into one of dimension three. The residual sheaf on the selected sheet is the same quartic sheaf. Its canonical map is an isomorphism, and the second Fourier cohomology also has dimension three. Hence both component maps for the selected sheet are isomorphisms.

For $g\in W_{T_a}$ and $y\in D$, the equations for the two sections, with their prescribed reductions, give
\[
 \rho(gy)=g(\rho(y)),\qquad z_0(gy)=g(z_0(y)).
\]
Indeed $t_E(y)$ and $\beta(y)$ are given by functions over $k$, and $g$ fixes $\varpi_a$. The first equality shows that $g$ preserves the selected sheet. The second shows that the translation $Y\mapsto Y-z_0$ commutes with transport. More explicitly, with $H=q_{x_c}s_0z+w$ as in the proof of Proposition~\ref{prop:quartic-component-comparison}, the correction in the second chart is $H-z_0$. Regarding $H$ as a function on $D$, we have
\[
 g\bigl(H(y)-z_0(y)\bigr)-(H(gy)-z_0(gy))
 =g(H(y))-H(gy).
\]
Thus Lemma~\ref{lem:component-equivariance} identifies the two Weil actions, with the extracted base character and tame line restored.

Finally $d\log t=a\,d\log\varpi_a=d\log\varpi_a$, and the residue field is unchanged. Both normalizations therefore use the same unramified factor $\mathcal Q^{-1}$. This gives the asserted isomorphism.
\end{proof}

\subsection{Coprime tame descent of local factors}

\begin{lemma}[Induction constants for odd-degree normal closures]\label{lem:odd-closure-induction-constant}
Let $T/F$ be a finite separable extension whose normal closure has odd degree. Then
\[
 \delta_{T/F}=1,
 \qquad \lambda_{T/F}(\psi_F)=1.
\]
\end{lemma}
\begin{proof}
The permutation representation $P=\Ind_{W_T}^{W_F}1$ factors through a finite group $G$ of odd order. Its determinant is a sign character and is therefore trivial. Every nontrivial irreducible representation $\rho$ of $G$ is distinct from its dual. Indeed the trace of the interchange of factors on $(\rho\otimes\rho)^G$ is
\[
 \frac1{|G|}\sum_{g\in G}\tr\rho(g^2)=0,
\]
since squaring permutes $G$. If $\rho$ were self-dual, that space would be one-dimensional and the interchange would act by $1$ or $-1$, a contradiction. The nontrivial constituents of the self-dual representation $P$ thus occur in distinct dual pairs with equal multiplicities. Equation~\eqref{eq:epsilon-duality} gives
\[
 \Delta_F(\rho,\psi_F)\Delta_F(\rho^\vee,\psi_F)
       =\det\rho(-1)=1,
\]
because the determinant has odd order. The trivial constituent also has central local constant one, so multiplicativity gives $\Delta_F(P,\psi_F)=1$. We already have $\delta_{T/F}=1$, and since $\Delta_T(1,\psi_T)=1$, the definition gives $\lambda_{T/F}(\psi_F)=\Delta_F(P,\psi_F)/\Delta_T(1,\psi_T)=1$. Thus both assertions of the lemma are proved.
\end{proof}

For $a=4$ or $13$ put $T_a=k((\varpi_a))$, with $t=\varpi_a^a$, and construct $\pi_a$ from the adapted data in Proposition~\ref{prop:conceptual-tame-compatibility}.

\begin{lemma}[Transfer of the matrix local factor]\label{lem:matrix-factor-tame-transfer}
Let $m=1$ or $2$, let $\nu$ be a quasi-character of $F^\times$, and put $\nu_a=\nu\circ \Nm_{T_a/F}$. With the trace additive character on $T_a$, one has
\[
 \Delta_{T_{13}}(\pi_{13}\nu_{13})=\Delta_F(\pi\nu)^{13},
 \qquad
 \frac{\Delta_{T_4}(\pi_4\nu_4)}{\Delta_F(\pi\nu)^4}\in\mu_4.
\]
\end{lemma}
\begin{proof}
Put $d=\Sw_F(\nu)$. For $d>0$, Lemma~\ref{lem:full-Witt-quadratic-depth} supplies a standard polar Witt representative $\boldsymbol a_\nu\in W_{n_{\mathrm W,\nu}}(F)$ of the wild part of $\nu$; define $c\in F$ by $D_{n_{\mathrm W,\nu}}\boldsymbol a_\nu=-c\,dt/t$. For tame $\nu$, put $c=0$. Proposition~\ref{prop:conceptual-tame-compatibility} supplies the adapted norm-pulled data. Since $a\equiv1\pmod3$, the equality $dt/t=d\varpi_a/\varpi_a$ makes $c$ the same differential coefficient for $\nu_a$. For a wild character of Swan conductor $n$, Lemma~\ref{lem:full-Witt-quadratic-depth} applies at depth $\lceil n/2\rceil$, since $3\lceil n/2\rceil>n$; here $n=d$ over $F$ and $n=ad$ over $T_a$. Together with Theorem~\ref{thm:general-automorphic-factors} and Lemma~\ref{lem:stationary}, it gives~\eqref{eq:conceptual-matrix-factor} with $X=\beta+c$ and $g_F,g_{T_a}\in\mu_4$. These are the quadratic factor in~\eqref{eq:general-automorphic-core} when $3d<m$, and the cube of the rank-one Gaussian when $3d>m$, with value $1$ in the corresponding odd parity. Lemma~\ref{lem:norm-pullback-local-constants} proves the degree-four assertion. The norm-pulled characters include the value $\Nm_{T_4/F}(\varpi_4)=-t$.

For $a=13$, parity is unchanged and the residue field remains $k$. When $3d<m$ and $m$ is odd, both Gaussian factors are one. When $3d<m$ and $m=2$, Proposition~\ref{prop:conceptual-tame-compatibility} makes $E_{13}/E$ totally ramified of degree thirteen with the same residue field. Choose uniformizers $u$ of $E$ and $w$ of $E_{13}$; then $u/w^{13}$ is a unit, so $u=d_0w^{13}$ times a principal unit for some $d_0\in k^\times$. If $\beta=c_\beta u^{-m}+O(u^{1-m})$, then its expansion in $w$ has leading coefficient $c_\beta d_0^{-m}$. Since $m=2$, the factor $d_0^{-m}$ is a square, so these Gaussians agree. When $3d>m$, the leading residue of $c(\varpi_{13}^{13})\varpi_{13}^{13d}$ is that of $c(t)t^d$. Odd $d$ gives no Gaussian, while even $d$ gives the same rank-one Gaussian and hence the same cube. Thus $g_{T_{13}}=g_F=g_F^{13}$, since $13\equiv1\pmod4$. This proves the exact degree-thirteen identity.
\end{proof}

\begin{theorem}[Equal-characteristic comparison]\label{thm:equal-characteristic-comparison}
Let $(E,\beta,\xi)$ be adapted minimal totally ramified cubic data over $F=k((t))$ with positive Swan conductor $m$ prime to three. Put $\pi=\pi(E,\beta,\xi)$. Then the Weil representation $\Sigma(E,\beta,\xi)$ defined by~\eqref{eq:Fourier-construction} is irreducible of dimension three and satisfies
\[
 \det\Sigma(E,\beta,\xi)=\omega_\pi=\xi|_{F^\times},\qquad
 \varepsilon(s,\Sigma(E,\beta,\xi)\otimes\nu,\psi_F)
 =\varepsilon(s,\pi\otimes(\nu\circ\det),\psi_F)
\]
for every quasi-character $\nu$ and every $s\in\C$. Both standard $L$-factors are one.
\end{theorem}
\begin{proof}
Proposition~\ref{prop:critical-normalization} preserves the supercuspidal representation and the Fourier construction, so we may assume the data normalized. Rank and irreducibility follow from Lemma~\ref{lem:Fourier-basic-properties}. For $m>3$, apply Theorem~\ref{thm:unified-large-conductor-comparison}. Suppose $m=1$ or $2$.

For $a=4,13$, let $(E_a,\beta,\xi_a)$ be the adapted data of Proposition~\ref{prop:conceptual-tame-compatibility} and put $\pi_a=\pi(E_a,\beta,\xi_a)$. Apply Proposition~\ref{prop:critical-normalization} over $T_a$ to obtain normalized adapted data $(E_{a,c},\beta_{a,c},\xi_{a,c})$. The two propositions give
\[
\begin{gathered}
 \pi(E_{a,c},\beta_{a,c},\xi_{a,c})\simeq\pi_a,\\
 \Sigma(E_{a,c},\beta_{a,c},\xi_{a,c})
 =\Sigma(E_a,\beta,\xi_a)
 \simeq\Sigma(E,\beta,\xi)|_{W_{T_a}}.
\end{gathered}
\]
Their Swan conductor $am$ is prime to three and exceeds three, so Theorem~\ref{thm:unified-large-conductor-comparison} proves~\eqref{eq:combined-matching} for $(\Sigma(E,\beta,\xi)|_{W_{T_a}},\pi_a)$. Since normalization preserves $\pi_a$, its central character is
\[
 \xi_{a,c}|_{T_a^\times}=\omega_{\pi_a}
 =\xi_a|_{T_a^\times}
 =(\xi|_{F^\times})\circ\Nm_{T_a/F}.
\]
The last equality is extension of scalars for the norm, also when $E/F$ is inseparable. The quotient $\det\Sigma(E,\beta,\xi)/(\xi|_{F^\times})$ is therefore trivial on Weil subgroups of indices four and thirteen. Its order divides both indices and hence is one. This proves the full determinant identity.

The normal closure of $T_{13}/F$ has odd degree: the thirteenth roots of unity lie in $\F_{27}$, so it is contained in $k_3((\varpi_{13}))$, where $[k_3:k]=3$. This is a Galois extension of $F$ of degree $39$. Lemma~\ref{lem:odd-closure-induction-constant} therefore gives
\begin{equation}\label{eq:degree-thirteen-constants}
 \delta_{T_{13}/F}=1,\qquad \lambda_{T_{13}/F}(\psi_F)=1.
\end{equation}

Fix $\nu$ and put
\[
 \sigma_\nu=\Sigma(E,\beta,\xi)\otimes\nu,\qquad
 R=\Delta_F(\sigma_\nu)/\Delta_F(\pi\nu).
\]
The restriction of $\sigma_\nu$ to wild inertia is irreducible and nontrivial, since this holds for $\Sigma(E,\beta,\xi)$ and is preserved by a character twist. Apply Lemma~\ref{lem:tame-local-constant-restriction}. For $T_{13}/F$, equation~\eqref{eq:degree-thirteen-constants}, the higher-conductor comparison, and Lemma~\ref{lem:matrix-factor-tame-transfer} give
\[
 \Delta_F(\sigma_\nu)^{13}
 =\Delta_{T_{13}}(\sigma_\nu|_{W_{T_{13}}})
 =\Delta_{T_{13}}(\pi_{13}\nu_{13})
 =\Delta_F(\pi\nu)^{13}.
\]
Thus $R^{13}=1$.

For $T=T_4$, let $B_\nu$ represent the inverse refined Swan class of $\sigma_\nu$. Since $\lambda_{T/F}(\psi_F)\in\mu_4$ by Lemma~\ref{lem:tame-local-constant-restriction}, the tame-restriction formula gives
\[
 \Delta_F(\sigma_\nu)^4
 =\lambda_{T/F}(\psi_F)^{-1}\delta_{T/F}(B_\nu)
                         \Delta_T(\pi_4\nu_4).
\]
Since $\delta_{T/F}(B_\nu)\in\{1,-1\}$, Lemma~\ref{lem:matrix-factor-tame-transfer} gives $R^4\in\mu_4$, hence $R^{16}=1$. Together with $R^{13}=1$, this gives $R=1$. This proves the local-constant identity for every quasi-character. The representations $\sigma_\nu$ and $\pi\nu$ both have Swan conductor $\max(m,3\Sw_F(\nu))$, so the identity holds for every complex $s$; determinant equality gives additive-character scaling. 
\end{proof}

\part{The mixed-characteristic case}

\section{Corrected induction from the parameter field}\label{sec:mixed-strict}
Assume that $F$ has mixed characteristic $(0,3)$, put $e=v_F(3)$, and retain the additive character $\psi_F$ fixed in the Introduction. Let $\pi$ be a supercuspidal representation of $G=\GL_3(F)$ with positive Swan conductor $m$ prime to three. Proposition~\ref{prop:minimal-cubic-types} supplies a minimal simple character $\theta:H^1\to\C^\times$ occurring in $\pi$, and the adapted-parameter result recalled in Subsection~\ref{subsec:adapted-character-model} supplies a parameter $\alpha$ to which $\theta$ is adapted. Put $E_0=F[\alpha]$ and $w=d_{E_0/F}-2$.

\begin{theorem}[Corrected cubic induction]\label{thm:mixed-strict}
If $m>2w$, there are a parameter $\beta$ for the same simple character $\theta$, a cubic field $E=F[\beta]$ of wild different $w$, and a quasi-character $\xi:E^\times\to\C^\times$ in the compact-induction model of $\pi$ with the following property. For these data put $\kappa_\beta=1$ when $m>3w$, and otherwise let $\kappa_\beta$ be the correction character of Lemma~\ref{lem:correction-character-properties}. The representation
\[
 \sigma=\delta_{E/F}\otimes\Ind_{W_E}^{W_F}(\xi\kappa_\beta)
\]
is irreducible, with Swan conductor $m$ and determinant $\omega_\pi$, and matches $\pi$ in the sense of~\eqref{eq:combined-matching}.
\end{theorem}
For $m>3w$, Proposition~\ref{prop:sep-normal-form} supplies the required adapted data, and Theorem~\ref{thm:sep-deep} proves the assertion with $\kappa_\beta=1$. We prove the remaining range $2w<m<3w$.  

\Needspace{6\baselineskip}
\subsection{The correction character}
\subsubsection{Construction of the correction character}\label{subsec:finite-correction}
\begin{lemma}[Different and uniformizer norm]\label{lem:cubic-different-norm}
Let $E/F$ be a totally ramified cubic extension, put $w=d_{E/F}-2$, and let $\varpi_E$ be a uniformizer of $E$. Then
\begin{equation}\label{eq:mixed-different-bound}
 w\leq3e,\qquad \Nm_{E/F}(\varpi_E)/\varpi_E^3\in U_E^w.
\end{equation}
\end{lemma}
\begin{proof}
In the Eisenstein polynomial $f_{\varpi_E}(X)=X^3+a_2X^2+a_1X-\Nm_{E/F}(\varpi_E)$, the finite valuations of $3\varpi_E^2$, $2a_2\varpi_E$, and $a_1$ are distinct modulo three. Thus the valuation of the derivative gives $w\leq3e$. The norm assertion follows because $v_E(a_2/\varpi_E)$ and $v_E(a_1/\varpi_E^2)$ are at least $w$.
\end{proof}

\begin{lemma}[Correction character]\label{lem:correction-character-properties}
Let $E/F$ be totally ramified cubic, put $w=d_{E/F}-2$, and assume $2w\leq m<3w$ and $3\nmid m$. Let $\beta\in E$ satisfy $v_E(\beta)=-m$, and choose a uniformizer $\varpi_E$ such that $\beta=[a]\varpi_E^{-m}$ for some $a\in k^\times$. Put $n_\kappa=3w-m$ and $R=\lfloor n_\kappa/3\rfloor$. Then
\begin{equation}\label{eq:finite-character-precision}
 n_\kappa+1\leq3e,\qquad R+1\leq e.
\end{equation}
There are unique coefficients $W_i,D_i\in k$ for $0\leq i\leq R$ satisfying
\begin{equation}\label{eq:strict-additive-jets}
 \psi_F([z]\Nm_{E/F}(\varpi_E)^{-i})=\Psi(W_i z),\qquad
 \psi_E([z]\varpi_E^{-w-i})=\Psi(D_i z)\quad(z\in k).
\end{equation}
Here $W_0=1$, and $D_0$ is the derivative residue in~\eqref{eq:sep-residue-data}. Define
\begin{equation}\label{eq:finite-character-series}
 \begin{gathered}
 W(T)=\sum_{i=0}^R W_iT^i,\qquad
 D(U)=U^w\sum_{i=0}^R D_iU^i,\qquad
 \widetilde\beta(U)=aU^{-m},\\
 \frac{mW(U^3)^2}{\widetilde\beta(U)D(U)^3}
   =\sum_{j\in\mathbf Z}h_jU^j,\qquad
 H(U)=\sum_{j<0}h_jU^j.
 \end{gathered}
\end{equation}
For $y\in U_E^1$, let $\widetilde y(U)\in1+Uk[U]$ represent $y$ modulo $\mathfrak p_E^{n_\kappa+1}$ under $[z]\mapsto z$, $\varpi_E\mapsto U$. The prescriptions
\begin{equation}\label{eq:strict-kappa}
 \kappa_\beta(y)=\Psi\bigl(-\Res_U H(U)d\log\widetilde y(U)\bigr),
 \qquad \kappa_\beta(\varpi_E)=1,\qquad
 \kappa_\beta([z])=1\quad(z\in k^\times)
\end{equation}
define a quasi-character of $E^\times$, independent of the lift, with
\[
 \Sw_E(\kappa_\beta)=3w-m,\qquad
 \kappa_\beta|_{U_F^1}=1,\qquad \kappa_\beta(\beta)=1.
\]
Its leading-unit value is
\[
 \kappa_\beta(1+[z]\varpi_E^{3w-m})=\Psi\left(\frac{z}{aD_0^3}\right)
 \qquad(z\in k).
\]
If $m>2w$, then $\kappa_\beta|_{F^\times}=1$.
\end{lemma}
\begin{proof}
Since $3\nmid m$, raising to the $m$th power is an automorphism of $U_E^1$, so the stated choice of $\varpi_E$ is possible. One has $0<n_\kappa\leq w$ and $3\nmid n_\kappa$. If $n_\kappa=w$ and $w=3e$, then $m=6e$, contrary to $3\nmid m$; if $n_\kappa<w$, then $n_\kappa<3e$ by Lemma~\ref{lem:cubic-different-norm}. This proves~\eqref{eq:finite-character-precision}.

The maps on the left of~\eqref{eq:strict-additive-jets} are additive on $k$: the Teichmueller addition errors have valuations at least $e-i\geq1$ on $F$ and $3e-w-i\geq1-w=c(\psi_E)$ on $E$. Additive duality gives the unique coefficients. The residue normalization of $\psi_F$ gives $W_0=1$, and Lemma~\ref{lem:cubic-quadratic-constants} identifies $D_0$.

Only finitely many negative powers occur in~\eqref{eq:finite-character-series}. By~\eqref{eq:finite-character-precision}, the assignments $[z]\mapsto z$ and $\varpi_E\mapsto U$ induce an isomorphism
\[
 \mathcal O_E/\mathfrak p_E^{n_\kappa+1}\simeq k[U]/(U^{n_\kappa+1}).
\]
Since $H$ has pole order at most $n_\kappa$, the residue in~\eqref{eq:strict-kappa} is independent of the lift. The identity $d\log(fg)=d\log f+d\log g$ proves multiplicativity on $U_E^1$; the uniformizer and residue-root prescriptions extend it to $E^\times$.

The smallest exponent in $H$ is $-n_\kappa$, with coefficient $m/(aD_0^3)\ne0$, and all its exponents are congruent to $-n_\kappa$ modulo three. Thus~\eqref{eq:strict-kappa} is trivial on $U_E^{n_\kappa+1}$ and evaluates on $1+[z]\varpi_E^{n_\kappa}$ as $\Psi(-mn_\kappa z/(aD_0^3))$. Since $n_\kappa\equiv-m\pmod3$ and $3\nmid m$, this is the stated leading-unit value and is nontrivial as a character of $z$. Hence $\Sw_E(\kappa_\beta)=n_\kappa$.

For $j\geq1$, Lemma~\ref{lem:cubic-different-norm} gives
\[
 \Nm_{E/F}(\varpi_E)^j-\varpi_E^{3j}\in\mathfrak p_E^{3j+w}.
\]
Since $3j+w>n_\kappa$, a principal unit of $F$ is represented in the truncated polynomial ring by a cube, whose logarithmic differential is zero. Thus $\kappa_\beta|_{U_F^1}=1$. The identity $\beta=[a]\varpi_E^{-m}$ and the normalizations in~\eqref{eq:strict-kappa} give $\kappa_\beta(\beta)=1$. If $n_\kappa<w$, then $\Nm_{E/F}(\varpi_E)/\varpi_E^3\in U_E^w\subset U_E^{n_\kappa+1}$, so $\kappa_\beta(\Nm_{E/F}(\varpi_E))=1$. Together with the unit calculation this gives $\kappa_\beta|_{F^\times}=1$.
\end{proof}

\subsubsection{Evaluation of the stationary correction}
\begin{lemma}[Formal residue identity]\label{lem:formal-cubic-residue}
Let $k$ be a field of characteristic three, let $m$ be an integer prime to three, and let $a\in k^\times$. For $A,C\in k((U))$ and $D\in k((U))^\times$, put
\[
 \widetilde x=aU^{-m}+C^3.
\]
Write
\[
 \frac{mA^6}{aU^{-m}D^3}=\sum_{j\in\mathbf Z}h_jU^j,
 \qquad H=\sum_{j<0}h_jU^j.
\]
Then
\[
 \left(\Res_U\frac{C^2A^2}{2\widetilde xD}\frac{dU}{U}\right)^3
 =\Res_U H\,d\log\widetilde x.
\]
\end{lemma}
\begin{proof}
The valuations of $aU^{-m}$ and a nonzero $C^3$ differ modulo three, so $\widetilde x\ne0$. Write $Z$ for the residue on the left. Cubing commutes with taking a Laurent series' constant coefficient. Since $C^3=\widetilde x-aU^{-m}$, one obtains
\[
 Z^3=\Res_U\frac{A^6}{2D^3}
 \left(\widetilde x^{-1}+aU^{-m}\widetilde x^{-2}
       +a^2U^{-2m}\widetilde x^{-3}\right)\frac{dU}{U}.
\]
The coefficient $A^6/D^3$ has derivative zero, and
\[
 d(aU^{-m}/\widetilde x^2)
 =-m\left(aU^{-m}/\widetilde x^2+a^2U^{-2m}/\widetilde x^3\right)\frac{dU}{U}.
\]
Hence the last two residues sum to zero. As $m^2=1$ and $1/2=-1$ in $k$,
\[
 \frac{mA^6}{aU^{-m}D^3}\,d\log\widetilde x
 =\frac{A^6}{2D^3\widetilde x}\frac{dU}{U}.
\]
The left coefficient has all exponents congruent to $m$ modulo three and thus no constant term. Moreover $d\log\widetilde x$ is a power series times $dU/U$. Its residue therefore depends only on the terms of negative $U$-degree in that coefficient, whose sum is $H$.
\end{proof}

\begin{lemma}[Evaluation of the stationary correction]\label{lem:normalized-cubic-stationary}
Let $E/F$ be totally ramified cubic, put $w=d_{E/F}-2$, and assume $2w\leq m<3w$ and $3\nmid m$. Choose $\beta=[a]\varpi_E^{-m}$ and let $\kappa_\beta$ be the correction character of Lemma~\ref{lem:correction-character-properties}. Suppose a quasi-character $\chi$ of $E^\times$ has Swan conductor $m-w$ and satisfies
\[
 \chi(1+x)=\psi_E\bigl(\beta(x-x^2/2)\bigr)
 \quad\bigl(x\in\mathfrak p_E^{j_{\min}}\bigr),
 \qquad j_{\min}=\lceil2m/3\rceil-w.
\]
For a quasi-character $\nu$ of $F^\times$, use the twisting notation $d,c,S,x_\nu,j$ of Lemma~\ref{lem:cubic-stationary-sum}, and put
\[
 v_c=\begin{cases}
 1+c/\beta,&3d<m,\\
 1+\beta/c,&3d>m.
 \end{cases}
\]
Then there exists $q_c\in E$ satisfying~\eqref{eq:strict-norm-dual}, and
\begin{equation}\label{eq:strict-residue-goal}
 \psi_E\left(-\frac{q_c^2}{2x_\nu}\right)=\kappa_\beta(v_c).
\end{equation}
\end{lemma}
\begin{proof}
Put $n_\kappa=3w-m$, $R=\lfloor n_\kappa/3\rfloor$, $n_*=S-w$ and $k_*=S-w-d$, so that
\[
 j=\min\{k_*,\lfloor(n_*+1)/2\rfloor\}.
\]
Write $m=3a_0+\epsilon$, with $\epsilon\in\{1,2\}$. Then
$j_{\min}=2a_0+\epsilon-w$. If $d\leq a_0$, then
$k_*=m-w-d\geq j_{\min}$; if $d\geq a_0+1$, then
$k_*=2d-w\geq j_{\min}$. Moreover
\[
 2j_{\min}\leq m-w+1\leq n_*+1.
\]
Thus $j\geq j_{\min}$ and
$\mathfrak p_E^j\subseteq\mathfrak p_E^{j_{\min}}$. Hence the hypothesis on
$\chi$ gives
\[
 \chi(1+x)=\psi_E\bigl(\beta(x-x^2/2)\bigr)
 \qquad(x\in\mathfrak p_E^j).
\]
All hypotheses of Lemma~\ref{lem:cubic-stationary-sum} are therefore satisfied,
so it supplies $q_c\in E$ satisfying~\eqref{eq:strict-norm-dual}. It remains to
prove~\eqref{eq:strict-residue-goal}.
Suppose first that $j=k_*\leq d$. All additive arguments needed for~\eqref{eq:strict-norm-dual} and its quadratic correction lie in $\mathfrak p_E^{-w-R}/\mathfrak p_E^{1-w}$; the base phases lie in $\mathfrak p_F^{-R}/\mathfrak p_F$. These quotients have length $R+1$. By~\eqref{eq:finite-character-precision}, these coefficient identities are valid modulo the required powers of the maximal ideals, and the higher-order correction terms in the Teichmueller expansions vanish at this precision.

Let $c_{\rm form}(T)$ be the required finite Laurent expansion of $c$ in $\Nm_{E/F}(\varpi_E)$. With $W,D,\widetilde\beta,H$ from~\eqref{eq:finite-character-series}, let $A,C\in k((U))$ be determined by
\[
 A^3=W(U^3),\qquad C^3=c_{\rm form}(U^3),
\]
and put
\[
 Q=CA/D,\qquad \widetilde x_\nu=\widetilde\beta+C^3.
\]
These cube roots are unique because $k$ is perfect. Additivity of the norm phase and the exact monomial norms $\Nm_{E/F}([z]\varpi_E^l)=[z]^3\Nm_{E/F}(\varpi_E)^l$ identify $q_c$ with $Q$ to the required precision. Changing its representative in $\mathfrak p_E^{1-w-j}$ changes $q_c^2/x_\nu$ only in $\mathfrak p_E^{1-w}$. Replacing $\Nm_{E/F}(\varpi_E)$ by $\varpi_E^3$ has relative error at least $w>R$. Thus
\[
 \psi_E(q_c^2/(2x_\nu))=\Psi(Z),\qquad
 Z=\Res_U\frac{C^2A^2}{2\widetilde x_\nu D}\frac{dU}{U}.
\]
Lemma~\ref{lem:formal-cubic-residue} gives $Z^3=\Res_UH\,d\log\widetilde x_\nu$; the absolute trace is invariant under cubing. If $3d<m$, factor $\widetilde x_\nu=\widetilde\beta(1+C^3/\widetilde\beta)$. The monomial contributes zero because $H$ has no constant term. If $3d>m$, factor $\widetilde x_\nu=C^3(1+\widetilde\beta/C^3)$; the cube has zero logarithmic differential. In either case the remaining factor represents $v_c$. Replacing $\Nm_{E/F}(\varpi_E)$ by $\varpi_E^3$ changes this principal unit only at depth at least $w+1>n_\kappa=3w-m$. This proves~\eqref{eq:strict-residue-goal}.

When $j>d$, one has $q_c=0$ and the Laurent coefficient defining $Z$ has valuation $S-w-2d=k_*-d>0$. The same formal identity gives $\kappa_\beta(v_c)=1$.
\end{proof}

\Needspace{16\baselineskip}
\subsubsection{Stability under a change of parameter}
\begin{lemma}[Stability of the correction character]\label{lem:strict-kappa-stability}
Let $\mathfrak a\subset M_3(F)$ be a cubic Iwahori order. Suppose $E=F[\beta]$ and $E'=F[\beta']$ are totally ramified cubic fields normalizing $\mathfrak a$, with the same wild different $w$, and $v_E(\beta)=v_{E'}(\beta')=-m$, where $2w\leq m<3w$ and $3\nmid m$. Let $j$ be a positive integer such that
\[
 \beta'-\beta\in\mathfrak p_{\mathfrak a}^{-j},\qquad m-j>w.
\]
Given a uniformizer $\varpi_E$ of $E$ with $\beta=[a]\varpi_E^{-m}$, $a\in k^\times$, a uniformizer $\varpi_{E'}$ of $E'$ can be chosen with $\beta'=[a](\varpi_{E'})^{-m}$. Let $\kappa_\beta$ and $\kappa_{\beta'}$ be the correction characters of Lemma~\ref{lem:correction-character-properties} constructed using these uniformizers. If $f\in F[X]$ has degree at most two and $f(\beta),f(\beta')$ have valuation at least $j$ in their respective fields, then
\[
 \kappa_{\beta'}(1+f(\beta'))=\kappa_\beta(1+f(\beta)).
\]
\end{lemma}
\begin{proof}
Write $\mathfrak P=\mathfrak p_{\mathfrak a}$, $l=m-j$ and $n_\kappa=3w-m$. We have $l>w\geq n_\kappa$. In the lattice chain of $\mathfrak a$ a uniformizer of either field acts by a shift of one. Indeed, its action is a shift since it normalizes the order, and the valuation of its determinant is one. Thus
\[
 E\cap\mathfrak P^r=\mathfrak p_E^r,\qquad
 E'\cap\mathfrak P^r=\mathfrak p_{E'}^r\qquad(r\in\Z).
\]
If $b(X)=\sum_{i=0}^2b_iX^i$ and $v_E(b(\beta))\geq r$, then $3v_F(b_i)-im\geq r$ for each nonzero term, since these orders are distinct modulo three. As $\beta'-\beta\in\mathfrak P^{l-m}$, subtraction of the corresponding powers gives
\[
 b(\beta')\in\mathfrak p_{E'}^r,\qquad
 b(\beta')-b(\beta)\in\mathfrak P^{r+l}.
\]
In particular, exact order $r$ is preserved.

Apply this to a polynomial representing $\varpi_E$, and denote its value at $\beta'$ by $p$. Then $p$ is a uniformizer and $\beta'p^m/[a]\in U_{E'}^l$. Since $3\nmid m$, Hensel's lemma gives an $m$th root in $U_{E'}^l$. Dividing $p$ by this root gives $\varpi_{E'}$ with $\beta'=[a]\varpi_{E'}^{-m}$ and $\varpi_{E'}-\varpi_E\in\mathfrak P^{1+l}$. Subtracting powers, using the difference of the inverses for negative exponents, gives
\[
 \varpi_{E'}^v-\varpi_E^v\in\mathfrak P^{v+l}\qquad(v\in\Z).
\]
Also $\varpi_{E'}\varpi_E^{-1}\in1+\mathfrak P^l$, so taking determinants gives
$\Nm_{E'/F}(\varpi_{E'})/\Nm_{E/F}(\varpi_E)\in U_F^{\lceil l/3\rceil}$.

If $j>n_\kappa$ there is nothing to prove. Otherwise put $s=\lfloor(n_\kappa-j)/3\rfloor$. For $0\leq i\leq s$ one has
\[
 l-w-i=2(m-2w)+(n_\kappa-j)-i\geq1,\qquad
 \lceil l/3\rceil-i\geq1.
\]
For the first inequality, $m=2w$ implies $j<w=n_\kappa$. The second follows from $l-(n_\kappa-j)=2m-3w>0$. Thus the difference of the powers with exponent $-w-i$ lies in $\mathfrak P$, whose trace is in $\mathfrak p_F$. The difference of the $(-i)$th powers of the norms lies in $\mathfrak p_F$ as well. By~\eqref{eq:strict-additive-jets} the two sets of coefficients $W_i,D_i$ agree through index $s$.

In~\eqref{eq:finite-character-series} the series after removal of the factor $U^{-n_\kappa}$ is a power series in $U^3$, since the residue characteristic is three. Consequently the coefficients just compared determine all terms of $H$ of exponent at most $-j$. By~\eqref{eq:finite-character-precision} and~\eqref{eq:strict-kappa}, the correction characters therefore agree on corresponding factors
\[
 1+[z]\varpi_E^t,\qquad 1+[z]\varpi_{E'}^t
 \qquad(j\leq t\leq n_\kappa,\ z\in k).
\]

Now let $u\in U_E^t$ and $u'\in U_{E'}^t$ agree modulo $\mathfrak P^{n_\kappa+1}$. Choose $z$ so that $u$ agrees with the first factor above modulo $\mathfrak p_E^{t+1}$. Since $t+l>n_\kappa$, the two factors agree modulo $\mathfrak P^{n_\kappa+1}$, and hence $u'$ agrees with the second modulo $\mathfrak p_{E'}^{t+1}$. Dividing out these factors preserves the matrix congruence and raises $t$ by one. At $t=n_\kappa+1$ both characters are trivial. This proves agreement at depth $j$, and the initial polynomial comparison with $b=f$ gives the required congruence since $j+l>n_\kappa$.
\end{proof}

\subsection{Normalization of the inducing character}
Return to the simple character and parameter field of Theorem~\ref{thm:mixed-strict} and assume $2w<m<3w$ throughout this subsection. Write $\mathfrak a$ for its cubic Iwahori order, and put $j_{\min}=\lceil2m/3\rceil-w$. Then $j_{\min}\geq1$ and $3j_{\min}>m-w$.

\begin{lemma}\label{lem:strict-normalization}
The given simple character admits an adapted parameter $\beta$ with $E=F[\beta]$ of wild different $w$, and a quasi-character $\xi:E^\times\to\C^\times$ with $\pi\simeq\pi(E,\beta,\xi)$, such that
\begin{equation}\label{eq:strict-normalized-character}
 \theta(1+x)\kappa_\beta(1+x)
 =\psi_E\bigl(\beta(x-x^2/2)\bigr)
 \qquad(x\in\mathfrak p_E^{j_{\min}}).
\end{equation}
Moreover, $\Sw_E(\xi\kappa_\beta)=m-w$ and $(\xi\kappa_\beta)|_{F^\times}=\omega_\pi$.
\end{lemma}
\begin{proof}
We use the local parameter-change proposition and different-stability proposition in~\cite[Sections~6.1--6.2, pp.~2005--2006]{BH19Car}: a perturbation $z\in\mathfrak p_{\mathfrak a}^{-j}$, $j\leq\lfloor m/2\rfloor$, preserves the simple-character set; under $m>2w$ it also preserves the wild different. Section~\ref{sec:general-automorphic-factors} then supplies the character of the parameter field in the compact-induction model of $\pi$.

Start with $\beta=\alpha$ and $E=E_0$. At $j_0=\lfloor m/2\rfloor+1$ the simple-character identity holds linearly, the quadratic term is trivial, and $\kappa_\beta$ is trivial because $\Sw_E(\kappa_\beta)=3w-m<m/2$. Suppose the identity holds at depth $j+1$ with $j_{\min}\leq j\leq\lfloor m/2\rfloor$. Its discrepancy at depth $j$ is a character of $U_E^j/U_E^{j+1}$: the degree-three error in the quadratic logarithm is killed since $3j\geq3j_{\min}>m-w$. Trace duality gives $z\in\mathfrak p_{\mathfrak a}^{-j}$ with
\[
 \theta(1+y)\kappa_\beta(1+y)
 =\psi_F\tr\bigl(\beta(y-y^2/2)+zy\bigr)
 \quad(y\in\mathfrak p_E^j).
\]
Put $\beta'=\beta+z$ and $E'=F[\beta']$. For $x\in\mathfrak p_{E'}^j$, let $f\in F[X]$ be the unique polynomial of degree at most two with $x=f(\beta')$, and put $y=f(\beta)$. Each term has valuation at least $j$, so $g=x-y\in\mathfrak p_{\mathfrak a}^m$. The factorization
\[
 1+x=(1+y)(1+g)(1-v),\qquad
 v=(1+g)^{-1}(1+y)^{-1}yg\in\mathfrak p_{\mathfrak a}^{m+j}
\]
gives $\theta(1+x)=\theta(1+y)\psi_F\tr(\beta g)$. Since $m-j\geq\lceil m/2\rceil>w$, Lemma~\ref{lem:strict-kappa-stability} identifies the two $\kappa$ values. Finally
\[
 \psi_F\tr\bigl(\beta'(x-x^2/2)\bigr)
 =\psi_F\tr\bigl(\beta(y-y^2/2)+zy+\beta g\bigr).
\]
The discarded terms lie in $\mathfrak p_{\mathfrak a}^{m-j}$ or $\mathfrak p_{\mathfrak a}^j$, so their trace characters are trivial. This proves the equality at depth $j$ for $\beta'$. Descending induction proves~\eqref{eq:strict-normalized-character}.

For $m=2h$, the correction kills $U_E^h$, while $\beta x^2$ has nonnegative field valuation there. The resulting parameter is adapted at the even jump; the defining deep matrix equality handles the other factor of $H^1\cap U_{\mathfrak a}^h$. The original $\pi$ therefore supplies the character $\xi$ of its adapted model. It satisfies $\xi|_{U_E^1}=\theta|_{U_E^1}$, so~\eqref{eq:strict-normalized-character} also holds with $\xi$ in place of $\theta$. Trace duality, using $v_E(\beta)=-m$ and $c(\psi_E)=1-w$, gives triviality of $\xi\kappa_\beta$ on $U_E^{m-w+1}$ and nontriviality on $U_E^{m-w}$. Finally $\kappa_\beta|_{F^\times}=1$, so the central-character assertion follows from the character model.
\end{proof}

\subsection{Comparison of twisted epsilon factors}
\begin{proof}[Proof of Theorem~\ref{thm:mixed-strict}]
Take the normalized parameter $\beta$ and character $\xi$ supplied by Lemma~\ref{lem:strict-normalization}, put $E=F[\beta]$, and use the uniformizer $\varpi_E$ chosen in the definition of $\kappa_\beta$.
Fix a quasi-character $\nu:F^\times\to\C^\times$ and put $d=\Sw_F(\nu)$. Choose $c$ as in Lemma~\ref{lem:cubic-stationary-sum}, with $c=0$ for tame $\nu$, and put
\[
 S=\max(m,3d),\qquad x_\nu=\beta+c,\qquad
 a_*=\overline{x_\nu \varpi_E^S}.
\]
Let $v_c$ be the principal unit defined in Lemma~\ref{lem:normalized-cubic-stationary}, put $\chi=\xi\kappa_\beta$, and set
\[
 \sigma=\delta_{E/F}\otimes\Ind_{W_E}^{W_F}\chi.
\]
Apply Lemmas~\ref{lem:cubic-stationary-sum} and~\ref{lem:normalized-cubic-stationary} to this $\chi$, in the strict range $2w<m<3w$. The latter lemma verifies the normalization depth and evaluates the correction in~\eqref{eq:cubic-stationary-sum} as $\kappa_\beta(v_c)$. Since $\kappa_\beta|_{F^\times}=1$ and $\kappa_\beta(\beta)=1$, one has $\kappa_\beta(x_\nu)=\kappa_\beta(v_c)$, which cancels against the correction in $\chi(x_\nu)^{-1}$. Equation~\eqref{eq:sep-low-gauss-match}, together with $G_k(a_*/2)^3=G_k(a_*)$ following~\eqref{eq:sep-residue-data} when $3d>m$, gives exactly the factors of Theorem~\ref{thm:general-automorphic-factors}. The common additive factor retains $\psi_E(c)=\psi_F(3c)$.

Conductor and determinant induction give
\[
 \Sw_F(\sigma)=m,\qquad
 \det\sigma=\chi|_{F^\times}=\omega_\pi.
\]
Since $\Sw_E(\chi)=m-w>w/2$ and $3\nmid m$, Proposition~\ref{prop:imprimitive-list} gives irreducibility on wild inertia. Both twists have Swan conductor $S=\max(m,3d)$, so~\eqref{eq:epsilon-exponent} gives the matching identity for every complex $s$. 
\end{proof}

\section{Boundary construction by cubic induction}\label{sec:mixed-boundary}
\subsection{Adapted trace-zero cubic parameter}\label{sec:mixed-depressed}
Retain $F$, $\pi$, and the simple character $\theta$ adapted to $\alpha$ from Section~\ref{sec:mixed-strict}. Let $[\mathfrak a,m,0,\alpha]$ be the chosen minimal simple stratum, with parameter field $E_0=F[\alpha]$. Put $w=d_{E_0/F}-2$ and $h=\lfloor m/2\rfloor$, and assume $m\leq2w$.

\begin{lemma}[Different of a cubic parameter]\label{lem:minimal-cubic-derivative}
Let $E=F[\gamma]$ be separable and totally ramified cubic, with $v_E(\gamma)=-m$ and $3\nmid m$, and let $f_\gamma$ be the minimal polynomial of $\gamma$. Then
\begin{equation}\label{eq:minimal-cubic-derivative}
 d_{E/F}-2=v_E(f_\gamma'(\gamma))+2m.
\end{equation}
\end{lemma}
\begin{proof}
The vectors $\varpi^{\lceil im/3\rceil}\gamma^i$, $i=0,1,2$, form an integral basis. Their change-of-basis determinant has $F$-valuation $m+1$, so comparison of the power-basis discriminant with the field discriminant gives~\eqref{eq:minimal-cubic-derivative}.
\end{proof}

\begin{proposition}[Trace-zero adapted parameter]\label{prop:mixed-depressed}
Put $A=\Nm_{E_0/F}(\alpha)$. Then $v_F(A)=-m$, and there exist an adapted parameter $\beta$ for $\theta$ and an element $s_0\in F$ such that, with $E=F[\beta]$ and $\xi:E^\times\to\C^\times$ the associated quasi-character,
\begin{equation}\label{eq:mixed-depressed-equation}
 \beta^3+s_0\beta=A.
\end{equation}
If $s_0=0$, then
\[
 \Sw_E(\xi)\leq\lfloor(m-1)/2\rfloor.
\]
If $s_0\ne0$, then $m=2h$, $w=h$, and
\[
 v_F(s_0)=-h,\qquad \Sw_E(\xi)=h.
\]
For every $c\in F$,
\begin{equation}\label{eq:mixed-depressed-norm}
 \Nm_{E/F}(\beta+c)=A+s_0c+c^3.
\end{equation}
\end{proposition}
\begin{proof}
Since $A=\Nm_{E_0/F}(\alpha)$, one has $v_F(A)=-m$. Equation~\eqref{eq:mixed-different-bound} gives $m\leq6e$; equality is impossible since $3\nmid m$. Thus $m<6e$ and $h+1\leq3e$.

In the basis $1,\alpha,\alpha^2$, distinct residues of the valuations modulo three give
\[
 v_{E_0}(a_0+a_1\alpha+a_2\alpha^2)
 =\min_i\{3v_F(a_i)-im\}.
\]
Put $t_\alpha=\Tr_{E_0/F}\alpha$ and $s_\alpha=s_2(\alpha)$. The trace ideal formula gives
\[
 3v_F(t_\alpha)\geq w-m,\qquad
 3v_F(s_\alpha)\geq w-2m.
\]
Let
\[
 \beta_0=\begin{pmatrix}0&0&A\\1&0&0\\0&1&0\end{pmatrix},
 \qquad
 \alpha=\begin{pmatrix}0&0&A\\1&0&-s_\alpha\\0&1&t_\alpha\end{pmatrix}.
\]
Then $\beta_0^3=A$, and
$\beta_0-\alpha\in\mathfrak p_{\mathfrak a}^{w-m}\subset\mathfrak p_{\mathfrak a}^{-\lfloor m/2\rfloor}$. The local parameter-change proposition~\cite[Section~6.1, Proposition~(2)]{BH19Car} shows that $\beta_0$ defines the same simple character on the same domain. The polynomial $X^3-A$ is irreducible since an $F$-root would have nonintegral valuation $-m/3$.

If $m$ is odd, put $s_0=0$ and take $\beta=\beta_0$. If $m=2h$ and $w>h$, then $\beta_0-\alpha\in\mathfrak p_{\mathfrak a}^{1-h}$, so the trace character at the even jump is unchanged; again put $s_0=0$ and take $\beta=\beta_0$. It remains to treat $m=2h$ and $w=h$.

At equality,~\eqref{eq:minimal-cubic-derivative} applied to $\alpha$ gives $v_{E_0}(f_\alpha'(\alpha))=-3h$. The trace bound sharpens to $3v_F(t_\alpha)\geq1-h$. The terms $3\alpha^2$ and $-2t_\alpha\alpha$ have valuations respectively $3e-4h>-3h$ and at least $1-3h$. Thus $v_F(s_\alpha)=-h$. Define
\[
 s_0=\varpi^{-h}[\overline{\varpi^h s_\alpha}],
\]
so $v_F(s_0)=-h$. For $X=z\varpi^h\beta_0$, adaptedness of $\theta$ to $\alpha$ gives
\[
 \theta(1+X)=\psi_F(-z\varpi^hs_\alpha),\qquad
 \psi_F(\tr(\beta_0X))=1.
\]
These values differ as $z$ varies in $\mathcal O_F$, so $\beta_0$ is not adapted. Define
\[
 \beta=\begin{pmatrix}0&0&A\\1&0&-s_0\\0&1&0\end{pmatrix}.
\]
Then $\beta^3+s_0\beta=A$ and
$\beta-\alpha\in\mathfrak p_{\mathfrak a}^{1-h}$, so the trace character at the even jump agrees with $\theta$. Thus $\beta$ is adapted. In the derivative $3\beta^2+s_0$, the $s_0$ term has smaller valuation, so Lemma~\ref{lem:minimal-cubic-derivative} gives wild different $h$.

Put $E=F[\beta]$ and let $\xi:E^\times\to\C^\times$ be the associated quasi-character of the fixed extended type. When $s_0=0$, one has $\beta^3=A\in F$ and $3\nmid m$. Choose integers $a,b$ with $-ma+3b=1$ and put $\varpi_E=\beta^a\varpi^b$; then $\varpi_E$ is a uniformizer of $E$ and $\varpi_E^3\in F$. Its derivative $3\varpi_E^2$ gives wild different $3e$. If $m=2h+1$, the deep simple-character identity makes $\xi$ trivial on $U_E^{h+1}$, so $\Sw_E(\xi)\le h$; if $m=2h$, adaptedness makes it trivial on $U_E^h$, so $\Sw_E(\xi)\le h-1$. Thus $\Sw_E(\xi)\le\lfloor(m-1)/2\rfloor$. When $s_0\ne0$, trace duality gives $\Sw_E(\xi)=h$. The characteristic polynomial $X^3+s_0X-A$ gives~\eqref{eq:mixed-depressed-norm}.
\end{proof}

\subsection{Cubic induction in the boundary range}
\begin{theorem}[Cubic induction in the boundary range]\label{thm:mixed-boundary}
Let $F$ be a nonarchimedean local field of mixed characteristic $(0,3)$ with residue field $k$, and put $e=v_F(3)$. Fix an additive character $\psi_F$ of conductor ideal $\mathfrak p_F$ whose restriction to $\mathcal O_F$ is $x\mapsto\Psi(\bar x)$, where $\Psi(z)=\exp(2\pi i\Tr_{k/\mathbf F_3}(z)/3)$. Let $\pi$ be a supercuspidal representation of $\GL_3(F)$ with positive Swan conductor $m=2h$ prime to three, and assume $h<3e$. Let $(E,\beta,\theta,\xi)$ be adapted cubic data for $\pi$ relative to $\psi_F$, as in Subsection~\ref{subsec:adapted-character-model}. Assume
\[
 E=F[\beta],\qquad \beta^3+s_0\beta=A,\qquad v_F(A)=-m,
\]
where $s_0\in F$ and $A\in F^\times$, and either $s_0=0$ or $v_F(s_0)=-h$. With the fixed uniformizer $\varpi$ of $F$, define
\[
 C=\overline{s_0\varpi^h},\qquad D=\overline{A\varpi^m}\ne0.
\]
Suppose the residue polynomial
\begin{equation}\label{eq:boundary-quartic}
 P(y)=y^4-Cy^3+D^2
\end{equation}
has a root in $k$. Then there exist a totally ramified cubic field $L/F$ and a quasi-character $\chi:L^\times\to\C^\times$ such that
\[
 \sigma=\delta_{L/F}\otimes\Ind_{W_L}^{W_F}\chi
\]
is irreducible and imprimitive, with Swan conductor $m$ and determinant $\omega_\pi$, and satisfies~\eqref{eq:combined-matching} with $\pi$ for every quasi-character $\nu:F^\times\to\C^\times$.
\end{theorem}

\subsubsection{The cubic field and correction character}\label{subsec:boundary-2}\label{subsec:boundary-3}\label{subsec:boundary-derivative-coefficient}

To prove Theorem~\ref{thm:mixed-boundary}, fix a root $y_1\in k$ of~\eqref{eq:boundary-quartic} and put $s_1=\varpi^{-h}[y_1]$.  In the ordered $F$-basis $(1,\beta,\beta^2)$ of $E$, define
\[
 \gamma_1=\begin{pmatrix}0&0&A\\1&0&-s_1\\0&1&0\end{pmatrix}.
\]
Choose a uniformizer $\varpi_E$ of $E$ and $a\in k^\times$ such that $\beta=[a]\varpi_E^{-m}$; such a choice is possible because $3\nmid m$.

\begin{lemma}[Boundary parameter and correction character]\label{lem:boundary-field-correction}
The quasi-character $\xi$ has Swan conductor at most $h-1$ when $s_0=0$, and exactly $h$ when $s_0\ne0$.

The element $\gamma_1$ generates a totally ramified cubic field $L_1=F[\gamma_1]$ with $d_{L_1/F}-2=h$ and defines the same simple character $\theta$ on $H^1$. Moreover, $\gamma_1-\beta\in\mathfrak p_{\mathfrak a}^{-h}$. There is a uniformizer $\varpi_{L_1}$ of $L_1$ such that $\gamma_1=[a]\varpi_{L_1}^{-m}$.

For this choice of $\varpi_{L_1}$, let $D_0\in k^\times$ be the derivative residue defined by~\eqref{eq:sep-residue-data}, and put $r_1=\overline{s_1^2/A}$. Then the correction character $\kappa_{\gamma_1}$ of Lemma~\ref{lem:correction-character-properties} satisfies $\Sw_{L_1}(\kappa_{\gamma_1})=h$, $\kappa_{\gamma_1}|_{U_F^1}=1$,
\begin{equation}\label{eq:boundary-3-6}
 \kappa_{\gamma_1}(1+[z]\varpi_{L_1}^h)=\Psi\left(\frac{z}{aD_0^3}\right)
 \qquad(z\in k),
\end{equation}
and $r_1=aD_0^2$.
\end{lemma}
\begin{proof}
We have $1\leq h<3e$ and $3\nmid h$. Put $w_E=d_{E/F}-2$. The derivative $3\beta^2+s_0$ and~\eqref{eq:minimal-cubic-derivative} give $w_E=3e$ when $s_0=0$ and $w_E=h$ otherwise. The conductor ideal of $\psi_E$ is $\mathfrak p_E^{1-w_E}$, and adaptedness gives
\[
 \xi(1+x)=\psi_E(\beta x)\qquad(x\in\mathfrak p_E^h).
\]
Since $\beta\mathfrak p_E^h=\mathfrak p_E^{-h}$, this character is trivial on $U_E^h$ in the first case. In the second case it is trivial on $U_E^{h+1}$ and nontrivial on $U_E^h$.

Write $\mathfrak P=\mathfrak p_{\mathfrak a}$. Since $P(0)=D^2\ne0$, we have $v_F(s_1)=-h$. The difference $\gamma_1-\beta$ kills $1,\beta$ and sends $\beta^2$ to $(s_0-s_1)\beta$. The three basis terms have distinct valuations modulo three, and the change in order on the last term is at least $-3h+m=-h$. Thus $\gamma_1-\beta\in\mathfrak P^{-h}$. By~\cite[Section~6.1, Proposition~(2), p.~2005]{BH19Car}, $\gamma_1$ defines the same simple character $\theta$ on $H^1$. Its equation is $\gamma_1^3+s_1\gamma_1=A$. In the Newton polygon the point $(1,-h)$ is strictly above the segment from $(0,-m)$ to $(3,0)$, so all roots have valuation $-m/3$ over $F$. This proves irreducibility and total ramification. The terms $3\gamma_1^2,s_1$ have $L_1$-valuations $3e-4h,-3h$, respectively. Hence~\eqref{eq:minimal-cubic-derivative} gives $d_{L_1/F}-2=h$.

First normalize $\gamma_1$. Starting with any uniformizer of $L_1$, remove the principal unit in its $m$th power times $\gamma_1$ by Hensel's lemma. This gives a uniformizer $q$ with $\gamma_1q^m=[b]$, $b\in k^\times$. Write $q=f(\gamma_1)$ with $\deg f\leq2$. The polynomial comparison at the beginning of the proof of Lemma~\ref{lem:strict-kappa-stability}, with relative precision $h$, gives
\[
 p_0=f(\beta),\qquad p_0-q\in\mathfrak P^{h+1},\qquad
 \beta p_0^m/[b]\in U_E^h.
\]
Here only the termwise order calculation is used. Dividing $p_0$ by the principal $m$th root of the last unit gives a uniformizer $p$ with $\beta p^m=[b]$ and $p-q\in\mathfrak P^{h+1}$. Now $(\varpi_E/p)^m=[a/b]$, so $\varpi_E/p$ is a Teichmueller unit in $F$ by injectivity of the $m$th power on $U_E^1$. Multiplying $q$ by this same unit gives the required $\varpi_{L_1}$, with $\varpi_{L_1}-\varpi_E\in\mathfrak P^{h+1}$.

Put $u=\varpi_{L_1}$ and $\rho=\Nm_{L_1/F}(u)$. We have $\rho/u^3\in U_{L_1}^h$ by~\eqref{eq:mixed-different-bound}. For $v\in\mathcal O_{L_1}$ the trace pairing gives
\[
 \overline{\Tr_{L_1/F}(v/u^h)}=D_0\bar v.
\]
Indeed, with $d=f_u'(u)$ write $v/u^h=(dv/u^{h+2})u^2/d$. The second factor has trace one by the power-basis trace formula. In the first factor we may replace the integral element by any lift of its residue in $F$, since $\Tr_{L_1/F}(\mathfrak p_{L_1}^{1-h})=\mathfrak p_F$. This gives the asserted identity by~\eqref{eq:sep-residue-data}. Taking $v=[a]^2(\rho/u^3)^h$ gives $v/u^h=\rho^h\gamma_1^2$. As $\Tr_{L_1/F}(\gamma_1^2)=-2s_1$ and $-2=1$ in $k$, we obtain
\[
 a^2D_0=\overline{s_1\rho^h},\qquad
 A\rho^m=[a]^3,\qquad
 r_1=\overline{s_1^2/A}=aD_0^2.
\]
The middle identity follows by taking norms of $\gamma_1u^m=[a]$.

Since $m=2h$, Lemma~\ref{lem:correction-character-properties} gives the asserted conductor, triviality on $U_F^1$ and~\eqref{eq:boundary-3-6}. We record also the value on $\rho$. The equation
\[
 \gamma_1^3/A=1-(s_1/A)\gamma_1
 \equiv1+[-D_0]u^h\pmod{U_{L_1}^{h+1}}
\]
follows from the two identities for $s_1\rho^h,A\rho^m$ and $\rho/u^3\in U_{L_1}^h$. Thus, putting $Q=\kappa_{\gamma_1}(\rho)$, we have
\[
 Q^m=\kappa_{\gamma_1}(\gamma_1^3/A)=\Psi(-1/r_1).
\]
The defining formula~\eqref{eq:strict-kappa} gives $Q^3=1$. Since $mh+1\equiv0\pmod3$, it follows that $Q=\Psi(h/r_1)$.
\end{proof}

Fix $\varpi_{L_1}$ as in Lemma~\ref{lem:boundary-field-correction}, together with $D_0$, $r_1$, and $\kappa_{\gamma_1}$.

\subsubsection{Construction and normalization of the inducing character}\label{subsec:boundary-4}\label{subsec:boundary-5}

\begin{lemma}[Initial boundary inducing character]\label{lem:boundary-initial-character}
There is a unique quasi-character $\chi_1:L_1^\times\to\C^\times$ such that
\[
 \chi_1|_{F^\times}=\omega_\pi,\qquad
 \chi_1|_{U_{L_1}^1}=\theta|_{U_{L_1}^1}\kappa_{\gamma_1},\qquad
 \chi_1(\gamma_1)=\xi(\beta).
\]
It has Swan conductor $h$ and satisfies
\begin{equation}\label{eq:boundary-4-3}
 \chi_1(1+x)=\psi_{L_1}(\gamma_1x)
 \qquad(x\in\mathfrak p_{L_1}^h).
\end{equation}
The representation $\delta_{L_1/F}\otimes\Ind_{W_{L_1}}^{W_F}\chi_1$ is irreducible on wild inertia, with Swan conductor $m$ and determinant $\omega_\pi$. Moreover,
\[
 \xi(\beta)^3=\omega_\pi(A)\Psi(-r_1).
\]
\end{lemma}
\begin{proof}
By Proposition~\ref{prop:minimal-cubic-types} applied to $\gamma_1$,
\[
 H^1=U_{L_1}^1(1+\mathfrak p_{\mathfrak a}^{h+1}).
\]
Put $\lambda_1=(\theta|_{U_{L_1}^1})(\kappa_{\gamma_1}|_{U_{L_1}^1})$. To prove~\eqref{eq:boundary-4-3} on principal units we must compare $\kappa_{\gamma_1}(1+x)$ with
\[
 \psi_F\bigl(\tr((\gamma_1-\beta)x)\bigr)
 \qquad(x\in\mathfrak p_{L_1}^h),
\]
by adaptedness to $\beta$. Both depend only on $x$ modulo $\mathfrak p_{L_1}^{h+1}$. For the first this follows from its conductor, and for the second from $\gamma_1-\beta\in\mathfrak p_{\mathfrak a}^{-h}$ and $\tr(\mathfrak p_{\mathfrak a})\subseteq\mathfrak p_F$.

Write $u=\varpi_{L_1}$, $\rho=\Nm_{L_1/F}(u)$ and $p=\overline{(\rho/\varpi)^h}$. The identities of Lemma~\ref{lem:boundary-field-correction} give
\[
 Dp^2=a^3,\qquad a^2D_0=y_1p.
\]
As $\rho/u^3\in U_{L_1}^h$, the elements $x=z\varpi^h\gamma_1$, $z\in\mathcal O_F$, have $\overline{x/u^h}=a\bar z/p$ and represent the entire quotient. For these elements~\eqref{eq:boundary-3-6} gives
\[
 \kappa_{\gamma_1}(1+x)=\Psi\left(\frac{\bar z}{pD_0^3}\right).
\]
On the other hand $\tr(\beta\gamma_1)=-(s_0+s_1)$ and $\Tr_{L_1/F}(\gamma_1^2)=-2s_1$, so the required factor is $\Psi((C-y_1)\bar z)$. These agree since
\[
 \frac1{pD_0^3}=\frac{D^2}{y_1^3}=C-y_1
\]
by~\eqref{eq:boundary-quartic}. This proves~\eqref{eq:boundary-4-3} for $\lambda_1$. It also shows that $\theta$ cannot be adapted to $\gamma_1$, since that would make $\kappa_{\gamma_1}$ trivial on $U_{L_1}^h$, contrary to its exact Swan conductor $h$.

Put $r_0=C^2/D=\overline{s_0^2/A}$. If $s_0\ne0$, division of the quartic by $C^4$ gives, with $t=\overline{s_1/s_0}$,
\begin{equation}\label{eq:boundary-4-4}
 t^4-t^3+r_0^{-2}=0,\qquad r_1=r_0t^2.
\end{equation}
In both cases $y_1\ne0$. Dividing~\eqref{eq:boundary-quartic} by $y_1^4$ and using $r_0=r_1(C/y_1)^2$ gives
\begin{equation}\label{eq:boundary-5-1}
 \frac{C}{y_1}=1+r_1^{-2},\qquad
 r_0-r_1=r_1^{-3}-r_1^{-1}.
\end{equation}
Thus $\Psi(r_0)=\Psi(r_1)$ by invariance of the absolute trace under cubing.

By Lemma~\ref{lem:adapted-character-parametrization}, $\xi|_{F^\times}=\omega_\pi$. Since $\beta^3/A=1-s_0\beta/A\in U_E^h$ and $\Tr_{E/F}(\beta^2)=-2s_0$, adaptedness gives
\begin{equation}\label{eq:boundary-5-2}
 \xi(\beta)^3=\omega_\pi(A)\psi_F(2s_0^2/A)
             =\omega_\pi(A)\Psi(-r_0).
\end{equation}
The same calculation with $\gamma_1^3/A=1-s_1\gamma_1/A$ and the formula for $\lambda_1$ gives
\[
 \lambda_1(\gamma_1^3/A)=\psi_F(2s_1^2/A)=\Psi(-r_1).
\]

The characters $\lambda_1$ and $\omega_\pi$ agree on $U_F^1$, since $\theta$ agrees there with $\xi$ and $\kappa_{\gamma_1}$ is trivial there by Lemma~\ref{lem:correction-character-properties}. They therefore define a character of $F^\times U_{L_1}^1=F^\times\mathcal O_{L_1}^\times$. This subgroup has index three and $\gamma_1$ generates the quotient, since $3\nmid m$. Thus the prescribed value $\xi(\beta)$ gives a unique extension precisely when
\[
 \xi(\beta)^3=\omega_\pi(A)\lambda_1(\gamma_1^3/A).
\]
This follows from~\eqref{eq:boundary-5-1}--\eqref{eq:boundary-5-2} and the last evaluation. The extension is continuous since the subgroup is open. This proves the asserted cube identity and~\eqref{eq:boundary-4-3}.

By trace duality the character in~\eqref{eq:boundary-4-3} is trivial on $U_{L_1}^{h+1}$ and nontrivial on $U_{L_1}^h$. Since $\Sw_{L_1}(\chi_1)=d_{L_1/F}-2=h$ and $3\nmid2h$, Proposition~\ref{prop:imprimitive-list} gives irreducibility on wild inertia. Conductor induction gives Swan conductor $2h=m$, and determinant induction gives
\[
 \det(\delta_{L_1/F}\otimes\Ind_{W_{L_1}}^{W_F}\chi_1)
 =\delta_{L_1/F}^4\,\chi_1|_{F^\times}=\omega_\pi.
\]
\end{proof}

\begin{proposition}[Normalized boundary inducing character]\label{prop:boundary-normalized-character}
There is a parameter $\gamma$ for the same simple character $\theta$ such that $L=F[\gamma]$ is totally ramified cubic with $d_{L/F}-2=h$, and
\[
 \gamma-\beta\in\mathfrak p_{\mathfrak a}^{-h},\qquad
 v_F(s_2(\gamma)-s_1)\ge1-h,\qquad
 v_F(\Nm_{L/F}(\gamma))=-m,\qquad 3v_F(\tr \gamma)\ge1-h.
\]
With the correction character $\kappa_\gamma$ of Lemma~\ref{lem:correction-character-properties}, one has
\begin{equation}
\theta(1+x)\kappa_\gamma(1+x)
 =\psi_L\bigl(\gamma(x-x^2/2)\bigr),\qquad x\in\mathfrak p_L^{\lceil h/3\rceil}.
 \label{eq:boundary-6-1}
\end{equation}
There is a unique quasi-character $\chi_\gamma:L^\times\to\C^\times$ satisfying
\begin{equation}\label{eq:boundary-6-7}
 \chi_\gamma|_{F^\times}=\omega_\pi,\qquad
 \chi_\gamma|_{U_L^1}=\theta|_{U_L^1}\kappa_\gamma,\qquad
 \chi_\gamma(\gamma)=\xi(\beta)\psi_F(\tr \gamma).
\end{equation}
It has Swan conductor $h$. The representation $\delta_{L/F}\otimes\Ind_{W_L}^{W_F}\chi_\gamma$ is irreducible on wild inertia, with Swan conductor $m$ and determinant $\omega_\pi$.
\end{proposition}
\begin{proof}
Write $\mathfrak P=\mathfrak p_{\mathfrak a}$ and $j_{\min}=\lceil h/3\rceil$, so $3j_{\min}>h$. We first construct the parameter and the character on principal units. For a current parameter $\gamma$ put $L=F[\gamma]$ and $\lambda_\gamma=(\theta|_{U_L^1})(\kappa_\gamma|_{U_L^1})$. This restriction is defined since Proposition~\ref{prop:minimal-cubic-types} gives $H^1=U_L^1(1+\mathfrak P^{h+1})$. We keep $d_{L/F}-2=h$, a uniformizer $u$ with $\gamma=[a]u^{-m}$, and the same $a$ throughout. Start with $\gamma_1$, for which~\eqref{eq:boundary-6-1} holds at depth $h$ by~\eqref{eq:boundary-4-3}. Indeed, $\gamma_1x^2/2$ is integral there and $\psi_{L_1}$ is trivial on $\mathcal O_{L_1}$.

Suppose~\eqref{eq:boundary-6-1} holds at depth $j+1$, where $j_{\min}\leq j<h$. The map
\[
 1+y\longmapsto\psi_L\bigl(\gamma(y-y^2/2)\bigr)
 \qquad(y\in\mathfrak p_L^j)
\]
is a character, since the error in the quadratic logarithm of a product has order at least $3j$, and $3j-m\geq1-h$. Its discrepancy from $\lambda_\gamma$ thus factors through $\mathfrak p_L^j/\mathfrak p_L^{j+1}$. This space embeds in $\mathfrak P^j/\mathfrak P^{j+1}$. Extending its additive character to the latter quotient and using $(\mathfrak P^j)^\perp=\mathfrak P^{1-j}$, choose $Z\in\mathfrak P^{-j}$ such that
\[
 \lambda_\gamma(1+y)=
 \psi_F\bigl(\tr(\gamma(y-y^2/2)+Zy)\bigr)
 \qquad(y\in\mathfrak p_L^j).
\]
Set $\gamma'=\gamma+Z$ and $L'=F[\gamma']$. By~\cite[Section~6.1, Proposition~(2)]{BH19Car}, this change gives a parameter of the same simple character on the same group, still of order $-m$.

We check the different before transferring the correction. Write $t=\tr\gamma$, $s=s_2(\gamma)$ and use primes for $\gamma'$. We have $3v_F(t)\geq1-h$ and $v_F(s)=-h$ initially. The identity
\[
 2(s'-s)=(t'-t)(t'+t)-\tr\bigl((\gamma')^2-\gamma^2\bigr)
\]
gives the bounds
\begin{equation}\label{eq:boundary-6-2}
 \begin{gathered}
 v_F(s'-s)\geq\left\lceil-\frac{m+j}{3}\right\rceil\geq1-h,\\
 3v_F(t')\geq1-h.
 \end{gathered}
\end{equation}
Indeed, $t'-t=\tr Z$, the squared matrices differ by an element of $\mathfrak P^{-m-j}$, and $\tr(\mathfrak P^r)\subseteq\mathfrak p_F^{\lceil r/3\rceil}$. In particular $v_F(s')=-h$. In the derivative
\[
 3(\gamma')^2-2t'\gamma'+s'
\]
the first two terms have orders $3e-4h>-3h$ and at least $1-3h$, respectively, whereas the last has order $-3h$. Hence~\eqref{eq:minimal-cubic-derivative} gives $d_{L'/F}-2=h$.

Since $m-j>h$, Lemma~\ref{lem:strict-kappa-stability} and its proof give a uniformizer $u'$ with $\gamma'=[a](u')^{-m}$ and $u'-u\in\mathfrak P^{m-j+1}\subseteq\mathfrak P^{h+2}$. Given $x\in\mathfrak p_{L'}^j$, write $x=f(\gamma')$ with $\deg f\leq2$ and put $y=f(\gamma)$. By the polynomial comparison in that lemma,
\[
 y\in\mathfrak p_L^j,\qquad g=x-y\in\mathfrak P^m,\qquad
 \kappa_{\gamma'}(1+x)=\kappa_\gamma(1+y).
\]
Now $(1+y)^{-1}(1+x)=1+(1+y)^{-1}g$ and $(1+y)^{-1}g-g\in\mathfrak P^{m+j}$. The deep simple-character identity therefore gives
\[
 \theta(1+x)=\theta(1+y)\psi_F\bigl(\tr(\gamma g)\bigr).
\]
Furthermore
\[
 \gamma'(x-x^2/2)-\gamma(y-y^2/2)-Zy-\gamma g
 =Zg-\gamma(x^2-y^2)/2-Zx^2/2\in\mathfrak P,
\]
since $x^2-y^2\in\mathfrak P^{m+j}$. These identities prove~\eqref{eq:boundary-6-1} for $\gamma'$ at depth $j$.

After descending to $j_{\min}$, write $\gamma,L,u$ for the final data. All the changes after $\gamma_1$ lie in $\mathfrak P^{1-h}$, and $u-\varpi_{L_1}\in\mathfrak P^{h+2}$. Thus $\gamma-\beta\in\mathfrak P^{-h}$, and~\eqref{eq:boundary-6-2} gives the asserted bounds on $s=s_2(\gamma)$ and $t=\tr\gamma$. Put $N=\Nm_{L/F}(\gamma)$, so $v_F(N)=-m$. The derivative residue is still $D_0$, since $u^{-h}-\varpi_{L_1}^{-h}\in\mathfrak P$ and the trace of the inverse $h$th power reduces to the derivative residue by the trace calculation in Lemma~\ref{lem:boundary-field-correction}.

We now extend the final principal character. We have
\[
 N/A=\det(1+\gamma_1^{-1}(\gamma-\gamma_1))
 \in U_F^{\lceil(h+1)/3\rceil}.
\]
This subgroup lies in $U_E^{h+1}$, on which $\xi$ is trivial by Lemma~\ref{lem:boundary-field-correction}. Hence $\omega_\pi(N)=\omega_\pi(A)$. Also $\psi_F(3t)=1$ since $3v_F(t)\geq1-h$ and $h<3e$.

For clarity, put $\rho=\Nm_{L/F}(u)$. Applying the same trace calculation to $\rho^h\gamma^2$ gives
\[
 a^2D_0=\overline{\rho^h(t^2-2s)}=\overline{\rho^hs}.
\]
Indeed $v_F(\rho^ht^2)\geq(h+2)/3>0$. As $N\rho^m=[a]^3$, we obtain $\overline{s^2/N}=aD_0^2=r_1$. The characteristic polynomial gives
\[
 \gamma^3/N=1-s\gamma/N+t\gamma^2/N\in U_L^h,\qquad
 v_L(t\gamma^2/N)\geq h+1.
\]
At depth $h$ the quadratic term in~\eqref{eq:boundary-6-1} has trivial phase. Using $\Tr_{L/F}(\gamma^2)=t^2-2s$ and $v_F(st^2/N)>0$, we get
\[
 \lambda_\gamma(\gamma^3/N)
 =\psi_F\bigl(-s(t^2-2s)/N\bigr)=\Psi(-r_1).
\]
By Lemma~\ref{lem:boundary-initial-character} the required cube relation is therefore
\[
 \bigl(\xi(\beta)\psi_F(t)\bigr)^3
 =\omega_\pi(A)\Psi(-r_1)=\omega_\pi(N)\lambda_\gamma(\gamma^3/N).
\]
Since $\lambda_\gamma$ and $\omega_\pi$ agree on $U_F^1$, and $\gamma$ generates the order-three quotient $L^\times/(F^\times U_L^1)$, this relation gives the unique quasi-character in~\eqref{eq:boundary-6-7}.

Finally~\eqref{eq:boundary-6-1} at depth $h$ and trace duality give $\Sw_L(\chi_\gamma)=h$. Proposition~\ref{prop:imprimitive-list} gives irreducibility on wild inertia since $d_{L/F}-2=h$ and $3\nmid2h$. Conductor and determinant induction give Swan conductor $m$ and determinant $\omega_\pi$.
\end{proof}

\subsection{Comparison of twisted local factors}
\subsubsection{Comparison of inducing character values}\label{subsec:boundary-7}

Let $L=F[\gamma]$ and $\chi=\chi_\gamma$ be the inducing data of Proposition~\ref{prop:boundary-normalized-character}.

\begin{lemma}[Comparison of character values]\label{lem:boundary-full-character}
Let $\nu:F^\times\to\C^\times$ be a quasi-character with Swan conductor $d$, and choose its coefficient $c$ as in Lemma~\ref{lem:cubic-stationary-sum}, with $c=0$ for tame $\nu$. Define $v_c$ as in Lemma~\ref{lem:normalized-cubic-stationary}, with $E=L$ and $\beta=\gamma$; explicitly,
\begin{equation}\label{eq:boundary-7-1}
 v_c=
 \begin{cases}
  1+c/\gamma,&3d<m,\\
  1+\gamma/c,&3d>m.
 \end{cases}
\end{equation}
Then
\begin{equation}\label{eq:boundary-7-2}
 \frac{\chi(\gamma+c)\nu\bigl(\Nm_{L/F}(\gamma+c)\bigr)}
      {\xi(\beta+c)\nu\bigl(\Nm_{E/F}(\beta+c)\bigr)}
 =\psi_F(\tr \gamma)\,\kappa_\gamma(v_c).
\end{equation}
\end{lemma}
\begin{proof}
Put $Z=\gamma-\beta$. Since $3\nmid m$, exactly one case in~\eqref{eq:boundary-7-1} occurs, and in each case $v_c\in U_L^1$.
Since $\tr(\mathfrak p_{\mathfrak a})\subseteq\mathfrak p_F$, the character $X\mapsto\psi_F(\tr X)$ is trivial on $\mathfrak p_{\mathfrak a}$.
In the low range $3d<m$, put
\[
 K_c=(1+c/\beta)^{-1}c(\gamma^{-1}-\beta^{-1}).
\]
Then $K_c\in\mathfrak p_{\mathfrak a}^{3h-3d}\subset\mathfrak p_{\mathfrak a}^{h+1}$, and the quotient of the two unit $\theta$-values is $\psi_F(\tr(\beta K_c))$. On the other hand
$H_c=(\beta+c)^{-1}Z\in\mathfrak p_{\mathfrak a}^h$, and
\[
 \left\lceil h/3\right\rceil\ge\lfloor d/2\rfloor+1,\qquad
 \left\lceil m/3\right\rceil>d,\qquad h>d.
\]
The complete determinant $1+\tr H_c+s_2(H_c)+\det H_c$ therefore gives
\[
 \nu\!\left(\frac{\Nm_{L/F}(\gamma+c)}{\Nm_{E/F}(\beta+c)}\right)=\psi_F(c\tr H_c).
\]
The product of the two additive factors is
\[
 \psi_F\bigl(\tr(c(\beta+c)^{-1}Z\gamma^{-1}Z)\bigr)=1,
\]
because $c(\beta+c)^{-1}Z\gamma^{-1}Z\in\mathfrak p_{\mathfrak a}^{m-3d}\subset\mathfrak p_{\mathfrak a}$. Restoring \eqref{eq:boundary-6-7} proves \eqref{eq:boundary-7-2}.

In the case $3d>m$,
\[
 (1+\beta/c)^{-1}(1+\gamma/c)=1+H_c,\qquad
 H_c=(\beta+c)^{-1}Z\in\mathfrak p_{\mathfrak a}^{3d-h}\subset\mathfrak p_{\mathfrak a}^{h+1}.
\]
The relevant determinant bounds are
\[
 d-\lfloor h/3\rfloor\ge\lfloor d/2\rfloor+1,\quad
 2d-\lfloor m/3\rfloor>d,\quad 3d-h>d.
\]
They give the same norm linearization. Combined with the deep $\theta$-value, its phase is
\[
 \psi_F(\tr((\beta+c)H_c))
 =\psi_F(\tr Z)
 =\psi_F(\tr \gamma).
\]
Here $\chi(c)=\xi(c)=\omega_\pi(c)$. This proves \eqref{eq:boundary-7-2}. At $d=0$ use \eqref{eq:boundary-6-7} and $\Nm_{L/F}(\gamma)/A\in U_F^1$.
\end{proof}

\subsubsection{Stationary summation and epsilon factors}\label{subsec:boundary-8}\label{subsec:boundary-9}\label{subsec:boundary-10}

\begin{proof}[Completion of the proof of Theorem~\ref{thm:mixed-boundary}]
Proposition~\ref{prop:boundary-normalized-character} supplies $L$, $\gamma$, and $\chi$, together with the irreducibility, conductor, and determinant assertions. Fix a quasi-character $\nu:F^\times\to\C^\times$ with $d=\Sw_F(\nu)$, and choose $c$ and $v_c$ as in Lemma~\ref{lem:boundary-full-character}. It remains to compare the twisted local factors.

The final field $L=F[\gamma]$ has wild different $h$, and $\chi$ has Swan conductor $h$ and satisfies~\eqref{eq:boundary-6-1} at $j_{\min}=\lceil h/3\rceil$. Lemma~\ref{lem:normalized-cubic-stationary}, with $E=L$, $\beta=\gamma$, and $w=h$, uses exactly the principal unit $v_c$ of~\eqref{eq:boundary-7-1}, verifies the normalization depth required in Lemma~\ref{lem:cubic-stationary-sum}, and evaluates its correction as $\kappa_\gamma(v_c)$. Apply the two lemmas.

Let $\varpi_L$ be the final compatible uniformizer of $L$, so that $\gamma=[a]\varpi_L^{-m}$. Put $S=\max(m,3d)$ and $a_* =\overline{(\gamma+c)\varpi_L^S}$. The Gaussian in Lemma~\ref{lem:cubic-stationary-sum} and~\eqref{eq:sep-low-gauss-match} give $1$ for odd $S$ and $G_k(a_*)$ for even $S$. When $3d<m$, $a_*=a$ is the residue $\overline{\beta\varpi_E^m}$. When $3d>m$, $a_*=\overline{c\Nm_{L/F}(\varpi_L)^d}$, and Lemma~\ref{lem:cubic-quadratic-constants} gives $G_k(a_*/2)^3=G_k(a_*)$, identifying this factor with the cube of the rank-one Gaussian.

Apply local epsilon induction, with the discriminant twist, to~\eqref{eq:cubic-stationary-sum}, using~\eqref{eq:strict-residue-goal}. Lemma~\ref{lem:boundary-full-character} contributes the reciprocal of $\psi_F(\tr \gamma)\kappa_\gamma(v_c)$. The stationary additive phase is
\[
 \psi_L(\gamma+c)=\psi_F(\tr \gamma)\psi_F(3c).
\]
The factors $\psi_F(\tr \gamma)$ and $\kappa_\gamma(v_c)$ cancel. The remaining expression is
\[
 \xi(\beta+c)^{-1}\nu\bigl(\Nm_{E/F}(\beta+c)\bigr)^{-1}\psi_F(3c)
 \begin{cases}
 1,&S\text{ odd},\\
 G_k(a_*),&S\text{ even}.
 \end{cases}
\]
This is Theorem~\ref{thm:general-automorphic-factors} for the fixed adapted data $(E,\beta,\xi)$. Both twists have Swan conductor $S$, so~\eqref{eq:combined-matching} follows for every complex $s$.
\end{proof}

\section{Boundary construction by tame descent}\label{sec:mixed-descent}
Let $F$ be a nonarchimedean local field of mixed characteristic $(0,3)$, and let $\pi$ be a supercuspidal representation of $\GL_3(F)$ with $m=\Sw_F(\pi)>0$ prime to three. Let $\theta$ be a minimal simple character occurring in $\pi$, adapted to $\alpha$, put $E_0=F[\alpha]$ and $w=d_{E_0/F}-2$, and assume $m\leq2w$. Put $A=\Nm_{E_0/F}(\alpha)$, and retain the adapted data $(E,\beta,\xi)$ and $s_0\in F$ of Proposition~\ref{prop:mixed-depressed}; thus $E=F[\beta]$ and $\beta^3+s_0\beta=A$. Theorem~\ref{thm:mixed-boundary} applies when $m$ is even and the quartic~\eqref{eq:boundary-quartic} has a root in $k$, including when $s_0=0$. This section treats $s_0=0$ for both parities of $m$, and constructs primitive Weil representations when $s_0\ne0$ and the quartic has no root in $k$ (Remark~\ref{rem:boundary-primitivity}). Thus Theorems~\ref{thm:mixed-boundary} and~\ref{thm:boundary-tame-descent} overlap when $m$ is even, $s_0=0$, and the quartic has a root in $k$.

\subsection{Highly ramified twists}\label{subsec:retained-high}
\begin{lemma}\label{lem:cyclic-equality-high}
Let $\sigma$ be an irreducible cubic Weil representation of Swan conductor $m>0$ prime to three. Suppose a finite tame extension $T/F$ of degree prime to three, with ramification index $e_{T/F}$, admits a cyclic cubic extension $M/T$ of break $b$ and a quasi-character $\chi$ of $M^\times$ such that
\[
 \sigma|_{W_T}=\Ind_{W_M}^{W_T}\chi,\qquad
 \Sw_M\chi=2b,\qquad e_{T/F}m=4b.
\]
Let $\nu:F^\times\to\C^\times$ be a quasi-character of Swan conductor $d$ with $2d>m$. There exists $c\in F^\times$ such that $v_F(c)=-d$ and $\nu(1+x)=\psi_F(cx)$ for $x\in\mathfrak p_F^{\lfloor d/2\rfloor+1}$. Then
\[
 \varepsilon_F(s,\sigma\nu)
 =\det\sigma(c)^{-1}\varepsilon_F(s,\nu)^3.
\]
The supercuspidal representation with the parameter and characters of Proposition~\ref{prop:mixed-depressed} satisfies the same identity with $\omega_\pi$ in place of $\det\sigma$.
\end{lemma}
\begin{proof}
Lemma~\ref{lem:stationary}, with $a_F(\nu)=d+1$ and $c(\psi_F)=1$, supplies $c$ as stated. Write $e_T=e_{T/F}$, $d_T=e_Td>2b$ and $\nu_T=\nu\circ\Nm_{T/F}$. The trace pullback $\psi_T$ has conductor ideal $\mathfrak p_T$ by tameness. If $v_T(x)\geq k=\lfloor d_T/2\rfloor+1$, then
\[
 \Nm_{T/F}(1+x)\equiv1+\Tr_{T/F}x\pmod{\mathfrak p_F^{d+1}},
 \qquad v_F(\Tr_{T/F}x)\geq\lceil k/e_T\rceil>d/2.
\]
Indeed the terms of degree at least two in the norm expansion have $F$-valuation at least $\lceil 2k/e_T\rceil>d$. Hence $\nu_T(1+x)=\psi_T(cx)$ at this depth, and $v_T(c)=-d_T$ gives $\Sw_T(\nu_T)=d_T$.

Put $\mu=\nu_T\circ\Nm_{M/T}$, $d_M=3d_T-2b>4b$ and $j=d_M-2b$. The cyclic cubic has different exponent $2b+2$, so $c(\psi_M)=1-2b$. For $x\in\mathfrak p_M^j$ the trace ideal formula gives
\[
 \begin{gathered}
 v_T(\Tr_{M/T}x)\geq d_T-\lceil(2b-2)/3\rceil\geq d_T-b+1,\\
 v_T(\Tr_{M/T}(x^2))\geq2d_T-2b>d_T,\qquad
 v_T(\Nm_{M/T}x)\geq j>d_T.
 \end{gathered}
\]
Thus $s_2(x)=((\Tr_{M/T}x)^2-\Tr_{M/T}(x^2))/2$ has valuation greater than $d_T$, and $\mu(1+x)=\psi_M(cx)$ throughout $\mathfrak p_M^j$. As $v_M(c)=-3d_T$, this gives $\Sw_M(\mu)=d_M$.

Let $c_\mu$ be a coefficient for $\mu$ at depth $\lfloor d_M/2\rfloor+1$ as in Theorem~\ref{thm:DH}. Since $j\geq\lfloor d_M/2\rfloor+1$, comparison on $\mathfrak p_M^j$ gives
\[
 v_M(c-c_\mu)\geq c(\psi_M)-j,\qquad
 v_M(c_\mu)=c(\psi_M)-d_M-1.
\]
Consequently $c/c_\mu\in U_M^{2b+1}$ and $\chi(c_\mu)=\chi(c)$. Since $d_M>2\Sw_M(\chi)$, Theorem~\ref{thm:DH} gives
\[
 \Delta_M(\chi\mu)/\Delta_M(\mu)=\chi(c)^{-1}.
\]
The two nontrivial characters $\eta,\eta^{-1}$ of $\Gal(M/T)$ have Swan conductor $b$. By Theorem~\ref{thm:DH} their multipliers in the twists of $\nu_T$ are $\eta(c)^{-1},\eta(c)$, which cancel. Applying~\eqref{eq:induction} to $\chi\mu$ and $\mu$ and writing $\sigma_T=\sigma|_{W_T}$ gives
\[
 \frac{\Delta_T(\sigma_T\nu_T)}{\Delta_T(\nu_T)^3}
 =\chi(c)^{-1}=\det\sigma_T(c)^{-1}.
\]
Here $\det\Ind_{W_M}^{W_T}1=1$ since $M/T$ is cyclic of odd degree.

Put $n=[T:F]$, $\lambda=\lambda_{T/F}(\psi_F)$ and
\[
 R_F=\frac{\Delta_F(\sigma\nu)\det\sigma(c)}{\Delta_F(\nu)^3}.
\]
The sole break of $\sigma$ is $m/3<d$. Thus $\sigma\nu$ has break $d$, and both $\sigma\nu$ and $\nu$ have no wild inertia invariants. The determinant of the permutation representation of $W_F$ on $W_F/W_T$ has square one. Squaring the two identities of Lemma~\ref{lem:tame-local-constant-restriction} therefore gives
\[
 \bigl(\lambda^3\Delta_T(\sigma_T\nu_T)\bigr)^2
       =\Delta_F(\sigma\nu)^{2n},\qquad
 \bigl(\lambda\Delta_T(\nu_T)\bigr)^2=\Delta_F(\nu)^{2n}.
\]
Divide the first identity by the cube of the second. Since $c\in F^\times$, we have $\det\sigma_T(c)=\det\sigma(c)^n$. The calculation over $T$ now gives $R_F^{2n}=1$. On the other hand, the local congruence~\cite[Theorem~4.2]{DH81}, applied with $d>m/3$, gives $R_F\in\mu_{3^\infty}$. As $3\nmid2n$, we have $R_F=1$. The Swan conductor of $\sigma\nu$ is $3d$, so the identity holds for every $s$.

For the automorphic assertion use the adapted data of Proposition~\ref{prop:mixed-depressed} and put $h=\lfloor m/2\rfloor$. Equation~\eqref{eq:mixed-depressed-equation} gives
\[
 \Tr_{E/F}(\beta)=0,\qquad \Tr_{E/F}(\beta^2)=-2s_0.
\]
Since $v_E(\beta/c)=3d-m\geq h+1$, the adapted character identity gives
\[
 \xi(1+\beta/c)=\psi_F\bigl(\Tr_{E/F}(\beta^2)/c\bigr)
              =\psi_F(-2s_0/c)=1.
\]
Indeed $s_0=0$ or $v_F(s_0/c)=d-h\geq1$. By~\eqref{eq:mixed-depressed-norm},
\[
 \frac{\Nm_{E/F}(\beta+c)}{c^3}=1+\frac{s_0}{c^2}+\frac{A}{c^3}.
\]
Here $v_F(A/c^3)=3d-m>d$ and, when $s_0\ne0$, $v_F(s_0/c^2)=2d-h>d$. Thus $\nu(\Nm_{E/F}(\beta+c)/c^3)=1$ and $\xi(\beta+c)=\omega_\pi(c)$. Substitution in~\eqref{eq:general-automorphic-scalar} proves the assertion.
\end{proof}

\subsection{Cyclic cubic conjugation and the boundary quartic}\label{subsec:boundary-11}\label{subsec:cyclic-equality}

\begin{lemma}\label{lem:cyclic-equality-character}
Let $M/T$ be a totally ramified cyclic cubic extension with break $b>0$, $3\nmid b$, and let $\chi$ be a quasi-character of $M^\times$ of Swan conductor $2b$. Let $g$ generate $\Gal(M/T)$, and put $\nu=\chi^g/\chi$ and $\nu_2=\nu^g/\nu$. Then $\nu_2$ is unramified. For a uniformizer $\varpi_M$, define $a_g\in k_T^\times$ by $g(\varpi_M)/\varpi_M\equiv1+[a_g]\varpi_M^b\pmod{U_M^{b+1}}$. Then
\begin{equation}\label{eq:cyclic-second-quotient}
 \nu_2(\varpi_M)=\chi(1+[ba_g^2]\varpi_M^{2b}).
\end{equation}
If $\nu_2=1$, then $\tau=\Ind_{W_M}^{W_T}\chi$ has nine self-twists.
\end{lemma}
\begin{proof}
Put $u=\varpi_M$ and $\partial x=g(x)/x$ for $x\in M^\times$. Thus $\nu(x)=\chi(\partial x)$ and $\nu_2(x)=\chi(\partial^2x)$. By the definition of the break, $\partial u\in U_M^b\setminus U_M^{b+1}$, giving the stated $a_g$. Since $g$ fixes the residue lifts and $g(u)^i-u^i\in\mathfrak p_M^{i+b}$ for $i\geq1$, expansion in powers of $u$ gives
\[
 \partial(\mathcal O_M^\times)\subseteq U_M^{b+1},\qquad
 \partial(U_M^i)\subseteq U_M^{i+b}\quad(i\geq1).
\]
In particular $\partial^2(\mathcal O_M^\times)\subseteq U_M^{2b+1}$, so $\nu_2$ is unramified.

On the layer of index $b$, if $x\equiv1+[z]u^b\pmod{U_M^{b+1}}$, then
\[
 \partial x\equiv1+[ba_gz]u^{2b}\pmod{U_M^{2b+1}}.
\]
Indeed the error of depth $b+1$ disappears under $\partial$ at this precision, and $g(u)^b-u^b\equiv b[a_g]u^{2b}\pmod{\mathfrak p_M^{2b+1}}$. Taking $x=\partial u$ proves~\eqref{eq:cyclic-second-quotient}. Thus $\nu_2^3=1$, since the last nontrivial unit quotient for $\chi$ has exponent three. As $\nu_2^g=\nu_2$, we have
\[
 1=\chi^{g^3}/\chi=\nu\nu^g\nu^{g^2}=\nu^3\nu_2^3,
\]
so $\nu^3=1$. Also $\nu$ is trivial on $U_M^{b+1}$, and the displayed map on the layer of index $b$ is onto $U_M^{2b}/U_M^{2b+1}$ since $ba_g\ne0$. Hence $\Sw_M(\nu)=b$.

Suppose now $\nu_2=1$, so $\nu^g=\nu$. Regard $\chi,\nu$ as characters of $W_M$ by reciprocity and take a lift $t\in W_T$ of $g$, with $\chi(tht^{-1})=\chi^g(h)$. The three weights of $\tau|_{W_M}$ are $\chi,\chi\nu,\chi\nu^2$. Conjugating the argument by $t$ multiplies each by $\nu$, whence
\[
 \tau(t)\tau(h)=\nu(h)\tau(h)\tau(t)\qquad(h\in W_M).
\]
The operators $\tau(h)$ for $h\in W_M$ commute with one another. Choose $v\in W_M$ with $\nu(v)\ne1$. The two operators $\tau(t),\tau(v)$ therefore intertwine $\tau$ with twists by characters $\eta_1,\eta_2$ satisfying
\[
 \eta_1|_{W_M}=\nu,\quad\eta_1(t)=1,\qquad
 \eta_2|_{W_M}=1,\quad\eta_2(t)=\nu(v)^{-1}.
\]
Indeed, for either operator $B$ the relation $B\tau(x)B^{-1}=\eta(x)\tau(x)$ holds on the generators $W_M,t$. It extends to their products and inverses, and uniqueness of the scalar makes $\eta$ a character, continuous since $W_M$ is open. The nine products $\eta_1^i\eta_2^j$, $0\leq i,j<3$, are distinguished by evaluation at $v$ and $t$, as $\nu(v)$ has order three. The three inducing weights are distinct, so $\tau$ is irreducible, and Lemma~\ref{lem:general-self-twists} gives the opposite bound.
\end{proof}

\begin{proposition}[Boundary quartic and cyclic conjugation quotient]\label{prop:boundary-quartic-frobenius}
Assume the hypotheses of Theorem~\ref{thm:mixed-boundary} on $F$, $\psi_F$, $\pi$, $m=2h$, $(E,\beta,\theta,\xi)$, $s_0$, and $A$, except for the existence of a residue-quartic root. Put
\[
 C=\overline{s_0\varpi^h},\qquad D=\overline{A\varpi^m},\qquad P(y)=y^4-Cy^3+D^2.
\]
If $P$ has no root in $k$, its factorization type is $2+2$. Let $k'/k$ be a field extension containing a root $y_1$ of $P$, and put $r_1=y_1^2/D$. The other three roots correspond over $k'$ to the solutions of
\[
 z^3-z=-r_1.
\]

If $y_1\in k$, let $(L,\chi)$ be the normalized inducing data of Proposition~\ref{prop:boundary-normalized-character} constructed from $y_1$, and suppose that $L/F$ is cyclic. Let $\varpi_L$ be its compatible uniformizer, let $g$ be a generator of $\Gal(L/F)$, and put
$\nu_2=(\chi^g/\chi)^g/(\chi^g/\chi)$. Then
\[
 \nu_2(\varpi_L)=\Psi(hr_1).
\]
\end{proposition}
\begin{proof}
The derivative of~\eqref{eq:boundary-quartic} is $y^3$, and its discriminant is $D^6$, a nonzero square. Hence the Frobenius permutation of the four roots is even, so the possible factorization types are
\[
 1+1+1+1,\qquad 1+3,\qquad 2+2.
\] In particular, if there is no root over $k$, the factorization is $2+2$ and all roots appear over the quadratic extension.

For a root $y\ne y_1$ of $P$, put $v=y-y_1$. Since $P(y_1)=0$, one has
\[
 C=y_1+\frac{D^2}{y_1^3},\qquad
 v^3-\frac{D^2}{y_1^3}v^2+y_1^3=0.
\]
The substitution $z=r_1+y_1^3/(Dv)$ gives $z^3-z=-r_1$, with inverse $v=y_1^3/(D(z-r_1))$. Every solution of the Artin--Schreier equation satisfies $z\ne r_1$, since $r_1\ne0$. Thus the two root sets are identified over $k'$.

Now suppose $L/F$ is cyclic. Its break is $b_0=h/2$, since its wild different is $h$. Choose a generator $g$ of $\Gal(L/F)$. For the fixed uniformizer $\varpi_L$ of $L$, the definition of the break gives a unique $a_g\in k^\times$ such that
$g(\varpi_L)/\varpi_L=1+[a_g]\varpi_L^{b_0}$ modulo $U_L^{b_0+1}$. Put $\nu_g=\chi^g/\chi$ and $\nu_2=\nu_g^g/\nu_g$. The leading coefficient in
$f'_{\varpi_L}(\varpi_L)=(\varpi_L-g(\varpi_L))(\varpi_L-g^2(\varpi_L))$ gives $D_0=-a_g^2$. The identity on $U_L^{2b_0}$ and the coefficient relation from the boundary construction are
\[
 \chi(1+[z]\varpi_L^{2b_0})=\Psi(aD_0z),\qquad r_1=aD_0^2.
\]
Equation~\eqref{eq:cyclic-second-quotient}, with $M=L$, $T=F$ and $b=b_0$, gives
\[
 \nu_2(\varpi_L)
 =\chi(1+[b_0a_g^2]\varpi_L^{2b_0})
 =\Psi(-b_0aD_0^2)=\Psi(hr_1),
\]
since $-b_0=2b_0=h$ in $k$.
\end{proof}

\subsection{Self-twists of the supercuspidal representation}\label{subsec:descent-15}

Let $T$ be a local field of mixed characteristic $(0,3)$, put $e_T=v_T(3)$, and fix an additive character $\psi_T:T\to\C^\times$ of conductor ideal $\mathfrak p_T$. Let $b$ be a positive integer, assume $3\nmid b$ and $2b<3e_T$, and put $m_T=4b$. Fix adapted cubic data $(E,\beta,\theta,\xi)$ of Swan conductor $m_T$ over $T$, relative to $\psi_T$, as in Subsection~\ref{subsec:adapted-character-model}. Thus $E=T[\beta]$. Assume that $\beta^3+s_0\beta=A$ for $s_0\in T$ and $A\in T^\times$ with $v_T(A)=-4b$, and that either $s_0=0$ and $\Sw_E(\xi)\le2b-1$, or $v_T(s_0)=-2b$ and $\Sw_E(\xi)=2b$. Put $\pi_T=\pi(E,\beta,\xi)$.

Define $\Psi_T(z)=\exp(2\pi i\Tr_{k_T/\mathbf F_3}(z)/3)$ for $z\in k_T$, and assume $\psi_T(x)=\Psi_T(\epsilon_\psi\bar x)$ for $x\in\mathcal O_T$, with $\epsilon_\psi\in\mathbf F_3^\times$. Write $\operatorname{gr}(T)=\bigoplus_{j\in\mathbf Z}\mathfrak p_T^j/\mathfrak p_T^{j+1}$. Identities in this ring refer to the initial forms of the indicated elements.

\begin{proposition}[Automorphic self-twist bound]\label{prop:source-self-twist-bound} Every nontrivial self-twist $\eta$ of $\pi_T$ has Swan $b$. The leading class of a linearizing coefficient $c$ determines $\eta$ uniquely and satisfies the following identity in the associated graded ring of $T$:
\begin{equation}
{c^9+s_0^3c^3+A^2c=0.}
 \label{eq:boundary-15-2}
\end{equation}
Thus $| X(\pi_T)|\le9$.
\end{proposition}
\begin{proof}
Let $\mathfrak a$ be the Iwahori order of the adapted datum and put $\mathfrak P=\mathfrak p_{\mathfrak a}$, $U_{\mathfrak a}^j=1+\mathfrak P^j$ for $j\geq1$. Central characters give $\eta^3=1$. A tame $\eta$ is therefore unramified, since $3\nmid |k_T^\times|$. In that case Theorem~\ref{thm:general-automorphic-factors} gives the multiplier $\eta(A)^{-1}$, so a self-twist has $\eta(A)=1$ and is trivial since $3\nmid v_T(A)$. Thus a nontrivial self-twist is wild. Put $d=\Sw_T(\eta)>0$. By Theorem~\ref{thm:general-automorphic-factors}, $3d<m_T$. Take any coefficient $c$ as in Lemma~\ref{lem:stationary}, so that
\[
 v_T(c)=-d,\qquad \eta(1+x)=\psi_T(cx)
 \quad(x\in\mathfrak p_T^{\lfloor d/2\rfloor+1}),
 \qquad \ell=m_T-3d>0.
\]

The characters $\theta$ and $\theta(\eta\circ\det)$ intertwine since both occur in $\pi_T$. The local conjugacy theorem gives $g\in U_{\mathfrak a}^1$ conjugating the first to the second. We use here and below~\cite[Section~2.5, Note~(2), p.~1977; Section~2.3, Remarks~(2)--(3), p.~1975; Section~6.1, Proposition~(2), p.~2005]{BH19Car}, with the underlying intertwining statements~\cite[(3.5.11) and (3.3.2)]{BK93}. On $U_{\mathfrak a}^{2b+1}$ the determinant twist has phase $X\mapsto\psi_T(c\tr X)$ at $1+X$. Indeed $\tr X$ has valuation at least $\lceil(2b+1)/3\rceil>d/2$, and the higher determinant terms have valuation at least $\lceil(4b+2)/3\rceil>d$. Trace duality gives
\[
 B=g\beta g^{-1}\equiv\mu=\beta+c\pmod{\mathfrak P^{-2b}}.
\]
Put $f(X)=X^3+s_0X-A$. Since $f(B)=0$ and $B,\mu\in\mathfrak P^{-m_T}$, subtraction of the cubes gives
\[
 f(\mu)\in E\cap\mathfrak P^{-2m_T-2b}=\mathfrak p_E^{-2m_T-2b}.
\]
For either sign, expansion at $\beta$ gives
\[
 f(\beta\pm c)-(\pm c)^3\in\mathfrak p_E^{-6b-3d},
\]
using $v_E(3)=3e_T>2b$, $v_E(s_0)\geq-6b$ and $3d<4b$. Since $-6b-3d>-2m_T-2b$, this gives $-9d=v_E(c^3)\geq-2m_T-2b$, or $3\ell\geq2b$. Write
\[
 \rho=\min(3\ell,2b+\ell)\geq2b.
\]

Identify $E$ with its multiplication operators. In the basis $1,\beta,\beta^2$ let $C_c$ send $p(\beta)$ to $p(\beta+c)$ for $\deg p\leq2$. Then $C_c^{-1}=C_{-c}$ and $C_c-1\in\mathfrak P^\ell$, since the orders of the three terms in the basis expansion are distinct modulo three. The error $R=C_c\beta C_c^{-1}-(\beta+c)$ vanishes on $1,\beta$ and sends $\beta^2$ to $-f(\beta+c)$. In particular
\[
 R=(-c^3-s_0c,-3c^2,-3c)^{\mathrm t}(0,0,1),\qquad
 R\in\mathfrak P^{\rho-m_T}.
\]
Indeed $v_E(f(\beta+c))\geq\rho-3m_T$ and $v_E(\beta^2)=-2m_T$. The same estimate holds for the opposite translation.

For $y=p_y(\beta)\in U_E^j$, $j\geq1$, put $\phi_c(y)=p_y(\beta-c)$, with $\deg p_y\leq2$. Applying the two estimates to the terms of $p_y(\beta)-1$ gives
\[
 \phi_c(y)-y\in\mathfrak p_E^{j+\ell},\qquad
 C_c^{-1}yC_c-\phi_c(y)\in\mathfrak P^{j+\rho}.
\]
For the second estimate, replacing $\beta-c$ by its conjugation approximation in the linear and quadratic terms introduces errors of orders at least $\rho-m_T$ and $\rho-2m_T$, respectively, before multiplication by their coefficients. Thus $C_c$ and its inverse preserve $H^1=U_E^1U_{\mathfrak a}^{2b+1}$. Since $\rho-m_T\geq-2b$, the characters $u\mapsto\theta(C_c^{-1}uC_c)$ and $\theta(\eta\circ\det)$ belong to the same simple-character set $\mc C(\mathfrak a,\beta+c,\psi_T)$ of Section~\ref{sec:all-conductor-classification}. Both occur in $\pi_T$, so the same-set intertwining theorem gives equality. Writing $C_c^{-1}yC_c=\phi_c(y)(1+Y_y)$, where $Y_y\in\mathfrak P^{j+\rho}$, we get
\begin{equation}\label{eq:boundary-15-7}
 \eta(\Nm_{E/T}y)=\xi(\phi_c(y)/y)\,\psi_T\bigl(\tr(\beta Y_y)\bigr).
\end{equation}
Only the action on $H^1$ is needed, including when $\rho=2b$.

We combine the two contributions before evaluating the trace. Put $w=d_{E/T}-2$. The derivative $3\beta^2+s_0$ and~\eqref{eq:minimal-cubic-derivative} give $w\geq2b$. Suppose
\[
 j+\ell\geq2b,\qquad 2j+\rho\geq m_T+1.
\]
Write $X=C_c^{-1}yC_c$, $u=\phi_c(y)-y$ and $Z=X-\phi_c(y)$. Then $Xy^{-1}\in H^1\cap U_{\mathfrak a}^{2b}$ and
\[
 Xy^{-1}-1=X-y+u(y^{-1}-1)+Z(y^{-1}-1).
\]
The last two terms lie respectively in $\mathfrak p_E^{2b+1}$ and $\mathfrak P^{m_T+1}$. After multiplication by $\beta$ the first has trivial $\psi_E$-value since $c(\psi_E)=1-w$, and the second has trace in $\mathfrak p_T$. Thus by adaptedness we can evaluate the right side of~\eqref{eq:boundary-15-7} as $\theta(Xy^{-1})$, obtaining
\[
 \eta(\Nm_{E/T}y)=\psi_T\bigl(\tr(\beta(C_c^{-1}yC_c-y))\bigr).
\]

If $d<b$, take $j=d$. Then $j+\ell>2b$ and $j+\rho>m_T$, so the same estimates on $u,Z$ make this phase trivial for every $y\in U_E^d$. But for $x\in\mathfrak p_E^d$, the trace ideal formula and $w\geq2b$ put $\Tr_{E/T}x$ and $\Tr_{E/T}(x^2)$ in $\mathfrak p_T^{d+1}$. Hence $\Nm_{E/T}(1+x)\equiv1+\Nm_{E/T}x\pmod{U_T^{d+1}}$. On writing $x=[z]\varpi_E^d$ the last norm is $[z]^3\Nm_{E/T}(\varpi_E)^d$, so these units cover the depth-$d$ quotient. This contradicts $\Sw_T(\eta)=d$.

For $d\geq b$ take $j=9d-8b$ and $y=1+z\beta^2$ with $z\in\mathfrak p_T^{3d}$. We have $y\in U_E^j$, $j+\ell=6d-4b\geq2b$, and $2j+\rho=9d-4b\geq m_T+1$. Cyclicity of the trace and the rank-one formula for $R$ give
\[
 \begin{aligned}
 \tr(\beta(C_c^{-1}yC_c-y))
 &=\tr((c+R)y)\\
 &=c(3-2s_0z)-3c+z(-c^3+2s_0c)=-zc^3.
 \end{aligned}
\]
Here $\tr(R\beta^2)$ is the coefficient of $\beta^2$ in $-\beta^2f(\beta+c)$, evaluated using $\beta^3=A-s_0\beta$. Since $zc^3$ is integral, the phase is $\psi_T(2zc^3)$. On the other hand, the cubic equation gives the exact norm
\begin{equation}\label{eq:self-twist-quadratic-norm}
 \Nm_{E/T}(1+z\beta^2)=1-2s_0z+s_0^2z^2+A^2z^3.
\end{equation}
If $d>b$, all three nonconstant terms have valuation greater than $d$, whereas $z\mapsto\psi_T(2zc^3)$ is nontrivial on $\mathfrak p_T^{3d}$. Thus $d=b$.

At $d=b$ the square term in~\eqref{eq:self-twist-quadratic-norm} has valuation at least $2b$ and the other nonconstant terms have valuation at least $b$. Linearization gives
\[
 \psi_T\bigl(c(-2s_0z+A^2z^3)\bigr)=\psi_T(2zc^3)
 \qquad(z\in\mathfrak p_T^{3b}).
\]
Fix a uniformizer $\varpi_T$ and put $x=\overline{c\varpi_T^b}$, $S=\overline{s_0\varpi_T^{2b}}$, $B_0=\overline{A\varpi_T^{4b}}$. Varying $\overline{z/\varpi_T^{3b}}$ and using Frobenius invariance of the absolute trace gives
\[
 \epsilon_\psi Sx+(\epsilon_\psi x B_0^2)^{1/3}=-\epsilon_\psi x^3.
\]
Cubing and using $\epsilon_\psi^2=1$ gives $x^9+S^3x^3+B_0^2x=0$, which is~\eqref{eq:boundary-15-2} in degree $-9b$.

The restriction of $\eta$ to $U_T^b$ determines $x$ by nondegeneracy of the residue trace pairing. Conversely, two self-twists with the same $x$ have quotient trivial on $U_T^b$, so their quotient is trivial by the conductor assertion just proved. Assigning zero to the trivial self-twist embeds $X(\pi_T)$ in the roots of the degree-nine polynomial above, proving the bound.
\end{proof}

\subsection{Construction over a tame extension and Galois descent}\label{subsec:descent-16}
Return to the adapted data $(E,\beta,\xi)$ and coefficients $A,s_0$ over $F$ fixed in Proposition~\ref{prop:mixed-depressed}.

\subsubsection{Tame base change for the boundary construction}\label{subsec:descent-16-1}

\begin{lemma}[Tame splitting field for the boundary construction]\label{lem:boundary-tame-splitting}
Suppose $s_0=0$, or $s_0\ne0$ and the residue quartic~\eqref{eq:boundary-quartic} has no root over $k_F$. Let $T/F$ be the splitting field of $Q_8(x)=x^8+s_0^3x^2+A^2$. Then $T/F$ is tame Galois of two-power degree, and $4\mid e(T/F)m$.

When $s_0\ne0$, the initial forms of the eight roots, together with zero, form a two-dimensional $\F_3$-space $V$, whose lines correspond to the residue-quartic roots by $\bar s_1=\bar s_0+\bar c^2$.
\end{lemma}
\begin{proof}
Every root $c$ has $F$-valuation $-m/4$, by the Newton polygon. Thus $4\mid e(T/F)m$. Suppose first that $s_0=0$. Put $i=c^4/A$, so that $i^2=-1$. Since $-2$ is a square in $F$, $(1+i)/\sqrt{-2}$ is a primitive eighth root of unity. Hence $T=F(c)$. The extension $F(i)/F$ is unramified of degree at most two, and adjoining $c^2$ and then $c$ gives two extensions of degree at most two. In particular $[T:F]\mid8$ and $e(T/F)\mid4$.

Suppose now that $s_0\ne0$, and write $m=2h$. Use $C,D,P$ as in Proposition~\ref{prop:boundary-quartic-frobenius}. After scaling $x$ by an element of valuation $-h/2$ and dividing by its eighth power, the reduction of $Q_8$ is separable. Indeed a common root with the derivative would make the constant term zero. Thus the eight roots have distinct initial forms. Together with zero they form a two-dimensional $\F_3$-space $V$, since in the graded residue field their equation is
\[
 \bar c^9+\bar s_0^{\,3}\bar c^3+\bar A^2\bar c=0.
\]
Put $u=\overline{c^2\varpi^h}$. Then $u^4+C^3u+D^2=0$, or equivalently $P(C+u)=0$. Two roots give the same $u$ precisely when they differ by a sign. This gives the asserted correspondence $\bar s_1=\bar s_0+\bar c^{\,2}$.

Let $d$ be a second root, $v=\overline{d^2\varpi^h}$ and $z=\overline{d/c}$. If $v\ne u$, eliminating $C^3$ gives
\[
 uv(u-v)^2=D^2,\qquad z^2u=v,\qquad zu(u-v)=\pm D.
\]
Consequently an automorphism fixing $u,v$ fixes $z$, and one interchanging $u,v$ takes $z$ to $-z^{-1}$. In the former assertion we may allow $u=v$, since then $z=\pm1$.

Put $H=\Gal(T/F)$ and $\delta(g)=\overline{g(c)/c}$. By Proposition~\ref{prop:boundary-quartic-frobenius} the four values of $u$ form two Frobenius orbits of length two. If $\delta(g)=1$, then $g$ fixes $u$, hence all four values, and therefore all the ratios $z$. It fixes the initial form of every root, so $g=1$. Since
\[
 \delta(gg')=g(\delta(g'))\delta(g),\qquad
 \delta(g)^2u=g(u),
\]
$\delta$ is injective and takes at most four values. For a lift $\sigma$ of Frobenius the interchange formula gives $\delta(\sigma^2)=-1$. Thus $\sigma^2(c)=-c$ and
\[
 H=\langle\sigma\rangle\simeq C_4.
\]
If $h$ is even, $\sigma^2$ moves $\overline{c\varpi^{h/2}}$, so $f_{T/F}=4$ and $e(T/F)=1$. If $h$ is odd, $2\mid e(T/F)$ and $2\mid f_{T/F}$, giving $e(T/F)=f_{T/F}=2$.

We also record the $H$-invariant alternating pairing
\[
 \langle c,d\rangle_V=\overline{(c^3d-cd^3)/A}\in\F_3.
\]
Indeed its cube equals itself by the additive equation above, and for $cd\ne0$ it vanishes precisely when $\overline{d/c}\in\F_3$.
\end{proof}

When $s_0\ne0$ and the quartic has a root over $k_F$, apply Theorem~\ref{thm:mixed-boundary} directly. Otherwise use the field $T$ of Lemma~\ref{lem:boundary-tame-splitting}, and put $e_{T/F}=e(T/F)$, $b=e_{T/F}m/4$, and $m_T=e_{T/F}m=4b$.

\subsubsection{Norm pullback of characters}\label{subsec:descent-16-2}

Put $K=ET$, and define \begin{equation*}
\xi_T=\xi\circ \Nm_{K/E},\qquad
 \psi_T=\psi_F\circ\Tr_{T/F},\qquad
 \psi_K=\psi_{E}\circ\Tr_{K/E}=\psi_T\circ\Tr_{K/T}.
\end{equation*}

Define $\psi'_T(x)=\psi_T(e_{T/F}^{-1}x)$, $\beta'=e_{T/F}\beta$, $s'=e_{T/F}^2s_0$, and $A'=e_{T/F}^3A$.

\begin{lemma}[Norm pullback of adapted boundary data]\label{lem:boundary-norm-pullback}
The algebra $K$ is a field. The data $(K,\beta,\xi_T)$ are adapted over $T$ and define a supercuspidal representation $\pi_T$ of Swan conductor $m_T$ and central character $\omega_{\pi_T}=\omega_\pi\circ\Nm_{T/F}$. The residue coefficient of $\psi_T$ is $\epsilon_\psi=\bar e_{T/F}\in\F_3^\times$. The same $\xi_T$ is adapted for $(\beta',s',A',\psi'_T)$, and $\psi'_T$ has canonical residue character.

For any finite separable extension $M/N$ of local fields, write $\Nm_{M/N}(1+x)=1+\sum_{i=1}^{[M:N]}N_i(x)$ with $N_i$ homogeneous of degree $i$. For every integer $j\ge1$,
\begin{equation}\label{eq:boundary-16-8}
 v_N(N_i(x))\ge\left\lceil\frac{ij}{e(M/N)}\right\rceil
 \qquad(x\in\mathfrak p_M^j).
\end{equation}
\end{lemma}
\begin{proof}
Since $[T:F]$ is prime to three, $K$ is a field and $[K:E]=[T:F]$. We verify adaptedness of $\beta$ and $\xi_T$ before applying the local character model.

Put $n=[K:E]=[T:F]$ and define the degree-$i$ norm coefficients $N_i(x)\in E$ by
\[
\Nm_{K/E}(1+x)=1+N_1(x)+\cdots+N_n(x).
\]
For a finite separable extension $M/N$ of local fields, every conjugate of $x\in\mathfrak p_M^j$ has extended $N$-valuation at least $j/e(M/N)$. Each degree-$i$ product therefore has valuation at least $ij/e(M/N)$; their sum lies in $N$, proving~\eqref{eq:boundary-16-8}. Apply this bound to $K/E$, with $e(K/E)=e_{T/F}$. When $s_0\ne0$, at $j=e_{T/F}h$, the trace has depth at least $h$, and every term of degree at least two has depth at least $2h\ge h+1$. They are killed by the conductor of $\xi$. Consequently \begin{equation*}
\xi_T(1+x)=\xi(1+\Tr_{K/E}x)
 =\psi_{E}(\beta\Tr_{K/E}x)=\psi_K(\beta x).
\end{equation*} At depth $e_{T/F}h+1$, the intersection prescription is trivial. The derivative $3\beta^2+s_0$ gives $d_{K/T}-2=e_{T/F}h$. This proves the even adaptedness condition and the deep character-model compatibility.

For $s_0=0$, $\Sw_{E}(\xi)\le\lfloor(m-1)/2\rfloor$. Tame norm conductor scaling gives $\Sw_K(\xi_T)=e_{T/F}\Sw_{E}(\xi)<e_{T/F}m/2$. When $s_0=0$, the wild different is $3e_{T/F}e$, and $e_{T/F}m<6e_{T/F}e$, so $\psi_K(\beta x)$ is also trivial at the required field half-depth. This proves adaptedness for either parity of $m$. The character model of Section~\ref{sec:general-automorphic-factors} now defines the supercuspidal representation $\pi_T$ from $\beta$ and $\xi_T$, with Swan conductor $m_T=e_{T/F}m$.

The central character is $\omega_{\pi_T}=\omega_\pi\circ\Nm_{T/F}$. For $x\in\mathcal O_T$,
\[
 \psi_T(x)=\Psi_T(\bar e_{T/F}\bar x),\qquad \psi'_T(x)=\Psi_T(\bar x).
\]
Put $\psi'_K=\psi'_T\circ\Tr_{K/T}$. Since $\beta'=e_{T/F}\beta$,
\[
 \psi'_K(\beta'x)=\psi_K(\beta x)\qquad(x\in K).
\]
Thus $\xi_T$ is adapted to $\beta'$ relative to $\psi'_T$. Its value at $\beta'$ is
\[
 \xi_T(\beta')=\xi(e_{T/F}\beta)^{[T:F]}
 =\omega_\pi(e_{T/F})^{[T:F]}\xi(\beta)^{[T:F]}.
\]
For a leading root $c$ and its cubic coefficient $s_1=s_0+c^2$ in the graded field, the rescaled coefficients are $c'=e_{T/F}c$ and $s'_1=e_{T/F}^2s_1$. If $r_1=\overline{s_1^2/A}$ and $r'_1=\overline{(s'_1)^2/A'}$, then $r'_1=\bar e_{T/F} r_1$. Substitution, using $\bar e_{T/F}^2=1$, preserves the leading equations. Since $e_{T/F}$ is a unit and $\psi_T(x)=\psi'_T(e_{T/F}x)$, the change-of-additive-character formula multiplies both epsilon factors by the common determinant value at $e_{T/F}$.
\end{proof}

\subsubsection{Self-twists after tame base change}\label{subsec:descent-16-3}\label{subsec:descent-17-1}

\begin{proposition}[Self-twists after tame base change]\label{prop:tame-base-self-twists}
Let $T/F$, $\pi_T$, and the primed boundary data be as in Lemmas~\ref{lem:boundary-tame-splitting} and~\ref{lem:boundary-norm-pullback}. Let
\[
 \tau=\delta_{L/T}\otimes\Ind_{W_L}^{W_T}\chi_T
\]
be the Weil representation supplied by Theorem~\ref{thm:mixed-boundary} over $T$, using these primed data. Then $L/T$ is cyclic of break $b$, $\Sw_L(\chi_T)=2b$, and $\tau$ matches $\pi_T$ after every quasi-character twist. Moreover,
\[
 |X(\tau)|=9,\qquad X(\tau)=X(\pi_T).
\]
Under the leading-coefficient identification, $H=\Gal(T/F)$ acts on $X(\tau)$ by its field action and preserves a nondegenerate alternating $\F_3$-valued form $\langle\ ,\ \rangle_{X(\tau)}$.
\end{proposition}
\begin{proof}
Lemma~\ref{lem:boundary-tame-splitting} shows that $b=e_{T/F}m/4$ is a positive integer prime to three. Put $h_T=m_T/2=2b$ and $e_T=v_T(3)=e_{T/F}e$. Then $h_T<3e_T$, since $m<6e$. Lemma~\ref{lem:boundary-norm-pullback} gives adapted data for $\pi_T$ relative to $\psi'_T$, whose residue character is canonical. Since $e_{T/F}$ is a unit in $T$, the primed data satisfy
\[
 (\beta')^3+s'\beta'=A',\qquad v_T(A')=-m_T,
\]
and either $s'=0$ or $v_T(s')=-h_T$. The root correspondence of Lemma~\ref{lem:boundary-tame-splitting}, after rescaling by $e_{T/F}$, gives all four roots of the primed residue quartic in $k_T$; when $s_0=0$, the same conclusion follows by squaring the roots of $x^8+(A')^2$.

Thus Theorem~\ref{thm:mixed-boundary} applies over $T$ to $(\beta',s',A',\psi'_T)$ and any residue-quartic root. Lemma~\ref{lem:boundary-field-correction} gives $\Sw_K(\xi_T)\leq h_T-1$ if $s'=0$, and $\Sw_K(\xi_T)=h_T$ otherwise. Let $L/T$ and $\chi_T:L^\times\to\C^\times$ be the inducing field and quasi-character supplied by that construction. It gives
\[
\tau=\delta_{L/T}\otimes\operatorname{Ind}_{W_L}^{W_T}\chi_T,
 \qquad \det\tau=\omega_{\pi_T},
 \qquad \Sw_T(\tau)=m_T.
\]
It is irreducible on wild inertia and matches $\pi_T$ after every quasi-character twist.

Let $s'_1$ be the linear coefficient of the initial trace-zero cubic supplied by the boundary construction for $(\beta',s',A',\psi'_T)$, and put $r'_1=\overline{(s'_1)^2/A'}\in k_T$. In the graded field, choose a nonzero root $c'$ of $(c')^8+(s')^3(c')^2+(A')^2=0$ such that $s'_1=s'+(c')^2$. For $s_0\ne0$ this is the correspondence of Lemma~\ref{lem:boundary-tame-splitting} after scaling by $e_{T/F}$; for $s_0=0$ it follows directly by squaring the roots of $(c')^8+(A')^2=0$. Cubing $s'_1=s'+(c')^2$ in the graded field and using the root equation gives
\[
 (c')^2(s'_1)^3=-(A')^2,\qquad
 -s'_1=\left(\frac{A'}{c's'_1}\right)^2.
\]
Since $v_T(s'_1)=-2b$ is even, Hensel's lemma makes $-s'_1$ a square in $T$. Write $x^3-tx^2+s_2x-n$ for the minimal polynomial of the final parameter $\gamma$. By Proposition~\ref{prop:boundary-normalized-character},
\[
 v_L(\gamma)=-4b,\qquad v_L(t)\ge1-2b,\qquad
 v_T(s_2-s'_1)\ge1-2b.
\]
Over $L$, division by $x-\gamma$ leaves the quadratic
\[
 x^2+(\gamma-t)x+\gamma^2-t\gamma+s_2.
\]
Its discriminant is
\[
 t^2+2t\gamma-3\gamma^2-4s_2
 \equiv-4s'_1\pmod{\mathfrak p_L^{1-6b}},
\]
since $v_L(3\gamma^2)=3e_T-8b>-6b$. As $v_L(s'_1)=-6b$, the quadratic splits by Hensel's lemma. Thus $L/T$ is cyclic. Since $d_{L/T}-2=2b$, its break is $b$. Also $\Sw_L(\chi_T)=2b$ and $\delta_{L/T}=1$. The determinants agree, so changing $\psi'_T$ back to $\psi_T$ preserves the matching.

Let $g$ generate $\Gal(L/T)$, and let $\nu_2$ be the second conjugation quotient of Lemma~\ref{lem:cyclic-equality-character} for $\chi_T$. Choose the compatible uniformizer $\varpi_L$ from the boundary construction. All four quartic roots lie in $k_T$. By Proposition~\ref{prop:boundary-quartic-frobenius}, the equation $z^3-z=-r_1'$ splits over $k_T$, so $\Tr_{k_T/\mathbf F_3}(r_1')=0$ and
\[
\nu_2(\varpi_L)=\Psi_T(2b\,r_1')=1.
\]
The character $\nu_2$ is unramified by Lemma~\ref{lem:cyclic-equality-character}, so its value at $\varpi_L$ proves $\nu_2=1$. The same lemma gives nine cubic self-twists of $\tau$.

For $\eta\in X(\tau)$, matching over $T$ gives equal character-twisted epsilon factors for $\pi_T\eta$ and $\pi_T$, and their central characters agree. The local converse theorem (Theorem~\ref{thm:converse}) gives $\pi_T\eta\simeq\pi_T$. Thus $X(\tau)\subset X(\pi_T)$. Proposition~\ref{prop:source-self-twist-bound} and $|X(\tau)|=9$ imply
\[
X(\tau)=X(\pi_T).
\]
We check the $H$-action. For $g\in H$ and a quasi-character $\nu$ of $T^\times$, put $\nu^g=\nu\circ g$. We have
\[
 \varepsilon(s,\pi_T\nu^g,\psi_T)=\varepsilon(s,\pi_T\nu,\psi_T).
\]
Indeed, in Theorem~\ref{thm:general-automorphic-factors}, if $a$ linearizes $\nu$, then $g^{-1}a$ linearizes $\nu^g$. Extend $g$ to $K$ by the identity on $E$. It takes $\beta+g^{-1}a$ to $\beta+a$ and $P_{g^{-1}a}$ to $P_a$, and fixes $\xi_T$ and $\psi_T$. Thus the factors in~\eqref{eq:general-automorphic-core} agree. In~\eqref{eq:general-automorphic-scalar} the same comparison applies to $P_a/a^3$, and the rank-one factors agree by change of variable. Applying the identity to $\nu\eta$ and $\nu$ for $\eta\in X(\pi_T)$ gives $\eta^g\in X(\pi_T)$ by Theorem~\ref{thm:converse}, since $\eta^3=1$.

The leading classes of the nine self-twists exhaust the roots of~\eqref{eq:boundary-15-2}. If $\eta_c$ denotes the self-twist with leading class $c$, then $\eta_c^g=\eta_{g^{-1}c}$ by the same change of linearizing coefficient. Multiplication adds the leading classes. Put
\[
 \langle\eta_c,\eta_d\rangle_{X(\tau)}
 =\overline{\frac{\epsilon_\psi}{A}(c^3d-cd^3)}.
\]
This alternating form is $H$-invariant. Its cube equals itself by~\eqref{eq:boundary-15-2}, and for $c\ne0$ its kernel in the second variable is $\F_3c$. This proves the assertion.
\end{proof}

\subsubsection{Galois invariance and descent}\label{subsec:descent-17-2}\label{subsec:source-linear-descent}

\begin{lemma}[Galois invariance and descent]\label{lem:linear-Galois-invariance}
The Weil representation $\tau$ of Proposition~\ref{prop:tame-base-self-twists} extends to a Weil representation $\Sigma$ of $W_F$, irreducible on $I_F$, with Swan conductor $m$ and determinant $\omega_\pi$.
\end{lemma}
\begin{proof}
Let $g\in H=\Gal(T/F)$. Conjugation carries $\tau$ to a representation $\tau^g$ with determinant $\omega_{\pi_T}$, since $\omega_{\pi_T}=\omega_\pi\circ\Nm_{T/F}$. The invariance of $\psi_T$ and the twisted factor identity proved in Proposition~\ref{prop:tame-base-self-twists} give, for every quasi-character $\nu$ of $T^\times$,
\[
 \varepsilon(s,\tau^g\nu,\psi_T)
 =\varepsilon(s,\pi_T\nu,\psi_T).
\]
Indeed, conjugating the twist back to $\tau$ replaces $\nu$ by its pullback under the inverse automorphism. Matching over $T$ and the invariance just proved remove this change of character.

By Lemma~\ref{lem:general-self-twists} and $|X(\tau)|=9$,
\[
 \operatorname{End}(\tau)=\bigoplus_{\eta\in X(\tau)}\C A_\eta,
 \qquad \tau(w)A_\eta\tau(w)^{-1}=\eta(w)A_\eta.
\]
Thus the projective kernel of $\tau$ is exactly $\bigcap_{\eta\in X(\tau)}\ker\eta$, and its projective quotient has order nine. The commutator pairing of Lemma~\ref{lem:general-self-twists} is $\langle\ ,\ \rangle_\tau:X(\tau)\times X(\tau)\to\mu_3$. Identify $\mu_3$ with the additive group of $\mathbf F_3$ using the fixed primitive root $\exp(2\pi i/3)$. Since $X(\tau)$ has dimension two over $\mathbf F_3$, this pairing equals $\langle\ ,\ \rangle_{X(\tau)}$ or its negative. Both are $H$-invariant by Proposition~\ref{prop:tame-base-self-twists}. Hence $\tau$ and $\tau^g$ have the same commutator pairing on their character-labelled endomorphism spaces.

Choose a basis $\eta_1,\eta_2$ of $X(\tau)$. Rescale generators $A_1,A_2$ of its two eigenspaces so that $A_1^3=A_2^3=1$. They satisfy $A_1A_2=\zeta A_2A_1$ for a nontrivial $\zeta\in\mu_3$, and the nine monomials $A_1^iA_2^j$, $0\le i,j<3$, form a basis of $M_3(\C)$. The corresponding generators for $\tau^g$ satisfy the same relations. The resulting character-preserving isomorphism of full matrix algebras is conjugation by an invertible matrix $U_g$. It follows that
\[
 \tau^g(w)=\alpha_g(w)U_g\tau(w)U_g^{-1}\qquad(w\in W_T)
\]
for a scalar function $\alpha_g$: the quotient of the two operators commutes with every character eigenoperator. The representation identities make $\alpha_g$ multiplicative, and the smoothness of the two inertia actions makes it a character. Since $\det\tau^g=\omega_{\pi_T}=\det\tau$, one has $\alpha_g^3=1$.

Now $\tau\alpha_g$ matches $\pi_T\alpha_g$ by Lemma~\ref{lem:twist-conductors}. Hence
\[
 \varepsilon(s,\pi_T\alpha_g\nu,\psi_T)
 =\varepsilon(s,\tau^g\nu,\psi_T)
 =\varepsilon(s,\pi_T\nu,\psi_T).
\]
The central characters agree since $\alpha_g^3=1$. Theorem~\ref{thm:converse} gives $\alpha_g\in X(\pi_T)=X(\tau)$, so $\tau^g\simeq\tau$.

Since $[T:F]$ is prime to $\dim\tau=3$, Proposition~\ref{prop:general-determinant-descent} now gives a unique extension $\Sigma$ with determinant $\omega_\pi$. We have $P_F=P_T$ by tameness. Thus $\Sigma$ is irreducible on $P_F$, hence on $I_F$, and
\[
 e(T/F)\Sw_F(\Sigma)=\Sw_T(\tau)=e(T/F)m.
\]
\end{proof}

\subsection{Descent of twisted epsilon factors}\label{subsec:descent-18}\label{subsec:descent-18-1}\label{subsec:descent-18-2}\label{subsec:descent-18-3}\label{subsec:descent-18-4}

\begin{theorem}[Tame descent in the remaining boundary cases]\label{thm:boundary-tame-descent}
Let $F$ be a nonarchimedean local field of mixed characteristic $(0,3)$, and let $\pi$ be a supercuspidal representation of $\GL_3(F)$ with $m=\Sw_F(\pi)>0$ prime to three. Let $\theta$ be a minimal simple character occurring in $\pi$, adapted to $\alpha$, put $E_0=F[\alpha]$ and $w=d_{E_0/F}-2$, and assume $m\leq2w$. Put $A=\Nm_{E_0/F}(\alpha)$, and let $\beta,s_0,E,\xi$ be the data of Proposition~\ref{prop:mixed-depressed}, so $E=F[\beta]$ and $\beta^3+s_0\beta=A$. Suppose either $s_0=0$, or $s_0\ne0$ and, writing $m=2h$, the quartic
\[
 y^4-\overline{s_0\varpi^h}\,y^3+\overline{A\varpi^m}^{\,2}
\]
has no root in $k$. Then there is an irreducible three-dimensional Weil representation $\Sigma$ of $W_F$, irreducible on inertia, with
\[
 \Sw_F(\Sigma)=m,\qquad \det\Sigma=\omega_\pi,
\]
and, for every quasi-character $\nu:F^\times\to\C^\times$ and every $s\in\C$,
\[
 \varepsilon(s,\Sigma\nu,\psi_F)
 =\varepsilon(s,\pi\nu,\psi_F).
\]
\end{theorem}
\begin{proof}
Let $T/F$ be the tame extension of Lemma~\ref{lem:boundary-tame-splitting}, put $e_{T/F}=e(T/F)$ and $b=e_{T/F}m/4$, and let $\pi_T$ be the norm-pulled representation of Lemma~\ref{lem:boundary-norm-pullback}. Proposition~\ref{prop:tame-base-self-twists} supplies $\tau$ over $T$, and Lemma~\ref{lem:linear-Galois-invariance} supplies its extension $\Sigma$ to $W_F$, irreducible on inertia, with Swan conductor $m$ and determinant $\omega_\pi$.

Let $\nu$ be any quasi-character of $F^\times$, $d=\Sw_F(\nu)$ and $S=\max(m,3d)$. Put $n=[T:F]$, $\nu_T=\nu\circ\Nm_{T/F}$ and $K=ET$. If $d>0$, choose $c$ of valuation $-d$ such that
\[
 \nu(1+y)=\psi_F\bigl(c(y-y^2/2)\bigr)
 \qquad(y\in\mathfrak p_F^{\lfloor d/3\rfloor+1}).
\]
Indeed $1+y\mapsto y-y^2/2$ identifies this unit quotient modulo $U_F^{d+1}$ with the corresponding additive quotient, and restriction to $U_F^d$ determines the valuation. For tame $\nu$ put $c=0$. Write
\[
 X=\beta+c,\qquad A_\nu=\Nm_{E/F}X=A+s_0c+c^3.
\]
Since $3d\ne m$, $v_E(X)=-S$.

We have $\Sw_T(\nu_T)=e_{T/F}d$. The same $c$ works over $T$. In fact, for $x\in\mathfrak p_T^{\lfloor e_{T/F}d/3\rfloor+1}$, the degree-$i$ coefficient of $\Nm_{T/F}(1+x)$ has $F$-valuation greater than $id/3$, by the argument of~\eqref{eq:boundary-16-8}. Thus $\Nm_{T/F}(1+x)-1$ has valuation greater than $d/3$, and the degree-two identity gives
\[
 \log_2\Nm_{T/F}(1+x)\equiv\Tr_{T/F}(x-x^2/2)
 \pmod{\mathfrak p_F^{d+1}},\qquad
 \log_2(1+y)=y-y^2/2.
\]

Apply Theorem~\ref{thm:general-automorphic-factors} over $F$ and $T$. In the range $3d<m$ we obtain~\eqref{eq:conceptual-matrix-factor} directly. If $3d>m$, Lemma~\ref{lem:stationary} gives
\[
 \Delta_F(\nu)=\nu(c)^{-1}\psi_F(c)
 \begin{cases}
  1,&d\text{ odd},\\
  G_k(\overline{c\varpi^d}/2),&d\text{ even}.
 \end{cases}
\]
Cubing and substituting in~\eqref{eq:general-automorphic-scalar} gives the same formula~\eqref{eq:conceptual-matrix-factor}, since $\Tr_{E/F}X=3c$. The computation over $T$ is identical with its residue character. In either range $g_F^4=g_T^4=1$. Lemma~\ref{lem:norm-pullback-local-constants} therefore gives
\[
 \Delta_T(\pi_T\nu_T)^4=\Delta_F(\pi\nu)^{4n}.
\]
On the other hand $\Sigma\nu$ is irreducible on wild inertia. Taking fourth powers in Lemma~\ref{lem:tame-local-constant-restriction} gives
\[
 \Delta_F(\Sigma\nu)^{4n}
 =\Delta_T(\tau\nu_T)^4
 =\Delta_T(\pi_T\nu_T)^4.
\]

To determine the remaining root of unity, we claim
\begin{equation}\label{eq:boundary-18-7}
 \rsw(\Sigma\nu,\psi_F)^{-1}=A_\nu\pmod{U_F^1}.
\end{equation}
Indeed, a tame twist $\eta$ of $\nu_T$ leaves the choice of $c$ unchanged. Since $\Nm_{K/T}X=A_\nu$, the formula over $T$ and matching give
\[
 \Delta_T(\tau\nu_T\eta)/\Delta_T(\tau\nu_T)=\eta(A_\nu)^{-1}.
\]
Now apply Corollary~\ref{cor:rsw} and the injectivity of $F^\times/U_F^1\to T^\times/U_T^1$.

We have $g_F^{-1}=g_\psi(A_\nu)$ in the notation of Lemma~\ref{lem:coprime-local-descent}. For odd $S$ both sides are one. For even $S$, put $a_*=\overline{X\varpi_E^S}$. Then
\[
 \overline{A_\nu\varpi^S}
 =a_*^3\overline{\bigl(\varpi/\Nm_{E/F}(\varpi_E)\bigr)^S}.
\]
The second factor is a square. Also $g_F=G_k(a_*)$. This follows from~\eqref{eq:general-automorphic-core} when $3d<m$, and from $G_k(z/2)^3=G_k(z)$ with $z=\overline{c\varpi^d}$ when $3d>m$, since then $a_*/z$ is a square. Thus $g_\psi(A_\nu)=G_k(a_*^3/2)=g_F^{-1}$ by Lemma~\ref{lem:cubic-quadratic-constants}.

Finally $\det(\Sigma\nu)=\xi|_{F^\times}\nu^3$. Proposition~\ref{prop:cubic-source-congruence}, applied to $X$, and~\eqref{eq:conceptual-matrix-factor} give
\[
 \Delta_F(\Sigma\nu)/\Delta_F(\pi\nu)\in\mu_{3^\infty},
\]
since $\psi_F(\Tr_{E/F}X)$ has three-power order. Its $4n$-th power is one and $3\nmid4n$, so the ratio is one. Both Swan conductors equal $S$, by tame restriction on the Weil side and Theorem~\ref{thm:general-automorphic-factors} on the automorphic side. This proves the equality for every $s$.
\end{proof}

\begin{remark}[Primitivity and the boundary quartic]\label{rem:boundary-primitivity}
Section~\ref{sec:mixed-strict} gives the imprimitive cubic-induction construction. In the boundary range with $s_0\ne0$, Theorem~\ref{thm:mixed-boundary} likewise gives an imprimitive parameter when the quartic $P$ in~\eqref{eq:boundary-quartic} has a root in $k$. Thus it remains to consider
\[
 s_0\ne0,\qquad P\text{ has no root in }k.
\]
Let $\Sigma$ be the representation of Theorem~\ref{thm:boundary-tame-descent}. With $T/F$ and $H=\Gal(T/F)$ as in Lemma~\ref{lem:boundary-tame-splitting}, put $\tau=\Sigma|_{W_T}$. Proposition~\ref{prop:tame-base-self-twists} identifies the four lines in $X(\tau)\simeq\mathbf F_3^2$ with the four roots of $P$, compatibly with $H$. Since $P$ has factorization $2+2$ by Proposition~\ref{prop:boundary-quartic-frobenius}, no such line is $H$-invariant.

\Needspace{8\baselineskip}
If $\Sigma$ were imprimitive, its space $V$ would split into three lines permuted by $W_F$. Let $\mathfrak d\subset\End_{\C}(V)$ be the three-dimensional algebra diagonal for this decomposition. By Lemma~\ref{lem:general-self-twists} and Proposition~\ref{prop:tame-base-self-twists}, $\mathfrak d$ is a sum of character eigenspaces and contains $\C I_3$; hence, for some nontrivial $\eta\in X(\tau)$,
\[
 \mathfrak d=\C I_3\oplus\C A_\eta\oplus\C A_\eta^2.
\]
Its $W_F$-stability then preserves $\langle\eta\rangle\subset X(\tau)$, a contradiction. Hence $\Sigma$ is primitive.
\end{remark}

\section{The mixed-characteristic construction}\label{sec:mixed-completion}
\begin{theorem}[Mixed-characteristic construction]\label{thm:mixed-all-minimal}
Let $F$ be a nonarchimedean local field of mixed characteristic $(0,3)$, and let $\pi$ be a supercuspidal representation of $\GL_3(F)$ of positive Swan conductor prime to three. There exists an irreducible Weil representation $\sigma:W_F\to\GL_3(\C)$ satisfying~\eqref{eq:combined-matching} with $\pi$.
\end{theorem}
\begin{proof}
Put $m=\Sw_F(\pi)$ and $e=v_F(3)$. Proposition~\ref{prop:minimal-cubic-types} supplies a minimal simple character $\theta$ occurring in $\pi$, and the adapted-parameter result of Subsection~\ref{subsec:adapted-character-model} supplies a parameter $\alpha$ to which $\theta$ is adapted. Put $E_0=F[\alpha]$ and $w=d_{E_0/F}-2$. If $m>2w$, Theorem~\ref{thm:mixed-strict} supplies the required Weil representation.

Suppose $m\leq2w$. Lemma~\ref{lem:cubic-different-norm} and $3\nmid m$ give $m<6e$. Put $A=\Nm_{E_0/F}(\alpha)$. Proposition~\ref{prop:mixed-depressed} gives an adapted parameter $\beta$ satisfying $\beta^3+s_0\beta=A$, with $\Nm_{F[\beta]/F}\beta=A$.

If $m=2h$ and~\eqref{eq:boundary-quartic} has a root in $k$, then $h<3e$ and either $s_0=0$ or $v_F(s_0)=-h$. Theorem~\ref{thm:mixed-boundary} gives the required representation by cubic induction. This applies also when $s_0=0$, in which case Theorem~\ref{thm:boundary-tame-descent} gives a second construction.

In the remaining cases either $s_0=0$, or $s_0\ne0$, $m=2h$ and the residue quartic has no root in $k$. Apply Theorem~\ref{thm:boundary-tame-descent}.
\end{proof}

\begin{remark}[Relation with the equal-characteristic construction]\label{rem:mixed-equal-close-fields}
The constructions in Parts~II and~III are independent, but in a small-conductor range they are related by close-fields transport. Let $F$ be a nonarchimedean local field of mixed characteristic $(0,3)$, put $e=v_F(3)$, and let $\pi$ be a supercuspidal representation of $\GL_3(F)$ with $m=\Sw_F(\pi)>0$ and $3\nmid m$. If $2m<3e$, put $F_0=k((t))$. Proposition~\ref{prop:close-fields-comparison} transports $\pi$ to a supercuspidal representation $\pi_0$ of $\GL_3(F_0)$ through the close-fields equivalence of Appendix~\ref{app:close-fields}, attaches to $\pi_0$ its equal-characteristic Fourier parameter $\sigma_0$, and transports $\sigma_0$ back to a Weil representation $\sigma$ of $W_F$. It proves that $\sigma$ matches $\pi$ after every quasi-character twist.
\end{remark}

\clearpage
\part{The full correspondence}

\section{The supercuspidal correspondence}\label{sec:supercuspidal-correspondence}

\begin{theorem}[Supercuspidal correspondence for all local fields]\label{thm:supercuspidal-correspondence}
Let $F$ be any nonarchimedean local field. The matching relation~\eqref{eq:combined-matching} defines a unique bijection
\[
 \mathcal L_F^{-1}:\mathcal A_3(F)\xrightarrow{\sim}\mathcal G_3(F).
\]

More explicitly, the bijection is described as follows. Suppose that the residue characteristic is three. In equal characteristic, on adapted minimal cubic data,
\[
 \mathcal L_F^{-1}\bigl(\pi(E,\beta,\xi)\bigr)=\Sigma(E,\beta,\xi),
\]
where $\Sigma(E,\beta,\xi)$ is defined by~\eqref{eq:Fourier-construction}. In mixed characteristic, for $\pi$ of positive Swan conductor prime to three, $\mathcal L_F^{-1}(\pi)$ is the Weil representation constructed in Theorem~\ref{thm:mixed-all-minimal}. On the unramified-cubic family,
\[
 \mathcal L_F^{-1}(\pi_\xi)=\sigma_\xi,
\]
with $\sigma_\xi$ as in Theorem~\ref{thm:unramified-cubic-pairing}. In either characteristic, for $\pi$ outside this family, choose a quasi-character $\nu:F^\times\to\C^\times$ such that $\pi_0=\pi\otimes(\nu\circ\det)$ has positive Swan conductor prime to three. Let $\sigma_0$ be the Weil representation attached to $\pi_0$ by Theorem~\ref{thm:equal-characteristic-comparison} in equal characteristic or Theorem~\ref{thm:mixed-all-minimal} in mixed characteristic. Then
\[
 \mathcal L_F^{-1}(\pi)=\sigma_0\otimes\nu^{-1}.
\]
The bijection is independent of the choices of twist and adapted presentation and of the nontrivial additive character used to characterize it. If the residue characteristic is different from three, it is the bijection of Theorem~\ref{thm:prime-to-three-supercuspidal}.
\end{theorem}

For the rest of this section, let $F$ be a nonarchimedean local field with residue field $k$ of characteristic three and cardinality $q$. Retain the uniformizer $\varpi$ and additive character $\psi_F$ fixed in Section~\ref{sec:combined-intro}; in equal characteristic, $F=k((t))$ and $\varpi=t$, with the character of Section~\ref{sec:critical-data}.

%The proof in residue characteristic three counts the two sides at Swan conductor prime to three, then reduces the remaining representations by character twists.

\subsection{Conductor bounds from fixed vectors}
Let $n>1$ be an integer, let $\mathfrak a\subset M_n(F)$ be the standard Iwahori order, put $\mathfrak p_{\mathfrak a}=\operatorname{rad}(\mathfrak a)$ and $U_{\mathfrak a}^j=1+\mathfrak p_{\mathfrak a}^j$ for integers $j\geq1$.

\begin{lemma}\label{lem:Iwahori-fixed-conductor}
If a supercuspidal representation $\pi$ of $\GL_n(F)$ has a nonzero $U_{\mathfrak a}^j$-fixed vector, then $\Sw_F(\pi)\leq j-1$.

Suppose instead that the restriction $\pi|_{U_{\mathfrak a}^N}$ contains the character
\[
1+X\longmapsto\psi_F(\tr(\beta X)),
\qquad X\in\mathfrak p_{\mathfrak a}^N,
\]
where $m,N$ are positive integers with $N\leq m$ and $2N\geq m+1$, and where $\beta\in M_n(F)$ maps every lattice in the standard chain onto the lattice with index lower by $m$. Then $\Sw_F(\pi)=m$.
\end{lemma}
\begin{proof}
The trace dual of $\mathfrak p_{\mathfrak a}^j$ is $\mathfrak p_{\mathfrak a}^{1-j}$. Choose a matrix coefficient $f$ equal to one on $U_{\mathfrak a}^j$ and put $\Phi=\one_{1+\mathfrak p_{\mathfrak a}^j}$. Then
\[
\widehat\Phi(Y)=\vol(\mathfrak p_{\mathfrak a}^j)\psi_F(\tr Y)
\one_{\mathfrak p_{\mathfrak a}^{1-j}}(Y).
\]
The zeta integral $Z(s,\Phi,f,1)$ in~\eqref{eq:GJ} equals $\vol(U_{\mathfrak a}^j)$ and is independent of $s$. Every invertible $Y\in\mathfrak p_{\mathfrak a}^{1-j}$ has $v_F(\det Y)\geq1-j$. Indeed, a lattice-shift matrix $\Pi$ with $\Pi^n=\varpi I_n$ satisfies $\mathfrak p_{\mathfrak a}^r=\Pi^r\mathfrak a$ and $v_F(\det\Pi)=1$ for every integer $r$. Decomposing the dual integral into determinant-valuation shells gives, in its half-plane of convergence, a Laurent series in $q^s$ with exponents at least $1-j$. Since the epsilon factor is a nonzero constant times $q^{-\Sw_F(\pi)s}$, uniqueness of the Laurent expansion proves the bound.

For the second assertion choose $f(1+X)=\psi_F(\tr(\beta X))$ on $U_{\mathfrak a}^N$, and take $\Phi(1+X)=\psi_F(-\tr(\beta X))$ there, zero elsewhere. The integral $Z(s,\Phi,f,1)$ is again a nonzero constant. The Fourier support is
\[
\beta+\mathfrak p_{\mathfrak a}^{1-N}=\beta U_{\mathfrak a}^{m+1-N},
\]
on which every determinant has valuation $-m$. The functional equation consequently gives a nonzero constant times $q^{-ms}$, proving the assertion.
\end{proof}

\subsection{Counting and bijectivity at prime-to-three Swan conductor}
For $n=3$, use the standard Iwahori order $\mathfrak a$ and filtration $U_{\mathfrak a}^j$ of the preceding subsection.
For $m>0$ prime to three define
\[
\begin{aligned}
 \mathcal A_m^1&=\{\pi\in\mathcal A_3(F):\Sw_F(\pi)=m,\ \omega_\pi(\varpi)=1\},\\
 \mathcal G_m^1&=\{\sigma\in\mathcal G_3(F):\Sw_F(\sigma)=m,\ \det\sigma(\varpi)=1\}.
\end{aligned}
\]

Let $K$ be the normalizer of $\mathfrak a$ in $\GL_3(F)$, with $K=\langle\Pi\rangle\mathfrak a^\times$ for a lattice-shift matrix satisfying $\Pi^3=\varpi I_3$ and $\det\Pi=\varpi$. Put $\overline K_m=K/(\langle\varpi I_3\rangle U_{\mathfrak a}^{m+1})$. A character of $U_{\mathfrak a}^m/U_{\mathfrak a}^{m+1}$ is \emph{regular} if its linear form on $\mathfrak p_{\mathfrak a}^m/\mathfrak p_{\mathfrak a}^{m+1}\simeq k^3$, relative to the residue trace character, has three nonzero coefficients. A representation of $K$ trivial on $U_{\mathfrak a}^{m+1}$ is regular if its restriction contains such a character.

\begin{proposition}[Regular compact induction and counting]\label{prop:automorphic-normalized-count}
For every positive integer $m$ prime to three, compact induction gives a bijection from the regular irreducible representations of $\overline K_m$ to $\mathcal A_m^1$. In particular,
\[
|\mathcal A_m^1|=3(q-1)^2q^{m-1}.
\]
\end{proposition}
\begin{proof}
Put $\overline H=U_{\mathfrak a}^m/U_{\mathfrak a}^{m+1}$, viewed as a subgroup of $\overline K_m$. The groups $\overline K_m$ and $\overline H$ have orders $3(q-1)^3q^{3m}$ and $q^3$, respectively. There are $(q-1)^3$ regular characters of $\overline H$, and they form a $K$-stable set.

The trace pairing represents a regular character by a coset $\beta+\mathfrak p_{\mathfrak a}^{1-m}$ in $\mathfrak p_{\mathfrak a}^{-m}$. Every element $x$ of this coset shifts the lattice chain by $-m$. To see that $F[x]$ is a field, write $\det(zI_3-x)=z^3+c_1z^2+c_2z+c_3$. The Iwahori minor bounds and regularity give
\[
v_F(c_i)\geq\lceil-im/3\rceil\quad(i=1,2),\qquad v_F(c_3)=-m.
\]
The Newton polygon has a single slope $m/3$, so every root has valuation $-m/3$. The degree of any factor over $F$ is therefore divisible by three. Thus $E_x=F[x]$ is a totally ramified cubic field and $v_{E_x}(x)=-m$; this argument also allows an inseparable field.

Suppose $g\in\GL_3(F)$ intertwines two regular characters represented by $\beta$ and $\beta'$. Duality on the intersection of the two radical lattices gives
\[
(\mathfrak p_{\mathfrak a}^m\cap g\mathfrak p_{\mathfrak a}^mg^{-1})^\perp
=\mathfrak p_{\mathfrak a}^{1-m}+g\mathfrak p_{\mathfrak a}^{1-m}g^{-1}.
\]
Consequently $\beta+\mathfrak p_{\mathfrak a}^{1-m}$ and $g(\beta'+\mathfrak p_{\mathfrak a}^{1-m})g^{-1}$ have a common element $x$. Choose integers $a,b$ with $-ma+3b=1$. The element $x^a\varpi^b$ is an $E_x$-uniformizer and shifts each of the two lattice chains by one. Since a uniformizer generates the valuation ring of a totally ramified extension over $\mathcal O_F$, both chains consist of fractional $\mathcal O_{E_x}$-ideals in the one-dimensional $E_x$-space $F^3$. Such chains agree up to indexing. Hence $g\in K$.

Let $\rho_K$ be an irreducible representation of $\overline K_m$ whose restriction to the subgroup $\overline H$ contains a regular character, and inflate $\rho_K$ to $K$. The preceding argument, applied to constituents of $\rho_K|_{U_{\mathfrak a}^m}$, excludes intertwining outside $K$. The compact-induction criterion~\cite[Section~1.1]{Bus14} shows that $\cInd_K^{\GL_3(F)}\rho_K$ is irreducible and supercuspidal, and that different such $\rho_K$ give different representations. Since $\rho_K$ is trivial on $U_{\mathfrak a}^{m+1}$, its restriction to $U_{\mathfrak a}^{\lceil(m+1)/2\rceil}$ factors through the abelian quotient $U_{\mathfrak a}^{\lceil(m+1)/2\rceil}/U_{\mathfrak a}^{m+1}$; this quotient contains $\overline H$, and the restricted representation contains a character whose restriction to $\overline H$ is regular. Its trace-pairing representative shifts the chain by $-m$. Lemma~\ref{lem:Iwahori-fixed-conductor} gives $\Sw_F(\cInd_K^{\GL_3(F)}\rho_K)=m$, and $\varpi I_3$ acts trivially.

Conversely, Proposition~\ref{prop:minimal-cubic-types} gives every $\pi\in\mathcal A_m^1$ an extended type $(\boldsymbol J_\theta,\Lambda)$ with
$\boldsymbol J_\theta=E^\times U_{\mathfrak a}^{\lceil m/2\rceil}\subset K$. The representation $\Lambda$ is trivial on $U_{\mathfrak a}^{m+1}$ and $\varpi I_3$. The intertwining assertion of Proposition~\ref{prop:minimal-cubic-types} makes $\Ind_{\boldsymbol J_\theta}^K\Lambda$ irreducible. Since $U_{\mathfrak a}^{m+1}$ is normal in $K$, this induced representation is trivial on $U_{\mathfrak a}^{m+1}$; its restriction to $U_{\mathfrak a}^m$ therefore factors through $\overline H$ and contains regular characters of $\overline H$. Transitivity gives
\[
 \cInd_K^{\GL_3(F)}\bigl(\Ind_{\boldsymbol J_\theta}^K\Lambda\bigr)
 \simeq\cInd_{\boldsymbol J_\theta}^{\GL_3(F)}\Lambda\simeq\pi.
\]

For an integer $j\geq1$,
\[
[\mathfrak a^\times:\mathcal O_E^\times U_{\mathfrak a}^j]=(q-1)^2q^{2j-2}.
\]
The valuation images of $E^\times$ and $K$ are equal, so this is also $[K:E^\times U_{\mathfrak a}^j]$. If $m=2h+1$, then $\dim\Lambda=1$ and $[K:\boldsymbol J_\theta]=(q-1)^2q^{2h}$. If $m=2h$, then $\dim\Lambda=q$ and $[K:\boldsymbol J_\theta]=(q-1)^2q^{2h-2}$. Thus every $\overline K_m$-representation counted has dimension
\[
d_m=(q-1)^2q^{m-1}.
\]
In the regular representation $\C[\overline K_m]$, the sum of the regular $\overline H$-isotypic spaces has dimension
\[
(q-1)^3\frac{|\overline K_m|}{|\overline H|}
=3(q-1)^6q^{3m-3}.
\]
This is a sum of whole irreducible $\overline K_m$-isotypic blocks. Each contributes $d_m^2$, so division gives the stated count.
\end{proof}

\begin{proposition}\label{prop:Weil-normalized-count}
For every positive integer $m$ prime to three,
\[
|\mathcal G_m^1|=3(q-1)^2q^{m-1}.
\]
\end{proposition}
\begin{proof}
By Lemma~\ref{lem:general-inertia}, an irreducible Weil representation of coprime rank and Swan conductor is irreducible on inertia and has no nontrivial unramified self-twist.

If $F$ has mixed characteristic, apply~\cite[Theorem~5.9,
p.~267]{Koch80}.  In the notation of that paper, $G(j)$ is the
number of irreducible $p$-dimensional Weil representations
$\rho$ in general position with $\Sw_F(\rho)=j$ and
$\det\rho(\varpi)=1$~\cite[p.~244]{Koch80}.  General position
means that no character twist lowers the Swan conductor.
For $p=3$ and $j=m$ this condition is automatic: an irreducible
cubic representation of Swan conductor $m$ has its single break
at $m/3$, whereas the break $d$ of a ramified character is an
integer.  Since $3\nmid m$, these breaks are different and
\[
 \Sw_F(\rho\chi)=\max(m,3d)\ge m
\]
for every quasi-character $\chi$, with the same assertion for
tame $\chi$.  Thus Koch's normalized set is exactly
$\mathcal G_m^1$.  Its members have finite image by
Lemma~\ref{lem:general-inertia}, since their determinant is
finite on units and equals one at $\varpi$; they therefore
also satisfy the Galois-representation formulation used in
\cite[Section~2.1, p.~246]{Koch80}.  Theorem~5.9 gives
\[
 |\mathcal G_m^1|=3(q-1)^2q^{m-1}.
\]

The numerical assertion used here is proved directly on the
Galois side.  Theorem~4.6 of~\cite{Koch80} counts induced
representations by local class field theory and the ramification
filtration, and Theorem~5.8 counts primitive representations by
the finite symplectic-module description of~\cite{Koch77}.
The conductor formula needed for the latter count is proved in
\cite[Proposition~5.1]{Koch80}; the absence of nontrivial
self-twists for primitive representations is established there
by the finite-group argument in Lemma~5.7.  Adding the two
counts gives Theorem~5.9.  The reference to Theorem~5.9 in
its own printed proof is a typographical error for
Theorem~5.8.  Consequently this use of the numerical count
does not require a correspondence with representations of a
division algebra.

Suppose now $F=k((t))$. For an independent variable $b$, take the source field $B=k((b))$ and local Fourier functor $\mathcal F_\Psi^{(0,\infty)}$ when $m<3$, and $B=k((b^{-1}))$ and $\mathcal F_\Psi^{(\infty,\infty)}$ when $m>3$, in both cases with target field $F$ and kernel $\AS_\Psi(b/t)$. Applying the inverse local Fourier equivalence to a cubic representation of Swan conductor $m$, the rank--Swan formulas of~\cite[Theorem~2.4.3]{Lau87} give a bijection with irreducible representations of rank $r=|m-3|$ and Swan conductor $m$ over the source field $B$. Here $3\nmid r$ and $\gcd(r,m)=1$. The equivalence, including the sign pullback and Tate twist in its inverse, commutes with unramified twists by the projection formula. It therefore gives a bijection of unramified-twist orbits. Lemma~\ref{lem:general-inertia} gives finite image after an unramified twist. Thus the geometric equivalence applies to these finite-image representations, and the projection formula restores arbitrary unramified scalars.

Let $(\tau,V)$ be one of these representations of rank $r$ and Swan conductor $m$. By Lemma~\ref{lem:general-inertia}, $\tau|_{I_B}$ is irreducible. A constituent of $\tau|_{P_B}$ has three-power dimension dividing $r$, hence dimension one. The cyclic-quotient extension argument in that lemma makes its multiplicity one. Consequently
\[
 V|_{P_B}=\bigoplus_{i=1}^r V_i,\qquad \dim V_i=1,
\]
with pairwise distinct characters on the $V_i$, and $I_B$ acts transitively on these lines. Their stabilizer $W_E=\operatorname{Stab}_{W_B}(V_1)$ satisfies
\[
 P_B\subset W_E,\qquad [W_B:W_E]=r,\qquad I_BW_E=W_B.
\]
Thus $E/B$ is tame and totally ramified of degree $r$. If $\Gamma$ denotes the character of $W_E$ on $V_1$, identified with a quasi-character of $E^\times$ by reciprocity, then
\[
 \tau\simeq\Ind_{W_E}^{W_B}\Gamma,\qquad \Sw_E(\Gamma)=m,
\]
where the conductor identity follows from~\eqref{eq:induction}.

Conversely, Lemma~\ref{lem:Fourier-basic-properties} gives irreducibility of induction from every character of Swan conductor $m$ on such an $E$, since $\gcd(r,m)=1$. The wild-character lines recover the inducing pair up to $B$-isomorphism.

Put $g=\gcd(r,q-1)$ and choose a uniformizer $\varpi_B$ of $B$. The tame totally ramified extensions $E/B$ of degree $r$ are represented by $\varpi_E^r=c\varpi_B$, where $c$ runs through $k^\times/(k^\times)^r$. There are $g$ such fields, each with $g$ automorphisms over $B$. For any one of them the number of unit characters of exact Swan conductor $m$ is
\[
(q-1)q^m-(q-1)q^{m-1}=(q-1)^2q^{m-1}.
\]
The automorphism action on these characters is free by the distinct-conjugate argument of Lemma~\ref{lem:Fourier-basic-properties}. An arbitrary value on $\varpi_E$ is accounted for by an unramified twist from $B$, since $f(E/B)=1$. Summing over the $g$ fields and dividing by their free automorphism actions therefore gives $(q-1)^2q^{m-1}$ unramified-twist orbits.

The local Fourier equivalence gives the same orbit count in dimension three. In each orbit, an unramified twist taking the value $z$ at $\varpi$ multiplies the determinant at $\varpi$ by $z^3$. There are exactly three representatives with determinant value one, because there is no nontrivial unramified self-twist. This proves the proposition.
\end{proof}

\begin{proposition}\label{prop:prime-Swan-correspondence}
For every $m>0$ prime to three, the matching identities~\eqref{eq:combined-matching} define a bijection between the representations of Swan conductor $m$ in $\mathcal G_3(F)$ and those in $\mathcal A_3(F)$.
\end{proposition}
\begin{proof}
First impose determinant and central-character value one at $\varpi$. Every $\pi\in\mathcal A_m^1$ has at least one matching $\sigma\in\mathcal G_m^1$: Proposition~\ref{prop:minimal-cubic-types} and the adapted character model in Section~\ref{sec:general-automorphic-factors} supply its data, and Theorem~\ref{thm:equal-characteristic-comparison} in equal characteristic and Theorem~\ref{thm:mixed-all-minimal} in mixed characteristic supply the matching representation. A fixed $\sigma$ matches at most one $\pi$, by Theorem~\ref{thm:converse}. The two finite sets have the same cardinality by Propositions~\ref{prop:automorphic-normalized-count} and~\ref{prop:Weil-normalized-count}. For the finite matching relation $\mathcal R\subset\mathcal A_m^1\times\mathcal G_m^1$, these two properties give $|\mathcal A_m^1|\leq|\mathcal R|\leq|\mathcal G_m^1|=|\mathcal A_m^1|$. Equality forces every representation on either side to have exactly one match, proving bijectivity. A common unramified twist removes the normalization by Lemma~\ref{lem:twist-conductors}. Uniqueness of matching representations under this normalization proves independence of the choice of twist.
\end{proof}

\subsection{Conductor lowering by character twists}
\begin{lemma}\label{lem:automorphic-conductor-lowering}
Every supercuspidal representation outside the unramified-cubic family of Theorem~\ref{thm:unramified-cubic-pairing} is a quasi-character twist of one with positive Swan conductor prime to three.
\end{lemma}
\begin{proof}
The number of unramified self-twists is unchanged by character twisting. By Theorem~\ref{thm:unramified-cubic-pairing}, three such twists characterize the unramified-cubic family. A maximal simple type with parameter-field ramification index one has inducing-group determinant valuations in $3\Z$, so every unramified character of order dividing three gives a self-twist. This includes scalar parameter fields and level-zero representations. Consequently a representation outside that family has a totally ramified cubic parameter field in every character twist.

Since Swan conductors are nonnegative integers, choose a character twist $\pi$ of minimal Swan conductor $m$. Its Swan conductor is positive, since level-zero supercuspidals belong to the unramified-cubic family. Suppose $m=3a$. By Theorem~\ref{thm:all-supercuspidals}, choose a simple stratum $[\mathfrak a,m,0,\beta]$ with totally ramified cubic field $E=F[\beta]$ and an associated simple character $\theta:H^1(\beta,\mathfrak a)\to\C^\times$ occurring in $\pi$. The residue of $\varpi^a\beta$ is scalar. Choose $b\in F$ with $v_F(b)=-a$ and $\beta-b\in\mathfrak p_{\mathfrak a}^{1-m}$. The general deep-restriction formula from the recursive definition of simple characters~\cite[Section~6.5]{Bus14} applies on $1+\mathfrak p_{\mathfrak a}^{\lfloor m/2\rfloor+1}$. Since $m=3a\geq3$, it gives, for $X\in\mathfrak p_{\mathfrak a}^m$, $\theta(1+X)=\psi_F(\tr(\beta X))=\psi_F(b\tr X)$; the last equality uses $(\beta-b)X\in\mathfrak p_{\mathfrak a}$.

Choose a quasi-character $\chi:F^\times\to\C^\times$ of Swan conductor $a$ whose restriction to $U_F^a$ is $1+y\mapsto\psi_F(by)$. It exists by extension of a character of $U_F^a/U_F^{a+1}$. For $X\in\mathfrak p_{\mathfrak a}^m=\varpi^a\mathfrak a$, the second and third determinant coefficients have valuations at least $2a$ and $3a$, both at least $a+1$. Thus $\chi(\det(1+X))=\psi_F(b\tr X)$. The representation $\pi\otimes(\chi^{-1}\circ\det)$ has a nonzero $U_{\mathfrak a}^m$-fixed vector, so Lemma~\ref{lem:Iwahori-fixed-conductor} gives Swan conductor at most $m-1$. This contradicts minimality.
\end{proof}

\begin{lemma}\label{lem:Weil-conductor-lowering}
Every irreducible cubic Weil representation outside the unramified-cubic family of Theorem~\ref{thm:unramified-cubic-pairing} is a quasi-character twist of one with positive Swan conductor prime to three.
\end{lemma}
\begin{proof}
Choose a twist $\sigma$ of least Swan conductor $m_\sigma$. The group of unramified self-twists is unchanged by twisting. If $\sigma|_{I_F}$ were reducible, the cyclic-quotient argument of Lemma~\ref{lem:general-inertia} would give a nontrivial unramified self-twist. Its order is three by the determinant, contrary to Theorem~\ref{thm:unramified-cubic-pairing}. Thus $\sigma|_{I_F}$, and hence $\sigma|_{P_F}$, is irreducible. In particular $m_\sigma>0$.

Apply the argument of Proposition~\ref{prop:primitive-rank-one} to $\sigma|_{P_F}$. From this point on it uses only irreducibility on wild inertia. The group of self-twists of $\sigma|_{P_F}$ has order three or nine. Over a tame Galois extension $T/F$ of two-power degree a nontrivial member is fixed by $W_T$. The corresponding line in $\End(\sigma)$ gives a cubic self-twist of $\sigma|_{W_T}$ nontrivial on $P_T=P_F$. Its kernel defines a totally ramified cyclic cubic extension $M/T$, and the three eigenspaces of a generator of the line give
\[
 \sigma|_{W_T}\simeq\Ind_{W_M}^{W_T}\xi.
\]

Let $b>0$ be the ramification break of $M/T$, put $e_{T/F}=e(T/F)$, and let $m_\xi=\Sw_M(\xi)$. The quasi-character $\xi$ is wild, since every tame quasi-character of $M^\times$ is invariant under $\Gal(M/T)$. The different exponent is $2b+2$, so induction gives
\begin{equation*}
e_{T/F}m_\sigma=m_\xi+2b.
\end{equation*}
Moreover $m_\xi>b$. Otherwise, for $g\in\Gal(M/T)$ and $a\in\mathcal O_M^\times$, the inclusion $g(a)/a\in U_M^{b+1}$ would make $\xi|_{I_M}$ invariant under $I_T$. It extends across the cyclic quotient $I_T/I_M$, so its induction is reducible on inertia, a contradiction.

Suppose $3\mid m_\sigma$, and put $d=m_\sigma/3$ and $d_T=e_{T/F}d$. Then $m_\xi=3d_T-2b>b$, hence $d_T>b$. The trace-ideal formula gives
\[
\Tr_{M/T}(\mathfrak p_M^{m_\xi})=\mathfrak p_T^{d_T},
\qquad \Tr_{M/T}(\mathfrak p_M^{m_\xi+1})=\mathfrak p_T^{d_T+1}.
\]
For $x\in\mathfrak p_M^{m_\xi}$ one has
\[
v_T(\Tr_{M/T}(x^2))\geq2d_T+\lfloor(2-2b)/3\rfloor\geq d_T+1,
\qquad v_T(\Nm_{M/T}(x))=v_M(x)\geq m_\xi>d_T.
\]
Also $2v_T(\Tr_{M/T}x)\geq2d_T>d_T$. Thus $\Nm_{M/T}(1+x)\equiv1+\Tr_{M/T}x\pmod{U_T^{d_T+1}}$, and norm induces an isomorphism
\begin{equation*}
U_M^{m_\xi}/U_M^{m_\xi+1}\ \xrightarrow{\ \sim\ }\ U_T^{d_T}/U_T^{d_T+1}.
\end{equation*}
There is therefore a unique character of $U_T^{d_T}/U_T^{d_T+1}$ whose norm pullback cancels $\xi$ on $U_M^{m_\xi}$. Extend it to a quasi-character $\eta$ of $T^\times$ trivial on $U_T^{d_T+1}$. Then
\[
 a_M\bigl(\xi(\eta\circ\Nm_{M/T})\bigr)<a_M(\xi).
\]
By induction this is equivalent to a strict decrease of the Artin conductor of $\sigma|_{W_T}$ on twisting by $\eta$.

Put $H=\Gal(T/F)$. Since $\sigma|_{W_T}$ comes from $W_F$, each conjugate $\eta^g$, $g\in H$, gives the same decrease. Applying the induction formula once more, $\xi(\eta^g\circ\Nm_{M/T})$ is trivial on $U_M^{m_\xi}$. Uniqueness on the indicated quotient gives $\eta^g=\eta$ on $U_T^{d_T}$. Since $|H|$ is a power of two, choose an integer $a$ with $a|H|\equiv1\pmod3$ and define $\chi(u)=\eta(u)^a$ for $u\in U_F^d\subset U_T^{d_T}$. This is trivial on $U_F^{d+1}$. For $x\in U_T^{d_T}$, tame norm gives $\Nm_{T/F}(x)\in U_F^d$, and invariance gives
\[
\chi(\Nm_{T/F}(x))
=\left(\prod_{h\in H}\eta(hx)\right)^a=\eta(x).
\]
Thus $\chi$ is nontrivial on $U_F^d/U_F^{d+1}$. Since $\C^\times$ is divisible, this character extends to a quasi-character of $F^\times$, necessarily of Swan conductor $d$. The identity just proved is
\[
 (\chi\circ\Nm_{T/F})|_{U_T^{d_T}}=\eta|_{U_T^{d_T}}.
\]
Consequently $\xi(\chi\circ\Nm_{T/F}\circ\Nm_{M/T})$ is trivial on $U_M^{m_\xi}$. Induction and tame restriction now give
\[
 e_{T/F}\Sw_F(\sigma\otimes\chi)
 =\Sw_T\bigl(\sigma|_{W_T}\otimes(\chi\circ\Nm_{T/F})\bigr)
 <e_{T/F}m_\sigma,
\]
contrary to the minimality of $m_\sigma$. Thus $3\nmid m_\sigma$.
\end{proof}

\subsection{Proof of the supercuspidal correspondence}
\begin{proof}[Proof of Theorem~\ref{thm:supercuspidal-correspondence}]
If the residue characteristic is different from three, Theorem~\ref{thm:prime-to-three-supercuspidal} gives the stated bijection and local-factor identities. If $\sigma$ matches $\pi$, then $\mathcal L_F(\sigma)$ also matches $\pi$, so Theorem~\ref{thm:converse} gives $\mathcal L_F(\sigma)\simeq\pi$; bijectivity in Theorem~\ref{thm:prime-to-three-supercuspidal} proves uniqueness. We therefore assume that the residue characteristic is three.

By Lemma~\ref{lem:twist-conductors}, the matching identities~\eqref{eq:combined-matching} are preserved by common character twists. Their epsilon exponents show that matching representations have equal Swan conductors after every common character twist.

Every supercuspidal representation in the unramified-cubic family has a matching Weil representation by Theorem~\ref{thm:unramified-cubic-pairing}. Every other supercuspidal has a twist of positive Swan conductor prime to three by Lemma~\ref{lem:automorphic-conductor-lowering}; Proposition~\ref{prop:prime-Swan-correspondence} supplies a matching Weil representation, which can then be untwisted. Theorem~\ref{thm:unramified-cubic-pairing}, Lemma~\ref{lem:Weil-conductor-lowering}, and the same proposition similarly give a matching supercuspidal representation for every irreducible cubic Weil representation.

A fixed Weil representation matches at most one supercuspidal representation by Theorem~\ref{thm:converse}. Conversely, fix $\pi$ and two Weil representations $\sigma_1,\sigma_2$ matching $\pi$. Since the Swan conductors in the twist orbit of $\pi$ are nonnegative integers, choose a twist of minimal Swan conductor $m$ and apply the same twist to $\sigma_1,\sigma_2$. If $\pi$ lies outside the unramified-cubic family, then $m>0$ is prime to three and Proposition~\ref{prop:prime-Swan-correspondence} identifies these two Weil representations.

If $\pi$ belongs to the unramified-cubic family, every twist has Swan conductor divisible by three. When $m=0$, both Weil representations are tame and belong to that family. When $m>0$, a matching Weil representation outside that family would admit a conductor-lowering twist by Lemma~\ref{lem:Weil-conductor-lowering}. Equality of the twisted Swan conductors would then lower the conductor of $\pi$, contradicting minimality. Hence both Weil representations belong to the unramified-cubic family. Theorem~\ref{thm:unramified-cubic-pairing} assigns to each a supercuspidal representation in that family. Theorem~\ref{thm:converse} identifies each of these with $\pi$; bijectivity of the correspondence in Theorem~\ref{thm:unramified-cubic-pairing} then identifies $\sigma_1$ and $\sigma_2$. Untwisting proves uniqueness.

The matching relation therefore defines a bijection. Every adapted presentation produces a matching Weil representation by Theorem~\ref{thm:equal-characteristic-comparison} or Theorem~\ref{thm:mixed-all-minimal}, so uniqueness proves presentation independence and compatibility with character twists. Scaling the additive character multiplies both epsilon factors by the same determinant value and absolute-value power, which proves independence of that character.
\end{proof}

\section{Weil--Deligne parameters and the full correspondence}\label{sec:full-WD-correspondence}
Let $F$ now be an arbitrary nonarchimedean local field. We extend Theorem~\ref{thm:supercuspidal-correspondence} to all irreducible admissible representations of $\GL_3(F)$.

\subsection{Weil--Deligne parameters}
A Frobenius-semisimple Weil--Deligne representation is a pair $D=(r,N)$, where $r:W_F\to\GL(V)$ is a Weil representation on $V$, a geometric Frobenius acts semisimply, and $N\in\operatorname{End}_{\C}(V)$ is nilpotent with
\[
r(w)Nr(w)^{-1}=|w|_F N\qquad(w\in W_F).
\]
Here $|w|_F=q^{-n(w)}$, where $n(w)$ is the geometric Frobenius exponent. An isomorphism $T:(r,N)\to(r',N')$ is a linear isomorphism $T:V\to V'$ satisfying $T r(w)=r'(w)T$ for every $w\in W_F$ and $TN=N'T$. Write $\operatorname{WD}_3(F)$ for their isomorphism classes in dimension three and $\operatorname{Irr}_3(F)$ for the isomorphism classes of irreducible admissible complex representations of $\GL_3(F)$.

For an integer $a\geq1$, define the \(a\)-dimensional special Weil--Deligne representation $\operatorname{Sp}_a$ on a basis $e_0,\ldots,e_{a-1}$ by
\[
r_a(w)e_j=|w|_F^{j-(a-1)/2}e_j,\qquad
N_a e_j=e_{j+1}\ (j<a-1),\qquad N_a e_{a-1}=0.
\]
\begin{lemma}[Weil--Deligne block decomposition]\label{lem:WD-block-decomposition}
Every nonzero Frobenius-semisimple Weil--Deligne representation $D$ has a decomposition, unique up to reordering and isomorphism,
\begin{equation}\label{eq:WD-block-decomposition}
D=\bigoplus_{i=1}^{r_0}\tau_i\otimes\operatorname{Sp}_{a_i},
\end{equation}
where $r_0,a_1,\ldots,a_{r_0}$ are positive integers and each $\tau_i$ is an irreducible Weil representation.
\end{lemma}
\begin{proof}
For $D=(r,N)$, finite inertia and semisimple Frobenius make $r$ semisimple. Group its irreducible constituents into orbits under integral powers of $|\cdot|_F$. Distinct powers give nonisomorphic twists, since their determinants at Frobenius differ. In one orbit write
\[
 V=\bigoplus_j(\tau\otimes|\cdot|_F^j)\otimes M_j,
 \qquad N|_{(\tau\otimes|\cdot|_F^j)\otimes M_j}=1\otimes d_j,
 \quad d_j:M_j\to M_{j+1}.
\]
A homogeneous Jordan chain supported in degrees $j,\ldots,j+a-1$ gives the summand
$(\tau\otimes|\cdot|_F^{j+(a-1)/2})\otimes\operatorname{Sp}_a$.
To verify uniqueness, put $r_{i,j}=\operatorname{rank}(d_{j-1}\cdots d_i)$ for $i<j$ and $r_{i,i}=\dim M_i$. The number of chains beginning at $i$ and ending at $j$ is
\[
 r_{i,j}-r_{i-1,j}-r_{i,j+1}+r_{i-1,j+1}.
\]
These ranks are invariant under isomorphism, so the multiplicities of all summands are determined. Repeating this in each twist orbit proves the decomposition and its uniqueness. Taking dimensions gives $\sum_{i=1}^{r_0}a_i\dim\tau_i=\dim D$.
\end{proof}

Let $\Phi\in W_F$ be a geometric Frobenius and put $V_N=\ker N$. The standard factors are
\begin{equation}\label{eq:WD-standard-factors}
\begin{aligned}
L(s,D)&=\det\bigl(1-q^{-s}r(\Phi)\mid V_N^{I_F}\bigr)^{-1},\\
\varepsilon(s,D,\psi_F)&=\varepsilon(s,r,\psi_F)
\det\bigl(-q^{-s}r(\Phi)\mid V^{I_F}/V_N^{I_F}\bigr).
\end{aligned}
\end{equation}
Both factors are multiplicative on direct sums. For a quasi-character $\nu:F^\times\to\C^\times$, put $D\otimes\nu=(r\otimes\nu,N)$, using reciprocity for $\nu$.

\subsection{Supercuspidal correspondences in ranks one, two and three}\label{subsec:small-rank-inputs}
For $r\in\{1,2,3\}$, write $\mathcal L_{r,F}$ for the supercuspidal correspondence given by local reciprocity when $r=1$, by~\cite[Section~33.4, Theorem]{BH06} when $r=2$, and by Theorem~\ref{thm:supercuspidal-correspondence} when $r=3$.

\begin{proposition}[Supercuspidal correspondences in ranks one, two and three]\label{prop:small-rank-inputs}
For $r\in\{1,2,3\}$, the map $\mathcal L_{r,F}$ is a bijection between irreducible $r$-dimensional Weil representations and supercuspidal representations of $\GL_r(F)$. It commutes with quasi-character twists. For every irreducible $\tau$, quasi-character $\nu$ of $F^\times$, and $s\in\C$,
\[
\begin{gathered}
\omega_{\mathcal L_{r,F}(\tau)}=\det\tau,\\
\varepsilon\bigl(s,\mathcal L_{r,F}(\tau)\otimes(\nu\circ\det),\psi_F\bigr)
=\varepsilon(s,\tau\otimes\nu,\psi_F).
\end{gathered}
\]
The standard $L$-factors agree as well.
\end{proposition}
\begin{proof}
The rank-one and rank-three assertions follow from the defining inputs. For rank two, the required result is the theorem of~\cite[Section~33.4]{BH06}, with its determinant and additive-character assertions in the following proposition. Its proof for odd residue characteristic is the explicit admissible-pair calculation in~\cite[Section~34.4]{BH06}. In residue characteristic two, existence, including equality after every character twist, is the Existence Theorem of~\cite[Section~50.3]{BH06}, proved in Sections~50.3--50.6; bijectivity is the Bijectivity Theorem of~\cite[Section~52.1]{BH06}, proved in Sections~52.4--52.7. These proofs use local simple characters, local character sums, and descent over tame cubic extensions. The primitive tetrahedral and octahedral cases are included in the latter argument. The counting step in Section~52.4 is a finite-orbit comparison using local tame lifting and Clifford theory. The separate compatibility with restriction to every tame extension discussed in Section~52.9 is not required here.

We specify the epsilon-factor input in applying that proof. The existence argument in~\cite[Sections~30.7--30.9]{BH06} uses global fields. Here it is replaced by Langlands's local construction with the First and Second Main Lemmas, as in Proposition~\ref{prop:induction-duality}. It gives the same rank-one constants, multiplicativity and induction in dimension zero as the characterization in~\cite[Section~29.4]{BH06}; uniqueness in that characterization identifies the constants. The subsequent local twisting and descent calculations therefore apply to our constants. The reciprocity convention is the one of~\cite[Section~29.1(2)]{BH06}: geometric Frobenius corresponds to a uniformizer. Thus this application of the rank-two theorem has no remaining dependence on the global existence proof of epsilon factors.

There is one further point in residue characteristic two.
The proof of the lemma in~\cite[Section~48.5, pp.~302--303]{BH06},
used in Sections~48.4 and~50, invokes the product formula in a
cyclotomic field. We give a local proof. Let $a_F(\chi)=m\geq2$
and let $\delta\in F^\times$ satisfy
\[
 \chi(1+x)=\psi_F(\delta x)\qquad(x\in\mathfrak p_F^{m-1}).
\]
We must show that $\chi(\delta)\Delta_F(\chi,\psi_F)$ is a root of
unity of $2$-power order. Take $b$ as in Lemma~\ref{lem:stationary}.
By additive duality, $v_F(\delta-b)\geq c(\psi_F)-m+1$, so
$\delta/b\in U_F^1$. Both $\chi(\delta/b)$ and $\psi_F(b)$ have
$2$-power order. This proves the assertion for even $m$.

Let $m=2j+1$. For $x\in k$ take any lift $\widetilde x\in\mathcal O_F$
and put
\[
 f(x)=\chi(1+\varpi^j\widetilde x)^{-1}
       \psi_F(b\varpi^j\widetilde x),\qquad
 \Psi(z)=\psi_F(b\varpi^{2j}\widetilde z).
\]
The linearization on $U_F^{j+1}$ gives independence of the lifts and
\[
 f(x+y)=f(x)f(y)\Psi(xy).
\]
Indeed, the quotient of $(1+\varpi^j\widetilde x)(1+\varpi^j\widetilde y)$
by $1+\varpi^j(\widetilde x+\widetilde y)$ is congruent to
$1+\varpi^{2j}\widetilde x\widetilde y$ modulo $\mathfrak p_F^{2j+1}$.
As $\Psi$ is nontrivial, there is an $a\in k$ such that
$\Psi(x^2)=\Psi(ax)$ for all $x$. Taking $y=x$ gives
$f(x)^2\Psi(x^2)=1$, whence $f(x)^4=1$. Thus, for
$G=q^{-1/2}\sum_{x\in k}f(x)$,
\[
 \overline G=q^{-1/2}\sum_{x\in k}f(x)\Psi(ax)=f(a)^{-1}G.
\]
Orthogonality gives $|G|=1$, so $G^2=f(a)$ and $G^8=1$.
Lemma~\ref{lem:stationary} gives
$\chi(\delta)\Delta_F(\chi,\psi_F)=\chi(\delta/b)\psi_F(b)G$,
as required.

For $r=1$ and a quasi-character $\chi$ of $F^\times$, the common $L$-factor is
\[
 L(s,\chi)=\begin{cases}
 (1-\chi(\varpi)q^{-s})^{-1},&\chi\text{ unramified},\\
 1,&\chi\text{ ramified}.
 \end{cases}
\]
On the Weil side this follows from~\eqref{eq:WD-standard-factors}. On the automorphic side, normalize $\operatorname{vol}(\mathcal O_F^\times)=1$ in the defining integral $\int_{F^\times}f(x)\chi(x)|x|_F^s\,d^\times x$. For unramified $\chi$, the test function $f=\one_{\mathcal O_F}$ gives the geometric series above. For ramified $\chi$, all such integrals are Laurent polynomials in $q^{-s}$, and $f(x)=\chi(x)^{-1}\one_{\mathcal O_F^\times}(x)$ gives $1$. For $r>1$, both factors are one.
\end{proof}

\subsection{Generalized Steinberg representations, the Langlands classification and local factors}
For positive integers $h,n_1,\ldots,n_h$ and smooth complex representations $\rho_i$ of $\GL_{n_i}(F)$, write $\rho_1\times\cdots\times\rho_h$ for induction to $\GL_{n_1+\cdots+n_h}(F)$ from the standard upper block parabolic $P$, normalized by the factor $\delta_P^{1/2}$, where $\delta_P$ is the modulus character of $P$. A representation is essentially square-integrable if a real power-of-determinant twist is unitary with matrix coefficients square-integrable modulo the center. For a supercuspidal representation $\rho$ of $\GL_d(F)$ and an integer $a\geq1$, let $\operatorname{St}_a(\rho)$ denote the generalized Steinberg representation, namely the unique essentially square-integrable subquotient on $\GL_{ad}(F)$ of
\[
\bigl(\rho\otimes|\det|_F^{(a-1)/2}\bigr)\times
\bigl(\rho\otimes|\det|_F^{(a-3)/2}\bigr)\times\cdots\times
\bigl(\rho\otimes|\det|_F^{-(a-1)/2}\bigr).
\]
In particular $\operatorname{St}_1(\rho)=\rho$. When $d=1$ and $\rho$ is the trivial character, $\operatorname{St}_a(\rho)$ is the Steinberg representation of $\GL_a(F)$. The segment representation is the unique irreducible subrepresentation of the displayed descending induction by~\cite[Section~9.1]{Zel80}; it is essentially square-integrable by~\cite[Theorem~9.3]{Zel80}. Conversely, that theorem says that every essentially square-integrable representation of a general linear group has this form. The induction functor of~\cite[Section~1.1]{Zel80} includes the same factor $\delta_P^{1/2}$.

For an essentially square-integrable representation $\rho$, let $t(\rho)\in\mathbb R$ be the unique number for which $\rho\otimes|\det|_F^{-t(\rho)}$ is unitary.

\begin{proposition}[Langlands classification]\label{prop:Langlands-quotients}
For essentially square-integrable representations $\rho_1,\ldots,\rho_{r_0}$ with $t(\rho_1)\geq\cdots\geq t(\rho_{r_0})$, the normalized induction $\rho_1\times\cdots\times\rho_{r_0}$ has a unique irreducible quotient $J(\rho_1,\ldots,\rho_{r_0})$. It is independent of the ordering among equal exponents. Every irreducible admissible representation occurs exactly once in this way, up to that reordering.
\end{proposition}
\begin{proof}
We use the Langlands quotient theorem in the form of~\cite[Corollary~3.2 and Theorem~3.5]{Kon03}. Its hypothesis is that $F$ is a nonarchimedean local field of any characteristic and that induction is normalized; its inducing data are irreducible tempered representations, twisted by real unramified characters in the open positive chamber.

Group together the $\rho_i$ with the same exponent $t$. The corresponding representations $\rho_i\otimes|\det|_F^{-t}$ are unitary and square-integrable. Their cuspidal segments have the same real central exponent. Two such segments are either on different cuspidal lines or, when they are on the same line and meet, one contains the other. Consequently no two of them are linked in the sense of~\cite[Section~4.1]{Zel80}. By~\cite[Theorem~9.7(a)]{Zel80}, their normalized induction is irreducible; it is tempered by the local temperedness criterion recalled in~\cite[Section~2.4]{Kon03}. Induction in stages now gives a standard module with strictly decreasing exponents between its tempered factors. Corollary~3.2 of~\cite{Kon03} gives its unique irreducible quotient, and Theorem~3.5 gives uniqueness of these tempered data.

Conversely, Theorem~3.5 of~\cite{Kon03} expresses every irreducible admissible representation as such a quotient. Each of its tempered factors is a direct summand of induction from unitary square-integrable representations by~\cite[Proposition~2.2]{Kon03}. The same unlinked-segment argument makes this induction irreducible, so it is the whole tempered factor. Theorems~9.3 and~9.7(b) of~\cite{Zel80} give its unique square-integrable segment data. This proves exhaustion and uniqueness, including independence of the ordering among equal exponents.

The proof in~\cite[Sections~2--3]{Kon03} uses Jacquet modules, the geometric lemma, matrix-coefficient estimates, Bernstein's infinitesimal characters, and the geometry of restricted roots. No correspondence for Weil representations enters it.
\end{proof}

\Needspace{17\baselineskip}
\begin{theorem}[Correspondence for all three-dimensional parameters]\label{thm:full-GL3-correspondence}
Let
\[
 D\simeq\bigoplus_{i=1}^{r_0}\tau_i\otimes\operatorname{Sp}_{a_i}
\]
be the decomposition~\eqref{eq:WD-block-decomposition} of a three-dimensional Frobenius-semisimple Weil--Deligne parameter. Put
\[
 \rho_i=\operatorname{St}_{a_i}(\mathcal L_{\dim\tau_i,F}(\tau_i))
\]
and order the factors by decreasing $t(\rho_i)$. Then
\begin{equation}\label{eq:full-WD-assignment}
\operatorname{LL}_F(D)=J(\rho_1,\ldots,\rho_{r_0})
\end{equation}
defines a bijection
\[
\operatorname{LL}_F:\operatorname{WD}_3(F)\longrightarrow\operatorname{Irr}_3(F).
\]
For $D=(r,N)$, it satisfies $\omega_{\operatorname{LL}_F(D)}=\det r$. It extends Theorem~\ref{thm:supercuspidal-correspondence}, commutes with every quasi-character twist, and for every quasi-character $\nu:F^\times\to\C^\times$ and every $s\in\C$ satisfies
\[
\begin{aligned}
L\bigl(s,\operatorname{LL}_F(D)\otimes(\nu\circ\det)\bigr)&=L(s,D\otimes\nu),\\
\varepsilon\bigl(s,\operatorname{LL}_F(D)\otimes(\nu\circ\det),\psi_F\bigr)
&=\varepsilon(s,D\otimes\nu,\psi_F).
\end{aligned}
\]
It is independent of the nontrivial additive character used for the factor comparison and is uniquely determined by the rank-one, rank-two, and rank-three supercuspidal correspondences together with the segment and Langlands-quotient prescription above.
\end{theorem}
\begin{proof}
Lemma~\ref{lem:WD-block-decomposition} and Proposition~\ref{prop:Langlands-quotients} give uniqueness of the block and quotient data. Proposition~\ref{prop:small-rank-inputs} then proves bijectivity. The exponent weights of $\operatorname{Sp}_a$ sum to zero, so determinants and central characters agree blockwise. A character twist changes every exponent by the same real number and therefore respects the ordering prescription.

For an irreducible $\tau$, put $\rho=\mathcal L_{\dim\tau,F}(\tau)$. The monodromy kernel in $\tau\otimes\operatorname{Sp}_a$ is $\tau$ with weight $(a-1)/2$. Formula~\eqref{eq:WD-standard-factors} gives
\[
\begin{aligned}
 L(s,\tau\otimes\operatorname{Sp}_a)
 &=L(s+(a-1)/2,\tau),\\
 \varepsilon(s,\tau\otimes\operatorname{Sp}_a,\psi_F)
 &=c_a(s,\tau)\prod_{j=0}^{a-1}
   \varepsilon(s+j-(a-1)/2,\tau,\psi_F),\\
 c_a(s,\tau)&=
 \begin{cases}
  1,&\tau^{I_F}=0,\\
  (-\tau(\varpi))^{a-1}q^{(a-1)(1/2-s)},&\tau\text{ an unramified character}.
 \end{cases}
\end{aligned}
\]
These cases exhaust irreducible $\tau$: a nonzero inertia-fixed space is $W_F$-stable, and an irreducible representation of $W_F/I_F$ is one-dimensional. In the unramified case the weights outside the monodromy kernel sum to $-(a-1)/2$, giving the displayed correction. Proposition~\ref{prop:small-rank-standard-factors} gives the same factors for $\operatorname{St}_a(\rho)$ and proves multiplicativity for its Langlands quotients in total rank three. The supercuspidal compatibilities in ranks one, two, and three therefore prove the two asserted identities. Replacing every $\tau_i$ by $\tau_i\nu$ proves preservation after every character twist.

The three supercuspidal correspondences are independent of the additive character, and~\eqref{eq:full-WD-assignment} makes no further such choice. This proves independence. The uniqueness of the block decomposition and Langlands quotient proves the final uniqueness assertion.
\end{proof}

\begin{remark}[Nonsupercuspidal parameters in dimension three]
The parameters of nonsupercuspidal representations are precisely
\[
\tau_2\oplus\chi,\qquad
\chi_1\oplus\chi_2\oplus\chi_3,\qquad
\chi\otimes\operatorname{Sp}_3,\qquad
(\chi\otimes\operatorname{Sp}_2)\oplus\chi',
\]
where $\tau_2$ is irreducible of dimension two and the other symbols are quasi-characters of $F^\times$. Their images are the corresponding Langlands quotients, with the third parameter giving $\operatorname{St}_3(\chi)$. For example, the parameter with zero monodromy
$\chi|\cdot|_F^{-1}\oplus\chi\oplus\chi|\cdot|_F$ gives the one-dimensional representation $\chi\circ\det$, whereas $\chi\otimes\operatorname{Sp}_3$ has nonzero monodromy and gives the Steinberg twist. Indeed, by Lemma~\ref{lem:WD-block-decomposition}, a three-dimensional Frobenius-semisimple Weil--Deligne parameter is a direct sum of blocks $\tau\otimes\operatorname{Sp}_a$ of total dimension three. Excluding the irreducible three-dimensional block leaves exactly the four displayed forms, and their images follow from~\eqref{eq:full-WD-assignment}.
\end{remark}

\subsection{The local factor calculation in ranks at most three}
\begin{proposition}[Local standard factors in ranks at most three]
\label{prop:small-rank-standard-factors}
Let $\rho$ be supercuspidal on $\GL_d(F)$ and suppose that $ad\leq3$.
Then
\[
\begin{aligned}
 L(s,\operatorname{St}_a(\rho))
 &=L(s+(a-1)/2,\rho),\\
 \varepsilon(s,\operatorname{St}_a(\rho),\psi_F)
 &=c_a(s,\rho)\prod_{j=0}^{a-1}
   \varepsilon(s+j-(a-1)/2,\rho,\psi_F),
\end{aligned}
\]
where $c_a(s,\rho)=1$ unless $\rho=\chi$ is an unramified character,
in which case
\[
 c_a(s,\chi)=(-\chi(\varpi))^{a-1}
             q^{(a-1)(1/2-s)}.
\]
If $\rho_1,\ldots,\rho_r$ are essentially square-integrable,
their total rank is at most three, and their exponents are decreasing,
then
\[
\begin{aligned}
 L(s,J(\rho_1,\ldots,\rho_r))&=\prod_i L(s,\rho_i),\\
 \varepsilon(s,J(\rho_1,\ldots,\rho_r),\psi_F)
   &=\prod_i\varepsilon(s,\rho_i,\psi_F).
\end{aligned}
\]
These assertions hold over every nonarchimedean local field and after
every common quasi-character twist.
\end{proposition}
\begin{proof}
Put $X=q^{-s}$ and write $P_\pi(X)=L(s,\pi)^{-1}$, normalized by
$P_\pi(0)=1$.  We first record the precise local integration input.
For normalized induction $I=\sigma_1\times\cdots\times\sigma_t$,
the Godement--Jacquet integrals generate the fractional ideal
\[
 \prod_i L(s,\sigma_i)\,\C[X,X^{-1}],
 \qquad
 \gamma(s,I,\psi_F)=\prod_i\gamma(s,\sigma_i,\psi_F).
\]
Consequently, for every irreducible subquotient $\pi$ of $I$,
\begin{equation}\label{eq:small-rank-induction-factors}
 P_\pi(X)\mid\prod_i P_{\sigma_i}(X),\qquad
 \gamma(s,\pi,\psi_F)=\prod_i\gamma(s,\sigma_i,\psi_F).
\end{equation}
If $I$ is irreducible, the first divisibility is an equality.
These are the local induction calculations of Godement--Jacquet;
a complete proof, including reducible $I$, is given
in~\cite[Lemmas~2.10.4 and~5.3.1]{Dro26}.
Its integral is $Z(\Phi,Xq^{-(n-1)/2},f)$, which is exactly our
integral with the exponent $s+(n-1)/2$.
Its Fourier transform uses $\psi_F(\tr(XY))$ and self-dual measure.
The proof decomposes a matrix coefficient along a parabolic,
integrates the off-diagonal matrix entries, and applies Fourier
inversion to those entries.  The divisibility follows by lifting
matrix coefficients of a subquotient to $I$.  In the dual integral
the two compact variables are interchanged; their double integral is
unchanged.

For the Steinberg assertion, it suffices to consider $d=1$ and $a=2,3$.
If $\chi$ is ramified, all the factors of its inducing principal
series have $L$-factor one.  Formula~\eqref{eq:small-rank-induction-factors}
therefore proves the assertion, including the epsilon factor.
For an unramified $\chi$, a real power twist reduces us to
$|\chi(\varpi)|=1$; put $\alpha=\chi(\varpi)$ and
$u_j=j-(a-1)/2$.
The product of the rank-one gamma factors is
\[
 \prod_{j=0}^{a-1}\varepsilon(s+u_j,\chi,\psi_F)
 \prod_{j=0}^{a-1}
 \frac{1-\alpha q^{-u_j}X}
      {1-\alpha^{-1}q^{u_j-1}X^{-1}}.
\]
Cancel consecutive factors, using
\[
 \frac{1-\alpha q^{-u}X}
      {1-\alpha^{-1}q^uX^{-1}}
       =-\alpha q^{-u}X.
\]
Since $\sum_{j=0}^{a-2}u_j=-(a-1)/2$, the result is
\begin{equation}\label{eq:small-rank-Steinberg-gamma}
 c_a(s,\chi)\prod_{j=0}^{a-1}
       \varepsilon(s+u_j,\chi,\psi_F)
 \frac{1-\alpha q^{-(a-1)/2}X}
      {1-\alpha^{-1}q^{-(a+1)/2}X^{-1}}.
\end{equation}

We justify that this determines both $L$-factors.  A unitary
square-integrable representation has convergent Godement--Jacquet
integrals for $\Re(s)>0$.  We give the argument.  After a scalar dilation we may take the
test function to be supported in $M_a(\mathcal O_F)$.  Put
\[
 E_k=\{g\in M_a(\mathcal O_F)\cap\GL_a(F):v_F(\det g)=k\}
 \qquad(k\geq0).
\]
Normalize $\GL_a(\mathcal O_F)$ to have volume one.  Each coset
$g\GL_a(\mathcal O_F)$ in $E_k$ has a unique upper triangular
representative with diagonal $\varpi^{m_1},\ldots,\varpi^{m_a}$,
where $m_i\geq0$ and $\sum_i m_i=k$, and with the entries to the
right of $\varpi^{m_i}$ in a fixed system of representatives modulo
$\mf p_F^{m_i}$.  Indeed, the intersection of the column lattice
with the first coordinate line determines $\varpi^{m_1}$.
Choose the basis of the projected lattice in the last $a-1$
coordinates by induction.  Each basis vector has a unique lift
with first coordinate in the prescribed system.  Consequently
\[
 \operatorname{vol}(E_k)=\sum_{m_1+\cdots+m_a=k}q^{\sum_{i=1}^a(a-i)m_i}
 \leq(k+1)^a q^{(a-1)k}.
\]
For a matrix coefficient $f$, the integral of $|f|^2$ over $E_k$
is bounded independently of $k$.  Indeed, multiplication by
$\varpi^{-\lfloor k/a\rfloor}I_a$ carries $E_k$ into the set
$0\leq v_F(\det g)<a$ and preserves $|f|$.  The integral over this
set is finite by square-integrability modulo the center, since the
remaining central units form a compact group.  Cauchy--Schwarz
therefore bounds the absolute integral by a constant times
\[
 \sum_{k\geq0}(k+1)^{a/2}q^{-k\Re(s)},
\]
which converges for $\Re(s)>0$.
The same argument applies to the contragredient.
Thus $P_\pi(X)$ has no zero with $|X|<1$, whereas
$P_{\pi^\vee}(q^{-1}X^{-1})$ has all its zeros in $|X|\leq q^{-1}$.
There can be no cancellation between these two polynomials in the
functional equation.  Formula~\eqref{eq:small-rank-Steinberg-gamma}
therefore gives the asserted $L$-factor and then the asserted epsilon
factor.  Undoing the real power twist proves the formulas for every
$\chi$.

We next compute the factors of the one-dimensional representation
$\chi\circ\det$ on $\GL_b(F)$, for $b=2,3$.  When $\chi$ is unramified,
take $\Phi=\one_{M_b(\mathcal O_F)}$, normalize the multiplicative Haar
measure by $\operatorname{vol}(\GL_b(\mathcal O_F))=1$, and put
$\alpha=\chi(\varpi)$.  Direct integration gives
\begin{equation}\label{eq:small-rank-determinant-integral}
 Z(s,\Phi,\chi\circ\det,1)
  =\prod_{j=1}^{b}
    (1-\alpha q^{(b+1)/2-j}X)^{-1}.
\end{equation}
Indeed, in the preceding count with $a=b$, each coset of
determinant valuation $k$ contributes
$(\alpha q^{-(b-1)/2}X)^k$.  Summing independently over the
diagonal exponents gives
\[
 \prod_{j=1}^b\sum_{m_j\geq0}
 \bigl(q^{b-j}\alpha q^{-(b-1)/2}X\bigr)^{m_j},
\]
which is~\eqref{eq:small-rank-determinant-integral}.
Since $\chi\circ\det$ is a quotient of the descending principal
series with characters $\chi|\cdot|_F^{(b-1)/2-j}$,
$0\leq j<b$, divisibility in
\eqref{eq:small-rank-induction-factors} gives the reverse bound for
its zeta ideal.  Thus~\eqref{eq:small-rank-determinant-integral} is
its $L$-factor.  If $\chi$ is ramified, divisibility gives $L=1$.
The same statements for the contragredient and gamma multiplicativity
then give epsilon multiplicativity for these determinant characters.

We now reduce the remaining quotient assertion to two representations.
In rank two, irreducible principal series and the determinant
characters just computed exhaust the quotient assertion.
The unlinked-segment criterion~\cite[Theorems~4.2 and~9.7(a)]{Zel80}
shows that an induction of a supercuspidal representation of
$\GL_2(F)$ and a character is irreducible.  It also shows that an
induction of $\operatorname{St}_2(\chi)$ and a character $\chi'$
is irreducible unless $\chi'/\chi=|\cdot|_F^{3/2}$ or
$|\cdot|_F^{-3/2}$.  These two exceptions, up to a common twist, have
Langlands quotients
\[
 \Pi_+=J\bigl(\operatorname{St}_2(1)\otimes|\det|_F^{1/2},
                    |\cdot|_F^{-1}\bigr),\qquad
 \Pi_-=J\bigl(|\cdot|_F,
              \operatorname{St}_2(1)\otimes|\det|_F^{-1/2}\bigr).
\]
They are contragredient to one another: transpose-inverse duality
reverses the parabolic and the order of the dual inducing factors,
as in~\cite[Section~6.2.6]{JPSS79}, and uniqueness of the Langlands
quotient identifies the result.

For three inducing characters, a reducible principal series has two
characters with quotient $|\cdot|_F$.  Commuting any intervening
unlinked character places this pair consecutively.  The rank-two
quotient replaces the pair by $\chi\circ\det$ on $\GL_2(F)$.
Its induction with the third character is irreducible except when
the third character extends the two-term segment to a three-term
segment, by~\cite[Theorem~4.2]{Zel80} applied to the segment
representation of Section~3.1 there.  In that exception the three
characters are a common twist of
$|\cdot|_F,1,|\cdot|_F^{-1}$, and their Langlands quotient is a
determinant character on $\GL_3(F)$.
Consequently all these cases follow from irreducible induction and
\eqref{eq:small-rank-determinant-integral}.
The only cases still to check are the twists of $\Pi_+$ and $\Pi_-$.

We exhibit a zeta integral of $\Pi_+$ with a pole at $X=q^{-1}$.
Let $G=\GL_3(F)$, let $P=MU$ be its upper parabolic of type $(2,1)$, let
$\overline P=M\overline U$ be its opposite, and write
$r_P(\pi)=\delta_P^{-1/2}\pi_U$ for the normalized Jacquet module.
Put
\[
 \sigma=\bigl(\operatorname{St}_2(1)\otimes|\det|_F^{1/2}\bigr)
                     \otimes|\cdot|_F^{-1},\qquad
 a_t=\operatorname{diag}(I_2,t).
\]
The quotient $\operatorname{Ind}_P^G\sigma\twoheadrightarrow\Pi_+$
dualizes to an injection
$\Pi_+^\vee\hookrightarrow\operatorname{Ind}_P^G\sigma^\vee$,
where induction is normalized.  Ordinary Frobenius reciprocity gives
a surjection $r_P(\Pi_+^\vee)\twoheadrightarrow\sigma^\vee$.
Taking smooth duals and using the canonical pairing of opposite
Jacquet modules gives
\[
 \sigma\hookrightarrow r_{\overline P}(\Pi_+).
\]
For contragredients of normalized inductions and Frobenius
reciprocity see~\cite[\S I.3, p.~243]{Wal03}, and for the duality
of opposite Jacquet modules see~\cite[Corollary~I.4.2, p.~245]{Wal03}.
Passing from $r_{\overline P}(\Pi_+)$ to the unnormalized Jacquet
module $(\Pi_+)_{\overline U}$ replaces $\sigma$ by
$\sigma\delta_{\overline P}^{1/2}$.
Since $\delta_{\overline P}(a_t)=|t|_F^2$, every $a_t$ acts on this
subrepresentation as
\[
 |t|_F^{-1}|t|_F=1.
\]
Choose a nonzero vector $z$ in it and, by the nondegeneracy of the
canonical pairing, choose
$z'\in(\Pi_+^\vee)_U$ with $\langle z,z'\rangle_{\overline U}=1$.
Choose lifts $v,v'$ in $\Pi_+,\Pi_+^\vee$, respectively.  Averaging
$v$ over the compact group $\{a_u:u\in\mathcal O_F^\times\}$ makes
it invariant under that group and preserves its image $z$.
For the matrix coefficient
\[
 f(g)=\langle\Pi_+(g)v,v'\rangle,
\]
Casselman's exact asymptotic formula
\cite[Theorem~I.4.1, p.~245]{Wal03} gives an integer
$N\geq1$ such that
\begin{equation}\label{eq:small-rank-constant-coefficient}
 f(a_{\varpi^k u})=1
 \qquad(k\geq N,\ u\in\mathcal O_F^\times).
\end{equation}
Here $a_{\varpi^k}$ contracts $\overline U$.  In the normalization
of~\cite[Theorem~I.4.1, p.~245]{Wal03}, the factor
$\delta_{\overline P}^{1/2}(a_{\varpi^k})$ converts the normalized
Jacquet action into the action on $(\Pi_+)_{\overline U}$ used above.
The assertion for all units follows from the invariance of $v$.
The ground field in~\cite[p.~237]{Wal03} may have arbitrary
characteristic.

Choose $c\geq1$ so that $v$ and $v'$ are fixed by
$1+\varpi^cM_3(\mathcal O_F)$, and put
$H=1+\varpi^cM_2(\mathcal O_F)$.
Consider the following subset $\Omega$ of $M_3(F)$:
\[
 g(h,x,y,t)=
 \begin{pmatrix}I_2&0\\y&1\end{pmatrix}
 \begin{pmatrix}h&0\\0&t\end{pmatrix}
 \begin{pmatrix}I_2&x\\0&1\end{pmatrix}
 =\begin{pmatrix}h&hx\\yh&yhx+t\end{pmatrix},
\]
where
\[
 h\in H,\quad x\in\varpi^c\mathcal O_F^{2\times1},\quad
 y\in\varpi^c\mathcal O_F^{1\times2},\quad
 t\in\varpi^N\mathcal O_F.
\]
These are coordinates on the open set with invertible upper-left
block: the inverse sends a block matrix $(g_{ij})$ to
\[
 h=g_{11},\qquad x=h^{-1}g_{12},\qquad
 y=g_{21}h^{-1},\qquad t=g_{22}-g_{21}h^{-1}g_{12}.
\]
Consequently $\Omega$ is compact open, including at $t=0$, and
$\Phi=\one_\Omega$ is a Schwartz function on the full matrix space.
For $t\ne0$, the invariances of $v,v'$ and
\eqref{eq:small-rank-constant-coefficient} give
$f(g(h,x,y,t))=f(a_t)=1$.

The determinant is $(\det h)t$ and the additive Jacobian of these
coordinates is $|\det h|_F^2=1$.  Multiplicative Haar measure is a
positive constant times $|\det g|_F^{-3}$ times additive matrix
measure.  Converting $dt$ to a positive constant times
$|t|_F\,d^\times t$, we therefore obtain
\[
 dg=C_0|t|_F^{-2}\,dh\,dx\,dy\,d^\times t,\qquad C_0>0.
\]
Normalize $d^\times t$ to give $\mathcal O_F^\times$ volume one.
The exponent in the rank-three Godement--Jacquet integral is $s+1$,
so integration over $h,x,y$ yields
\begin{equation}\label{eq:small-rank-quotient-pole}
 Z(s,\Phi,f,1)
 =C\int_{\varpi^N\mathcal O_F\setminus\{0\}}
       |t|_F^{s-1}\,d^\times t
 =C\frac{(qX)^N}{1-qX},\qquad C>0.
\end{equation}
The numerator is $C\ne0$ at $X=q^{-1}$.  The definition of the
zeta ideal therefore gives $1-qX\mid P_{\Pi_+}(X)$.
On the other hand, the Steinberg calculation and
\eqref{eq:small-rank-induction-factors} give
\[
 P_{\Pi_+}(X)\mid(1-q^{-1}X)(1-qX),\qquad
 P_{\Pi_-}(X)\mid(1-q^{-1}X)(1-X).
\]
Both gamma factors are the product belonging to the three characters
$|\cdot|_F,1,|\cdot|_F^{-1}$.  After cancellation its nonmonomial
part is
\[
 \frac{1-q^{-1}X}{1-q^{-2}X^{-1}}.
\]
The zero $X=q$ forces $1-q^{-1}X$ to divide $P_{\Pi_+}$, and the
pole $X=q^{-2}$ forces that factor to divide $P_{\Pi_-}$.
The remaining possible factors $1-qX$ and $1-X$ must occur together:
after replacing $X$ by $q^{-1}X^{-1}$ on the contragredient side,
they have the same zero $X=q^{-1}$.
Since the first has already been proved to occur, we obtain
\[
 P_{\Pi_+}(X)=(1-q^{-1}X)(1-qX),\qquad
 P_{\Pi_-}(X)=(1-q^{-1}X)(1-X).
\]
These are exactly the products of the factors of their respective
standard modules.  Gamma multiplicativity now gives the required
epsilon identities as well.

An unramified common twist replaces $X$ everywhere in this argument
by $\chi(\varpi)X$ and replaces the contragredient twist by its
inverse.  A ramified common twist makes all three cuspidal $L$-factors
equal to one, so divisibility and gamma multiplicativity suffice.
This proves all assertions, including their compatibility with every
quasi-character twist.
\end{proof}

\appendix
\section{A close-fields comparison}\label{app:close-fields}
Let $F$ be a nonarchimedean local field of mixed characteristic $(0,3)$, let $k$ be its residue field, put $q=|k|$, $e=v_F(3)$, and $F_0=k((t))$. We compare the mixed-characteristic construction with the equal-characteristic Fourier construction by close-fields transport in the small-conductor range of Remark~\ref{rem:mixed-equal-close-fields}.

For an integer $1\leq\ell\leq e$, one has $3\in\mathfrak p_F^\ell$. After choosing a uniformizer $\varpi$ of $F$, Teichmueller expansion identifies $\mathcal O_F/\mathfrak p_F^\ell$ with $k[t]/(t^\ell)$ by $\varpi\mapsto t$, and the induced identification of $\mathfrak p_F/\mathfrak p_F^{\ell+1}$ respects the structural map below. Thus $F$ and $F_0=k((t))$ have isomorphic Deligne triples of level $\ell$; fix such an isomorphism
\[
 \Tr_{\ell}(F)\simeq\Tr_{\ell}(F_0),\qquad
 \Tr_{\ell}(L)=
 (\mathcal O_L/\mathfrak p_L^{\ell},
  \mathfrak p_L/\mathfrak p_L^{\ell+1},\epsilon_L),
\]
for a local field $L$, where
\[
\begin{aligned}
 \epsilon_L:\mathfrak p_L/\mathfrak p_L^{\ell+1}
 &\longrightarrow\mathcal O_L/\mathfrak p_L^\ell,\\
 x+\mathfrak p_L^{\ell+1}&\longmapsto x+\mathfrak p_L^\ell.
\end{aligned}
\]
\begin{lemma}[Weil representations under close-fields transport]\label{lem:close-fields-Weil-transport}
For the fixed level-$\ell$ triple isomorphism, there is an additive character $\psi_{F_0}$ of conductor ideal $\mathfrak p_{F_0}$ whose restriction to $\mathfrak p_{F_0}^{1-\ell}/\mathfrak p_{F_0}$ corresponds to $\psi_F|_{\mathfrak p_F^{1-\ell}/\mathfrak p_F}$. Quasi-characters of Swan conductor less than $\ell$ correspond on the unit quotients and have the same prescribed values on the chosen uniformizers. Deligne's equivalence identifies Weil representations trivial on the $\ell$th upper ramification group and preserves determinants, Frobenius actions and local factors for these additive characters.
\end{lemma}
\begin{proof}
Additive duality extends the prescribed character on
$\mathfrak p_{F_0}^{1-\ell}/\mathfrak p_{F_0}$ to $\psi_{F_0}$.
Its nontrivial restriction to $\mathcal O_{F_0}/\mathfrak p_{F_0}$
gives conductor ideal $\mathfrak p_{F_0}$.
The self-dual measures give $\mathcal O_F$ and $\mathcal O_{F_0}$
the same volume $q^{1/2}$.

We specify the locality and the precision of the comparison.
Deligne's equivalence of bounded extensions is
\cite[Theorem~2.8, p.~138]{Del84}; its condition $C^\ell$ means that
the $\ell$th upper ramification group of the normal closure is
trivial~\cite[Section~1.3, p.~127]{Del84}.
The equivalence preserves the ramification filtrations and residue-field
extensions, by the truncated Newton-polygon construction and
\cite[Sections~1.5.1--1.5.3 and~3.4.1]{Del84}.
Passing to automorphism groups gives the quotient-group isomorphism
of~\cite[Section~3.5, p.~144]{Del84}. It respects the quotient onto
the residue-field Galois group and therefore identifies the Weil
groups modulo their $\ell$th upper ramification groups, with geometric
Frobenius on the unramified quotient. Tensor products and determinants
are consequently preserved.

The multiplicative groups supplied by the triples are
$F^\times/U_F^\ell$ and $F_0^\times/U_{F_0}^\ell$.
Their compatibility with reciprocity is
\cite[Proposition~3.6.1, pp.~145--147]{Del84}. Its proof uses Dwork's
local description of reciprocity, with geometric Frobenius corresponding
to a uniformizer, and the norm maps between truncated extensions.
The chosen triple isomorphism sends the class of $\varpi$ to that of
$t$, so it gives exactly the character correspondence in the statement.
A ramified character of Swan conductor $d<\ell$ has conductor exponent
$d+1\leq\ell$; the endpoint $d=\ell-1$ is thus included.

For completeness the epsilon comparison can be obtained directly from
our local constants. For a ramified character $\chi$ of conductor
exponent $a\leq\ell$, apply
Lemma~\ref{lem:rank-one-finite-formula} with
$\gamma=\varpi^{a-1}$. The sum uses only
$\mathcal O_F^\times/U_F^a$, the value $\chi(\varpi)$, and the
restriction of $\psi_F$ to
$\mathfrak p_F^{1-a}/\mathfrak p_F$. The triple isomorphism and the
chosen additive characters identify all these data. The unramified
case follows from the rank-one unramified formula. Hence corresponding
rank-one representations have equal local constants.

Let $V$ have finite image and factor through $G=\Gal(M/F)$ with
$M$ fixed by the $\ell$th upper ramification group. The dimension-zero
induced-character presentation gives
\[
 [V]=(\dim V)[1]+\sum_i n_i\Ind_{H_i}^{G}(\chi_i-1).
\]
Put $E_i=M^{H_i}$. Deligne's construction induces a triple
isomorphism over the corresponding $E_i$ at level
$\ell_i=\psi_{E_i/F}(\ell)$, where $\psi_{E_i/F}$ is the inverse
Herbrand function~\cite[Section~3.4.1, p.~142]{Del84}.
The characters $\chi_i$ factor through
$E_i^\times/U_{E_i}^{\ell_i}$.
The trace compatibility of these triples identifies
$\psi_F\circ\Tr_{E_i/F}$ with its counterpart;
this is~\cite[Lemma~3.7.2, p.~149]{Del84}.
The rank-one comparison over these extensions, together with
induction in dimension zero from
Proposition~\ref{prop:induction-duality}, now compares the local
constants of every summand in the displayed presentation. It therefore
compares those of $V$.

Every irreducible Weil representation with finite inertia image is an
unramified twist of one with finite image. Indeed a power of Frobenius
centralizes the finite inertia image and hence acts by a scalar;
an unramified twist makes this power the identity. Corresponding
unramified twists have the same uniformizer value $z$, and their local
constant multiplier is $z^{a_F(V)-\dim V}$ for our characters of
conductor ideal $\mathfrak p_F$. The ramification comparison preserves
$a_F(V)$, so the finite-image result extends to all irreducible Weil
representations, and then to arbitrary ones by semisimplification and
multiplicativity. The equality of conductor exponents gives equality
for every $s$. The $L$-factors agree because the equivalence preserves
inertia invariants and their Frobenius actions.

This is the proof of~\cite[Proposition~3.7.1 and Remark~3.7.3,
pp.~148--150]{Del84}, using the local construction of epsilon factors
in Proposition~\ref{prop:induction-duality} in place of the existence
result cited there. In Deligne's notation $n(\psi)=-c(\psi)=-1$,
so his additive comparison window is precisely
$\mathfrak p^{1-\ell}/\mathfrak p$.
Finally, Lemma~\ref{lem:single-break} gives the sole upper break
$m/3$ for an irreducible cubic representation of Swan conductor $m$;
therefore $m<3e$ permits $\ell=e$.
\end{proof}

Fix the compatible additive character supplied by Lemma~\ref{lem:close-fields-Weil-transport}.

For $F$ and $F_0$, use the Iwahori orders, normalizers, and regular inducing representations of Proposition~\ref{prop:automorphic-normalized-count}.

\begin{lemma}[Close-fields transport of supercuspidal representations]\label{lem:finite-automorphic-transport}
Suppose $m>0$, $3\nmid m$, and $m<3\ell$. The chosen triple isomorphism identifies the regular irreducible inducing representations over $F$ and $F_0$, including their central values on the chosen uniformizers. Let $\pi$ and $\pi_0$ be the compact inductions of a pair of inducing representations identified in this way. Then $\Sw_F(\pi)=\Sw_{F_0}(\pi_0)=m$, and their central characters are identified on the unit quotients and have the prescribed values on $\varpi$ and $t$. Let $\nu$ and $\nu_0$ be corresponding quasi-characters of Swan conductor $d<\ell$ under Lemma~\ref{lem:close-fields-Weil-transport}, with equal values on $\varpi$ and $t$. Then
\[
 \varepsilon(s,\pi\nu,\psi_F)
 =\varepsilon(s,\pi_0\nu_0,\psi_{F_0})\qquad(s\in\C).
\]
\end{lemma}
\begin{proof}
Choose lattice-shift matrices $\Pi$ over $F$ and $\Pi_0$ over $F_0$ such that
\[
 \Pi^3=\varpi I_3,\qquad \Pi_0^3=tI_3,\qquad
 \det\Pi=\varpi,\qquad \det\Pi_0=t.
\]
Write $\mathfrak d$ for the diagonal integral matrices. The cyclic presentation
\[
 \mathfrak a=\mathfrak d\oplus\Pi\mathfrak d\oplus\Pi^2\mathfrak d,
 \qquad \Pi^3=\varpi I_3,
\]
with conjugation by $\Pi$ cycling the diagonal entries, identifies $\mathfrak a/\mathfrak p_{\mathfrak a}^J$ over the two fields for integers $1\leq J\leq3\ell$. Indeed $\mathfrak p_{\mathfrak a}^{3\ell}=\varpi^\ell\mathfrak a$, and multiplication in this presentation uses only the truncated coefficient ring and multiplication by the chosen uniformizer. Write $\mathfrak a_0,K_0,\Pi_0$ for the corresponding objects over $F_0$, with $\Pi_0^3=tI_3$, and let $\iota_J$ be the induced isomorphism of the truncated hereditary orders. The normal forms give the group isomorphism
\[
 K/U_{\mathfrak a}^J\xrightarrow{\sim}K_0/U_{\mathfrak a_0}^J,
 \qquad \varpi^b\Pi^i a\longmapsto t^b\Pi_0^i\iota_J(a),
\]
where $b\in\Z$, $0\le i<3$, and $a\in\mathfrak a^\times/U_{\mathfrak a}^J$. It respects multiplication because $\iota_J$ respects conjugation by the lattice-shift matrices; it sends $\varpi I_3$ to $tI_3$ and preserves the three nonzero coefficients defining regularity. Transport $\rho$ by this isomorphism to $\rho_0$. Proposition~\ref{prop:automorphic-normalized-count} then gives
\[
 \pi=\cInd_K^{\GL_3(F)}\rho,\qquad
 \pi_0=\cInd_{K_0}^{\GL_3(F_0)}\rho_0.
\]
For arbitrary central values, apply that proposition after a common unramified twist and then undo the twist. The group isomorphism identifies the prescribed scalar actions of the central generators.

Put $S=\max(m,3d)$ and $J=S+1$. Then $J\leq3\ell$. We compute the factor using only this quotient. Normalize multiplicative Haar measure by $\vol(\mathfrak a^\times)=1$. Averaging the diagonal matrix coefficients of $\rho$ gives a linear combination $f$ of matrix coefficients of $\pi$, supported on $K$, with
$f(g)=\tr\rho(g)/\dim\rho$ on $K$. Use $\Phi=\one_{1+\mathfrak p_{\mathfrak a}^J}$ in~\eqref{eq:GJ}. Since $J\geq m+1$ and $\det U_{\mathfrak a}^J\subset U_F^{\lceil J/3\rceil}\subset U_F^{d+1}$, $Z(s,\Phi,f,\nu)=\vol(U_{\mathfrak a}^J)$. The trace duality $\mathfrak a^\perp=\mathfrak p_{\mathfrak a}$ and $[\mathfrak a:\mathfrak p_{\mathfrak a}]=q^3$ give
\[
 \widehat\Phi(Y)=q^{3/2-3J}\psi_F(\tr Y)\one_{\mathfrak p_{\mathfrak a}^{-S}}(Y).
\]
The intersection $K\cap\mathfrak p_{\mathfrak a}^{-S}$ is the disjoint union of $\Pi^j\mathfrak a^\times$ for $j\geq-S$. In the dual integral the shell with determinant valuation $j$ contributes a multiple of $q^{js}$. Theorem~\ref{thm:general-automorphic-factors} gives $\Sw_F(\pi\nu)=S$. Comparing the coefficient of $q^{-Ss}$ with~\eqref{eq:epsilon-exponent}, in the half-plane of convergence, therefore gives
\[
 \begin{split}
 \Delta_F(\pi\nu,\psi_F)
 ={}&\frac{q^{-3(S+1)/2}}{\dim\rho}
 \sum_{a\in\mathfrak a^\times/U_{\mathfrak a}^{S+1}}
 \psi_F\bigl(\tr(\Pi^{-S}a)\bigr)\\
 &\hspace{7mm}\cdot\tr\rho(a^{-1}\Pi^S)
 \nu\bigl(\det(\Pi^{-S}a)\bigr)^{-1}.
 \end{split}
\]
For the normalization, the shell $j=-S$ contributes $q^{2S}$ from $|\det Y|^{2-s}$; the epsilon monomial contributes $q^{S/2}$. Together with $q^{3/2-3J}$ these give the displayed factor. Dividing by $Z(s,\Phi,f,\nu)=\vol(U_{\mathfrak a}^J)$ cancels the measure of each unit coset. Each summand is independent of its representative: changing $a$ by $U_{\mathfrak a}^J$ changes the trace argument by $\tr(\mathfrak p_{\mathfrak a})\subset\mathfrak p_F$ and the determinant by $U_F^{d+1}$, and $\rho$ kills $U_{\mathfrak a}^J$.

The trace arguments lie in
$\mathfrak p_F^{-\lfloor S/3\rfloor}/\mathfrak p_F$; since $\lfloor S/3\rfloor+1\leq\ell$, the transported additive characters agree on them. The determinant unit values require only $\mathcal O_F/\mathfrak p_F^{d+1}$, and $\nu(\det(\Pi^{-S}a))=\nu(\varpi)^{-S}\nu(\det a)$. The group isomorphism above gives
\[
 \rho_0(\iota_J(a)^{-1}\Pi_0^S)=\rho(a^{-1}\Pi^S),
\]
including the central factor when $S\ge3$. Thus every summand and the normalization in the two finite sums agree, so
$\Delta_F(\pi\nu,\psi_F)=\Delta_{F_0}(\pi_0\nu_0,\psi_{F_0})$.
Their common Swan conductor $S$ and~\eqref{eq:epsilon-exponent} give the claimed identity for every $s$.
\end{proof}

\begin{proposition}[Close-fields comparison in the small-conductor range]\label{prop:close-fields-comparison}
Let $\pi$ be a supercuspidal representation of $\GL_3(F)$ with $m=\Sw_F(\pi)>0$, $3\nmid m$, and $2m<3e$, and put $\ell=\lfloor2m/3\rfloor+1$. Let $\pi_0$ be its transport to $F_0$ under Lemma~\ref{lem:finite-automorphic-transport}, let $\sigma_0$ be the Weil representation attached to $\pi_0$ by Theorem~\ref{thm:equal-characteristic-comparison}, and let $\sigma$ be the transport of $\sigma_0$ to $W_F$ under Deligne's equivalence for the fixed level-$\ell$ triple isomorphism. Then $\det\sigma=\omega_\pi$, and $\sigma$ satisfies~\eqref{eq:combined-matching} with $\pi$ for every quasi-character twist.
\end{proposition}
\begin{proof}
Put $D=\lfloor2m/3\rfloor$, so $\ell=D+1\leq e$. Then $m<3\ell$, and simultaneous transport covers every twisting character with $d\leq D$.

Theorem~\ref{thm:equal-characteristic-comparison}, Deligne's compatibility with determinants, and Lemma~\ref{lem:finite-automorphic-transport} give $\det\sigma=\omega_\pi$. For $d<\ell$, the twisted Weil representation has break $\max(m/3,d)<\ell$, so Deligne's factor comparison and Lemma~\ref{lem:finite-automorphic-transport} prove the matching identity.

Here the equal-characteristic comparison also holds for the compatible character $\psi_{F_0}$: its already-proved determinant identity and the additive-character scaling formula extend the comparison from the residue character used in the Fourier construction to every nontrivial additive character.

For $d>D$, one has $3d>2m$. Proposition~\ref{prop:minimal-cubic-types} and Subsection~\ref{subsec:adapted-character-model} supply adapted data $(E,\beta,\xi)$ for $\pi$; choose the coefficient $c\in F^\times$ for $\nu$ from Lemma~\ref{lem:stationary}. Put $x=\beta/c$. Its radical depth is $3d-m>m$, so the deep simple-character formula gives
\[
 \xi(1+x)=\psi_F\bigl(\tr(\beta^2/c)\bigr)=1,
\]
since $\beta^2/c\in\mathfrak p_{\mathfrak a}^{3d-2m}\subset\mathfrak p_{\mathfrak a}$. The Iwahori minor bounds give
\[
\begin{aligned}
 v_F(\tr x)&\geq d-\lfloor m/3\rfloor\geq\lfloor d/2\rfloor+1,\\
 v_F(s_2(x))&\geq2d-\lfloor2m/3\rfloor>d,\qquad
 v_F(\det x)=3d-m>d.
\end{aligned}
\]
Thus $\nu(\det(1+x))=\psi_F(c\tr x)=\psi_F(\tr\beta)$. In~\eqref{eq:general-automorphic-scalar}, the first identity gives $\xi(\beta+c)=\omega_\pi(c)$ and the second cancels the additive factor. Hence
\[
 \varepsilon(s,\pi\nu,\psi_F)
 =\omega_\pi(c)^{-1}\varepsilon(s,\nu,\psi_F)^3.
\]
The transported Weil representation has break $m/3<d/2$ and determinant $\omega_\pi$. Theorem~\ref{thm:DH} gives the same expression for its twisted epsilon factor. This proves the remaining matching identities. Common character twists are restored by Lemma~\ref{lem:twist-conductors}.
\end{proof}

The parameter bound $m<3e$ is larger than the range in which these twists can be transported together. Extending the alternative to all $m<3e$ would additionally require a relative epsilon comparison for
\[
 e\leq d\leq\lfloor2m/3\rfloor,
\]
whose twisting characters cannot be transported at precision $e$. Such a comparison must retain the full factor $\varepsilon(s,\nu,\psi_F)^3$ over $F$; it is not a consequence of the finite transport lemma. The direct proof of Theorem~\ref{thm:mixed-all-minimal} covers these conductors without that additional comparison.

\section*{Acknowledgments}
The author used ChatGPT to explore candidate constructions for the correspondence and to develop calculations that tested and refined those constructions, as well as to suggest simplifications, identify errors, and assist with the exposition.

\begingroup
\raggedbottom

\endgroup
\end{document}